\documentclass[a4paper, reqno, 11pt]{amsart}   	
\usepackage[DIV=12, oneside]{typearea}			
\usepackage[english]{babel}

\usepackage{csquotes}

\usepackage{amsmath}
\usepackage{amstext,amssymb,amsopn,amsthm}
\usepackage{dsfont}  
\usepackage{thmtools}

\usepackage{tikz}
\usepackage{pgfplots}
\pgfplotsset{compat=newest}
\usetikzlibrary{patterns}
\usepgfplotslibrary{fillbetween}

\usepackage[backgroundcolor=white, bordercolor=blue, linecolor=blue]{todonotes}
\usepackage{enumitem}  
\usepackage[titletoc,title]{appendix}
\usepackage[most]{tcolorbox} 
\newtcolorbox{bluebox}{ 
  colframe=blue,
  colback=blue!5,
  boxrule=0.8pt,
  arc=2mm
}
\newtcolorbox{graybox}{
  colback=gray!10,
  colframe=gray!10,
  boxrule=0pt,
  arc=2mm
}

\theoremstyle{plain}
\declaretheorem[title=Theorem, parent=section]{Theorem}
\declaretheorem[title=Lemma,sibling=Theorem]{Lemma}
\declaretheorem[title=Proposition,sibling=Theorem]{Proposition}
\declaretheorem[title=Corollary,sibling=Theorem]{Corollary}

\theoremstyle{definition}
\declaretheorem[title=Definition,sibling=Theorem]{Definition}
\declaretheorem[title=Remark,sibling=Theorem]{Remark}
\declaretheorem[title=Remark, numbered=no]{Remark*}

\declaretheorem[title=Assumption, numbered=no]{Assumption*}

\def\XXint#1#2#3{{\setbox0=\hbox{$#1{#2#3}{\int}$}
     \vcenter{\hbox{$#2#3$}}\kern-.5\wd0}}

\numberwithin{equation}{section} 
\addto\extrasenglish{} 
\addto\extrasenglish{}
\addto\extrasenglish{}

\usepackage[ maxbibnames=5, style=alphabetic, doi=false,isbn=false , url=false]{biblatex} 
\AtBeginBibliography{\small}

\makeatletter
\providecommand\@dotsep{5}
\def\listtodoname{List of Todos}
\def\listoftodos{\@starttoc{tdo}\listtodoname}
\makeatother

\usepackage[colorlinks=true, linkcolor=black, citecolor=black, hypertexnames=false]{hyperref} 

\newcommand{\N}{\mathds{N}}
\newcommand{\R}{\mathds{R}}

\newcommand{\Z}{\mathds{Z}}
\newcommand{\Sph}{\mathbb{S}}

\newcommand{\ind}{\mathds{1}}
\newcommand{\intd}{\, \mathrm{d}} 

\DeclareMathOperator{\supp}{supp}
\DeclareMathOperator{\pv}{p.v.}

\newcommand{\eps}{\varepsilon}
\renewcommand{\d}{\textnormal{\,d}}

\begin{document}
	\allowdisplaybreaks
	\title[Optimal regularity of the free boundary]{Optimal regularity of the free boundary for parabolic nonlocal obstacle problems}
    \author{Philipp Svinger}
    \author{Marvin Weidner}
	
	\address{Fakult{\"a}t f{\"u}r Mathematik, Universit{\"a}t Bielefeld, Postfach 10 01 31, 33501 Bielefeld, Germany}
	\email{psvinger@math.uni-bielefeld.de}

    \address{Institute for Applied Mathematics, University of Bonn, Endenicher Allee 60, 53115, Bonn, Germany}
    \email{mweidner@uni-bonn.de}
    \urladdr{https://sites.google.com/view/marvinweidner/}

	\makeatletter
	\@namedef{subjclassname@2020}{%
		\textup{2020} Mathematics Subject Classification}
	\makeatother
	
	

\begin{abstract} 
We study higher regularity of the free boundary in the parabolic nonlocal obstacle problem for general $2s$-stable operators with $s \in (1/2,1)$. We show that, for smooth obstacles and smooth kernels, the free boundary is $C^\infty$ in space and $C^{5/2}$ in time near regular points. Moreover, we construct a counterexample showing that the free boundary is in general not better than $C^{5/2}$ in time. The lack of smoothness in time near regular points is a purely nonlocal phenomenon. In fact, we establish a criterion for smoothness of the free boundary near a regular point based on the absence of singular points near the corresponding time slice.
\end{abstract}

\maketitle


\section{Introduction} \enlargethispage{\baselineskip}
The goal of this paper is to study the higher regularity of the free boundary in the parabolic nonlocal obstacle problem. Given an obstacle $\varphi \in C^\infty_c(\mathbb{R}^d)$, we consider the solution $u$ to
\begin{equation}
    \label{eq:ParabolicObstacleProblem}
\left\{
\begin{aligned}
\min \{ \partial_t u - Lu, u - \varphi \} &= 0
    && \text{in } (-T,0) \times \mathbb{R}^d, \\
u(-T,\cdot) &= \varphi
    && \text{in } \mathbb{R}^d,
\end{aligned}
\right.
\end{equation}
where $L$ is an integro-differential operator of order $2s$ with $s\in (1/2,1)$ of the form
\begin{align}
\label{eq:operator-L}
-Lu(t,x) = \pv \int _{\R^d} (u(t,x)-u(t,y))  K\left( x-y \right) \intd y
\end{align}
with a uniformly elliptic and homogeneous kernel $K$, i.e. it holds that for some $0 < \lambda \le \Lambda$
\begin{equation} \label{eq:ellipticity-K}
    K(h) = |h| ^{-d-2s}K(h/|h|), \quad \lambda \leq K(h/|h|) = K(-h/|h|)\leq \Lambda, \qquad \forall h\in \R^d.
\end{equation}
Moreover, we assume that $K \in C^\infty(\mathbb{S}^{d-1})$. Note that this class of operators contains the fractional Laplacian $-(-\Delta)^s$ as a special case, which corresponds to $K(h) = |h|^{-d-2s}$.

Obstacle problems of the form \eqref{eq:ParabolicObstacleProblem} arise naturally in the study of optimal stopping problems for L\'evy processes. An important application is the pricing of American options, where nonlocal diffusion operators are particularly relevant as they allow for jumps of the underlying stochastic process (see  \cite{Caffarelli2013,Barrios2018}). 
One of the main challenges in the study of such problems is to understand the regularity of the free boundary. The study of this question goes back to the pioneering works of Caffarelli and Kinderlehrer--Nirenberg \cite{Caffarelli1977,Kinderlehrer1977,Kinderlehrer1978}. Over the past two decades, considerable progress has been made in the regularity theory for nonlocal obstacle problems (see \cite{Silvestre2006,Caffarelli2008,Caffarelli2017,Barrios2018,Figalli2023,RosOton2023,Kukuljan2023,RosOton2025,RosOton2024,RosOton2026,Athanasopoulos2026}). However, while smoothness of the free boundary near regular points is by now well known in the elliptic problem (see \cite{Koch2015,DeSilva2016,Jhaveri2017,Koch2019,Abatangelo2020}), the corresponding question has remained open in the parabolic setting. 

In this paper, we show that \emph{the situation in the parabolic case is fundamentally different}. In fact, near regular points the free boundary is always smooth in space, but may fail to be smooth in time.

The nature of the parabolic nonlocal obstacle problem changes completely depending on whether $s < \frac{1}{2}$, $s = \frac{1}{2}$, or $s > \frac{1}{2}$, due to the different relative orders of the operators $\partial_t$ and $L$ in these regimes. The supercritical case $s < \frac{1}{2}$, in which the time derivative is the leading term, was studied in \cite{RosOton2023}, while the regularity theory in the critical case $s = \frac{1}{2}$ was developed in \cite{Figalli2023}. In this paper, we focus on the subcritical case $s \in (\frac{1}{2},1)$, in which the diffusion operator $L$ is of higher order than $\partial_t$.

In this regime, the study of the free boundary
\begin{align*}
\Gamma := \partial \{u > \varphi\} \cap Q, \quad \text{where } Q:= (-T,0) \times \mathbb{R}^d
\end{align*}
was initiated in \cite{Barrios2018} for the fractional Laplacian, and their results were subsequently extended to general operators \eqref{eq:operator-L} in \cite{Figalli2023}. As in the elliptic case, the free boundary $\Gamma$ can be decomposed into a set of regular points and a set of singular points. At any regular point $z_0 \in \Gamma$ it holds
\begin{align}
\label{eq:def-free boundary-point-regular}
c r^{1+s} \leq \sup_{Q_r(z_0)} (u-\varphi) \leq C r^{1+s}
\end{align}
for some constants $C \geq c > 0$ and all $r>0$ small enough, whereas at any singular point $z_0\in \Gamma$,
\begin{align*}
0 \leq \sup_{Q_r(z_0)} (u-\varphi)
\leq C_\varepsilon r^{2-\varepsilon}
\end{align*}
for any $\varepsilon > 0$. Here, $Q_r(z_0) := (t_0-r^{2s},t_0+r^{2s}) \times B_r(x_0)$ denotes a parabolic cylinder, and $z_0 := (t_0,x_0)$. Moreover, it is shown in \cite{Barrios2018,Figalli2023} that the set of regular points is relatively open in $\Gamma$ and that the free boundary is of class $C^{1,\alpha}$ in space and time near any regular point for some $\alpha > 0$.

The question of higher regularity of the free boundary was addressed by Kukuljan in \cite{Kukuljan2023}, who established that the free boundary is of class $C^{2,\alpha}_p$ near any regular point, where $C^\beta_p = C_t^{\beta/(2s)}\cap C_x^{\beta}$ denotes the H\"older space with respect to the parabolic scaling. However, in contrast to the elliptic problem, higher regularity of the free boundary beyond $C^{2,\alpha}_p$ has remained open, even for the fractional Laplacian. The following question was posed in \cite{Kukuljan2023}:
\begin{equation}
\label{eq:main-question}
\begin{gathered}
\text{\itshape Is it true that the free boundary is $C^\infty$ (at least in space) near regular points?}
\end{gathered}
\end{equation}

The goal of this paper is precisely to settle this question by establishing sharp regularity results,
both in space and in time. Interestingly, in contrast to the elliptic setting, it turns out that
while the free boundary is always smooth in space near any regular point, we show that the optimal regularity in time is of order $5/2$.

\subsection{Main results}

Our first main result is already new for $L = - (-\Delta)^s$ and reads as follows:

\begin{Theorem}
\label{thm:main-regularity}
Let $s \in (\frac{1}{2},1)$ and let $K \in C^\infty(\mathbb{S}^{d-1})$ satisfy \eqref{eq:ellipticity-K}. Let $u$ be the solution to \eqref{eq:ParabolicObstacleProblem} with $\varphi \in C^\infty_c(\mathbb{R}^d)$. Then, near any regular point $z_0 \in \Gamma$, the free boundary is
\begin{align*}
\Gamma \in C^{5/2}_tC^\infty _x .
\end{align*}
\end{Theorem}

Here, the regularity $\Gamma \in C^{5/2}_tC^\infty _x$ means that all spatial derivatives of the function parameterizing $\Gamma$ near $z_0$ are of class $C^{5/2}_t$.

One of the main difficulties in the proof of Theorem \ref{thm:main-regularity} is that the techniques developed in the elliptic setting \cite{Koch2015,DeSilva2016,Jhaveri2017,Koch2019,Abatangelo2020} do not readily transfer to the parabolic setting. In fact, even in the case $-L = (-\Delta)^s$, the Caffarelli--Silvestre extension does not reduce the problem to a parabolic thin obstacle problem, but rather to a weighted thin obstacle problem with dynamic boundary conditions (see \cite{Barrios2018,Figalli2023}),  for which a higher regularity theory is still missing. In contrast, the parabolic thin obstacle problem, for which smoothness of the free boundary near regular points is known \cite{Banerjee2017,Hu2024}, arises as the  extension of the obstacle problem for the space-time nonlocal operator $(\partial_t-\Delta)^s$.

A more fundamental obstruction in the nonlocal parabolic
setting is the \emph{failure of higher order boundary Harnack estimates}, which have proven to be a powerful tool in the study of higher regularity of free boundaries \cite{DeSilva2015,DeSilva2016,Banerjee2016,Jhaveri2017,Abatangelo2020,Kukuljan2022,Kukuljan2021}. 
The main idea is to iteratively improve the regularity of the normal vector to the free boundary by establishing higher order regularity estimates for quotients of first order derivatives of $u -\varphi$. This approach was used in \cite{Abatangelo2020} to establish smoothness of the free boundary in the elliptic setting and in \cite{Kukuljan2023} to prove $C^{2,\alpha}_p$ regularity in the parabolic setting.

To continue the bootstrap beyond $C^{2,\alpha}_p$ by this approach, one would need higher order regularity estimates for quotients of the functions $v_i := \partial_{x_i}(u-\varphi)$ for $i=1,\ldots,d$ and $v_0 := \partial_t u$, which satisfy
\begin{equation}
\label{eq:boundary-Harnack-PDE}
\left\{
\begin{aligned}
\partial_t v_i - Lv_i &= f_i
    && \text{in } \Omega, \\
v_i &= 0
    && \text{in } Q \setminus \Omega,
\end{aligned}
\right.
\qquad \text{where} \qquad  \Omega := \{u>\varphi\}\cap Q,
\end{equation}
with smooth source terms $f_i$. However, \emph{higher order boundary Harnack estimates} for equations of the form \eqref{eq:boundary-Harnack-PDE} \emph{fail to hold beyond order $2s$}, even for the fractional heat equation in the half-line.\footnote{Consider the (generalized) solutions $u_1(t,x) = t x_+^s - c x^{3s}_+$ and $u_2(t,x) = x_+^s$ to the fractional heat equation $\partial_t u_i + (-\Delta)^s u_i = 0$ in $\R \times (0,\infty)$ with zero exterior data satisfying $u_1/u_2 \not\in C^{2s+\eps}$ near zero for any $\eps > 0$.} Similarly, it was shown in \cite{Grubb2019} that solutions $v$ to the fractional heat equation need not satisfy $v/d_\Omega^s \in C^\infty$ even if $\partial \Omega \in C^\infty$. Thus, in contrast to the elliptic setting, there is a fundamental obstruction to continuing the bootstrap argument to arbitrarily high orders.

The key observation underlying our approach in this paper is that, in order to improve the regularity of $\Gamma$, it is sufficient to establish higher order regularity estimates for the quotients $v_i/v_d$ (after rotation) \emph{along the free boundary} rather than in the whole domain $\Omega$.

Inspired by \cite{Barrios2025} (see also \cite{Terracini2024,Audrito2025}), we derive nonlocal equations directly for the quotients $v_i/v_d$. We then flatten the free boundary, take increments of the quotients in tangential directions, and establish regularity estimates for the equations satisfied by these increments (see \autoref{Prop:APrioriEstimate}). This allows us to bootstrap the regularity of the free boundary in space to $C^\infty$, despite the limited regularity of the quotients in the normal direction. We refer to Section \ref{sec:strategy} for a more detailed description of our approach (see also \autoref{Thm:localized-sol-tail-free-boundary-regularity}).

In view of the above discussion, it may at first sight seem surprising that the regularity of the free boundary in time in
Theorem \ref{thm:main-regularity} is limited to order $5/2$. However, our next result shows that this is not merely a limitation of our technique, but that the exponent $5/2$ is indeed optimal.

\begin{Theorem}\label{Thm:Existence-Counterex}
    For every $s \in (\frac12,1)$, there exists an obstacle $\varphi \in C^\infty _c(\R^d)$ such that the solution $u$ to \eqref{eq:ParabolicObstacleProblem} with $-L=(-\Delta )^s$ has a regular free boundary point $z_0 \in \Gamma$ such that near $z_0$
    \begin{equation*}
        \Gamma \notin C^{5/2+\eps}_t \qquad \text{for any} \quad \eps >0.
    \end{equation*}
\end{Theorem}

The lack of smoothness in time of the free boundary near regular points is a purely nonlocal phenomenon. Indeed, in the classical parabolic obstacle problem, the free boundary is smooth in both space and time near any regular point by the classical results of Caffarelli and Kinderlehrer--Nirenberg \cite{Caffarelli1977,Kinderlehrer1977,Kinderlehrer1978}.
In contrast, in the nonlocal setting the presence of a singular point $(t_0,y_0)\in\Gamma$, even if it is far away from a regular point $(t_0,x_0)\in\Gamma$, may prevent the free boundary from being smooth in time near $(t_0,x_0)$.

To understand this phenomenon, note that higher regularity estimates for solutions $v$ to nonlocal parabolic equations of the form \eqref{eq:boundary-Harnack-PDE} in a neighborhood of $(t_0,x_0)$ require higher regularity near $(t_0,x_0)$ of the corresponding nonlocal tails
\begin{align}
\label{eq:tail-intro}
(t,x)\mapsto \mathcal{T}_\eta v (t,x) := \int_{\mathbb{R}^d}
(1-\eta(y)) v(t,y)K(x-y)\,\mathrm{d}y,
\qquad x\in B_r(x_0),
\end{align}
where $\eta \in C^\infty_c(B_{2r}(x_0))$ is a smooth cut-off function with $\eta \equiv 1$ in $B_r(x_0)$ for some small $r > 0$ (see \cite{ChangLara2017,FernandezReal2017,RosOton2018,Kukuljan2023,Kassmann2024,Svinger2025a}). While these tails are always smooth in space due to the assumption $K \in C^\infty(\mathbb{S}^{d-1})$, their regularity in time may be limited by the presence of singular points. 

We exploit precisely this phenomenon in the proof of Theorem \ref{Thm:Existence-Counterex}, where we construct an obstacle $\varphi$ such that the solution has a regular free boundary point at some time $t_*$ and simultaneously detaches from the obstacle on a distant ball, giving rise to a ball of singular free boundary points at that time. We show that $u-\varphi$ vanishes on this ball for $t\leq t_*$ and grows at least like $(t-t_*)^2$ for $t>t_*$, so that its contribution to the tail is not twice differentiable at $t_*$. With the help of a barrier argument, we quantify how this lack of regularity affects the motion of the free boundary near the regular point and thereby establish the sharpness of Theorem \ref{thm:main-regularity}.

Nevertheless, with the help of semi-convexity estimates for solutions to \eqref{eq:ParabolicObstacleProblem}, we show that the tails are always of class $C^{1,1}_tC^\infty_x$. This, combined with our aforementioned bootstrap argument (see \autoref{Thm:localized-sol-tail-free-boundary-regularity}), allows us to establish the $C^{5/2}_tC^\infty_x$ regularity of the free boundary in Theorem \ref{thm:main-regularity}.\footnote{The gain of half a derivative in $t$ over the $C^{1,1}_t$ regularity of the tail is natural in view of the $C^s$ boundary regularity of solutions to \eqref{eq:boundary-Harnack-PDE}, which corresponds to $C^{1/2}_t$ regularity under the parabolic scaling.}

Finally, we show that, under a compactness assumption, the presence of singular points is indeed the
only obstruction to the smoothness of the free boundary in time near regular points. 

\begin{Theorem}\label{Thm:FreeBoundary-Smoothness-In-Time}
    Let $s\in (\frac12,1)$ and let $K\in C^\infty (\Sph ^{d-1})$ satisfy \eqref{eq:ellipticity-K}. Let $u$ be the solution to  \eqref{eq:ParabolicObstacleProblem} with $\varphi \in C^\infty_c (\R^d )$.
    Let $z_0=(t_0,x_0) \in \Gamma$ be a regular free boundary point  and assume that for some $\eps \in (0, \min \{ t_0 +T ,-t_0 \})$, every free boundary point in 
    \begin{equation*}
        \Gamma _\eps := \partial \{ u>\varphi \}\cap \left( [ t_0 -\eps , t_0+\eps ]  \times \R^d \right) 
    \end{equation*}
    is regular and that $\Gamma _\eps$ is compact.
    Then we have  near $z_0$ 
    \begin{equation*}
        \Gamma \in C^\infty _t C^\infty _x .
    \end{equation*}
\end{Theorem}

The key observation behind  this result is that the \emph{tails inherit the regularity in time of the free boundary} in the absence of singular points  (see \autoref{Prop:Time-reg-free-boundary-implies-time-reg-tail}). Indeed, to see this, it suffices to study the regularity of $\mathcal{T}_\eta v_0$, which can be achieved by flattening the free boundary in the tail integral and applying the higher regularity estimates in tangential directions to $v_0$, by using that $v_0$ is a solution to \eqref{eq:boundary-Harnack-PDE}.

Together with our aforementioned bootstrap argument (see \autoref{Thm:localized-sol-tail-free-boundary-regularity}),  we then get the following self-improvement property:
\begin{align}
\label{eq:no-sing-bootstrap}
\Gamma \in C^\beta_t C^\infty_x
\quad \Longrightarrow \quad
\mathcal{T}_\eta v \in C^\beta_t C^\infty_x
\quad \Longrightarrow \quad
\Gamma \in C^{\beta+\frac12}_t C^\infty_x.
\end{align}
Starting from the regularity established in Theorem \ref{thm:main-regularity}, we can thus iteratively improve the regularity of the tails and of the free boundary, which yields \autoref{Thm:FreeBoundary-Smoothness-In-Time}.

We conclude our discussion by giving two remarks.

\begin{Remark}
We leave the following question open for future investigation:
Do analogous higher regularity results for the free boundary hold in the critical and supercritical regimes $s=\frac12$ and $s<\frac12$? Our approach relies crucially on the growth of solutions near regular points \eqref{eq:def-free boundary-point-regular}, and extending our techniques to those cases would require substantial modifications.
\end{Remark}

\begin{Remark}
    Let us mention that a somewhat similar phenomenon to \autoref{Thm:Existence-Counterex} and \autoref{Thm:FreeBoundary-Smoothness-In-Time} occurs in Hele--Shaw flows, where the evolution of the free boundary is also nonlocal (see \cite{ChangLara2019} for a reformulation of the problem in terms of a nonlocal parabolic equation). In \cite{Collins2025}, it is observed that merging two components of the positivity set may lead to a jump in the velocity of the free boundary at distant regular points. Moreover, the authors establish higher regularity of the free boundary under the assumption that there are no singular points in a given time interval.
\end{Remark}

\subsection{Strategy of proof}
\label{sec:strategy}

The main ingredient in the proofs of \autoref{thm:main-regularity} and \autoref{Thm:FreeBoundary-Smoothness-In-Time} is the following general regularity result for solutions to the localized obstacle problem
\begin{align}
\label{eq:localized-obstacle-intro}
\min \{\partial_t u-Lu,u-\varphi\}=0
\qquad \text{in } Q_2.
\end{align}

We establish higher regularity of the free boundary under suitable assumptions on the regularity of the nonlocal tail. More precisely, we establish the following result.

\begin{Theorem}
\label{Thm:localized-sol-tail-free-boundary-regularity}
Let $s\in (\frac12,1)$ and let $K\in C^\infty (\Sph ^{d-1})$ satisfy \eqref{eq:ellipticity-K}. Let $u$ be a solution to \eqref{eq:localized-obstacle-intro} with $\varphi\in C^\infty_c(\R^d)$ and assume that for some $\delta>0$
\begin{align}
\label{eq:apriori-regularity-intro}
u\in C^{1+s}_x(I_2\times\R^d)\cap C^{1+\delta}_t(I_2\times\R^d),
\qquad
u,\partial_t u,\nabla_x u\in L^\infty(I_2;L^1_{2s}(\R^d)).
\end{align}

Set $v:=u-\varphi$ and $\Omega:=\{v>0\}$.
Assume that $0\in\partial\Omega$, that the free boundary $\Gamma = \partial \Omega \cap Q_2$ satisfies $\Gamma\in \mathcal{C}_1^{a,b}$ in $Q_2$ for some $a,b>1$, and that $\partial_{x_d}v\geq c d_\Omega^s$ in $\Omega\cap Q_2$ for some $c>0$.

Then, for every $\beta \ge 2$, $\beta+\frac{1}{2}\notin\Z$,
we have the implication
\begin{align}
\label{eq:tail-to-fb-intro}
\forall r \in (0,1),~ \eta\in \mathcal{A}_r : ~~\mathcal{T}_\eta v\in C^\beta_tC^\infty_x(I_2\times B_{r/2}) \qquad \Longrightarrow \qquad
\Gamma\in C^{\beta+\frac12}_t C^\infty_x \quad \text{near }0.
\end{align}
\end{Theorem}

Here, we denote $C^\beta_t = C^{\beta-1,1}_t$ if $\beta \in \N$.
Moreover, $\mathcal{A}_r$ is the space of all $\eta \in C_c^\infty(B_2)$ with $0 \le \eta \le 1$ and $\eta \equiv 1$ in $B_r$. The condition $\Gamma \in \mathcal{C}_1^{a,b}$ means that  after rotation, $\Gamma$ is the graph of a function $x_d=\psi(t,x')$, where $x=(x',x_d)$, such that $\partial_t\psi,\nabla_{x'}\psi\in C_t^{a-1}C_{x'}^{b-1}$ (see \autoref{Def:RegularityParabolicDomain}).

\autoref{Thm:localized-sol-tail-free-boundary-regularity} is of independent interest since it also applies to solutions of the localized obstacle problem \eqref{eq:localized-obstacle-intro}. For solutions of the global obstacle problem \eqref{eq:ParabolicObstacleProblem}, the assumptions on $u$ in \eqref{eq:apriori-regularity-intro} follow from the regularity estimates for solutions in \cite{Caffarelli2013,Figalli2023}, while $\Gamma \in \mathcal{C}_1^{a,b}$ follows from the $C^{1,\alpha}$ regularity of the free boundary near regular points established in \cite{Barrios2018,Figalli2023}. The lower bound $\partial_{x_d}v \ge c d_\Omega^s$ follows from \eqref{eq:def-free boundary-point-regular} and the boundary Harnack estimates established in \cite{Kukuljan2023}. We also refer to \autoref{Thm:localized-sol-tail-free-boundary-regularity-eps} for a version of \autoref{Thm:localized-sol-tail-free-boundary-regularity} with weaker regularity assumptions on $\mathcal{T}_\eta v$ in space, in which case the free boundary gains only $\frac12-\eps$ derivatives in time.

Combining \autoref{Thm:localized-sol-tail-free-boundary-regularity}
with the $C^{1,1}_t$ regularity of the tails established in
\autoref{Thm:Tails-C11}, we obtain \autoref{thm:main-regularity}
by taking $\beta = 2$.
Under the assumptions of \autoref{Thm:FreeBoundary-Smoothness-In-Time},
\autoref{Prop:Time-reg-free-boundary-implies-time-reg-tail} allows us to iterate
\eqref{eq:tail-to-fb-intro} as described in \eqref{eq:no-sing-bootstrap},
thereby establishing $\Gamma \in C^\infty_tC^\infty_x$.

Let us now describe the main ideas in the proof of \autoref{Thm:localized-sol-tail-free-boundary-regularity}.
As we explained before, the proof is based on a bootstrap argument in which we improve
the regularity of $\Gamma$ by improving the regularity of the quotients $w_i:=v_i/v_d$ in tangential directions.
Inspired by \cite{Barrios2025}, we derive equations for the quotients $w_i$ and flatten the free boundary.
Denoting the suitably localized and flattened functions again by $v_i$ and $w_i$, the equation for $w_i$ reads as
\begin{equation}
\label{eq:flattened-w-intro}
\begin{aligned}
& (x_d)_+^{2s}J^2
\big(A\partial_t w_i+B\cdot\nabla_x w_i\big)
\\
&\quad + \pv\int_{\R^d}
\big(w_i(t,x)-w_i(t,y)\big)
(x_d)_+^s(y_d)_+^s
J(t,x)J(t,y)K_\Gamma(t,x,y)\,\mathrm{d}y
 = f_i
\quad\text{in } Q_r^+
\end{aligned}
\end{equation}
for some small $r>0$, where $Q_r^+:=Q_r\cap\{x_d>0\}$.
The coefficients $A$, $B$, and the kernel $K_\Gamma$ inherit their regularity from that of the free boundary $\Gamma$,
and $J$ is defined as
\begin{align*}
J(t,x):=\frac{v_d(t,x)}{(x_d)_+^s}.
\end{align*}
Note that $J$ is bounded away from zero by assumption, which makes \eqref{eq:flattened-w-intro} a nonlocal equation with weights $(x_d)_+^s$ degenerating at the boundary $\{ x_d = 0 \}$.

Most importantly, to establish higher regularity estimates for solutions $w_i$
to \eqref{eq:flattened-w-intro}, we need to prove suitable
regularity estimates for $J$.
In the elliptic setting, this can be done by employing known boundary regularity results for linear nonlocal equations,
which yield $v_i/d_\Omega^s\in C^{k-1,\alpha}$ provided that
$\partial\Omega\in C^{k,\alpha}$ (see \cite{Abatangelo2020,Barrios2025}).
However, as discussed above, such results are in general false in 
the parabolic setting, due to the limited regularity of
$v_i/d_\Omega^s$ in the normal direction.
Therefore, an essential ingredient in our approach is to develop
a \emph{higher regularity theory for solutions to
\eqref{eq:boundary-Harnack-PDE} in the tangential directions}.

To this end, we localize and flatten the equation \eqref{eq:boundary-Harnack-PDE} as well, and obtain
\begin{equation}
\label{eq:flattened-v-intro}
\left\{
\begin{alignedat}{2}
\begin{aligned}[b]
&A\partial_t v_i + B\cdot\nabla_x v_i\\
&\quad + \pv\int_{\R^d}
\big(v_i(t,x)-v_i(t,y)\big)
K_\Gamma(t,x,y)\,\mathrm{d}y
\end{aligned}
&=g_i
&&\quad \text{in } Q_r^+,\\[2pt]
v_i&=0
&&\quad \text{in } I_r\times\{x_d\leq0\},
\end{alignedat}
\right.
\end{equation}
with the same coefficients $A$, $B$, and kernel $K_\Gamma$
as in \eqref{eq:flattened-w-intro}.

Let us now explain how we use the equations
\eqref{eq:flattened-v-intro} and \eqref{eq:flattened-w-intro}
to improve the regularity of the free boundary.
Assume that $\Gamma\in \mathcal{C}_1^{a,b}$ for some $a,b>1$ and consider
tangential incremental quotients $D_{\tau,h}^{p,q}$ of order $p \in [0,a-1]$ in $t$ and of order $q \in [0,b-1]$ in $x'$. 
The assumption on $\Gamma$ yields suitable regularity for the
coefficients of both equations \eqref{eq:flattened-v-intro} and \eqref{eq:flattened-w-intro}. Here, it is important to use a
flattening diffeomorphism constructed by regularizing the free
boundary in space at each fixed time (see \autoref{Lem:Flattening}).
This allows us to keep track of the regularity in time and space
separately.

Taking incremental quotients of \eqref{eq:flattened-v-intro},
we obtain an equation for $D_{\tau,h}^{p,q}v_i$ that is of the same form as \eqref{eq:flattened-v-intro} but contains additional terms involving incremental quotients of $A,B,K_\Gamma,g_i$ and \emph{lower order} incremental quotients of $v_i$ (see \eqref{eq:equation-for-V}). We establish a priori boundary H\"older estimates of order $\gamma \in (2s-1,s)$ for solutions to such equations by a blow-up argument (see \autoref{Prop:APrioriEstimate_vi}). Then, applying these estimates
iteratively, we prove in \autoref{Thm:Higher-tangential-reg-for-solutions} that
\begin{align}
\label{eq:tangential-v-bootstrap-intro}
\Gamma\in \mathcal{C}_1^{a,b}
\qquad\Longrightarrow\qquad
v_i\in \mathcal{C}^{s-\varepsilon}_{\mathrm{tang},p,q}.
\end{align}
Here, $\mathcal{C}^\gamma_{\mathrm{tang},p,q}$ denotes the space of
functions whose incremental quotients up to order $p$
in $t$ and up to order $q$ in $x'$ are uniformly bounded in $C^\gamma_p$ (see \eqref{eq:Def-Cgamma-tang}). Note that this result is not specific to the obstacle problem, but establishes higher tangential regularity for solutions to linear nonlocal parabolic equations \eqref{eq:boundary-Harnack-PDE} in moving domains. As such, we believe \autoref{Thm:Higher-tangential-reg-for-solutions} to be of independent interest. We do not expect \eqref{eq:tangential-v-bootstrap-intro} to be sharp, and it would be interesting to establish the optimal tangential regularity of solutions to such equations. For our purposes, however, the crucial consequence of \eqref{eq:tangential-v-bootstrap-intro} is that
\begin{align*}
|D_{\tau,h}^{p,q}J(t,x)|\leq C x_d^{-\varepsilon},
\end{align*}
which gives us precisely the regularity of $J$ needed to study incremental quotients of \eqref{eq:flattened-w-intro}.

In a second step, we take incremental quotients of \eqref{eq:flattened-w-intro}.
The equation satisfied by $D_{\tau,h}^{p,q}w_i$ is again of
the form \eqref{eq:flattened-w-intro} up to additional terms
involving incremental quotients of $A,B,K_\Gamma,f_i,J$ and lower order incremental quotients of $w_i$ (see \eqref{eq:equation-for-W}).

In \autoref{Prop:APrioriEstimate}, we establish a priori boundary H\"older estimates of order $\gamma \in (2s-1,s)$ for solutions to such equations and subsequently apply them\footnote{Here, we rely on the boundary Harnack estimates
established in \cite{Kukuljan2023} to obtain the initial H\"older
regularity $w_i\in C_p^{s-\varepsilon}$ required to apply our a priori estimate.} to obtain (see \autoref{Lem:Improvement-tang-reg-w})
\begin{align*}
w_i\in \mathcal{C}^{s-\varepsilon}_{\mathrm{tang},p,q}.
\end{align*}

Schematically, the two steps of our bootstrap argument can
thus be summarized as follows:
\begin{align}
\label{eq:bootstrap-summary}
\Gamma\in \mathcal{C}_1^{1+p,1+q}
\ \Longrightarrow\
\left\{
\begin{gathered}
\Gamma\in \mathcal{C}_1^{1+p,1+q}\\
v_i\in \mathcal{C}^{s-\varepsilon}_{\mathrm{tang},p,q}
\end{gathered}
\right.
\ \Longrightarrow\
w_i\in \mathcal{C}^{s-\varepsilon}_{\mathrm{tang},p,q}
\ \Longrightarrow\
\Gamma\in \mathcal{C}_1^{1+p+\delta_t,1+q+\delta_x},
\end{align}
whenever $\delta_t,\delta_x\ge0$ satisfy $2s\delta_t+\delta_x<s-\varepsilon$.

The regularity of the nonlocal tails $\mathcal{T}_\eta v \in C^\beta_t$ enters the bootstrap \eqref{eq:bootstrap-summary} through the source terms $f_i$ and $g_i$. Since $K \in C^\infty(\mathbb{S}^{d-1})$ and $\varphi \in C^\infty_c(\R^d)$, we can continue the bootstrap to arbitrarily high orders in space. In time, however, the source terms also involve $\partial_t\mathcal{T}_\eta v$, so that the order $p$ of the increments in time is limited to $p<\beta-1$. Thus, by choosing $\delta_t$ arbitrarily close to $1/2$,
we obtain
\begin{align*}
    \Gamma\in C_t^{\beta+\frac12-\eps}C_x^\infty
    \qquad\text{for every }\eps>0.
\end{align*}
The $\eps$-loss in this argument arises from the fact that the boundary H\"older estimates in
\autoref{Prop:APrioriEstimate_vi} and
\autoref{Prop:APrioriEstimate} only hold for exponents strictly below $s$. To improve the regularity of $\Gamma$ in time up to the endpoint $\beta+\frac12$, we exploit the $C^\infty_x$ regularity of $\Gamma$ and the $C^\infty_{x'}$ regularity of $v_i$. These allow us to approximate the free boundary at each fixed $(t,x')$ by its spatial tangent plane and to treat the tangential variations of $v_i$ as lower order terms, thereby reducing the equation for $v_i$ to a one-dimensional PDE of the form
\begin{equation}\label{eq:ep-global-intro}
    \left\{
    \begin{alignedat}{2}
        A(t,x')\partial_t U+(-\Delta_r)^s U
        &=B(t,x')\partial_r U+H(t,x',r)
        &\qquad&\text{in }\R\times\R^d_+,\\
        U&=0
        &&\text{in }\R\times\R^d_-,
    \end{alignedat}
    \right.
\end{equation}
where $r=x_d$ and $(-\Delta_r)^s$ denotes the
1D fractional Laplacian acting on $r$. $H$ inherits the $C_t^{\beta-1}C_{x'}^\infty$ regularity of $\partial_t \mathcal{T}_\eta v$, and the regularity of $A,B$ is controlled since $\Gamma \in C^{\beta+1/2-\eps}_tC^\infty_x$. The particular one-dimensional structure of this equation allows us to use a barrier argument to establish the sharp boundary regularity for solutions to \eqref{eq:ep-global-intro} in  \autoref{lem:endpoint}. We show that, assuming suitable regularity of $A,B$,
\begin{align*}
    H\in C_t^{\beta-1}C_{x'}^\infty \qquad\Longrightarrow\qquad \frac{U}{r^s}\in C_t^{\beta-\frac12}C_{x'}^\infty.
\end{align*}
Applying this implication to $v_0 = \partial_t u$ and $v_d$, we finally obtain the desired endpoint  regularity of the free boundary
\begin{align*}
    \Gamma\in C_t^{\beta+\frac12}C_x^\infty.
\end{align*}

We believe that this strategy of exploiting higher tangential regularity to improve the regularity of the free boundary in time may also be useful in other parabolic free boundary problems.

\subsection{Outline}
In Section \ref{sec:Notation-Preliminaries}, we introduce some notation and collect several preliminary results on flattening diffeomorphisms. Section \ref{sec:est-wi} is devoted to an a priori boundary H\"older estimate for a nonlocal equation with weights degenerating at the boundary (see \autoref{Prop:APrioriEstimate}), while Section \ref{sec:est-vi} contains a corresponding estimate for an equation without weights (see \autoref{Prop:APrioriEstimate_vi}). Building on the latter result, we develop a higher regularity theory in tangential directions for solutions to nonlocal parabolic
equations in Section \ref{sec:Regularity-vi}.
In Section \ref{sec:half-line-estimate} we study the nonlocal equation \eqref{eq:ep-global-intro} in the half-line. These results are combined in Section \ref{sec:mainproofs-local} to prove \autoref{Thm:localized-sol-tail-free-boundary-regularity}.
In Section \ref{sec:mainproofs}, we investigate the regularity of the nonlocal tails for global solutions and deduce \autoref{thm:main-regularity} and \autoref{Thm:FreeBoundary-Smoothness-In-Time}. We conclude with Section \ref{sec:counterexample}, where we construct the example given in \autoref{Thm:Existence-Counterex}.

\subsection{Acknowledgements}

Philipp Svinger was supported by the Deutsche Forschungsgemeinschaft (DFG, German Research Foundation) under Project-ID 317210226 – SFB 1283. Marvin Weidner was supported by the Deutsche Forschungsgemeinschaft (DFG, German Research Foundation) under Germany's Excellence Strategy - EXC-2047/1 - 390685813 and through the CRC 1720 ``Analysis of criticality: from complex phenomena to models and estimates'', 539309657.

\subsection{AI statement}
This project started in December 2025. By July 2026, we had obtained a complete proof of the $C^\infty_x$ regularity of the free boundary without any AI assistance. We then investigated whether our techniques could be extended to establish higher regularity in time as well as whether the free boundary could fail to be smooth in time, in general. After extensive interactions with ChatGPT 5.6, we were able to construct the counterexample given in \autoref{Thm:Existence-Counterex}. The proof presented in this paper is based on our own mathematical understanding of the construction and has been rewritten entirely by us. Subsequently, we decided to rewrite the paper and extend our original method to establish the optimal regularity of the free boundary in time. The idea of removing the $\eps$-loss in \autoref{Thm:localized-sol-tail-free-boundary-regularity-eps} by establishing sharp regularity estimates for the 1D problem in \autoref{lem:endpoint} was suggested by ChatGPT 6.2 Astra.

\section{Notation and Preliminaries}\label{sec:Notation-Preliminaries}
Given $r>0$, $t_0\in \R$, and $x_0\in \R^d$, we set $I_r(t_0):= (t_0-r^{2s},t_0+r^{2s})$, $Q_r((t_0,x_0)):=I_r(t_0)\times B_r(x_0)$, $I_r:=I_r(0)$, and $Q_r:=Q_r(0)$.
Furthermore, we use the notation $Q_r^+:= \{ x_d>0\} \cap Q_r$.

Given a kernel $G\colon \R^d \times \R^d \to \R$, we denote by $\mathcal{L}[G]$ the operator acting on a function $f\colon \R^d \to \R$, defined by
\begin{equation*}
    -\mathcal{L}[G]f (x):= \pv \int _{\R^d} (f(x)-f(y))G(x,y) \d y.
\end{equation*}

\subsection{Incremental Quotients}
Let $f(t,x)$ be a function which depends on time $t\in \R$ and space $x\in \R^d$.
For $h\in \R^d$ and $k\in \N$, we define finite differences in the spatial direction by
\begin{equation*}
    \Delta _{h,x} f(t,x):= \Delta ^1 _{h,x} f(t,x) =f(t,x+h)-f(t,x), \quad \Delta _{h,x}^kf(t,x) :=\Delta _{h, x}^{k-1} (\Delta _{h,x}f)(t,x) 
\end{equation*}
and set $\Delta _{h,x}^0 f:=f$.
For $\tau \in \R$ and $k\in \N$, we define finite differences in the time direction by
\begin{equation*}
    \Delta _{\tau,t} f(t,x):= \Delta ^1 _{\tau,t} f(t,x) =f(t+\tau,x)-f(t,x), \quad \Delta _{\tau,t}^kf(t,x) :=\Delta _{\tau , t}^{k-1} (\Delta _{\tau ,t}f)(t,x) 
\end{equation*}
and also set $\Delta _{\tau ,t}^0 f:=f$.
Note that the following product rule holds true for finite differences:
\begin{equation}\label{eq:Product-rule-finite-differences}
    \Delta_{\tau,t}^{m}\Delta_{h,x}^{n}(fg)(t,x) = \sum_{i=0} ^{m}\sum_{j=0}^{n}\binom{m}{i}\binom{n}{j} (\Delta_{\tau,t}^{i}\Delta_{h,x}^{j}f)(t,x) (\Delta_{\tau,t}^{m-i}\Delta_{h,x}^{n-j}g)(t+i\tau,x+jh).
\end{equation}

For $\beta ,\theta > 0$, choose $k_1,k_2 \in \N _0$, $\alpha_ 1,\alpha_2\in (0,1]$ such that $\beta = k_1+\alpha_1$ and $\theta = k_2+\alpha_2$. Then, we define incremental quotients by
\begin{equation}\label{eq:Def-Incremental-quotients}
    D_{\tau,h}^{\beta , \theta} f( t,x) := |\tau | ^{-\beta} |h|^{-\theta} \Delta ^{k_1+1}_{\tau ,t }\Delta ^{k_2+1}_{h,x}f (t,x) .
\end{equation}
We extend the notation of the incremental quotients in \eqref{eq:Def-Incremental-quotients} to include $\beta =0$ or $\theta =0$ by omitting the corresponding finite differences.

Finally, given a time-dependent kernel $K\colon \R \times \R ^d \times \R^d \to \R$, $h\in \R^d$, and $k\in \N$, we use diagonal finite differences in the spatial direction:
\begin{equation}\label{eq:Def-Difference-Quotients-Kernel}
\begin{aligned}
    \Delta _{h,x} K(t,x,y)&:= \Delta ^1 _{h,x} K(t,x,y) =K(t,x+h,y+h)-K(t,x,y),\\
     \Delta _{h,x}^kK(t,x,y) &:=\Delta _{h,x}^{k-1} (\Delta _{h,x}K)(t,x,y) .
\end{aligned}
\end{equation}
Recall that the following product rule holds true (see, e.g., \cite[eq. (6.16)]{Barrios2025}):
\begin{equation*}
    \begin{aligned}
        &\Delta_{\tau,t}^{m}\Delta_{h,x}^{n}\bigl(\mathcal{L}[K(t,x,y)](f)\bigr)(t,x)\\
    &\qquad = \sum_{i=0}^{m}\sum_{j=0}^{n}\binom{m}{i}\binom{n}{j}\mathcal{L}[\Delta_{\tau,t}^{i}\Delta_{h,x}^{j}K(t,x,y)]\bigl((\Delta_{\tau,t}^{m-i}\Delta_{h,x}^{n-j}f)(t+i\tau,\cdot+jh)\bigr)(x).
    \end{aligned}
\end{equation*}

\subsection{Notation for parabolic Hölder spaces}
By $C^\alpha_x$ and $C^\alpha_t$, we denote the usual Hölder spaces in the spatial and in the time direction, with the supremum taken over the other variable.
Furthermore, for $\alpha \in (0,1)$ and $Q\subset \R \times \R^d$, we define the parabolic Hölder space
\begin{equation*}
    C^{\alpha}_{p}(Q) = \left\{ f\in C(Q) : [ f] _{C^\alpha _p (Q)}:= \sup _{(t,x),(t',x') \in Q } \frac{|f(t,x)-f(t',x')|}{|x-x'|^{\alpha} + |t-t' |^{\frac{\alpha}{2s}} }  <\infty \right\} 
\end{equation*}
and set $\| f\| _{C^{\alpha}_{p}(Q)} = \| f\| _{L^\infty (Q)} + [ f] _{C^\alpha _p (Q)}$.

In order to prove higher regularity of the free boundary, we will take incremental quotients in tangential directions of the boundary of the domain.
After flattening, this will include incremental quotients in time and in the direction $h=(h',0)\in \R^{d-1}\times \{ 0\}$.
Given $a,b\geq 0$, we will therefore introduce the space $\mathcal{L}^\infty _{\mathrm{tang},a,b}$ of functions whose incremental quotients up to order $a$ in time and up to order $b$ in $\R^{d-1}$ are uniformly bounded:
\begin{equation}\label{eq:Def-Linfty-tang}
    \mathcal{L}^\infty _{\mathrm{tang},a,b} (Q) := \left\{ f\in L^\infty (Q) ~ : ~ \sup_{\substack{0\le\beta\leq a\\0\leq \theta\leq b}} \,\sup_{\substack{\tau \in \R \\ h=(h',0)\in\R^d}} \left\| D_{\tau,h}^{\beta ,\theta}f \right\|_ {L^\infty (Q_{\tau,h}^{\beta,\theta})} <\infty\right\} ,
\end{equation}
where, by $Q_{\tau,h}^{\beta,\theta}$, we denote the space such that the evaluations of $f$ are inside $Q$
\begin{equation*}
    Q_{\tau,h}^{\beta,\theta} := \left\{ (t,x)\in Q ~ : ~ (t+i\tau,x+jh)\in Q \text{ for all } i,j \in \N _0 ,  i\le\lceil\beta \rceil,   j\le\lceil\theta\rceil \right\} .
\end{equation*}

In the proofs later it will be important to also keep track of some regularity in the normal direction $x_d$.
Given $\gamma \in (0,1)$, we will therefore also define the space $\mathcal{C}^\gamma_{\mathrm{tang}, a,b}$ where incremental quotients up to order $a$ in time and up to order $b$ in $\R^{d-1}$ are uniformly bounded in $C^\gamma _p$:
\begin{equation}\label{eq:Def-Cgamma-tang}
    \mathcal{C}^\gamma_{\mathrm{tang}, a,b}(Q):= \left\{ f\in L^\infty (Q) ~ : ~ \sup_{\substack{0\le\beta\leq a\\0\leq \theta\leq b}} \,\sup_{\substack{\tau \in \R \\ h=(h',0)\in\R^d}} \left\| D_{\tau,h}^{\beta ,\theta}f \right\|_ {C^\gamma _p (Q_{\tau,h}^{\beta,\theta})} <\infty\right\} .
\end{equation}

\subsection{Regularized distance function and flattening diffeomorphism}
\begin{Definition}\label{Def:RegularityParabolicDomain}
    Let $\Omega \subset \R ^{d+1}$ be an open subset with $0\in \partial \Omega$.
    We say that $\partial \Omega $ is $\mathcal{C}_1^{a,b}$ in $Q_r$ for $a,b\geq 1$, $r>0$, if, after a rotation in space, $\partial \Omega \cap Q_r = \{ x_d = \psi (t,x') \} \cap Q_r$ for some function $\psi\colon Q_r' \to \R$ with $\partial _t\psi ,\nabla _{x'}\psi\in C_t^{a-1}C_{x'}^{b-1}(Q_r')$.
    Here we set $Q_r'=I_r \times B_r' \subset \R \times \R^{d-1}$.
    Moreover, we assume that $\Omega \cap Q_r = \{ x_d > \psi (t,x') \} \cap Q_r$.
\end{Definition}
Throughout the paper, we will, without loss of generality, use the spatial coordinates from \autoref{Def:RegularityParabolicDomain}, so that $\Omega$ lies above the graph in the $e_d$-direction.

In the following lemma we construct a time-slice regularized distance rather than a fully parabolic regularized distance as in \cite[Lemma A.1]{Kukuljan2023}.
More precisely, for each fixed time $t$ we set $\Omega_t:=\{x\in\R^d:\ (t,x)\in\Omega\}$ and regularize the spatial distance to $\partial\Omega_t$ following the construction in \cite{Lieberman1985}.
This avoids entangling spatial and time derivatives in the regularization procedure, since we have to treat them differently.

\begin{Lemma}\label{Lem:RegularizedDistance}
    Let $s\in (1/2,1)$, $a,b \in (1,\infty ) \setminus \Z$.
    Assume that $\Omega \subset \R^{d+1}$ is a domain with $0\in \partial \Omega$ and $\partial \Omega \in \mathcal{C}_1^{a,b}$ in $Q_2$ as in \autoref{Def:RegularityParabolicDomain}.
    Then, there exist $c>0$ and a regularized distance function $d_\Omega \in C^1_{\mathrm{loc}}(\R ^{d+1})$ with $d_{\Omega} \in C^\infty_x(\{ d_\Omega >0 \})$ and $\partial_t d_{\Omega} \in C^\infty_x( \{ d_\Omega >0 \} )$ such that the following properties hold true:
    \begin{itemize}
        \item[(i)] $\{d_\Omega>0\} \cap Q_{3/2}=\Omega \cap Q_{3/2}$ and $\{d_\Omega=0\}\cap Q_{3/2}=\partial\Omega\cap Q_{3/2}$.
        For every $(t,x) \in  Q_{3/2} \cap \Omega $, it holds that
            \begin{equation*}
            c^{-1}\min\{1,\mathrm{dist}(x,\R^d\setminus\Omega_t)\}\leq d_\Omega(t,x)\leq c\min\{1,\mathrm{dist}(x,\R^d\setminus\Omega_t)\}.
            \end{equation*}
        \item[(ii)] $\partial_d d_\Omega \geq c^{-1}$ holds true globally.
        \item[(iii)] For any integer $m \geq 1$, there exists a constant $c_m > 0$ such that
            \begin{equation*}
                |D_x^m d_\Omega |\leq c_m (1+d_\Omega^{b-m}) \quad \text{in } Q_{3/2} \cap \Omega .
            \end{equation*}
        \item[(iv)] For any integer $m \geq 1$, there exists a constant $c_m > 0$ such that
            \begin{equation*}
                |D_x^m\partial_t d_\Omega|\leq c_m(1+d_\Omega^{b-1-m}) \quad \text{in } Q_{3/2} \cap \Omega .
            \end{equation*}
        \item[(v)] $\nabla_x d_\Omega \in C^{\gamma_0}_p(Q_{3/2})$ and $\partial_t d_\Omega \in C^{\gamma _0}_p(Q_{3/2})$ for $\gamma_0 \in (0,\min \{1,2s(a-1),b-1 \})$.
    \end{itemize}
\end{Lemma}

\begin{proof}
    Let $\partial \Omega \cap Q_2$ be given by the graph of a function $\psi$ as in \autoref{Def:RegularityParabolicDomain}.
    By using a smooth cut-off function, we extend $\psi $ to all of $\R \times \R^{d-1}$ such that the relevant norms are comparable.
    Then, we have globally $\psi \in C^b_x$ and $\partial _t \psi \in C^{b-1}_x$.
    Choose some non-negative $\rho \in C^\infty _c(B_1')$ such that $\int _{\R ^{d-1}} \rho =1$ and define
    \begin{equation*}
        H(t,x, r )= x_d - \int _{\R^{d-1}} \psi \left( t,x' - \frac{r}{A}z'\right) \rho (z') \intd z' -r
    \end{equation*}
    for $r\in\R$, where $A\geq 1$ is a sufficiently large constant, depending only on the norms of $\psi$ and $\rho$.

    For $(t,x) \in \R^{d+1}$, we define $d_\Omega (t,x)$ as the unique solution to the equation
    \begin{equation}\label{eq:def-regularized-distance}
        H(t,x,d_{\Omega }(t,x)) = 0.
    \end{equation}
    Indeed, $H(t,x,r) \to \mp\infty$ as $r \to \pm\infty$ (since the extension of $\psi$ is globally bounded), and
    \begin{equation*}
        |\partial_r H(t,x,r) +1 | = \left| \frac{1}{A} \int _{\R^{d-1}} \nabla _{x'}\psi \left( t,x' - \frac{r}{A}z'\right) \cdot z' \rho (z') \intd z' \right| \le \frac{1}{2}
    \end{equation*}
    by choosing $A$ large enough.
    Hence, \eqref{eq:def-regularized-distance} has a unique solution.
    Moreover, for $(t,x)\in Q_{3/2}\cap\Omega$, we have
    \begin{align*}
        | x_d -\psi (t,x') -d_ \Omega (t,x)| & \leq \int _{\R^{d-1}} \left|\psi \left( t,x'-\frac{d_\Omega (t,x)}{A}z'\right) -\psi (t,x') \right| \rho (z') \intd z' \\
        & \leq c\frac{d_\Omega (t,x)}{A} \| \nabla_{x'}\psi \| _{L^\infty} \leq \frac{1}{2}d_\Omega (t,x) ,
    \end{align*}
    which implies that $d_\Omega$ is comparable to $x_d -\psi (t,x')$, which, since $\partial\Omega$ is Lipschitz in space, is comparable to $\min\{1,\mathrm{dist}(x,\R^d\setminus\Omega_t)\}$.
    Hence, (i) holds true.
    
    Since $H$ is $C^1$ and $\partial_r H\leq - 1/2$, the implicit function theorem implies $d_\Omega\in C^1_{\mathrm{loc}}(\R^{d+1})$.
    Moreover, $H(t,x,r)$ is $C^\infty$ in $(x,r)$ for $r>0$ (because the integral term in $H$ is essentially a convolution with a smooth function), so $d_\Omega\in C^\infty_x(\{d_\Omega>0\})$.
    Differentiating \eqref{eq:def-regularized-distance} with respect to $t$ yields
    \begin{equation}\label{eq:partial-t-dOmega-formula}
        \partial_t d_\Omega(t,x)=-\frac{\partial_t H(t,x,d_\Omega(t,x))}{\partial_r H(t,x,d_\Omega(t,x))}.
    \end{equation}
    Since $\partial_t H$ is again $C^\infty$ in the variables $(x,r)$ for $r>0$, and since $d_\Omega\in C^\infty_x(\{d_\Omega>0\})$, it follows that $\partial_t d_\Omega\in C^\infty_x(\{d_\Omega>0\})$.

    Furthermore, differentiating \eqref{eq:def-regularized-distance} with respect to $x_d$ yields
    \begin{equation*}
        \partial_d d_\Omega(t,x) = \frac{-1}{\partial_r H(t,x,d_\Omega (t,x))},
    \end{equation*}
    which is bounded from below globally by $c^{-1}$ by the choice of $A$. Hence, (ii) holds true.

    Next, we prove the derivative estimates from (iii) and (iv).
    For $r>0$, set
    \begin{equation} \label{eq:def-psi-r}
    \begin{aligned}
        \psi_r(t,x') :&= \int_{\R^{d-1}}\psi\left(t,x'-\frac{r}{A}z'\right)\rho(z')\intd z' \\
        & = \int_{\R^{d-1}}\psi\left(t,z'\right) \left( \frac{A}{r}\right) ^{d-1}\rho \left( \frac{A}{r}(x'-z')\right)\intd z' = (\psi (t, \cdot ) \ast \rho_r ) (x'),
    \end{aligned}
    \end{equation}
    where $\rho_r(z') = (A/r)^{d-1} \rho((A/r) z')$.
    Thus, $H(t,x,r)=x_d-\psi_r(t,x')-r$.
    We claim that, for all integers $j,\ell\geq0$ with $j+\ell>b$,
    \begin{equation}\label{eq:mollifier-estimates-psi}
        \big|D_{x'}^j\partial_r^\ell \psi_r(t,x')\big| \leq c r^{b-j-\ell},
    \end{equation}
    and, for all integers $j,\ell\geq0$ with $j+\ell>b-1$,
    \begin{equation}\label{eq:mollifier-estimates-psit}
        \big|D_{x'}^j\partial_r^\ell \partial_t\psi_r(t,x')\big| \leq c r^{b-1-j-\ell}.
    \end{equation}

    We start by proving \eqref{eq:mollifier-estimates-psi}.
    Fix some $(t,x')$ and let $T(y')$ be the Taylor polynomial of $\psi(t,\cdot)$ at $x'$ of order $\lfloor b\rfloor$.
    Then,
    \begin{equation*}
        |\psi (t,y') -T(y')| \leq c\| \psi \| _{C^b_x} |x'-y'|^b \quad \text{for all } y'\in \R^{d-1} .
    \end{equation*}
    Next, observe that
    \begin{equation*}
        (T\ast \rho_r)(y') = \int _ {\R^{d-1}} T\left( y'-\frac{r}{A}z'\right) \rho(z') \intd z' .
    \end{equation*}
    Because $T$ is a polynomial of degree at most $\lfloor b\rfloor$, we get $D_{x'}^j\partial_r^\ell (T\ast \rho_r)(x')=0$ for all $j,\ell\geq0$ with $j+\ell>b$.
    Therefore,
    \begin{align*}
        | D_{x'}^j\partial_r^\ell \psi_r (t,x') | &= \left| D_{x'}^j\partial_r^\ell ((\psi (t,\cdot ) -T)\ast \rho_r ) (x') \right| \\
        & \leq c \| \psi \| _{C^b_x} \int _{\R^{d-1}} |x'-z'|^b \left|D_{x'}^j\partial_r^\ell\rho_r (x'-z')\right| \intd z' .
    \end{align*}
    Observe that $\left|D_{x'}^j\partial_r^\ell\rho_r (x'-z')\right|$ is bounded by a finite sum of constant multiples of terms of the form
    \begin{equation*}
         r^{-(d-1)-j-\ell -i} |x'-z'|^i \left|D ^{i+j}_{x'}\rho \left( \frac{A}{r}(x'-z') \right)\right|
    \end{equation*}
    for some $i\in \{ 0, \dots , \ell \}$.
    Hence,
    \begin{align*}
        | D_{x'}^j\partial_r^\ell \psi_r (t,x') | & \leq c\sum _{i=0}^\ell  \| \psi \| _{C^b_x} r^{-(d-1)-j-\ell -i} \int _{\R^{d-1}} |x'-z'|^{b+i} \left|D ^{i+j}_{x'}\rho \left( \frac{A}{r}(x'-z') \right)\right| \intd z' \\
        & = c\sum _{i=0}^\ell  \| \psi \| _{C^b_x} r^{b-j-\ell} \int _{\R^{d-1}} |z'|^{b+i} \left|D ^{i+j}_{x'}\rho (A z')\right| \intd z' \leq c r^{b-j-\ell} .
    \end{align*}
    This proves \eqref{eq:mollifier-estimates-psi}.
    We prove \eqref{eq:mollifier-estimates-psit} analogously by first differentiating $\psi_r$ in time and then using the $C^{b-1}_x$ regularity of $\partial_t \psi$.

    Now, we will prove (iii) by induction on the order $m$.
    First note that $\big|D_{x'}^j\partial_r^\ell \psi_r(t,x')\big| \leq c $ for all $j,\ell\geq0$ with $j+\ell<b$, and hence, by implicit differentiation, also $|D_x^j d_\Omega (t,x)| \leq c$ for all $1\leq j<b$.
    Now, let $m$ be some multiindex with $|m|>b$.
    By differentiating $H(t,x,d_\Omega (t,x))=0$, we obtain
    \begin{equation*}
        \partial _r H (t,x,d_\Omega (t,x)) D_x^{m} d_\Omega (t,x) = -\mathcal{P}_m (t,x),
    \end{equation*}
    where $\mathcal{P}_m$ is a finite sum of terms of the form
    \begin{equation*}
        \big(D_x^\mu \partial_r^\ell H\big)(t,x,d_\Omega(t,x)) \prod_{q=1}^\ell D_x^{m_q}d_\Omega(t,x),
    \end{equation*}
    with $|\mu|+\ell\leq |m|$, $1\leq |m_q|<|m|$ for all $q$, and $|\mu|+|m_1|+\cdots+|m_\ell|=|m|$.
    By using \eqref{eq:mollifier-estimates-psi} and the already established bounds for the lower-order derivatives, we obtain $|\mathcal{P}_m(t,x)| \leq c (1+d_\Omega(t,x)^{b-|m|})$, which proves (iii) since $\partial _r H$ is bounded away from zero.

    Similarly, starting from \eqref{eq:partial-t-dOmega-formula}, we use \eqref{eq:mollifier-estimates-psit} for the numerator and \eqref{eq:mollifier-estimates-psi} for the denominator.
    The same arguments as above imply the bounds in (iv) for both the numerator and the denominator.
    Because the denominator is bounded away from zero, this yields (iv).

    Finally, fix $\gamma_0 \in (0,\min \{1,2s(a-1),b-1 \})$.
    By assumption, we have $\nabla_{x'}\psi,\partial_t\psi\in C^{\gamma_0}_p(\R\times\R^{d-1})$.
    For $i\in \{ 1, \dots ,d-1\}$, we get
    \begin{align*}
        |\partial _{i} H(t,x,r) - \partial _{i} H(t',y,q)| & \leq \int \left| \partial_i \psi \left( t,x' -\frac{r}{A}z' \right) -\partial_i \psi \left( t',y' -\frac{q}{A}z' \right) \right| \rho (z') \intd z' \\
        & \leq c \| \partial _i \psi \| _{C^{\gamma_0} _p} \left( |t-t'|^{\frac{\gamma_0}{2s}} + |x-y|^{\gamma_0} + |r-q|^{\gamma_0} \right) .
    \end{align*}
    Now, for $(t,x),(t',y) \in Q_{3/2}$ set $r=d_\Omega(t,x)$, $q=d_\Omega(t',y)$.
    Since the first derivatives of $H$ are bounded and $\partial_r H$ is bounded away from zero, implicit differentiation gives
    \begin{equation*}
        |r-q| = |d_\Omega(t,x)-d_\Omega(t',y)| \leq c (|t-t'| + |x-y|) .
    \end{equation*}
    This implies that $\partial_{i} H(t,x,d_\Omega(t,x))\in C^{\gamma_0}_p(Q_{3/2})$, and the same is immediate for $\partial_d H=1$.
    Similarly, we can show that $\partial_t H(t,x,d_\Omega(t,x))\in C^{\gamma_0}_p(Q_{3/2})$ and $\partial_r H(t,x,d_\Omega(t,x))\in C^{\gamma_0}_p(Q_{3/2})$.
    Using the expression \eqref{eq:partial-t-dOmega-formula} (and the analog for $\partial_i d_\Omega$), together with the fact that $\partial _rH$ is bounded away from zero, gives (v).
\end{proof}

We will also need a flattening diffeomorphism.
This map will be introduced in the following lemma.

\begin{Lemma}\label{Lem:Flattening}
    Assume that we are in the same setting as in \autoref{Lem:RegularizedDistance}.
    Then, there exist $\rho>0$ and a flattening diffeomorphism $\Phi \colon \R^{d+1} \to \R^{d+1}$ of the form $\Phi (t,x', x_d)= (t, \Phi ^x(t,x))=(t,x',\phi (t,x))$ such that $\phi , \partial _t \phi \in C^{\infty}_x (\{ x_d>0 \})$ and $\partial_t \phi , \nabla _{x}\phi \in \mathcal{L}^\infty _{\mathrm{tang},a-1,b-1}(\R^{d+1})$.
    Furthermore, the following properties hold true:
    \begin{itemize}
        \item[(i)] $\Phi (Q_\rho) \subset Q_1$, $\Phi ( \{ x_d=0 \} \cap Q_\rho )= \partial \Omega \cap \Phi (Q_\rho )$, $\Phi(Q_\rho^+)=\Omega\cap\Phi(Q_\rho)$, and $x_d = d_{\Omega } (\Phi (t,x))$ for all $(t,x)\in Q_\rho^+$, where $d_\Omega$ is the regularized distance function from \autoref{Lem:RegularizedDistance}.
        \item[(ii)] There exists a constant $c > 0$ such that $c^{-1} \leq \det D_x\Phi^x(t,x) \leq c$ globally. Moreover, $\Phi^x(t,\cdot)$ is globally bi-Lipschitz, uniformly in $t$.
        \item[(iii)] For any integer $m \geq 1$, there exists a constant $c_m > 0$ such that for any $0\leq \beta \leq a-1$ and $0 \leq \theta \leq b-1$, we have for $\tau \in \R$ and $h=(h',0)\in\R^d$
            \begin{equation*}
                |D_x^m D_{\tau,h}^{\beta , \theta }\nabla _x \phi | + |D_x^m D_{\tau,h}^{\beta , \theta } \partial_t \phi |  \leq c_m (1+ (x_d)_+ ^{ b-1-\theta -m}) \quad \text{on}\quad \{ 0<x_d<1 \} ,
            \end{equation*}
            where $c_m>0$ is independent of $\tau$ and $h$.
        \item[(iv)] $\nabla _x \phi\in C^{\gamma_0}_p(\R^{d+1})$ and $\partial_t \phi \in C^{\gamma_0}_p(\R^{d+1})$ for $\gamma_0 \in (0,\min \{1,2s(a-1),b-1 \})$.
    \end{itemize}
\end{Lemma}

\begin{proof}
    As in the proof of \autoref{Lem:RegularizedDistance}, let $\partial \Omega \cap Q_2$ be given by the graph of a function $\psi$ and extend $\psi$ to the whole space $\R \times \R ^{d-1}$ with comparable norms.
    Moreover, let $\psi_r$ be the spatial regularization of $\psi$ constructed in the proof of \autoref{Lem:RegularizedDistance} (see \eqref{eq:def-psi-r}):
    \begin{equation*}
        \psi_r(t,x') := \int_{\R^{d-1}}\psi\left(t,x'-\frac{r}{A}z'\right)\rho(z')\intd z' .
    \end{equation*}
    For $x_d\in \R$ we define
    \begin{equation}\label{eq:definition-Phi-flattening-in-proof}
        \Phi(t,x',x_d) := (t,\Phi^x(t,x)) := (t,x',\phi(t,x',x_d)), \qquad \phi(t,x',x_d):=x_d+\psi_{x_d}(t,x').
    \end{equation}
    Since $\psi _0 (t,x')=\psi (t,x')$ and $\psi(0,0)=0$, we have $\Phi(0)=0$ and there exists $\rho>0$ such that $\Phi(Q_\rho ) \subset Q_1$.
    Moreover, by defining $H(t,x,r)=x_d-\psi_r(t,x')-r$ as in the proof of \autoref{Lem:RegularizedDistance}, we have
    \begin{equation*}
        H(t,\Phi^x(t,x),x_d) = \phi(t,x)-\psi_{x_d}(t,x')-x_d = 0.
    \end{equation*}
    Recall that $d_\Omega$ is defined as the unique solution to $H(t,x,d_\Omega(t,x))=0$.
    Hence, we conclude that $d_\Omega(\Phi(t,x))=x_d$ for all $(t,x)\in\R^{d+1}$.
    Using \autoref{Lem:RegularizedDistance}(i), we also obtain that $\Phi ( \{ x_d=0 \} \cap Q_\rho )= \partial \Omega \cap \Phi (Q_\rho )$ and $\Phi(Q_\rho^+)=\Omega\cap\Phi(Q_\rho)$.
    This proves (i).

    Note that the defining equation for $d_\Omega$ gives $x_d=d_\Omega(t,x)+\psi_{d_\Omega(t,x)}(t,x')$, so $\Phi$ is a global $C^1$ diffeomorphism with inverse $(t,x)\mapsto(t,x',d_\Omega(t,x))$.
    Moreover, observe that
    \begin{equation*}
        \det D_x\Phi^x(t,x) = \partial_{x_d}\phi(t,x) = 1+\partial_r\psi_r(t,x')\big|_{r=x_d}.
    \end{equation*}
    Recall that in the proof of \autoref{Lem:RegularizedDistance} we have chosen the parameter $A$ in the definition of $\psi_r$ such that $|\partial_r\psi_r|\leq 1/2$.
    Since $\nabla_{x'}\psi$ is globally bounded, both $D_x\Phi^x$ and its inverse are uniformly bounded.
    This proves (ii).

    Moreover, note that we also have $\phi , \partial _t \phi \in C^{\infty}_x (\{ x_d>0 \})$, which follows from the convolution formula (see \eqref{eq:def-psi-r}) as in the proof of \autoref{Lem:RegularizedDistance}.
    Furthermore, using the definition of $\psi_r$ (see \eqref{eq:def-psi-r}) and the assumption $\partial_t \psi ,\nabla _{x'}\psi \in C_t^{a-1}C_{x'}^{b-1}(\R\times\R^{d-1})$, we get $\partial_t \phi , \nabla _{x}\phi \in \mathcal{L}^\infty _{\mathrm{tang},a-1,b-1}(\R^{d+1})$.

    It remains to prove (iii) and (iv).
    Fix $0\leq \beta \leq a-1$ and let $F$ denote either $D_{\tau,0}^{\beta,0}\nabla_x\phi$ or $D_{\tau,0}^{\beta,0}\partial_t\phi$.
    By assumption, $D_{\tau,0}^{\beta,0}\nabla_{x'}\psi$ and $D_{\tau,0}^{\beta,0}\partial_t\psi$ are uniformly bounded in $C^{b-1}_{x'}$.
    Hence, by using \eqref{eq:def-psi-r}, we get $\|D_x^k F(t,\cdot,x_d)\|_{C^{b-1-k}(\R^{d-1})} \leq c_k$ for $0<x_d<1$, for all $k<b-1$.
    Moreover, for $k>b-1$, arguing as in the proof of \eqref{eq:mollifier-estimates-psit}, we obtain $|D_x^k F(t,x)| \leq c_k x_d^{b-1-k}$ for all $0<x_d<1$.
    Here, for $\partial_d\phi$, we have used that differentiating $\psi_r$ with respect to $r$ introduces additional factors $-z_i'/A$ in front of $\partial_i\psi$ in the integral in \eqref{eq:def-psi-r}.

    This already proves (iii) for $\theta =0$ and for $m+\theta\leq b-1$.
    Now, assume that $\theta>0$ and $m+\theta >b-1$ and set $n:=\lceil \theta\rceil$.
    If $|h|\leq x_d$, then, using $m+n > b-1$, we obtain
    \begin{equation*}
        |\Delta_{h,x}^n D_x^m F(t,x)| \leq c_m |h|^n x_d^{b-1-m-n} \leq c_m |h|^\theta x_d^{b-1-m-\theta}.
    \end{equation*}
    If $|h|>x_d$ and $m<b-1$, then we get
    \begin{equation*}
        |\Delta_{h,x}^n D_x^m F(t,x)| \leq c_m |h|^{b-1-m} \leq c_m |h|^\theta x_d^{b-1-m-\theta}.
    \end{equation*}
    If $|h|>x_d$ and $m>b-1$, the same estimate follows by bounding each term in the finite difference by $c_m x_d^{b-1-m}$.
    Dividing by $|h|^\theta$ proves (iii).

    Finally, (iv) follows exactly as in the proof of \autoref{Lem:RegularizedDistance}(v).
\end{proof}

Finally, we collect some results on the flattening diffeomorphism that we will need in the proofs later.

\begin{Corollary}\label{Cor:properties-diff-quot-flattening}
    Assume that we are in the same setting as in \autoref{Lem:Flattening} with the flattening $\Phi^x (t,x)=(x',\phi (t,x))$.
    Set $M(t,x):=D_x\Phi^x(t,x)$, $J(t,x):=\det M(t,x)$, $A(t,x):=\partial_t \Phi^x(t,x)$.
    Then, there exists $c>0$ such that the following properties hold true:
    \begin{itemize}
        \item[(i)] $J,M^{-1},A \in \mathcal{L}^\infty _{\mathrm{tang},a-1,b-1}(\R^{d+1})\cap C^{\gamma_0}_p(\R^{d+1})$ for $\gamma_0 \in (0,\min \{1,2s(a-1),b-1 \})$.
        \item[(ii)] There exists $\eps _0>0$ such that the following estimate holds in $\{ 0<x_d<1 \}$:
            \begin{equation*}
                |\partial_t J| + |\nabla_x M^{-1}| + |\nabla _x A| \leq c (x_d)_+ ^{-2s+\eps _0} .
            \end{equation*}
        \item[(iii)] For every $0\leq \beta \leq a-1$ and $0 \leq \theta \leq b-1$, we have for $\tau \in \R$ and $h=(h',0)\in\R^d$
            \begin{equation*}
                |\partial_t D_{\tau,h}^{\beta , \theta }J | + |\nabla_x D_{\tau,h}^{\beta , \theta } M^{-1}| + |\nabla _x D_{\tau,h}^{\beta , \theta } A| \leq c (x_d)_+ ^{ -1} \quad \text{on}\quad \{ 0<x_d<1 \} ,
            \end{equation*}
            where $c>0$ is independent of $\tau$ and $h$.
        \item[(iv)] Assume additionally that the kernel $K$ satisfies \eqref{eq:ellipticity-K}.
        Set
        \begin{equation*}
            \mathcal{K}(t,x,y):=J(t,x)J(t,y)K(\Phi^x(t,x)-\Phi^x(t,y)).
        \end{equation*}
        Then, it holds that 
        \begin{equation*}
            c^{-1} |x-y|^{-d-2s}\leq\mathcal{K}(t,x,y)\leq c|x-y|^{-d-2s}
        \end{equation*}
        for all $t\in\R$ and $x,y\in\R^d$.
        If, in addition, $K \in C^{a+b}(\Sph ^{d-1})$, then for every $0\leq \beta \leq a-1$, $0 \leq \theta \leq b-1$,
        \begin{equation*}
              |D_{\tau,h}^{\beta,\theta}\mathcal{K}(t,x,y)|\leq c|x-y|^{-d-2s},
        \end{equation*}
        for any $\tau \in \R$ and $h=(h',0)\in\R^d$, where $c>0$ is independent of $\tau$ and $h$.
        \item[(v)] Assume additionally that the kernel $K$ satisfies \eqref{eq:ellipticity-K} and $K \in C^{a+b+1}(\Sph ^{d-1})$.
        Then, there exists $c_0\in(0,1/2)$ such that, for $0<x_d<1/2$ and $0<|z|<c_0x_d$, and for every $0\leq \beta \leq a-1$, $0 \leq \theta \leq b-1$,
    \begin{equation*}
        \left|D_{\tau,h}^{\beta,\theta}\left[\mathcal{K}(t,x,x+z)-\mathcal{K}(t,x,x-z)\right]\right|\leq c x_d^{-1}|z|^{1-d-2s},
    \end{equation*}
    for any $\tau \in \R$ and $h=(h',0)\in\R^d$, where $z$ is kept fixed under the incremental quotients.
    \end{itemize}
\end{Corollary}
\begin{proof}
    Set
    \begin{equation*}
        M(t,x):=D_x\Phi^x(t,x),\qquad J(t,x):=\det M(t,x),\qquad A(t,x):=\partial_t \Phi^x(t,x).
    \end{equation*}
    By \autoref{Lem:Flattening}, we have $M,J,A \in \mathcal{L}^\infty_{\mathrm{tang},a-1,b-1}(\R^{d+1})\cap C^{\gamma_0}_p(\R^{d+1})$.
    Since $M$ is uniformly invertible (\autoref{Lem:Flattening}(ii)), we also have $M^{-1} \in \mathcal{L}^\infty_{\mathrm{tang},a-1,b-1}(\R^{d+1})\cap C^{\gamma_0}_p(\R^{d+1})$.
    Hence, this proves (i).

    Next, let us prove (ii). 
    Write $b=k+\alpha$ with $k\in\N$ and $\alpha\in(0,1)$.
    If $k=1$, \autoref{Lem:Flattening}(iii) with $m=1$ and $\beta=\theta=0$ (again using \autoref{Lem:Flattening}(ii)) implies
    \begin{equation*}
        | \partial_t J | + | \nabla_x M^{-1} | + | \nabla_x A| \leq c x_d^{-1+\alpha} \quad \text{in } \{0<x_d<1\}.
    \end{equation*}
    If $k\geq 2$, the same quantities are bounded in $\{0<x_d<1\}$.
    Hence, by choosing
    \begin{equation*}
        0<\eps_0 \leq 
        \begin{cases}
            2s-1+\alpha, & k=1,\\
            2s, & k\geq 2,
        \end{cases}
    \end{equation*}
    we obtain in both cases $| \partial _t J | + | \nabla _x M^{-1} | + | \nabla _x A| \leq c x_d^{-2s+\eps_0}$, since $0<x_d<1$, which proves (ii).

    Next, we show (iii).
    Fix $0\leq\beta\leq a-1$, $0\leq\theta\leq b-1$, $\tau\in\R$ and $h=(h',0)\in\R^d$.
    By \autoref{Lem:Flattening}(iii) with $m=1$, we have
    \begin{equation*}
        |\nabla_x D_{\tau,h}^{\beta,\theta} M|+|\nabla_x D_{\tau,h}^{\beta,\theta} A| \leq c(1+x_d^{b-2-\theta})\leq c x_d^{-1} 
    \end{equation*}
    in $ \{0<x_d<1\}$, which proves (iii).
    Here we have used that the incremental quotients leave $x_d$ unchanged.

    The first statement in (iv) follows from \eqref{eq:ellipticity-K} and \autoref{Lem:Flattening}(ii).
    The second statement in (iv) follows by arguing as in the proof of \cite[Lemma 2.1]{Barrios2025} and additionally taking incremental quotients in time and using the bounds on the mixed incremental quotients of $D_x\Phi^x$ from \autoref{Lem:Flattening}.

    Finally, let us prove (v).
    For simplicity, we suppress $t$ in the notation and keep $z$ fixed under the incremental quotients.
    Set
    \begin{equation*}
        A_z(x):=\Phi^x(x)-\Phi^x(x+z), \qquad B_z(x):=-D_x\Phi^x(x)z, \qquad R_z(x):=A_z(x)-B_z(x).
    \end{equation*}
    Thus,
    \begin{equation*}
        K(\Phi^x(x)-\Phi^x(x+z))-K(-D_x\Phi^x(x)z)=K(B_z(x)+R_z(x))-K(B_z(x)).
    \end{equation*}
    By Taylor's formula for $\Phi^x$, we have
    \begin{equation*}
        R_z(x)=-\int_0^1 (D_x\Phi^x(x+r z)-D_x\Phi^x(x))z\d r.
    \end{equation*}
    Since $|z|\leq c_0 x_d$, all points $x+r z$ which appear in the integral above have a $d$-th coordinate comparable to $x_d$.
    Hence, using the estimate for $\nabla_x D_{\tau,h}^{\beta,\theta}M$ from the proof of (iii), we have
    \begin{equation}\label{eq:Diff-quot-Rz}
        |D_{\tau,h}^{\beta,\theta}R_z(x)|\leq c x_d^{-1}|z|^2.
    \end{equation}
    Moreover, using $|B_z(x)|\asymp |z|$ and decreasing $c_0$ if necessary, we get
    \begin{equation}\label{eq:BzThehtaRz-Comp-z}
        \left|B_z(x)+r R_z(x)\right|\asymp |z|, \qquad \text{uniformly for all } r\in[0,1].
    \end{equation}
    By the fundamental theorem of calculus, we obtain
    \begin{equation}\label{eq:K-diff-Phi-DPhi}
        K(B_z(x)+R_z(x))-K(B_z(x))=\int_0^1 DK(B_z(x)+r R_z(x))\cdot R_z(x)\d r.
    \end{equation}
    Next, we claim that
    \begin{equation}\label{eq:Diff-quot-DK}
        \left|D_{\tau,h}^{\beta,\theta}[DK(B_z(x)+r R_z(x))]\right|\leq c |z|^{-d-2s-1}, \qquad r\in[0,1].
    \end{equation}
    Indeed, following the same arguments for the chain rule estimate as in the proof of \cite[Lemma 2.1, (2.5)]{Barrios2025}, with $DK$ instead of $K$ and $B_z(x)+r R_z(x)$ instead of $\Phi^x(x)-\Phi^x(y)$, we obtain \eqref{eq:Diff-quot-DK} by using \eqref{eq:BzThehtaRz-Comp-z} and the fact that $|D_{\tau,h}^{\beta,\theta}[B_z(x)+r R_z(x)]|\leq c|z|$ by \autoref{Lem:Flattening} and \eqref{eq:Diff-quot-Rz} (compare also with the last step of the proof of \cite[Lemma 2.1, (2.6)]{Barrios2025}).

    Using \eqref{eq:K-diff-Phi-DPhi}, together with the product rule for finite differences and the estimates \eqref{eq:Diff-quot-Rz} and \eqref{eq:Diff-quot-DK}, we obtain
    \begin{equation*}
        \left|D_{\tau,h}^{\beta,\theta}\left[K(B_z(x)+R_z(x))-K(B_z(x))\right]\right|\leq c x_d^{-1}|z|^{1-d-2s}.
    \end{equation*}
    Furthermore, as in the proof of \eqref{eq:Diff-quot-Rz}, we get
    \begin{equation*}
        \left| D_{\tau,h}^{\beta,\theta}[J(x+z)-J(x)]\right| \leq c x_d^{-1}|z|.
    \end{equation*}
    Hence, using (i) and the estimate for $K(A_z(x))$ from the proof of (iv), we obtain
    \begin{equation*}
        \left| D_{\tau,h}^{\beta,\theta}\left[\mathcal{K}(x,x+z)-J(x)^2 K(B_z(x))\right]\right| \leq c x_d^{-1}|z|^{1-d-2s}.
    \end{equation*}
    Replacing $z$ by $-z$ and using that $K$ is even, we obtain (v) by the triangle inequality.
\end{proof}

\section{An a priori estimate for an equation with weights}\label{sec:est-wi}
The goal of this section is to prove an a priori boundary Hölder estimate for $w$ which satisfies an equation with weights in the half-space
\begin{align*}
    F(x_d)_+^{2s}\partial _t w - &\mathcal{L}[J(t,x)J(t,y) (x_d)_+^s (y_d)_+^s K(\Phi ^x (t,x) - \Phi ^x (t,y))]w + (x_d)_+^{2s} B \cdot \nabla_x w \\
    & = g + (x_d)_+^{2s} \mu \partial_t M - \mathcal{L}[(x_d)_+^{s-\eps } (y_d)_+^{s -\eps } I(t,x,y)](f)  + (x_d)_+^{2s} \nu \cdot \nabla N.
\end{align*}
The coefficients and data are tailored to our use case (see \autoref{Lem:Improvement-tang-reg-w}) and the precise assumptions are stated in the following proposition.

\begin{Proposition}\label{Prop:APrioriEstimate}
    Let $s\in (1/2,1)$, $\eps >0$ and $\gamma \in (2s-1, s-\eps )$ such that $\gamma + 2\eps < 1$.
     Let $K\in C^\sigma (\Sph ^{d-1})$ for some $\sigma\in(0,1)$ satisfying \eqref{eq:ellipticity-K} and let $\Phi^x$ be as in \autoref{Lem:Flattening} for some domain where the function $\psi$ parametrizing $\partial \Omega$ over the $d$-th coordinate satisfies $\nabla_{x'}\psi \in C^{\theta } _p $, $\partial_t \psi \in C^{\theta } _p$ in $Q_2'$ for some $\theta\in(0,1)$.
     Let $w \in C^{1}_{t,loc}(Q_1^+) \cap C^1_{x,loc}(Q_1^+) \cap C^{\gamma}_{p,loc}(I_1 \times \overline{\R^d_+})$ and assume that for every $\eta \in C^{\infty}_c(Q_1^+)$ it holds that
    \begin{equation}\label{eq:APrioriEstimate-weak-formulation-equation}
     \begin{aligned}
        &\int_{\R }  \int_{\R ^d} F(t,x)  (x_d)_+ ^{2s} \partial_t w (t,x) \eta (t,x) \intd x \intd t\\
        & \quad +  \int_{\R}\int _{\R^d } \int _{\R^d}[J(t,x)J(t,y)(x_d)_+^s (y_d)_+^s K(\Phi ^x(t,x) -\Phi ^x (t,y))]\\
        & \qquad \qquad  \qquad \qquad  \qquad \qquad \qquad (w(t,x)-w(t,y)) (\eta (t,x) -\eta (t,y)) \intd x \intd y \intd t \\
        & \quad + \int _{\R} \int _{\R^d } (x_d)_+^{2s} B(t,x) \cdot \nabla_x w(t,x) \eta (t,x) \d x \d t\\
         &=  \int _{\R} \int_{\R^{d}} \eta(t,x) g(t,x)  \d x \d t + \int_{\R} \int_{\R^d} (x_d)_+^{2s} \eta(t,x) \mu(t,x) \partial_t M(t,x)  \d x \d t \\
         & \quad + \int_{\R} \int_{\R^d} \int_{\R^d} (f(t,x) - f(t,y)) (\eta(t,x) - \eta(t,y)) I(t,x,y) (x_d)_+^{s-\eps } (y_d)_+^{s -\eps } \d y \d x \d t \\
                &\quad + \int_{\R} \int_{\R^d} (x_d)_+^{2s}  \eta(t,x) \nu(t,x) \cdot \nabla N(t,x) \d x \d t ,
    \end{aligned}
    \end{equation}
    where $(x_d)_+^{-s+\eps}g\in L^\infty (Q_1^+)$, $f \in C^{\gamma +2\eps}_p(I_1\times \R^d_+)$, $M\in C^{\gamma +2\eps}_p(Q_1^+) \cap  C^1_{t,loc}(Q_1^+)$, $N\in  C^{\gamma +2\eps}_p(Q_1^+) \cap C^1_{x,loc}(Q_1^+)$, and the functions $\mu$ and $\nu$ satisfy
    \begin{align*}
          \Vert (x_d)_+^{2s+2\eps} \partial_t\mu \Vert_{L^{\infty}(Q_1^+)} + \Vert (x_d)_+^{2\eps }\mu \Vert_{L^{\infty}(Q_1^+)} + \Vert (x_d)_+^{2s+2\eps} \nabla_x\nu \Vert_{L^{\infty}(Q_1^+)} + \Vert (x_d)_+^{2\eps }\nu \Vert_{L^{\infty}(Q_1^+)} \le \Lambda
    \end{align*}
    for some $\Lambda>0$.

    Furthermore, assume that for some $\eps _0 >0$ the functions $F,J$, and $B$ satisfy
    \begin{equation*}
        \| F\| _{C^\theta _p(Q_1^+)}+ \| (x_d)_+^{2s-\eps _0} \partial_t F \| _{L^\infty (Q_1^+)}  + \| J\| _{C^\theta _p(I_1\times \R^d_+)}   + \| (x_d)_+^{2s-\eps _0}\mathrm{div}_xB\| _{L^\infty (Q_1^+)} + \Vert B \Vert_{L^{\infty}(Q_1^+)}
        \!\leq\! \Lambda .
    \end{equation*}

    Moreover, assume that $F\geq \Lambda^{-1}$ and $J \geq \Lambda ^{-1}$ in $Q_{1/2}^+$, and $|I(t,x,y)| \leq \Lambda |x-y|^{-d-2s} $ as well as $\| K \| _{C^\sigma (\Sph ^{d-1})} \leq \Lambda$.
    Then, there exists some constant $c>0$ depending only on $d,s,\theta ,\sigma ,\gamma ,\eps ,\eps _0 ,\lambda, \Lambda$, and the constants from \autoref{Lem:Flattening} such that
    \begin{equation*}
        \begin{aligned}
            \relax [w]_{C^{\gamma}_p( Q_{1/2}^+)} &\le c \Big( \Vert w \Vert_{L^{\infty}( Q_1^+)} + \Vert (x_d)_+^s w \Vert_{L^{\infty}( I_1 ; L^1_{2s}(\R ^d_+ \setminus B_1))} +\Vert (x_d)_+^{-s+\eps} g \Vert_{L^{\infty}(  Q_1^+)} \\
          &\quad\qquad \qquad + \Vert f \Vert_{C^{\gamma +2\eps}_p( I_1 \times \R^d_+)}  + \Vert M \Vert_{L^{\infty}_x(B_1^+ ; C^{(\gamma +2\eps )/2s}_t(I_1))} + \Vert N \Vert_{L^{\infty}_t(I_1 ; C^{\gamma+2\eps }_x(B_1^+))} \Big).
        \end{aligned}
    \end{equation*}
\end{Proposition}

We prove the result in several steps. First, we establish expansions of order $\gamma$ at boundary points via a blow-up argument.

\begin{Lemma}\label{Lem:APriori-Boundary-regularity-w}
    Assume that we are in the same setting as in \autoref{Prop:APrioriEstimate}. Then, for every $\delta >0$, there exists some constant $c_\delta >0$ depending only on $\delta , d,s,\theta ,\sigma ,\gamma ,\eps ,\eps _0 ,\lambda, \Lambda$, and the constants from \autoref{Lem:Flattening} such that
    \begin{equation}\label{eq:APriori-Boundary-regularity-w}
    \begin{aligned}
&\sup_{t \in I_{1/2}, x \in \{x_d=0\} \cap B_{1/2}} \sup_{\tilde{t} \in I_{1/2}, y \in  B^+_{1/2}} \frac{|w(t,x) - w(\tilde{t},y)|}{|x-y|^\gamma + |t-\tilde{t}|^{\frac{\gamma}{2s}}} \\ 
& \quad \leq \delta [w]_{C^\gamma_p(I_1\times \R^d_+)} + c_\delta \Big( \Vert w \Vert_{L^{\infty}(Q_1^+)}  +\Vert (x_d)_+^{-s+\eps} g \Vert_{L^{\infty}(  Q_1^+)} \\
          &\quad\qquad \qquad + \Vert f \Vert_{C^{\gamma+2\eps }_p( I_1 \times \R^d_+)}  + \Vert M \Vert_{L^{\infty}_x(B_1^+ ; C^{(\gamma +2\eps )/2s}_t(I_1))} + \Vert N \Vert_{L^{\infty}_t(I_1 ; C^{\gamma+2\eps }_x(B_1^+))} \Big) .
    \end{aligned}
    \end{equation}
\end{Lemma}
\begin{proof}
    We proceed by contradiction as in \cite[Lemma 2.4.12]{RosOton2024Book}.
    
    \textbf{Step 1:} Assume that \eqref{eq:APriori-Boundary-regularity-w} does not hold.
    Then, there exist a $\delta > 0$ and sequences $(w_k) \subset C^\gamma_p(I_1 \times \R^d_+)$, flattening functions $(\Phi_k)$ as in \autoref{Lem:Flattening}, kernels $(K_k)$, satisfying \eqref{eq:ellipticity-K}, kernels $(I_k)$, satisfying $| I_k(t,x,y)| \leq \Lambda |x-y|^{-d-2s}$, and sequences of coefficients $(F_k)$, $(J_k)$, $(B_k)$, $(\mu _k)$, $(\nu _k)$, and data $(g_k)$, $(f_k)$, $(M_k)$, $(N_k)$ such that  \eqref{eq:APrioriEstimate-weak-formulation-equation} holds for any $\eta \in C_c^{\infty}(Q_1^+)$ and such that
    \begin{align}
    \label{eq:Lambda-bds}
    \begin{split}
        \| F_k\| _{C^\theta _p(Q_1^+)} &+ \| (x_d)_+^{2s-\eps_0} \partial_t F_k \| _{L^\infty (Q_1^+)}  + \| J_k\| _{C^\theta _p(I_1\times \R^d_+)}  \\
        & + \| (x_d)_+^{2s-\eps _0}\mathrm{div}_xB_k\| _{L^\infty (Q_1^+)} + \Vert B_k \Vert_{L^{\infty}(Q_1^+)}
        + \Vert (x_d)_+^{2s+2\eps} \partial_t\mu _k \Vert_{L^{\infty}(Q_1^+)} \\
        &+ \Vert (x_d)_+^{2\eps}\mu _k \Vert_{L^{\infty}(Q_1^+)} + \Vert (x_d)_+^{2s+2\eps} \nabla_x\nu _k \Vert_{L^{\infty}(Q_1^+)} + \Vert (x_d)_+^{2\eps} \nu _k \Vert_{L^{\infty}(Q_1^+)} \le 2\Lambda ,
        \end{split}
    \end{align}
    as well as
    \begin{align}
    \label{eq:conv-to-zero}
    \begin{split}
        \frac{\Vert w_k \Vert_{L^{\infty}(Q_1^+)}  +\Vert (x_d)_+^{-s+\eps} g_k \Vert_{L^{\infty}(  Q_1^+)}  + \Vert f_k \Vert_{C^{\gamma+2\eps}_p( I_1 \times \R^d_+)}}{[w_k]_{C^\gamma_p(I_1\times \R^d_+)}} &\to 0 ,\\
        \frac{\Vert M_k \Vert_{L^{\infty}_x(B_1^+ ; C^{(\gamma+2\eps )/2s}_t(I_1))} + \Vert N_k \Vert_{L^{\infty}_t(I_1 ; C^{\gamma+2\eps }_x(B_1^+))}}{[w_k]_{C^\gamma_p(I_1\times \R^d_+)}} &\to 0 .
        \end{split}
    \end{align}
    Moreover, there exist $r_k \to 0$ and $z_k = (t_k, x_k) \in Q_{1/2} \cap \{x_d = 0\}$ such that the rescaled functions
    \begin{equation*}
        u_k(t,x) := \frac{w_k(t_k + r_k^{2s}t, x_k + r_k x) - w_k(t_k, x_k)}{r_k^\gamma [w_k]_{C^\gamma_p(I_1\times \R^d_+)}}
    \end{equation*}
    satisfy
    \begin{equation}
    \label{eq:contra-w-bdry}
        \|u_k\|_{L^\infty(Q_{1/2}^+ )} \ge \frac{\delta}{2}, \quad u_k(0) = 0. 
    \end{equation}

Our goal will be to get a contradiction with \eqref{eq:contra-w-bdry} by applying a Liouville theorem to the equation satisfied by $u = \lim_{k \to \infty} u_k$. To do so, we first observe that it holds for any $k$,
    \begin{equation}
    \label{eq:uk-growth}
        [u_k]_{C^\gamma _p (I_{1/(2r_k)} \times \R^d_+)} \le 1, \qquad | u_k(t,x)| \le |x|^\gamma + |t|^{\gamma/(2s)} \quad \forall |t| \le (2r_k)^{-2s}, ~ x \in \overline{\R^d_+},
    \end{equation}
    and thus by Arzelà--Ascoli's theorem, the sequence $(u_k)$ converges locally uniformly (after passing to a subsequence) to some $u \in C^{\gamma}_p(\R \times \overline{\R^d_+})$ where
 \begin{align}
 \label{eq:u-growth}
     |u(t,x)| \le |x|^\gamma + |t|^{\gamma/(2s)} ~~ \forall (t,x) \in \R \times \overline{\R^d_+}, \quad u(0) = 0, \quad \Vert u \Vert_{L^{\infty}(Q_{1/2}^+)} \ge \frac{\delta}{2} > 0.
 \end{align}
    
Note that the first claim in \eqref{eq:uk-growth} follows immediately by construction of $u_k$, while for the second claim, we use that
    \begin{align*}
        |u_k(t,x)| = |u_k(t,x) - u_k(0)| \le [u_k]_{C^\gamma _p (I_{1/(2r_k)} \times \R^d_+)} (|x|^\gamma + |t|^{\gamma/(2s)}),
    \end{align*}
as well as the first claim in \eqref{eq:uk-growth}.

    Now, we determine the equation satisfied by $u_k$. To do so, we set
    \begin{equation}\label{eq:tilde-coeff-apriori-w-boundary}
    \begin{aligned}
        \tilde{g_k}(t,x)&:=\frac{g_k(t_k+r_k^{2s}t,x_k+r_kx)}{r_k^{\gamma}[w_k]_{C^\gamma_p (I_1 \times \R^d_+)}}, \\
        \tilde{F}_{k}&:= F_{k}(t_k+r_k^{2s}t,x_k+r_kx) ,\\
        \tilde{J}_{k}&:= J_{k}(t_k+r_k^{2s}t,x_k+r_kx) ,\\
        \tilde{\Phi}^x_k & := \Phi _k ^x(t_k+r_k^{2s}t,x_k+r_kx) , \\
        \tilde{B}_k & := r_k^{2s-1} B_k(t_k+r_k^{2s}t,x_k+r_kx) , \\
        \tilde{I}_k (t,x,y)& := r_k^{d+2s}I_k(t_k+r_k^{2s}t,x_k+r_kx,x_k+r_ky) ,\\
        \tilde{f}_k & := \frac{f_k(t_k+r_k^{2s}t,x_k+r_kx)}{r_k^{\gamma }[w_k]_{C^\gamma_p (I_1 \times \R^d_+)}} , \\
        \tilde{\mu}_k &:= \mu_k(t_k+r_k^{2s}t,x_k+r_kx) , \\
        \tilde{\nu} _k & :=  \nu_k(t_k+r_k^{2s}t,x_k+r_kx) ,\\
        \tilde{M}_k &:= \frac{M_k(t_k+r_k^{2s}t,x_k+r_kx)}{r_k^{\gamma }[w_k]_{C^\gamma_p (I_1 \times \R^d_+)}} , \\
        \tilde{N}_k & := r_k^{2s-1}\frac{N_k(t_k+r_k^{2s}t,x_k+r_kx)}{r_k^{\gamma }[w_k]_{C^\gamma_p (I_1 \times \R^d_+)}},
    \end{aligned}
    \end{equation}
and conclude from \eqref{eq:APrioriEstimate-weak-formulation-equation} that for any $\eta \in C_{c}^{\infty}(Q_{1/r_k}(-r_k^{-2s}t_k , - r_k^{-1} x_k) \cap \{ x_d > 0 \})$, we have 
 \begin{align}
 \label{eq:uk-PDE}
 \begin{split}
     &\int_{\R }  \int_{\R ^d} \tilde{F}_{k}(t,x)  (x_d)_+ ^{2s} \partial_t u_k (t,x) \eta (t,x) \intd x \intd t\\
        & +  \int_{\R}\int _{\R^d } \int _{\R^d}[\tilde{J}_{k}(t,x)\tilde{J}_{k}(t,y)(x_d)_+^s (y_d)_+^s r_k^{d+2s} K_k(\tilde{\Phi}_k ^x(t,x) - \tilde{\Phi}_k ^x (t,y))]\\
        & \qquad \qquad  \qquad \qquad \qquad \qquad \qquad \qquad \qquad \qquad (u_k(t,x)-u_k(t,y)) (\eta (t,x) -\eta (t,y)) \intd x \intd y \intd t \\
        & + \int_{\R} \int_{\R^d} (x_d)_+^{2s} \tilde{B}_k(t,x) \cdot \nabla_x u_k(t,x) \eta(t,x) \d x \d t \\
         &=  \int _{\R} \int_{\R^{d}} \eta(t,x) \tilde{g}_k(t,x)  \d x \d t \\
         & \quad + \int_{\R} \int_{\R^d} \int_{\R^d} (x_d)_+^{s-\eps} (y_d)_+^{s-\eps} (\tilde{f}_k(t,x) - \tilde{f}_k(t,y)) (\eta(t,x) - \eta(t,y)) r_k^{-2\eps}\tilde{I}_k(t,x,y) \d y \d x \d t \\
        &\quad + \int_{\R} \int_{\R^d} (x_d)_+^{2s} \eta(t,x)  \tilde{\mu}_k(t,x) \partial_t\tilde{M}_k(t,x)  \d x \d t\\
                &\quad + \int_{\R} \int_{\R^d} (x_d)_+^{2s}  \eta(t,x) \tilde{\nu}_k(t,x) \cdot \nabla_x  \tilde{N}_k(t,x) \d x \d t .
                \end{split}
 \end{align}

\textbf{Step 2:} Our next goal is to find the equation satisfied by $u = \lim_{k \to \infty} u_k$. This will follow immediately after proving the following claim.

\textbf{Claim:} For any fixed $R>0$ and any test function $\eta \in C^{\infty}_c(Q)$, where $Q=Q_R^+$, $I=I_R$ and $B=B_R$, it holds
\begin{equation} \label{eq:Claim-limit-equation-with-wights}
\begin{aligned}
    &-\int_{\R }  \int_{\R ^d} \tilde{F}_{k}(0)  (x_d)_+ ^{2s} u_k (t,x) \partial_t \eta (t,x) \intd x \intd t \\
    & +  \int_{\R}\int _{\R^d } \int _{\R^d}[\tilde{J}_{k}(0)\tilde{J}_{k}(0)(x_d)_+^s (y_d)_+^s K_k((D_x \Phi^x_k)(t_k,x_k) \cdot (x-y))]\\
        & \qquad \qquad  \qquad \qquad \qquad \qquad \qquad \qquad (u_k(t,x)-u_k(t,y)) (\eta (t,x) -\eta (t,y)) \intd x \intd y \intd t \\
        &\to 0.
\end{aligned}    
\end{equation}

Indeed, let us assume for the moment that claim \eqref{eq:Claim-limit-equation-with-wights} is already proved. Then, we deduce from \eqref{eq:uk-growth} and \eqref{eq:contra-w-bdry} that $u$ from \eqref{eq:u-growth} satisfies
in the weak sense
 \begin{align}
 \label{eq:u-PDE}
     (x_d)_+^{2s} \partial_t u - C \mathcal{L}[(x_d)_+^s (y_d)_+^s K(x-y)](u) = 0 ~~ \text{ in } \R \times \{ x_d  > 0 \},
 \end{align}
i.e. for any $\eta \in C^{\infty}_c(\R \times \{ x_d > 0 \})$
\begin{align*}
    &\int_{\R} \int_{\R^d} (x_d)_+^{2s} \partial_t \eta(t,x) u(t,x) \d x \d t \\
    &\quad - \frac{C}{2}\int_{\R}\iint_{\R^d \times \R^d} (x_d)_+^s (y_d)_+^s (u(t,x) - u(t,y)) (\eta(t,x) - \eta(t,y)) K(x-y) \d y \d x \d t = 0
\end{align*}
for some kernel $K$ satisfying \eqref{eq:ellipticity-K} and some $C > 0$. 

Note that $C = 2\lim_{k \to \infty} \tilde{J}_k^2(0)/\tilde{F}_k(0)$, which exists by the uniform bounds on $\tilde{J}_k(0)$ and $\tilde{F}_k(0)$ (after passing to a subsequence), and the existence of $K$ follows as in \cite[Proposition 2.2.36]{RosOton2024Book} by local weak convergence of the measures
\begin{align*}
    (1 \wedge |x-y|)^2 (x_d)_+^s (y_d)_+^s K_k((D_x \Phi^x_k)(t_k,x_k) \cdot (x-y)) \to (1 \wedge |x-y|)^2 (x_d)_+^s (y_d)_+^s K(x-y).
\end{align*}
Hence, \eqref{eq:u-PDE} follows by dominated convergence in the first integral of \eqref{eq:Claim-limit-equation-with-wights} and local weak convergence away from the diagonal in the second, using \eqref{eq:uk-growth}. For the nonlocal integral, we recall that $\gamma > 2s-1$ to guarantee convergence of the portion where $|x-y| < 1$ and that $\gamma < s$ to guarantee uniform bounds of the tails, i.e. of the portion $|x-y| \ge 1$. Note that the exact same argument can be found in \cite[Step 3, Proof of Lemma 5.5]{Barrios2025}.

Now, we aim to prove the claim \eqref{eq:Claim-limit-equation-with-wights}. First, let us decompose the nonlocal kernel into three parts:
\begin{equation}\label{eq:apriori-w-proof-bound-decomp-kernel}
\begin{aligned}
    &\tilde{J}_{k}(t,x)\tilde{J}_{k}(t,y) r_k^{d+2s} K_k(\tilde{\Phi}_k ^x(t,x) - \tilde{\Phi}_k ^x (t,y)) \\
    &\quad= \tilde{J}_{k}(0)\tilde{J}_{k}(0) K_k((D_x \Phi_k^x)(t_k,x_k) \cdot (x-y)) \\
    &\quad\quad + \tilde{J}_{k}(0)\tilde{J}_{k}(0) \big( r_k^{d+2s} K_k(\tilde{\Phi}_k ^x(t,x) - \tilde{\Phi}_k ^x (t,y)) - K_k((D_x \Phi_k^x)(t_k,x_k) \cdot (x-y)) \big) \\
    &\quad\quad + \big(\tilde{J}_{k}(t,x)\tilde{J}_{k}(t,y) - \tilde{J}_{k}(0)\tilde{J}_{k}(0) \big) r_k^{d+2s} K_k(\tilde{\Phi}_k ^x(t,x) - \tilde{\Phi}_k ^x (t,y)) \\
    &\quad=: K_k^{(1)}(t,x,y) + K_k^{(2)}(t,x,y) + K_k^{(3)}(t,x,y).
\end{aligned}
\end{equation}

Next, we observe that claim \eqref{eq:Claim-limit-equation-with-wights} will follow from \eqref{eq:uk-PDE} after integrating by parts, once we prove all of the following subclaims:
 \begin{align}
  \label{eq:new-claim-1}
     \int_{\R }  \int_{\R ^d} \partial_t \tilde{F}_{k}(t,x) (x_d)_+ ^{2s}  u_k (t,x) \eta (t,x) \intd x \intd t &\to 0 , \\
\label{eq:new-claim-2}
     \int_{\R }  \int_{\R ^d} [\tilde{F}_{k}(0) - \tilde{F}_{k}(t,x)] (x_d)_+ ^{2s}  u_k (t,x) \partial_t \eta (t,x) \intd x \intd t &\to 0 , \\
\label{eq:new-claim-old-1}
     \int_{\R} \int_{\R^d} \int_{\R^d} (x_d)_+^{s} (y_d)_+^{s} (u_k(t,x) - u_k(t,y)) (\eta(t,x) - \eta(t,y)) K_k^{(2)}(t,x,y) \d y \d x \d t & \to 0 ,\\
\label{eq:new-claim-old-2}
     \int_{\R} \int_{\R^d} \int_{\R^d} (x_d)_+^{s} (y_d)_+^{s} (u_k(t,x) - u_k(t,y)) (\eta(t,x) - \eta(t,y)) K_k^{(3)}(t,x,y) \d y \d x \d t & \to 0 ,\\
\label{eq:new-claim-3}
     \int_{\R} \int_{\R^d} (x_d)_+^{2s} u_k(t,x) \tilde{B}_k(t,x) \cdot \nabla_x \eta(t,x) \d x \d t &\to 0,\\
\label{eq:new-claim-4}
    \int_{\R} \int_{\R^d} (x_d)_+^{2s} u_k(t,x) \mathrm{div}_x \tilde{B}_k(t,x) \eta(t,x) \d x \d t &\to 0,\\
\label{eq:new-claim-5}
    \int_{\R} \int_{\R^d} (x_d)_+^{2s-1} u_k(t,x) (\tilde{B}_k)_d(t,x) \eta(t,x) \d x \d t &\to 0,\\
\label{eq:new-claim-6}
     \int_{\R} \int_{\R^d} \tilde{g}_k(t,x) \eta(t,x) \d x \d t &\to 0, \\
\label{eq:new-claim-7} 
      \int_{\R} \int_{\R^d} \int_{\R^d} (x_d)_+^{s-\eps} (y_d)_+^{s-\eps} (\tilde{f}_k(t,x) - \tilde{f}_k(t,y)) (\eta(t,x) - \eta(t,y)) r_k^{-2\eps}\tilde{I}_k(t,x,y) \d y \d x \d t & \to 0 ,\\
\label{eq:new-claim-8}
\int_{\R} \int_{\R^d} (x_d)_+^{2s} \eta(t,x)  \tilde{\mu}_k(t,x) \partial_t\tilde{M}_k(t,x)  \d x \d t & \to 0 , \\
\label{eq:new-claim-9}
\int_{\R} \int_{\R^d} (x_d)_+^{2s}  \eta(t,x) \tilde{\nu}_k(t,x) \cdot \nabla_x  \tilde{N}_k(t,x) \d x \d t &\to 0 .
 \end{align}

We now proceed to prove claims \eqref{eq:new-claim-1} -- \eqref{eq:new-claim-9}. In the sequel, all constants $C$ depend only on $d,s,\theta,\sigma,\gamma,\eps,\eps_0,\lambda , \Lambda$, the constants in \autoref{Lem:Flattening}, and $\eta,Q$.

Proof of \eqref{eq:new-claim-1}:
By \eqref{eq:uk-growth} and \eqref{eq:Lambda-bds}, we have
\begin{align*}
    \left|\iint_Q  \partial_t \tilde{F}_{k}(t,x) (x_d)_+ ^{2s} u_k (t,x) \eta (t,x)  \d x \d t \right| &\le C \Vert u_k \Vert_{L^{\infty}(Q)} \Vert \eta \Vert_{L^{\infty}(Q)} \Vert (x_d)_+^{2s-\eps _0}\partial_t \tilde{F}_{k}\Vert _{L^\infty(Q)} \\
    & \le C r_k^{\eps_0} \Vert (x_d)_+^{2s-\eps _0}\partial_tF_{k}\Vert_{L^\infty(Q_1^+)} \le C \Lambda r_k^{\eps_0}\to 0.
\end{align*}

Proof of \eqref{eq:new-claim-2}: By \eqref{eq:uk-growth} and \eqref{eq:Lambda-bds}, we have
\begin{align*}
    \left|\iint_Q  [\tilde{F}_{k}(0) - \tilde{F}_{k}(t,x)] (x_d)_+ ^{2s} u_k (t,x) \partial_t  \eta (t,x)  \d x \d t \right| &\le C \Vert u_k \Vert_{L^{\infty}(Q)} \Vert \eta \Vert_{C^{0,1}_t(Q)} [\tilde{F}_{k}]_{C^{\theta}_p(Q)} \\
    & \le C\Lambda r_k^{\theta} \to 0.
\end{align*}

Proof of \eqref{eq:new-claim-old-1}: The proof is very similar to the elliptic case (see \cite[(5.14)]{Barrios2025}). First, we observe that by \autoref{Lem:Flattening}, \autoref{Cor:properties-diff-quot-flattening}, and the definition of $\tilde{\Phi}_k^x$, and using also that (see \cite[(2.2)]{Barrios2025})
\begin{align*}
    |K_k(x) - K_k(y)| \le C \min\{ |x| , |y| \}^{-d-2s-\sigma'} |x-y|^{\sigma'},
\end{align*}
it holds for any $t\in I$, $\sigma' \in (0,\sigma]$ and $\theta' \in (0,\theta]$ (after decreasing $\theta$ if necessary so that $2s\theta\leq\gamma_0$ in \autoref{Lem:Flattening}(iv))
\begin{align*}
    &|r_k^{d+2s} K_k(\tilde{\Phi}_k ^x(t,x) - \tilde{\Phi}_k ^x (t,y)) - K_k((D_x \Phi_k^x)(t_k,x_k) \cdot (x-y))| \\
    &\quad\le r_k^{d+2s}  |K_k(\tilde{\Phi}_k ^x(t,x) - \tilde{\Phi}_k ^x (t,y)) - K_k((D_x \tilde{\Phi}_k^x)(0) \cdot (x-y))|\\
    &\quad\le C r_k^{d+2s} \big( |\tilde{\Phi}_k ^x(t,x) - \tilde{\Phi}_k ^x(t,y)|^{-d-2s-\sigma'} + |D_x \tilde{\Phi}^x_k(0) \cdot (x-y)|^{-d-2s-\sigma'} \big) \times \\
    &\quad\quad \times |\tilde{\Phi}_k ^x(t,x) - \tilde{\Phi}_k ^x(t,y) - D_x \tilde{\Phi}_k^x(0) \cdot (x-y)|^{\sigma'}\\
    &\quad \le C r_k^{d+2s} \big([(\tilde{\Phi}_k^x)^{-1}]^{-1}_{C^{0,1}_x} + r_k\big)^{-d-2s-\sigma'} |x-y|^{-d-2s-\sigma'} \times \\
    &\quad\quad \times \big( |\tilde{\Phi}_k ^x(t,x) - \tilde{\Phi}_k ^x(0)  - D_x \tilde{\Phi}_k^x(0) \cdot x - t\partial_t \tilde{\Phi}_k^x(0) | \\
    & \qquad \qquad \qquad \qquad\qquad + |\tilde{\Phi}_k ^x(t,y) - \tilde{\Phi}_k ^x(0) - D_x \tilde{\Phi}_k^x(0) \cdot y - t\partial_t \tilde{\Phi}_k^x(0)| \big)^{\sigma'}\\ 
    &\quad \le C r_k^{-\sigma'} |x-y|^{-d-2s-\sigma'} [\tilde{\Phi}_k^x]_{C^{1+\theta'}}^{\sigma'} (|t|^{1/(2s)} + |x| + |y|)^{(1+\theta')\sigma'}\\
    &\quad\le C r_k^{\theta' \sigma'} |x-y|^{-d-2s-\sigma'} (|t|^{1/(2s)} + |x| + |x-y|)^{(1+\theta')\sigma'}.
\end{align*}

Therefore, and using also \eqref{eq:Lambda-bds}, we get
\begin{equation}\label{eq:K2-bound-w-boundary}
    |K_k^{(2)}(t,x,y)| \le C r_k^{\theta' \sigma'} |x-y|^{-d-2s-\sigma'} (|t|^{1/(2s)} +|x| + |x-y|)^{(1+\theta')\sigma'}.
\end{equation}

Hence, we get by \eqref{eq:uk-growth}, upon choosing  $\sigma'$ such that $\gamma > 2s - 1 + \sigma'$ (which is possible since $\gamma > 2s -1$), 
\begin{align*}
    &\left| \int_I \int_{2B} \int_{2B} (x_d)_+^s (y_d)_+^s (u_k(t,x) - u_k(t,y)) (\eta(t,x) - \eta(t,y)) K_k^{(2)}(t,x,y) \d y \d x \d t \right| \\
    &\quad \le C \Vert \eta \Vert_{C^1(2Q)} [u_k]_{C^{\gamma}_x(2Q)} r_k^{\theta'\sigma'}  \int_I \int_{2B} \int_{2B} (x_d)_+^s (y_d)_+^s \frac{(|t|^{1/(2s)} + |x| + |x-y|)^{(1+\theta')\sigma'}}{|x-y|^{d+2s - 1 - \gamma +\sigma'}} \d y \d x \d t \\
    &\le C r_k^{\theta'\sigma'} \int_{2B}  (x_d)_+^s \left( \int_{2B} (y_d)_+^s  |x-y|^{-d-2s + 1 + \gamma - \sigma'} \d y \right) \d x \\
    &\le C r_k^{\theta'\sigma'} \to 0.
\end{align*}
Note that the inner integral converges by the choice of $\sigma'$. 

Moreover, by \eqref{eq:uk-growth} and upon choosing $\theta'\sigma' > 0$ so small that $s - 2s + \gamma + \theta'\sigma' < 0$ (which is possible since $\gamma < s$), we get
\begin{align*}
    &\left| \int_I \int_{B} \int_{(2B)^c} (x_d)_+^s (y_d)_+^s (u_k(t,x) - u_k(t,y)) (\eta(t,x) - \eta(t,y)) K_k^{(2)}(t,x,y) \d y \d x \d t \right| \\
    &\quad \le C \Vert \eta \Vert_{L^{\infty}} [u_k]_{C^{\gamma}_x(I\times\R^d_+)} r_k^{\theta'\sigma'}  \int_I \int_{B} \int_{(2B)^c} (x_d)_+^s (y_d)_+^s \frac{(|t|^{1/(2s)} + |x| + |x-y|)^{(1+\theta')\sigma'} } {|x-y|^{d+2s - \gamma +\sigma'} } \d y \d x \d t \\
    &\le C r_k^{\theta'\sigma'} \int_{(2B)^c} (y_d)_+^s (1+|y|)^{-d-2s + \gamma + \theta'\sigma'}  \d y \\
    &\le C r_k^{\theta'\sigma'} \to 0,
\end{align*}
where the integral in the last step converges by the choice of $\theta'\sigma'$.
This proves \eqref{eq:new-claim-old-1}.

Proof of \eqref{eq:new-claim-old-2}: The proof is very similar to the elliptic case. First, we observe that by \autoref{Lem:Flattening}, \autoref{Cor:properties-diff-quot-flattening}, and \eqref{eq:Lambda-bds}, it holds
\begin{align*}
    |r_k^{d+2s} K_k(\tilde{\Phi}_k^x(t,x) - \tilde{\Phi}_k^x(t,y))| &\asymp r_k^{d+2s} |\tilde{\Phi}_k^x(t,x) - \tilde{\Phi}_k^x(t,y)|^{-d-2s} \\
    &\asymp r_k^{d+2s} [(\tilde{\Phi}_k^{x})^{-1}]_{C^{0,1}_x}^{d+2s} |x-y|^{-d-2s} \asymp |x-y|^{-d-2s},
\end{align*}
as well as for any $\theta' \in (0,\theta]$,
\begin{align*}
    |\tilde{J}_k(t,x)\tilde{J}_k(t,y) - \tilde{J}_k(0)\tilde{J}_k(0)| &\le C \Vert \tilde{J}_k \Vert_{L^{\infty}} [\tilde{J}_k]_{C^{\theta'}_p(I\times\R^d_+)} (|t|^{1/(2s)} + |x| + |x-y|)^{\theta'} \\
    &\le C r_k^{\theta'}  (|t|^{1/(2s)} + |x| + |x-y|)^{\theta'}.
\end{align*}
Therefore,
\begin{equation}\label{eq:bound-K3-apriori-w-boundary}
    |K_k^{(3)}(t,x,y)| \le C r_k^{\theta'}  (|t|^{1/(2s)} + |x| + |x-y|)^{\theta'} |x-y|^{-d-2s}.
\end{equation}
Then, we can estimate by using also \eqref{eq:uk-growth},
\begin{align*}
    &\left| \int_I \int_{2B} \int_{2B} (x_d)_+^s (y_d)_+^s (u_k(t,x) - u_k(t,y)) (\eta(t,x) - \eta(t,y)) K_k^{(3)}(t,x,y) \d y \d x \d t \right| \\
    &\le C \Vert \eta \Vert_{C^1} [u_k]_{C^{\gamma}_x} r_k^{\theta'}  \int_I \int_{2B} \int_{2B} (x_d)_+^s (y_d)_+^s (|t|^{1/(2s)} + |x| + |x-y|)^{\theta'} |x-y|^{-d-2s + 1 + \gamma } \d y \d x \d t \\
    &\le C r_k^{\theta'} \int_{2B}  (x_d)_+^s \left( \int_{2B} (y_d)_+^s  |x-y|^{-d-2s + 1 + \gamma} \d y \right) \d x \\
    &\le C r_k^{\theta'} \to 0,
\end{align*}
where we used that $\gamma > 2s - 1$ for the convergence of the integral. 

Moreover, by \eqref{eq:uk-growth} and upon choosing $\theta' > 0$ so small that $s - 2s + \gamma + \theta' < 0$ (which is possible since $\gamma < s$), we get
\begin{align*}
    &\left| \int_I \int_{B} \int_{(2B)^c} (x_d)_+^s (y_d)_+^s (u_k(t,x) - u_k(t,y)) (\eta(t,x) - \eta(t,y)) K_k^{(3)}(t,x,y) \d y \d x \d t \right| \\
    &\le C \Vert \eta \Vert_{L^\infty} [u_k]_{C^{\gamma}_x} r_k^{\theta'}  \int_I \int_{B} \int_{(2B)^c} (x_d)_+^s (y_d)_+^s (|t|^{1/(2s)} + |x| + |x-y|)^{\theta'} |x-y|^{-d-2s  + \gamma } \d y \d x \d t \\
    &\le C r_k^{\theta'} \int_{(2B)^c} (y_d)_+^s (1+|y|)^{-d-2s  + \gamma + \theta'}  \d y \\
    &\le C r_k^{\theta'} \to 0,
\end{align*}
where the integral in the last step converges by the choice of $\theta'$.
Altogether, this proves \eqref{eq:new-claim-old-2}.

Proof of \eqref{eq:new-claim-3}: Using $2s-1 >0$, \eqref{eq:uk-growth}, and \eqref{eq:Lambda-bds}, we get
\begin{align*}
    \left| \int_{\R} \int_{\R^d} (x_d)_+^{2s} u_k(t,x) \tilde{B}_k(t,x) \cdot \nabla_x \eta(t,x) \d x \d t \right| & \leq C \Vert u_k \Vert_{L^{\infty}(Q)} \| \tilde{B}_k \| _{L^\infty(Q) } \leq C r_k^{2s-1} \Lambda \to 0.
\end{align*}

Proof of \eqref{eq:new-claim-4}: We have by \eqref{eq:uk-growth} and \eqref{eq:Lambda-bds},
\begin{align*}
    \left|\int_{\R}\!\!\int_{\R^d} (x_d)_+^{2s} u_k(t,x) \mathrm{div}_x \tilde{B}_k(t,x) \eta(t,x) \d x \d t \right| &\le \Vert u_k \Vert_{L^{\infty}(Q)} \Vert \eta \Vert_{L^{\infty}} \iint_Q (x_d)_+^{2s} |\mathrm{div}_x \tilde{B}_k(t,x)| \d x \d t \\
    &\le C \Vert (x_d)_+^{2s-\eps_0} \mathrm{div}_x \tilde{B}_k \Vert_{L^{\infty}(Q)} \\
    &\le C r_k^{\eps_0} \Vert (x_d)_+^{2s-\eps_0} \mathrm{div}_x B_k \Vert_{L^{\infty}(Q_1^+)} \le C \Lambda r_k^{\eps_0} \to  0.
\end{align*}

Proof of \eqref{eq:new-claim-5}:
Since $2s > 1$, and using also \eqref{eq:uk-growth} and \eqref{eq:Lambda-bds}, we have 
\begin{align*}
     \Bigg| \int_{\R} \int_{\R^d} & (x_d)_+^{2s-1} u_k(t,x) (\tilde{B}_k)_d(t,x)  \eta(t,x) \d x \d t  \Bigg| \\
    & \le \Vert \eta \Vert_{L^{\infty}(Q)} \Vert u_k \Vert_{L^{\infty}(Q)} \Vert \tilde{B}_k \Vert_{L^{\infty}(Q)} \iint_{Q} (x_d)_+^{2s-1} \d x \d t
    \le C r_k^{2s-1} \Vert B_k \Vert_{L^{\infty}(Q_1^+)} \to 0.
\end{align*}

Proof of \eqref{eq:new-claim-6}: We use that $\gamma \le s-\eps $, as well as \eqref{eq:conv-to-zero} to obtain
\begin{align*}
    \| (x_d)_+^{-s+\eps}\tilde{g}_k \|_{L^\infty (Q)} \leq r_k ^{s-\eps -\gamma} \frac{\| (x_d) _+^{-s+\eps} g_k \| _{L^\infty (Q_1^+)}}{[w_k]_{C^\gamma_p(I_1 \times \R^d_+)}} \to 0.
\end{align*}
Therefore, we deduce
\begin{align*}
    \left| \int_{\R} \int_{\R^d} \tilde{g}_k(t,x) \eta(t,x) \d x \d t \right| & \leq \| \eta \| _{L^\infty (\R \times \R^d )} \iint_{\supp (\eta )} | \tilde{g}_k (t,x)| \d x \d t \\
    & \leq  \| \eta \| _{L^\infty (\R \times \R^d )} \| (x_d)_+^{-s+\eps}\tilde{g}_k \|_{L^\infty ( Q )} \iint _{\supp (\eta )} (x_d)^{s-\eps }_+ \d x \d t \\
    & \leq C \| (x_d)_+^{-s+\eps}\tilde{g}_k \|_{L^\infty ( Q )} \to 0 .
\end{align*}

Proof of \eqref{eq:new-claim-7}: we use that $\gamma +2\eps >2s-1$ and \eqref{eq:conv-to-zero} to obtain
\begin{align*}
   & \left| \int _I \int _{2B} \int _{2B} (x_d)_+^{s-\eps} (y_d)_+^{s-\eps} (\tilde{f}_k(t,x) - \tilde{f}_k(t,y)) (\eta(t,x) - \eta(t,y)) r_k^{-2\eps}\tilde{I}_k(t,x,y) \d y \d x \d t \right| \\
   & \qquad \le C r_k^{-2\eps}[\tilde{f}_k]_{C^{\gamma +2\eps}_x(2Q)} \Vert\eta \Vert_{C^1(2Q)}  \int _I \int _{2B} \int _{2B} (x_d)_+^{s-\eps} (y_d)_+^{s-\eps} |x-y| ^{-d-2s+\gamma +2 \eps +1}\d y \d x \d t \\
    & \qquad \le C \frac{[f_k]_{C^{\gamma +2\eps}_x(I_1 \times \R^d_+)}}{[w_k]_{C^\gamma_p(I_1 \times \R^d_+)}} \to 0.
\end{align*}
Moreover, using that for $x\in B$ and $y \in (2B)^c$, we have $|x-y| \geq c (1+|y|)$ and $(y_d)_+\leq 1+|y|$, we get by \eqref{eq:conv-to-zero},
\begin{align*}
    & \left| \int _I \int _{B} \int _{(2B)^c} (x_d)_+^{s-\eps} (y_d)_+^{s-\eps} (\tilde{f}_k(t,x) - \tilde{f}_k(t,y)) \eta(t,x)  r_k^{-2\eps}\tilde{I}_k(t,x,y) \d y \d x \d t \right| \\
    & \qquad \le C r_k^{-2\eps}[\tilde{f}_k]_{C^{\gamma +2\eps}_x(I \times \R^d_+)} \int _B (x_d)_+^{s-\eps} \int _{(2B)^c}  (y_d)_+^{s-\eps} |x-y| ^{-d-2s+\gamma +2 \eps }\d y \d x  \\
    & \qquad \le C \Vert \eta \Vert_{L^{\infty}(Q)}  \frac{[f_k]_{C^{\gamma +2\eps}_x(I_1 \times \R^d_+)}}{[w_k]_{C^\gamma_p(I_1 \times \R^d_+)}}  \int _{(2B)^c} (1+ |y| ) ^{-d-s+\gamma +\eps}\d y \\
    & \qquad \le C \frac{[f_k]_{C^{\gamma +2\eps}_x(I_1 \times \R^d_+)}}{[w_k]_{C^\gamma_p(I_1 \times \R^d_+)}} \to 0.
\end{align*}
Note that the integral converges since $ \gamma < s-\eps$.

Proof of \eqref{eq:new-claim-8}: We use \eqref{eq:conv-to-zero} and \eqref{eq:Lambda-bds} to deduce
 \begin{align*}
   &\left|\iint_Q (x_d)_+^{2s} \eta(t,x)\tilde{\mu}_k(t,x) \partial_t  \tilde{M}_k(t,x)  \d x \d t \right| \\
    & \qquad = \left| \iint_Q (x_d)_+^{2s}  \eta(t,x) \tilde{\mu}_k(t,x)  \partial_t [  \tilde{M}_k(t,x) -  \tilde{M}_k(0,x)] \d x \d t \right|  \\
    & \qquad = \left| \iint_Q \partial _t [ (x_d)_+^{2s}  \eta(t,x) \tilde{\mu}_k(t,x)]   (\tilde{M}_k(t,x) -  \tilde{M}_k(0,x)) \d x \d t \right| \\
    & \qquad \leq  \iint_{Q}  \Big[  (x_d)_+^{2s-2\eps} \|\partial _t \eta \| _{L^\infty(Q)} \| (x_d)_+^{2\eps} \tilde{\mu}_k\| _{L^\infty(Q)} \\
    & \qquad  \qquad \qquad \qquad +   (x_d)_+^{-2\eps}\|\eta \| _{L^\infty(Q)} \| (x_d)^{2s+2\eps}_+\partial_t\tilde{\mu}_k \| _{L^\infty(Q)} \Big]   [\tilde{M}_k]_{C^{(\gamma+2\eps)/2s}_t(Q)} |t|^{(\gamma+2\eps)/(2s)} \d x \d t \\
    & \leq C\| (x_d)_+^{2\eps} \mu_k\| _{L^\infty(Q_1^+)} \frac{ [M_k]_{C^{(\gamma+2\eps )/(2s)}_t(Q_1^+)}}{[w_k]_{C^{\gamma}_p(I_1 \times \R^d_+)}} + C\| (x_d)_+^{2s+2\eps}\partial_t\mu_k \| _{L^\infty(Q_1^+)}  \frac{ [M_k]_{C^{(\gamma+2\eps )/(2s)}_t(Q_1^+)}}{[w_k]_{C^{\gamma}_p(I_1 \times \R^d_+)}}  \to 0.
\end{align*}

Proof of \eqref{eq:new-claim-9}: We use \eqref{eq:conv-to-zero} and \eqref{eq:Lambda-bds} to deduce
\begin{align*}
   &\left| \int_{\R} \int_{\R^d}  (x_d)_+^{2s}  \eta(t,x) \tilde{\nu}_k(t,x) \cdot \nabla_x  \tilde{N}_k(t,x) \d x \d t \right| \\
    & \qquad = \left| \int_{\R} \int_{\R^d} (x_d)_+^{2s}  \eta(t,x) \tilde{\nu}_k(t,x) \cdot \nabla_x  [\tilde{N}_k(t,x)-\tilde{N}_k(t,0) ] \d x \d t \right|  \\
    & \qquad = \left| \int_{\R} \int_{\R^d} \operatorname{div}_x[ (x_d)_+^{2s}  \eta(t,x) \tilde{\nu}_k(t,x)]   (\tilde{N}_k(t,x)-\tilde{N}_k(t,0) ) \d x \d t \right| \\
    & \qquad \leq C \iint_{Q}  \Big[ (x_d)_+^{2s-1-2\eps}  \| \eta \| _{L^\infty(Q)} \|(x_d)_+^{2\eps}\tilde{\nu}_k\| _{L^\infty(Q)} +(x_d)_+^{2s-2\eps} \|\nabla_x \eta \| _{L^\infty(Q)} \| (x_d)_+^{2\eps} \tilde{\nu}_k\| _{L^\infty(Q)} \\
    & \qquad  \qquad \qquad \qquad \qquad +   (x_d)_+^{-2\eps}\|\eta \| _{L^\infty(Q)} \| (x_d)^{2s+2\eps}_+\nabla_x\tilde{\nu}_k \| _{L^\infty(Q)} \Big]   [\tilde{N}_k]_{C^{\gamma+2\eps}_x(Q)} |x|^{\gamma+2\eps } \d x \d t \\
    & \qquad \leq C \| (x_d)_+^{2\eps}\nu_k\| _{L^\infty(Q_1^+)} \frac{ [N_k]_{C^{\gamma +2\eps}_x(Q^+_1)}}{[w_k]_{C^{\gamma}_p(I_1 \times \R^d_+)}} r_k^{2s-1}+  C\| (x_d)_+^{2\eps} \nu_k\| _{L^\infty(Q_1^+)} \frac{ [N_k]_{C^{\gamma+2\eps}_x(Q_1^+)}}{[w_k]_{C^{\gamma}_p(I_1 \times \R^d_+)}} r_k^{2s-1} \\
    & \qquad \qquad \qquad \qquad \qquad \qquad \qquad\qquad \qquad + C \| (x_d)_+^{2s+2\eps}\nabla_x\nu_k \| _{L^\infty(Q_1^+)} \frac{ [N_k]_{C^{\gamma +2\eps}_x(Q_1^+)}}{[w_k]_{C^{\gamma}_p(I_1 \times \R^d_+)}}  \to 0.
\end{align*}

Altogether, this proves claim \eqref{eq:Claim-limit-equation-with-wights} and therefore, we obtain that $u$ satisfies \eqref{eq:u-growth} and \eqref{eq:u-PDE} holds in the weak sense.

\textbf{Step 3:}
Recall that $u$ satisfies \eqref{eq:u-growth} and is a solution to \eqref{eq:u-PDE} in the weak sense. Thus, using $\gamma \in (2s-1,s)$, we can apply \cite[Lemma 3.4 (3.9)]{Barrios2025} to conclude that for any $\eta \in C^{\infty}_c(\{ x_d > 0 \})$ it holds
\begin{align*}
        &\int_{\R} \int_{\R^d} (x_d)_+^{s}  u(t,x) \partial_t ((x_d)_+^{s} \eta)(t,x)  \d x \d t \\
        &\quad + C\int_{\R}\int_{\R^d} (x_d)_+^s u(t,x) \mathcal{L}[K(x-y)]((x_d)_+^s \eta)(t,x) \d x \d t = 0.
\end{align*}
Since $\eta \in C^{\infty}_c(\{ x_d > 0 \})$ was arbitrary, for any $\phi \in C^{\infty}_c(\{ x_d > 0 \})$ we can find $\eta \in C^{\infty}_c(\{ x_d > 0 \})$ such that $(x_d)_+^s \eta(t,x) = \phi(t,x)$. Moreover, note that by \eqref{eq:u-growth}, $v(t,x) = (x_d)_+^s u(t,x)$ satisfies
\begin{align*}
    \Vert v(t,\cdot) \Vert_{L^{\infty}(B_R)} \le C (R^{s+\gamma} + 1) \quad  \text{for } R \ge |t|^{1/(2s)}.
\end{align*}
Hence, $v$ is a distributional solution to
\begin{align*}
    \partial_t v - \mathcal{L}[CK(x-y)] v = 0 \quad \text{ in } \R \times \R^d_+.
\end{align*}
Moreover, note that since $u \in C^{\gamma}_p(\R \times \overline{\R^d_+})$ and $\gamma < s$, it also follows that $v \in C^{\gamma}_{p,\mathrm{loc}}(\R \times \R^d)$, and therefore,
\begin{align*}
    v = 0 ~~ \text{ in } (-\infty,0) \times \{x_d \le 0 \},
\end{align*}
and the exterior data is attained in a H\"older continuous way. Altogether,
we can apply the Liouville theorem from \cite[Theorem 4.11]{FernandezReal2017} (see also \cite[Theorem 2.7.2]{RosOton2024Book}) to conclude that for some $a \in \R$, 
\begin{align*}
    v(t,x) = a (x_d)_+^s,
\end{align*}
which implies that $u \equiv a$ in $\{x_d>0\}$, i.e. $u$ is constant. However, by the second claim in \eqref{eq:u-growth}, we conclude that $u \equiv 0$, which contradicts the third claim in \eqref{eq:u-growth}. The proof is complete.
\end{proof}

Next, we prove an interior estimate for solutions to \eqref{eq:APrioriEstimate-weak-formulation-equation}.

\begin{Lemma}\label{Lem:APriori-Interior-regularity-w}
    Let $z_0=(0, e_d)$. Assume that we are in the same setting as in \autoref{Prop:APrioriEstimate} and that $w\in C^1_{t,loc}(Q_{1}(z_0))\cap C^1_{x,loc}(Q_{1}(z_0)) \cap C^\gamma_p(I_1 \times \R^d_+)$ satisfies \eqref{eq:APrioriEstimate-weak-formulation-equation} for all $\eta \in C^\infty_c(Q_{1}(z_0))$ where the coefficients and data satisfy the same assumptions as in \autoref{Prop:APrioriEstimate} but with $Q_r^+$ replaced by $Q_r(z_0)$.
    Then, we have
    \begin{equation}\label{eq:APriori-Interior-regularity-w}
    \begin{aligned}
         \relax [w]_{C^{\gamma}_p (Q_{1/2}(z_0))} &\leq c \Big( \Vert w \Vert_{L^\infty (Q_{1}(z_0))} + \Vert (x_d)_+^s w |x-e_d| ^{-d-2s} \Vert_{L^{\infty}( I_1 ; L^1(\R ^d_+ \setminus B_{1}(e_d)))} \\
        & \qquad +\Vert (x_d)_+^{-s+\eps} g \Vert_{L^{\infty}(  Q_{1}(z_0))} 
           + \Vert f \Vert_{C^{\gamma +2\eps}_p( I_{1} \times \R^d_+)}  \\
           & \qquad+ \Vert M \Vert_{L^{\infty}_x(B_{1}(e_d) ; C^{(\gamma +2\eps )/2s}_t(I_{1}))} + \Vert N \Vert_{L^{\infty}_t(I_{1} ; C^{\gamma+2\eps }_x(B_{1}(e_d)))}  \Big)
    \end{aligned}
    \end{equation}
    for some constant $c>0$ depending only on $d,s,\theta ,\sigma ,\gamma ,\eps ,\eps _0 ,\lambda, \Lambda$, and the constants from \autoref{Lem:Flattening}.
\end{Lemma}
Let $z_0=(t_0,x_0) \in Q_1^+$ and set $r= (x_0)_d$. By scaling (only the Hölder seminorms of $f,M,N$ enter the proof), we observe that if $w$ satisfies a corresponding equation in $Q_r(z_0)$, then we obtain
\begin{equation}\label{eq:APriori-Interior-regularity-w-rescaled}
    \begin{aligned}
    \relax [w]_{C^{\gamma}_p (Q_{r/2}(z_0))} &\leq c r^{-\gamma}\Big( \Vert w \Vert_{L^\infty (Q_{r}(z_0))} + r^{s}\Vert (x_d)_+^s w |x-x_0| ^{-d-2s} \Vert_{L^{\infty}( I_r(t_0) ; L^1(\R ^d_+ \setminus B_{r}(x_0)))} \\
        & \qquad + r^{s-\eps}\Vert (x_d)_+^{-s+\eps} g \Vert_{L^{\infty}(  Q_{r}(z_0))} 
           + r^{\gamma}\Vert f \Vert_{C^{\gamma +2\eps}_p( I_{r}(t_0) \times \R^d_+)}  \\
           & \qquad+ r^{\gamma }\Vert M \Vert_{L^{\infty}_x(B_{r}(x_0) ; C^{(\gamma +2\eps )/2s}_t(I_{r}(t_0)))} + r^{\gamma }\Vert N \Vert_{L^{\infty}_t(I_{r}(t_0) ; C^{\gamma+2\eps }_x(B_{r}(x_0)))}  \Big) .
    \end{aligned}
\end{equation}

\begin{proof}[Proof of \autoref{Lem:APriori-Interior-regularity-w}]
    The proof is very similar to the one of the boundary expansions we established in \autoref{Lem:APriori-Boundary-regularity-w}. Hence, we only provide a sketch of the argument.

    First, note that by a standard covering argument (see \cite[(5.3)]{Barrios2025}), it suffices to show that for any $\delta \in (0,1)$ there is $c_{\delta} > 0$ such that
    \begin{align}
    \label{eq:main-claim-w-int}
    \begin{split}
        \relax [w]_{C^{\gamma}_p (Q_{1/2}(z_0))} &\leq \delta [w]_{C^{\gamma}_p(I_1 \times \R^d_+)} \\
        &\quad + c_{\delta} \Big( \Vert w \Vert_{L^\infty (Q_{1}(z_0))}  +\Vert (x_d)_+^{-s+\eps} g \Vert_{L^{\infty}(  Q_{1}(z_0))} 
           + \Vert f \Vert_{C^{\gamma +2\eps}_p( I_{1} \times \R^d_+)}  \\
           & \qquad\qquad \qquad + \Vert M \Vert_{L^{\infty}_x(B_{1}(e_d) ; C^{(\gamma +2\eps )/2s}_t(I_{1}))} + \Vert N \Vert_{L^{\infty}_t(I_{1} ; C^{\gamma+2\eps }_x(B_{1}(e_d)))}  \Big).
           \end{split}
    \end{align}
    We prove \eqref{eq:main-claim-w-int} by contradiction, proceeding in the same way as in the proof of \autoref{Lem:APriori-Boundary-regularity-w}. If \eqref{eq:main-claim-w-int} does not hold true, then there exist a $\delta > 0$ and sequences $(w_k) \subset C^\gamma_p(I_1 \times \R^d_+)$, flattening functions $(\Phi_k)$ as in \autoref{Lem:Flattening}, kernels $(K_k)$, satisfying \eqref{eq:ellipticity-K}, kernels $(I_k)$, satisfying $| I_k(t,x,y)| \leq \Lambda |x-y|^{-d-2s}$, and sequences of coefficients $(F_k)$, $(J_k)$, $(B_k)$, $(\mu _k)$, $(\nu _k)$, and data $(g_k)$, $(f_k)$, $(M_k)$, $(N_k)$ such that  \eqref{eq:APrioriEstimate-weak-formulation-equation} holds for any $\eta \in C_c^{\infty}(Q_1(z_0))$ and such that \eqref{eq:Lambda-bds} and \eqref{eq:conv-to-zero} hold with $Q_1^+$ and $B_1^+$ replaced by $Q_1(z_0)$ and $B_1(e_d)$, respectively.

    Moreover, there exist $r_k \to 0$ and $z_k = (t_k, x_k) \in Q_{1/2}(z_0)$ with $x_k \in B_{1/2}(e_d)$ such that the rescaled functions
    \begin{equation*}
        u_k(t,x) := \frac{w_k(t_k + r_k^{2s}t, x_k + r_k x) - w_k(t_k, x_k)}{r_k^\gamma [w_k]_{C^\gamma_p(I_1\times \R^d_+)}}
    \end{equation*}
    satisfy \eqref{eq:contra-w-bdry} with $Q_{1/2}$ in place of $Q_{1/2}^+$.
    Note that as in the proof of \autoref{Lem:APriori-Boundary-regularity-w}, we have that $u_k$ satisfies the uniform growth and $C^{\gamma}_p$ bounds in \eqref{eq:uk-growth} with $\R^d_+$ replaced by $\{x_d>-(x_k)_d/r_k\}$, and $u_k \to u$ locally uniformly (after passing to a subsequence) with
    \begin{align}
     \label{eq:u-growth-int}
     |u(t,x)| \le |x|^\gamma + |t|^{\gamma/(2s)} ~~ \forall (t,x) \in \R^{d+1}, \quad u(0) = 0, \quad \Vert u \Vert_{L^{\infty}(Q_{1/2})} \ge \frac{\delta}{2} > 0.
    \end{align}
 We set $\tilde{g}_k, \tilde{F}_k, \tilde{J}_k, \tilde{\Phi}_k^x, \tilde{B}_k, \tilde{I}_k, \tilde{f}_k, \tilde{\mu}_k, \tilde{\nu}_k, \tilde{M}_k, \tilde{N}_k$ in the same way as in the proof of \autoref{Lem:APriori-Boundary-regularity-w}. Hence, we conclude from \eqref{eq:APrioriEstimate-weak-formulation-equation} that for any $\eta \in C_{c}^{\infty}(Q)$, where $Q$ is a cylinder such that $Q \subset Q_{1/(8r_k)}(0) \subset Q_{1/r_k}(-r_k^{-2s}t_k , r_k^{-1} (e_d - x_k))$, we have
 \begin{align}
      \label{eq:uk-PDE-int}
 \begin{split}
     &\int_{\R }  \int_{\R ^d} \tilde{F}_{k}(t,x)  ((x_k)_d + r_k x_d)_+ ^{2s} \partial_t u_k (t,x) \eta (t,x) \intd x \intd t\\
        & +  \int_{\R}\int _{\R^d } \int _{\R^d}[\tilde{J}_{k}(t,x)\tilde{J}_{k}(t,y)((x_k)_d + r_k x_d)_+^s ((x_k)_d + r_k y_d)_+^s r_k^{d+2s} K_k(\tilde{\Phi}_k ^x(t,x) - \tilde{\Phi}_k ^x (t,y))]\\
        & \qquad \qquad  \qquad \qquad \qquad \qquad \qquad \qquad \qquad \qquad (u_k(t,x)-u_k(t,y)) (\eta (t,x) -\eta (t,y)) \intd x \intd y \intd t \\
        & + \int_{\R} \int_{\R^d} ((x_k)_d + r_k x_d)_+^{2s} \tilde{B}_k(t,x) \cdot \nabla_x u_k(t,x) \eta(t,x) \d x \d t \\
         &= r_k^{2s} \int _{\R} \int_{\R^{d}} \eta(t,x) \tilde{g}_k(t,x)  \d x \d t \\
         & \quad + \int_{\R} \int_{\R^d} \int_{\R^d} ((x_k)_d + r_k x_d)_+^{s-\eps} ((x_k)_d + r_k y_d)_+^{s-\eps} \times \\
         &\qquad \qquad \qquad \qquad \qquad \qquad \times (\tilde{f}_k(t,x) - \tilde{f}_k(t,y)) (\eta(t,x) - \eta(t,y)) \tilde{I}_k(t,x,y) \d y \d x \d t \\
        &\quad + \int_{\R} \int_{\R^d} ((x_k)_d + r_k x_d)_+^{2s} \eta(t,x)  \tilde{\mu}_k(t,x) \partial_t\tilde{M}_k(t,x)  \d x \d t\\
                &\quad + \int_{\R} \int_{\R^d} ((x_k)_d + r_k  x_d)_+^{2s}  \eta(t,x) \tilde{\nu}_k(t,x) \cdot \nabla_x  \tilde{N}_k(t,x) \d x \d t .
                \end{split}
 \end{align}

 As in Step 2 of the proof of \autoref{Lem:APriori-Boundary-regularity-w}, our next goal is to find the equation satisfied by $u$. We claim that $u$ satisfies in the weak sense
 \begin{align}
 \label{eq:limit-u-int}
     \partial_t u - C \mathcal{L}[K(x-y)](u) = 0 \quad \text{in } \R \times \R^d,
 \end{align}
 i.e. for any $\eta \in C_c^{\infty}(\R \times \R^d)$
 \begin{align*}
     \int_{\R} &\int_{\R^d} \partial_t \eta(t,x) u(t,x) \d x \d t \\
     & - \frac{C}{2} \int_{\R} \iint_{\R^d \times \R^d} (u(t,x) - u(t,y))(\eta(t,x) - \eta(t,y)) K(x-y) \d y \d x \d t = 0
 \end{align*}
 for some kernel $K$ satisfying \eqref{eq:ellipticity-K} and some $C > 0$. Note that once we have established \eqref{eq:limit-u-int}, we can apply the global Liouville theorem from \cite[Theorem 2.1]{FernandezReal2017} and deduce from the first claim in \eqref{eq:u-growth-int} and the fact that $\gamma < s$ that $u \equiv a$ for some $a \in \R$. 
 But then, due to the second claim in \eqref{eq:u-growth-int}, it must be $a  \equiv 0$, but this contradicts the third claim in \eqref{eq:u-growth-int}. 

 Hence, it remains to show \eqref{eq:limit-u-int}. The proof follows in the same way as the proof of \autoref{Lem:APriori-Boundary-regularity-w} but uses in addition that the weights disappear in the limit, since it holds $(\tilde{x}_{k,d})_+ := ((x_k)_d + r_k x_d)_+ \to (x_0)_d \ge \frac{1}{2}$ since $B_{1/2}(e_d) \ni x_k \to x_0$ (after passing to a subsequence). In order to show \eqref{eq:limit-u-int}, it remains to establish the following claim:
 
 \textbf{Claim:} For any fixed cylinder $Q=I\times B=Q_R(0)$ and any test function $\eta \in C^{\infty}_c(Q)$, it holds
 \begin{equation} \label{eq:Claim-limit-equation-with-wights-int}
\begin{aligned}
    &-\int_{\R }  \int_{\R ^d} \tilde{F}_{k}(0)  ((x_k)_d + r_k x_d)_+ ^{2s} u_k (t,x) \partial_t \eta (t,x) \intd x \intd t \\
    & +  \int_{\R}\int _{\R^d } \int _{\R^d}[\tilde{J}_{k}(0)\tilde{J}_{k}(0)((x_k)_d + r_k x_d)_+^s ((x_k)_d + r_k y_d)_+^s K_k((D_x \Phi^x_k)(t_k,x_k) \cdot (x-y))]\\
        & \qquad \qquad  \qquad \qquad \qquad \qquad \qquad \qquad (u_k(t,x)-u_k(t,y)) (\eta (t,x) -\eta (t,y)) \intd x \intd y \intd t \\
        &\to 0.
\end{aligned}    
\end{equation}

First, let us decompose the kernel into three parts $K_k^{(1)}(t,x,y)$, $K_k^{(2)}(t,x,y)$, $K_k^{(3)}(t,x,y)$ as in \eqref{eq:apriori-w-proof-bound-decomp-kernel}.
As in the proof of \autoref{Lem:APriori-Boundary-regularity-w}, the claim \eqref{eq:Claim-limit-equation-with-wights-int} follows from \eqref{eq:uk-PDE-int} after integrating by parts and establishing all of the following subclaims, recalling the notation $(\tilde{x}_{k,d})_+ = ((x_k)_d+ r_k x_d)_+$:
 \begin{align}
  \label{eq:new-claim-1-int}
     \int_{\R }  \int_{\R ^d} \partial_t \tilde{F}_{k}(t,x) (\tilde{x}_{k,d})_+^{2s}  u_k (t,x) \eta (t,x) \intd x \intd t &\to 0 , \\
\label{eq:new-claim-2-int}
     \int_{\R }  \int_{\R ^d} [\tilde{F}_{k}(0) - \tilde{F}_{k}(t,x)] (\tilde{x}_{k,d})_+^{2s}  u_k (t,x) \partial_t \eta (t,x) \intd x \intd t &\to 0 , \\
\label{eq:new-claim-old-1-int}
     \int_{\R} \int_{\R^d} \int_{\R^d} (\tilde{x}_{k,d})_+^{s} (\tilde{y}_{k,d})_+^{s} (u_k(t,x) - u_k(t,y)) (\eta(t,x) - \eta(t,y)) K_k^{(2)}(t,x,y) \d y \d x \d t & \to 0 ,\\
\label{eq:new-claim-old-2-int}
     \int_{\R} \int_{\R^d} \int_{\R^d} (\tilde{x}_{k,d})_+^{s} (\tilde{y}_{k,d})_+^{s} (u_k(t,x) - u_k(t,y)) (\eta(t,x) - \eta(t,y)) K_k^{(3)}(t,x,y) \d y \d x \d t & \to 0 ,\\
\label{eq:new-claim-3-int}
     \int_{\R} \int_{\R^d} (\tilde{x}_{k,d})_+^{2s} u_k(t,x) \tilde{B}_k(t,x) \cdot \nabla_x \eta(t,x) \d x \d t &\to 0,\\
\label{eq:new-claim-4-int}
    \int_{\R} \int_{\R^d} (\tilde{x}_{k,d})_+^{2s} u_k(t,x) \mathrm{div}_x \tilde{B}_k(t,x) \eta(t,x) \d x \d t &\to 0,\\
\label{eq:new-claim-5-int}
    \int_{\R} \int_{\R^d} r_k (\tilde{x}_{k,d})_+^{2s-1} u_k(t,x) (\tilde{B}_k)_d(t,x) \eta(t,x) \d x \d t &\to 0,\\
\label{eq:new-claim-6-int}
     \int_{\R} \int_{\R^d} r_k^{2s} \tilde{g}_k(t,x) \eta(t,x) \d x \d t &\to 0, \\
\label{eq:new-claim-7-int} 
      \int_{\R} \int_{\R^d} \int_{\R^d} (\tilde{x}_{k,d})_+^{s-\eps} (\tilde{y}_{k,d})_+^{s-\eps} (\tilde{f}_k(t,x) - \tilde{f}_k(t,y)) (\eta(t,x) - \eta(t,y)) \tilde{I}_k(t,x,y) \d y \d x \d t & \to 0 ,\\
\label{eq:new-claim-8-int}
\int_{\R} \int_{\R^d} (\tilde{x}_{k,d})_+^{2s} \eta(t,x)  \tilde{\mu}_k(t,x) \partial_t\tilde{M}_k(t,x)  \d x \d t & \to 0 , \\
\label{eq:new-claim-9-int}
\int_{\R} \int_{\R^d} (\tilde{x}_{k,d})_+^{2s}  \eta(t,x) \tilde{\nu}_k(t,x) \cdot \nabla_x  \tilde{N}_k(t,x) \d x \d t &\to 0 .
 \end{align}

A key ingredient in all the proofs is that $(\tilde{x}_{k,d})_+^{2s} \le C = C(Q)$ whenever $(t,x) \in Q$.

Proof of \eqref{eq:new-claim-1-int}: By \eqref{eq:uk-growth} and \eqref{eq:Lambda-bds} we have
 \begin{align*}
     \left| \int_{\R }  \int_{\R ^d} \partial_t \tilde{F}_{k}(t,x) (\tilde{x}_{k,d})_+^{2s}  u_k (t,x) \eta (t,x) \intd x \intd t \right| &\le C \Vert u_k \Vert_{L^{\infty}(Q)} \Vert \eta \Vert_{L^{\infty}(Q)} \Vert \partial_t \tilde{F}_k \Vert_{L^{\infty}(Q)} \\
     &\le C r_k^{2s} \Vert \partial_t F_k \Vert_{L^{\infty}(Q_{3/4}(z_0))} \to 0.
 \end{align*}

Proof of \eqref{eq:new-claim-2-int}: By \eqref{eq:uk-growth} and \eqref{eq:Lambda-bds} we have
\begin{align*}
     \left| \int_{\R }  \int_{\R ^d} [\tilde{F}_{k}(0) - \tilde{F}_{k}(t,x)] (\tilde{x}_{k,d})_+^{2s}  u_k (t,x) \partial_t \eta (t,x) \intd x \intd t \right| &\le C [\tilde{F}_k]_{C^{\theta}_p(Q)} \Vert \partial_t\eta \Vert_{L^{\infty}} \Vert u_k \Vert_{L^{\infty}(Q)} \\
     &\le C r_k^{\theta}  [F_k]_{C^{\theta}_p(Q_{3/4}(z_0))} \to 0.
\end{align*}

Proofs of \eqref{eq:new-claim-old-1-int} and \eqref{eq:new-claim-old-2-int}: We skip these proofs since they follow in the exact same way as in \cite[(5.14), (5.15)]{Barrios2025}.

Proofs of \eqref{eq:new-claim-3-int} and \eqref{eq:new-claim-5-int}: They follow in the exact same way as \eqref{eq:new-claim-3} and \eqref{eq:new-claim-5} after observing that the weight can be neglected in this case.

Proof of \eqref{eq:new-claim-4-int}: By \eqref{eq:uk-growth} and \eqref{eq:Lambda-bds}, we get
\begin{align*}
    \left| \int_{\R} \int_{\R^d} (\tilde{x}_{k,d})_+^{2s} u_k(t,x) \mathrm{div}_x \tilde{B}_k(t,x) \eta(t,x) \d x \d t \right| &\le C \Vert u_k \Vert_{L^{\infty}(Q)} \Vert \eta \Vert_{L^{\infty}(Q)} \Vert \mathrm{div}_x \tilde{B}_k \Vert_{L^{\infty}(Q)} \\
    &\le C r_k^{2s} \Vert \mathrm{div}_x B_k \Vert_{L^{\infty}(Q_{3/4}(z_0))} \to 0.
\end{align*}

Proof of \eqref{eq:new-claim-6-int}: By \eqref{eq:uk-growth} and \eqref{eq:conv-to-zero} we get since $\gamma < 2s$,
\begin{align*}
    \left|\int_{\R} \int_{\R^d} r_k^{2s} \tilde{g}_k(t,x) \eta(t,x) \d x \d t \right| &\le C r_k^{2s} \Vert \tilde{g}_k \Vert_{L^{\infty}(Q)} \Vert \eta \Vert_{L^{\infty}(Q)} \\
    &\le C r_k^{2s-\gamma} \frac{\Vert g_k \Vert_{L^{\infty}(Q_{3/4}(z_0))}}{[w_k]_{C^{\gamma}_p(I_1 \times \R^d_+)}} \to 0.
\end{align*}

Proof of \eqref{eq:new-claim-7-int}: The proof goes in the exact same way as the proof of \cite[(5.16)]{Barrios2025}.

Proof of \eqref{eq:new-claim-8-int}: By \eqref{eq:uk-growth}, \eqref{eq:Lambda-bds}, and \eqref{eq:conv-to-zero} we get after performing the same integration by parts as in the proof of \eqref{eq:new-claim-8},
\begin{align*}
    & \left| \int_{\R} \int_{\R^d} (\tilde{x}_{k,d})_+^{2s} \eta(t,x)  \tilde{\mu}_k(t,x) \partial_t[\tilde{M}_k(t,x) - \tilde{M}_k(0,x)] \d x \d t \right| \\
    & \qquad\le C \big(  \Vert \partial_t \eta \Vert_{L^{\infty}(Q)} \Vert \tilde{\mu}_k \Vert_{L^{\infty}(Q)} + \Vert \eta \Vert_{L^{\infty}(Q)} \Vert \partial_t \tilde{\mu}_k \Vert_{L^{\infty}(Q)}  \big) [\tilde{M}_k]_{C_t^{(\gamma+2\eps)/(2s)}(Q)} \\
    &\qquad\le C \big( \Vert \mu_k \Vert_{L^{\infty}(Q_{3/4}(z_0))} + \Vert \partial_t \mu_k \Vert_{L^{\infty}(Q_{3/4}(z_0))} \big) r_k^{2\eps} \frac{[ M_k ]_{C^{(\gamma+2\eps)/(2s)}_t(Q_{3/4}(z_0))}}{[w_k]_{C^{\gamma}_p(I_1 \times \R^d_+)}} \to 0.
\end{align*}

Proof of \eqref{eq:new-claim-9-int}: The proof goes in the same way as the proof of \eqref{eq:new-claim-9} up to the same modifications as in the proof of \eqref{eq:new-claim-8-int}.

Altogether, we conclude the proof of \eqref{eq:Claim-limit-equation-with-wights-int}, which completes the proof, as explained before.
\end{proof}

Finally, we are in a position to show \autoref{Prop:APrioriEstimate}.

\begin{proof}[Proof of \autoref{Prop:APrioriEstimate}]
    %
    %

    First, note that by a standard cut-off and covering argument (see \cite[(5.3)]{Barrios2025}, \cite[Theorem 2.4.1]{RosOton2024Book}), it is enough to show that for every $\delta >0$, there exists some $c_\delta >0$ such that
    \begin{equation}\label{eq:APrioriEstimat-Goal-Estimate-Delta}
        \begin{aligned}
            \relax [w]_{C^{\gamma}_p( Q_{1/4}^+)} &\le \delta [w]_{C^{\gamma}_p( I_1 \times \R^d_+)} + c_\delta \Big( \Vert w \Vert_{L^{\infty}( Q_1^+)} + \Vert (x_d)_+^s w \Vert_{L^{\infty}( I_1 ; L^1_{2s}(\R ^d_+ \setminus B_1))} +\Vert x_d^{-s+\eps} g \Vert_{L^{\infty}(  Q_1^+)} \\
          &\qquad + \Vert f \Vert_{C^{\gamma +2\eps}_p( I_1 \times \R^d_+)}  + \Vert M \Vert_{L^{\infty}_x(B_1^+ ; C^{(\gamma +2\eps )/2s}_t(I_1))} + \Vert N \Vert_{L^{\infty}_t(I_1 ; C^{\gamma+2\eps }_x(B_1^+))} \Big) .
        \end{aligned}
    \end{equation}

    In order to prove \eqref{eq:APrioriEstimat-Goal-Estimate-Delta}, we combine the interior regularity estimate from \autoref{Lem:APriori-Interior-regularity-w} with the boundary estimate from \autoref{Lem:APriori-Boundary-regularity-w} (see, e.g., \cite[Proposition 4.2, Step 3]{Svinger2025}).
    First, we can assume without loss of generality that the sum of the norms in parentheses on the right-hand side of \eqref{eq:APrioriEstimat-Goal-Estimate-Delta} is bounded by $1$.
    Let $z=(t,x), \bar{z} = (\bar{t} , \bar{x}) \in Q_{1/4}^+$ be two points and denote by $z_0=(t,(x',0))$ and $\bar{z}_0 = (\bar{t},(\bar{x}',0))$ the corresponding points on the boundary, where $x=(x',x_d)$ and $\bar{x}=(\bar{x}',\bar{x}_d)$.
    We assume without loss of generality that $x_d \le \bar{x}_d$.
    
    By \autoref{Lem:APriori-Boundary-regularity-w}, applied to the boundary points $z_0$ and $\bar{z}_0$, we obtain
    \begin{equation}\label{eq:APriori-Boundary-Quotients}
        \sup_{\tilde{z}=(\tilde{t}, \tilde{x}) \in Q_{1/2}^+} \frac{|w(z_0) - w(\tilde{z})|}{|(x',0) - \tilde{x}|^{\gamma} + |t-\tilde{t}|^{\frac{\gamma}{2s}}} + \sup_{\tilde{z}=(\tilde{t}, \tilde{x}) \in Q_{1/2}^+} \frac{|w(\bar{z}_0) - w(\tilde{z})|}{|(\bar{x}',0) - \tilde{x}|^{\gamma} + |\bar{t}-\tilde{t}|^{\frac{\gamma}{2s}}} \le \delta [w]_{C^{\gamma}_p( I_1 \times \R^d_+)} + c_\delta .
    \end{equation}
    
    \textbf{Case 1:} Assume that $|x-\bar{x}| + |t-\bar{t}|^{\frac{1}{2s}} < \bar{x}_d /2$.
    In this case, we have $z\in Q_{\bar{x}_d/2}(\bar{z}) \subset Q_{1/2}^+$.
    Applying \autoref{Lem:APriori-Interior-regularity-w} (or rather the rescaled version \eqref{eq:APriori-Interior-regularity-w-rescaled}) to the function $w-w(\bar{z}_0)$ yields
    \begin{align*}
        \frac{|w(z) - w(\bar{z})|}{|x-\bar{x}|^{\gamma} + |t-\bar{t}|^{\frac{\gamma}{2s}}} & \le c \bar{x}_d^{-\gamma} \Vert w-w(\bar{z}_0) \Vert _{L^{\infty}(Q_{\bar{x}_d}(\bar{z}))} \\
        & \qquad + c \bar{x}_d^{s-\gamma} \Vert (\cdot _d)^s_+ (w (\cdot ) - w(\bar{z}_0)) | \cdot - \bar{x}|^{-d-2s} \Vert _{L^\infty (I_{\bar{x}_d} (\bar{t}) ; L^1(\R ^d_+ \setminus B_{\bar{x}_d}(\bar{x})))} +c 
    \end{align*}
    where we have used that $\gamma \leq s-\eps $ and $s\geq 1/2$.
    By applying \eqref{eq:APriori-Boundary-Quotients}, we obtain
    \begin{align*}
        \bar{x}_d^{-\gamma} \Vert w-w(\bar{z}_0) \Vert _{L^{\infty}(Q_{\bar{x}_d}(\bar{z}))} & \le c \delta [w]_{C^{\gamma}_p( I_1 \times \R^d_+)} + c_\delta .
    \end{align*}
    Furthermore, by using \eqref{eq:APriori-Boundary-Quotients}, for any $\tilde{z} = (\tilde{t}, \tilde{x})$ with $\tilde{t} \in I_{\bar{x}_d}(\bar{t})$ and $\tilde{x} \in B_{1/2}^+ \setminus B_{\bar{x}_d}(\bar{x})$, we have
    \begin{align*}
        |w(\tilde{z}) - w(\bar{z}_0)| & \le (\delta [w]_{C^{\gamma}_p( I_1 \times \R^d_+)} + c_\delta) \left( |(\bar{x}',0) - \tilde{x}|^\gamma + |\bar{t}-\tilde{t}|^{\frac{\gamma}{2s}} \right) \\
        & \le c (\delta [w]_{C^{\gamma}_p( I_1 \times \R^d_+)} + c_\delta) |\bar{x} - \tilde{x}|^\gamma .
    \end{align*}
    Hence, for the tail term in $B_{1/2}^+ \setminus B_{\bar{x}_d}(\bar{x})$, we can estimate
    \begin{align*}
        \bar{x}_d^{s-\gamma} \Vert (\cdot _d)^s_+ & (w (\cdot ) - w(\bar{z}_0)) | \cdot - \bar{x}|^{-d-2s} \Vert _{L^\infty (I_{\bar{x}_d} (\bar{t}) ; L^1(B_{1/2}^+ \setminus B_{\bar{x}_d}(\bar{x})))} \\
        & \le c \bar{x}_d^{s-\gamma} (\delta [w]_{C^{\gamma}_p( I_1 \times \R^d_+)} + c_\delta) \int_{B_{1/2}^+ \setminus B_{\bar{x}_d}(\bar{x})} |\tilde{x} - \bar{x}|^{\gamma + s - d - 2s} \d \tilde{x} \\
        & \le c (\delta [w]_{C^{\gamma}_p( I_1 \times \R^d_+)} + c_\delta) .
    \end{align*}
    For the far field tail term, we obtain
    \begin{align*}
        \bar{x}_d^{s-\gamma} \Vert (\cdot _d)^s_+ & (w (\cdot ) - w(\bar{z}_0)) | \cdot - \bar{x}|^{-d-2s} \Vert _{L^\infty (I_{\bar{x}_d} (\bar{t}) ; L^1( \R^d_+\setminus B_{1/2}^+))} \\
        & \le c \bar{x}_d^{s-\gamma} \Vert (x_d)_+^s w \Vert_{L^{\infty}( I_1 ; L^1_{2s}(\R ^d_+ \setminus B_{1/2}))} \int_{\R^d_+ \setminus B_{1/2}^+} |\tilde{x}-\bar{x}|^{-d-2s} \d \tilde{x} \\
        & \qquad + c \bar{x}_d^{s-\gamma} | w(\bar{z} _0)| \int_{\R^d_+ \setminus B_{1/2}^+} (\tilde{x}_d)_+^s |\tilde{x}-\bar{x}|^{-d-2s} \d \tilde{x} \\
        & \le c \bar{x}_d^{s-\gamma} \Big( \Vert (x_d)_+^s w \Vert_{L^{\infty}( I_1 ; L^1_{2s}(\R ^d_+ \setminus B_1))} + \Vert w \Vert_{L^{\infty}( Q_1^+)} \Big) \leq c .
    \end{align*}
    
    \textbf{Case 2:} Assume that $|x-\bar{x}| + |t-\bar{t}|^{\frac{1}{2s}} \ge \bar{x}_d /2$.
    Since the expressions $(A+B)^\gamma$ and $A^\gamma + B^\gamma$ are comparable up to a constant, this implies
    \begin{align*}
        |x-\bar{x}|^{\gamma} + |t-\bar{t}|^{\frac{\gamma}{2s}}  \ge c \bar{x}_d^{\gamma} \quad \text{and} \quad
        |x-\bar{x}|^{\gamma} + |t-\bar{t}|^{\frac{\gamma}{2s}}  \ge c x_d^{\gamma} .
    \end{align*}
    Furthermore, we trivially have $|x-\bar{x}|^{\gamma} + |t-\bar{t}|^{\frac{\gamma}{2s}}  \ge |x'-\bar{x}'|^\gamma$.
    Hence, by the triangle inequality and \eqref{eq:APriori-Boundary-Quotients}, we get
    \begin{equation*}
        \begin{aligned}
            \frac{|w(z) - w(\bar{z})|}{|x-\bar{x}|^{\gamma} + |t-\bar{t}|^{\frac{\gamma}{2s}}} &\le c \frac{|w(z) - w(z_0)|}{x_d^\gamma} + c \frac{|w(z_0) - w(\bar{z}_0)|}{|x'-\bar{x}'|^{\gamma} + |t-\bar{t}|^{\frac{\gamma}{2s}}} + c \frac{|w(\bar{z}_0) - w(\bar{z})|}{\bar{x}_d^\gamma} \\
            &\le c \delta [w]_{C^{\gamma}_p( I_1 \times \R^d_+)} + c_\delta .
        \end{aligned}
    \end{equation*}

    Combining both cases concludes the proof of \eqref{eq:APrioriEstimat-Goal-Estimate-Delta}.
\end{proof}

\section{An a priori estimate for an equation without weights}\label{sec:est-vi}
This section contains an a priori boundary Hölder estimate (see \autoref{Prop:APrioriEstimate_vi}) for solutions $v$ which solve an equation similar to that in \autoref{Prop:APrioriEstimate} but without the weights and with Dirichlet exterior data $v=0$ on $\{ x_d <0 \}$.
\begin{Proposition}\label{Prop:APrioriEstimate_vi}
    Let $s\in (1/2,1)$, $\gamma \in (2s-1,s)$.
    Let $K\in C^\sigma (\Sph ^{d-1})$ for some $\sigma\in(0,1)$ satisfying \eqref{eq:ellipticity-K} and let $\Phi^x$ be as in \autoref{Lem:Flattening} for some domain where the function $\psi$ parametrizing $\partial \Omega$ over the $d$-th coordinate satisfies $\nabla_{x'}\psi \in C^{\theta } _p $, $\partial_t \psi \in C^{\theta } _p$ in $Q_2'$ for some $\theta\in(0,1)$.
    Assume that $v\in C^\gamma _{p,loc}(I_1 \times \R^d) \cap C^1_{x,loc}(Q_1^+) \cap C^1_{t,loc}(Q_1^+)$ satisfies $v=0$ in $\{ x_d < 0 \}$ and for all $\eta \in C^{\infty}_c(Q_1^+)$ it holds that
    \begin{equation}\label{eq:Apriori-est-v-weak-formulation}
    \begin{aligned}
        &\int_{\R }  \int_{\R ^d} F(t,x)   \partial_t v (t,x) \eta (t,x) \intd x \intd t\\
        & \quad +  \int_{\R}\int _{\R^d } \int _{\R^d}[J(t,x)J(t,y) K(\Phi ^x(t,x) -\Phi ^x (t,y))]\\
        & \qquad \qquad  \qquad \qquad  \qquad \qquad \qquad (v(t,x)-v(t,y)) (\eta (t,x) -\eta (t,y)) \intd x \intd y \intd t \\
        & \quad + \int _{\R} \int _{\R^d }  B(t,x) \cdot \nabla_x v(t,x) \eta (t,x) \d x \d t\\
         &=  \int _{\R} \int_{\R^{d}} \eta(t,x) g(t,x)  \d x \d t + \int_{\R} \int_{\R^d}  \eta(t,x) \mu(t,x) \partial_t M(t,x)  \d x \d t \\
         & \quad + \int_{\R} \int_{\R^d} \int_{\R^d} (f(t,x) - f(t,y)) (\eta(t,x) - \eta(t,y)) I(t,x,y)  \d y \d x \d t \\
                &\quad + \int_{\R} \int_{\R^d}   \eta(t,x) \nu(t,x) \cdot \nabla N(t,x) \d x \d t ,
    \end{aligned}
    \end{equation}
    where $g\in L^\infty (Q_1^+)$, $f \in C^{\gamma }_p(I_1\times \R^d)$, $M\in C^{\gamma }_p(Q_1^+) \cap  C^1_{t,loc}(Q_1^+)$, $N\in  C^{\gamma }_p(Q_1^+) \cap C^1_{x,loc}(Q_1^+)$, and the functions $\mu$ and $\nu$ satisfy
    \begin{equation}\label{eq:mu-nu-bounds-apriori-v}
          \Vert (x_d)_+^{2s} \partial_t\mu \Vert_{L^{\infty}(Q_1^+)} + \Vert \mu \Vert_{L^{\infty}(Q_1^+)} + \Vert (x_d)_+^{2s} \nabla_x\nu \Vert_{L^{\infty}(Q_1^+)} + \Vert \nu \Vert_{L^{\infty}(Q_1^+)} \le \Lambda
    \end{equation}
    for some $\Lambda>0$.

    Furthermore, assume that for some $\eps _0 >0$ the functions $F,J$, and $B$ satisfy
    \begin{equation}\label{eq:F-J-b-bounds-apriori-v}
        \| F\| _{C^\theta _p(Q_1^+)}+ \| (x_d)_+^{2s-\eps _0} \partial_t F \| _{L^\infty (Q_1^+)}  + \| J\| _{C^\theta _p(I_1\times \R^d)}   + \| (x_d)_+^{2s-\eps _0}\mathrm{div}_xB\| _{L^\infty (Q_1^+)} + \Vert B \Vert_{L^{\infty}(Q_1^+)}
        \leq \Lambda .
    \end{equation}
    Moreover, assume that $F\geq \Lambda^{-1}$ and $J \geq \Lambda ^{-1}$ in $Q_{1/2}^+$, and $|I(t,x,y)| \leq \Lambda |x-y|^{-d-2s} $ as well as $\| K \| _{C^\sigma (\Sph ^{d-1})} \leq \Lambda$.
    Then, there exists a constant $c>0$ depending only on $d,s,\theta ,\sigma ,\gamma  ,\eps _0 ,\lambda, \Lambda ,$ and the constants from \autoref{Lem:Flattening} such that
    \begin{equation*}
        \begin{aligned}
            \relax [v]_{C^{\gamma}_p( Q_{1/2}^+)} &\le c \Big( \Vert v \Vert_{L^{\infty}( Q_1^+)} + \Vert v \Vert_{L^{\infty}( I_1 ; L^1_{2s}(\R ^d_+ \setminus B_1))} +\Vert  g \Vert_{L^{\infty}(  Q_1^+)} \\
          &\quad\qquad \qquad + \Vert f \Vert_{C^{\gamma }_p( I_1 \times \R^d)}  + \Vert M \Vert_{L^{\infty}_x(B_1^+ ; C^{\gamma  /2s}_t(I_1))} + \Vert N \Vert_{L^{\infty}_t(I_1 ; C^{\gamma }_x(B_1^+))} \Big).
        \end{aligned}
    \end{equation*}
\end{Proposition}

The proof will be very similar to the one of \autoref{Prop:APrioriEstimate} (see also \cite[Proposition 5.1]{Barrios2025}).
We therefore omit some details and focus on the necessary modifications.
As before, the first step is to obtain a boundary expansion of order $\gamma $ by means of a blow-up argument.

\begin{Lemma}\label{Lem:APriori-Boundary-regularity-v}
    Assume that we are in the same setting as in \autoref{Prop:APrioriEstimate_vi}.
    Then, for every $\delta >0$, there exists some constant $c_\delta >0$ depending only on $\delta , d,s,\theta ,\sigma ,\gamma  ,\eps _0 ,\lambda, \Lambda$, and the constants from \autoref{Lem:Flattening} such that
    \begin{equation}\label{eq:APriori-Boundary-regularity-v}
    \begin{aligned}
&\sup_{t \in I_{1/2}, x \in \{x_d=0\} \cap B_{1/2}} \sup_{\tilde{t} \in I_{1/2}, y \in  B^+_{1/2}} \frac{|v(t,x) - v(\tilde{t},y)|}{|x-y|^\gamma + |t-\tilde{t}|^{\frac{\gamma}{2s}}} \\ 
& \quad \leq \delta [v]_{C^\gamma_p(I_1\times \R^d)} + c_\delta \Big( \Vert v \Vert_{L^{\infty}(Q_1^+)}  +\Vert  g \Vert_{L^{\infty}(  Q_1^+)} \\
          &\quad\qquad \qquad + \Vert f \Vert_{C^{\gamma}_p( I_1 \times \R^d)}  + \Vert M \Vert_{L^{\infty}_x(B_1^+ ; C^{\gamma/2s}_t(I_1))} + \Vert N \Vert_{L^{\infty}_t(I_1 ; C^{\gamma}_x(B_1^+))} \Big) .
    \end{aligned}
    \end{equation}
\end{Lemma}
\begin{proof}
    We proceed by contradiction as in \autoref{Lem:APriori-Boundary-regularity-w} (see also \cite[Lemma 2.4.12]{RosOton2024Book}).

    \textbf{Step 1:} Assume that \eqref{eq:APriori-Boundary-regularity-v} does not hold.
    Then, there exist $\delta > 0$ and sequences $(v_k) \subset C^\gamma_p(I_1 \times \R^d)$ satisfying $v_k=0$ in $\{x_d<0\}$, flattening functions $(\Phi_k)$ as in \autoref{Lem:Flattening}, kernels $(K_k)$ satisfying \eqref{eq:ellipticity-K}, kernels $(I_k)$ satisfying $|I_k(t,x,y)|\le \Lambda |x-y|^{-d-2s}$, and sequences of coefficients $(F_k)$, $(J_k)$, $(B_k)$, $(\mu_k)$, $(\nu_k)$, and data $(g_k)$, $(f_k)$, $(M_k)$, $(N_k)$ such that \eqref{eq:Apriori-est-v-weak-formulation} holds for any $\eta \in C_c^\infty(Q_1^+)$ and the bounds in \eqref{eq:mu-nu-bounds-apriori-v} and \eqref{eq:F-J-b-bounds-apriori-v} hold true for every $k$, as well as
    \begin{align}
    \label{eq:conv-to-zero-v}
    \begin{split}
        \frac{\|v_k\|_{L^\infty(Q_1^+)}+\|g_k\|_{L^\infty(Q_1^+)}+\|f_k\|_{C^\gamma_p(I_1\times\R^d)}}{[v_k]_{C^\gamma_p(I_1\times\R^d)}} &\to 0,\\
        \frac{\|M_k\|_{L^\infty_x(B_1^+;C^{\gamma/2s}_t(I_1))}+\|N_k\|_{L^\infty_t(I_1;C^\gamma_x(B_1^+))}}{[v_k]_{C^\gamma_p(I_1\times\R^d)}} &\to 0.
        \end{split}
    \end{align}
    Moreover, there exist $r_k\to 0$ and $z_k=(t_k,x_k)\in Q_{1/2}\cap\{x_d=0\}$ such that the rescaled functions
    \begin{equation*}
        u_k(t,x):=\frac{v_k(t_k+r_k^{2s}t,x_k+r_kx)-v_k(t_k,x_k)}{r_k^\gamma [v_k]_{C^\gamma_p(I_1\times\R^d)}} = \frac{v_k(t_k+r_k^{2s}t,x_k+r_kx)}{r_k^\gamma [v_k]_{C^\gamma_p(I_1\times\R^d)}}
    \end{equation*}
    satisfy
    \begin{equation}
    \label{eq:contra-v-bdry}
        \|u_k\|_{L^\infty(Q_{1/2}^+)}\ge \frac{\delta}{2}, \qquad u_k(0)=0.
    \end{equation}
    Since $v_k=0$ in $\{x_d<0\}$, we also have $u_k=0$ in $\{x_d<0\}$.

    Our goal is to get a contradiction with \eqref{eq:contra-v-bdry} by applying a Liouville theorem to the equation satisfied by $u=\lim_{k\to\infty}u_k$. To do so, we first observe that for every $k$,
    \begin{equation}
    \label{eq:uk-growth-v}
        [u_k]_{C^\gamma_p(I_{1/(2r_k)}\times\R^d)}\le 1, \qquad |u_k(t,x)|\le |x|^\gamma+|t|^{\gamma/(2s)}
    \end{equation}
    for all $|t|\le (2r_k)^{-2s}$ and $x\in\R^d$. Thus, by Arzelà--Ascoli's theorem, a subsequence of $(u_k)$ converges locally uniformly to some $u\in C^\gamma_p(\R^{d+1})$ with $u=0$ in $\{x_d<0\}$ and
    \begin{align}
    \label{eq:u-growth-v}
        |u(t,x)|\le |x|^\gamma+|t|^{\gamma/(2s)} \quad \forall (t,x)\in\R^{d+1}, \qquad u(0)=0, \qquad \|u\|_{L^\infty(Q_{1/2}^+)}\ge \frac{\delta}{2}>0.
    \end{align}

    Now, we determine the equation satisfied by $u_k$. 
    We set $\tilde{F}_k$, $\tilde{J}_k$, $\tilde{\Phi}^x_k$, $\tilde{B}_k(t,x)$, $\tilde{I}_k$, $\tilde{f}_k$, $\tilde{\mu}_k$, $\tilde{\nu}_k$,  $\tilde{M}_k$, $\tilde{N}_k$ as in \eqref{eq:tilde-coeff-apriori-w-boundary} with $v_k$ in place of $w_k$, and
    \begin{equation*}
        \tilde{g}_k(t,x):=r_k^{2s}\frac{g_k(t_k+r_k^{2s}t,x_k+r_kx)}{r_k^\gamma [v_k]_{C^\gamma_p(I_1\times\R^d)}}.
    \end{equation*}
    We conclude from \eqref{eq:Apriori-est-v-weak-formulation} that for any $\eta\in C_c^\infty(Q_{1/r_k}(-r_k^{-2s}t_k,-r_k^{-1}x_k)\cap\{x_d>0\})$, we have
    \begin{align}
    \label{eq:uk-PDE-v}
    \begin{split}
        &\int_{\R}\int_{\R^d}\tilde{F}_k(t,x)\partial_tu_k(t,x)\eta(t,x)\d x\d t\\
        &\quad+\int_{\R}\int_{\R^d}\int_{\R^d}\tilde{J}_k(t,x)\tilde{J}_k(t,y)r_k^{d+2s}K_k(\tilde{\Phi}^x_k(t,x)-\tilde{\Phi}^x_k(t,y))\\
        &\qquad\qquad\qquad\qquad\qquad\qquad \times (u_k(t,x)-u_k(t,y))(\eta(t,x)-\eta(t,y))\d x\d y\d t\\
        &\quad+\int_{\R}\int_{\R^d}\tilde{B}_k(t,x)\cdot\nabla_xu_k(t,x)\eta(t,x)\d x\d t\\
        &=\int_{\R}\int_{\R^d}\eta(t,x)\tilde{g}_k(t,x)\d x\d t\\
        &\quad+\int_{\R}\int_{\R^d}\int_{\R^d}(\tilde{f}_k(t,x)-\tilde{f}_k(t,y))(\eta(t,x)-\eta(t,y))\tilde{I}_k(t,x,y)\d y\d x\d t\\
        &\quad+\int_{\R}\int_{\R^d}\eta(t,x)\tilde{\mu}_k(t,x)\partial_t\tilde{M}_k(t,x)\d x\d t\\
        &\quad+\int_{\R}\int_{\R^d}\eta(t,x)\tilde{\nu}_k(t,x)\cdot\nabla_x\tilde{N}_k(t,x)\d x\d t.
        \end{split}
    \end{align}

    \textbf{Step 2:} Our next goal is to find the equation satisfied by $u=\lim_{k\to\infty}u_k$. This will follow immediately after proving the following claim.

    \textbf{Claim:} For any fixed cylinder $Q=I\times B=Q_R(0)$ and any test function $\eta\in C_c^\infty(Q\cap\{x_d>0\})$, it holds
    \begin{equation}
    \label{eq:Claim-limit-equation-v}
    \begin{aligned}
        &-\int_{\R}\int_{\R^d}\tilde{F}_k(0)u_k(t,x)\partial_t\eta(t,x)\d x\d t\\
        &\quad+\int_{\R}\int_{\R^d}\int_{\R^d}\tilde{J}_k(0)\tilde{J}_k(0)K_k((D_x\Phi_k^x)(t_k,x_k)\cdot(x-y))\\
        &\qquad\qquad\qquad\qquad\qquad\qquad \times (u_k(t,x)-u_k(t,y))(\eta(t,x)-\eta(t,y))\d x\d y\d t \to 0.
    \end{aligned}
    \end{equation}
    Let us assume for the moment that claim \eqref{eq:Claim-limit-equation-v} is already proved. Then, exactly as in the proof of \autoref{Lem:APriori-Boundary-regularity-w}, we get that $u$ from \eqref{eq:u-growth-v} satisfies in the weak sense
    \begin{align}
    \label{eq:u-PDE-v}
        \partial_tu-C\mathcal{L}[K(x-y)](u)=0 \quad \text{in } \R\times\{x_d>0\},
    \end{align}
    i.e. for any $\eta\in C_c^\infty(\R\times\{x_d>0\})$,
    \begin{align*}
        &\int_{\R}\int_{\R^d}\partial_t\eta(t,x)u(t,x)\d x\d t\\
        &\quad-\frac{C}{2}\int_{\R}\iint_{\R^d\times\R^d}(u(t,x)-u(t,y))(\eta(t,x)-\eta(t,y))K(x-y)\d y\d x\d t=0,
    \end{align*}
    for some kernel $K$ satisfying \eqref{eq:ellipticity-K} and some $C>0$.

    Now, we aim to prove the claim \eqref{eq:Claim-limit-equation-v}. 
    First, let us decompose the kernel into three parts $K_k^{(1)}(t,x,y)$, $K_k^{(2)}(t,x,y)$, $K_k^{(3)}(t,x,y)$ as in \eqref{eq:apriori-w-proof-bound-decomp-kernel}.
    Next, we observe that claim \eqref{eq:Claim-limit-equation-v} follows from \eqref{eq:uk-PDE-v} after integrating by parts, once we prove 
    \begin{align}
    \label{eq:new-v-claim-1}
        \int_{\R}\int_{\R^d}\partial_t\tilde{F}_k(t,x)u_k(t,x)\eta(t,x)\d x\d t&\to 0,\\
    \label{eq:new-v-claim-2}
        \int_{\R}\int_{\R^d}[\tilde{F}_k(0)-\tilde{F}_k(t,x)]u_k(t,x)\partial_t\eta(t,x)\d x\d t&\to 0,\\
    \label{eq:new-v-claim-kernel-1}
        \int_{\R}\int_{\R^d}\int_{\R^d}(u_k(t,x)-u_k(t,y))(\eta(t,x)-\eta(t,y))K_k^{(2)}(t,x,y)\d y\d x\d t&\to 0,\\
    \label{eq:new-v-claim-kernel-2}
        \int_{\R}\int_{\R^d}\int_{\R^d}(u_k(t,x)-u_k(t,y))(\eta(t,x)-\eta(t,y))K_k^{(3)}(t,x,y)\d y\d x\d t&\to 0,\\
    \label{eq:new-v-claim-3}
        \int_{\R}\int_{\R^d}u_k(t,x)\tilde{B}_k(t,x)\cdot\nabla_x\eta(t,x)\d x\d t&\to 0,\\
    \label{eq:new-v-claim-4}
        \int_{\R}\int_{\R^d}u_k(t,x)\mathrm{div}_x\tilde{B}_k(t,x)\eta(t,x)\d x\d t&\to 0,\\
    \label{eq:new-v-claim-6}
        \int_{\R}\int_{\R^d}\tilde{g}_k(t,x)\eta(t,x)\d x\d t&\to 0,\\
    \label{eq:new-v-claim-7}
        \int_{\R}\int_{\R^d}\int_{\R^d}(\tilde{f}_k(t,x)-\tilde{f}_k(t,y))(\eta(t,x)-\eta(t,y))\tilde{I}_k(t,x,y)\d y\d x\d t&\to 0,\\
    \label{eq:new-v-claim-8}
        \int_{\R}\int_{\R^d}\eta(t,x)\tilde{\mu}_k(t,x)\partial_t\tilde{M}_k(t,x)\d x\d t&\to 0,\\
    \label{eq:new-v-claim-9}
        \int_{\R}\int_{\R^d}\eta(t,x)\tilde{\nu}_k(t,x)\cdot\nabla_x\tilde{N}_k(t,x)\d x\d t&\to 0.
    \end{align}

    We now prove \eqref{eq:new-v-claim-1} -- \eqref{eq:new-v-claim-9}. In the sequel, all constants may depend on $d$, $s$, $\theta$, $\sigma$, $\gamma$, $\eps_0$, $\lambda$, $\Lambda$, $\eta$, $Q$, and on the constants in \autoref{Lem:Flattening}.

    The claims in \eqref{eq:new-v-claim-1}, \eqref{eq:new-v-claim-2}, \eqref{eq:new-v-claim-3}, and \eqref{eq:new-v-claim-4} follow exactly as the corresponding claims with weights in \eqref{eq:new-claim-1}, \eqref{eq:new-claim-2}, \eqref{eq:new-claim-3}, and \eqref{eq:new-claim-4}, since the weights are comparable to a constant in $\supp (\eta )$.



    Proof of \eqref{eq:new-v-claim-kernel-1}: 
    Recall from \eqref{eq:K2-bound-w-boundary} that
     \begin{equation*}
        |K_k^{(2)}(t,x,y)| \le C r_k^{\theta' \sigma'} |x-y|^{-d-2s-\sigma'} (|t|^{1/(2s)} +|x| + |x-y|)^{(1+\theta')\sigma'}
    \end{equation*}
    for any $\sigma'\in(0,\sigma]$ and $\theta'\in(0,\theta]$.
    By choosing $\sigma'>0$ such that $\gamma>2s-1+\sigma'$, we obtain
    \begin{align*}
        &\left|\int_I\int_{2B}\int_{2B}(u_k(t,x)-u_k(t,y))(\eta(t,x)-\eta(t,y))K_k^{(2)}(t,x,y)\d y\d x\d t\right|\\
        &\quad\le C r_k^{\theta'\sigma'}\int_I\int_{2B}\int_{2B}|x-y|^{-d-2s+1+\gamma-\sigma'}\d y\d x\d t
        \le C r_k^{\theta'\sigma'}\to 0.
    \end{align*}
    Moreover, choosing $\theta'\sigma'>0$ so small that $\gamma+\theta'\sigma'<2s$, we get
    \begin{align*}
        &\left|\int_I\int_B\int_{(2B)^c}(u_k(t,x)-u_k(t,y))\eta(t,x)K_k^{(2)}(t,x,y)\d y\d x\d t\right|\\
        &\quad\le C r_k^{\theta'\sigma'}\int_{(2B)^c}(1+|y|)^{-d-2s+\gamma+\theta'\sigma'}\d y
        \le C r_k^{\theta'\sigma'}\to 0.
    \end{align*}
    This proves \eqref{eq:new-v-claim-kernel-1}.

    Proof of \eqref{eq:new-v-claim-kernel-2}: Recall from \eqref{eq:bound-K3-apriori-w-boundary} that
    \begin{align*}
        |K_k^{(3)}(t,x,y)|\le C r_k^{\theta'}(|t|^{1/(2s)}+|x|+|x-y|)^{\theta'}|x-y|^{-d-2s}
    \end{align*}
    for any $\theta'\in(0,\theta]$. Hence, using \eqref{eq:uk-growth-v} and $\gamma>2s-1$,
    \begin{align*}
        &\left|\int_I\int_{2B}\int_{2B}(u_k(t,x)-u_k(t,y))(\eta(t,x)-\eta(t,y))K_k^{(3)}(t,x,y)\d y\d x\d t\right|\\
        &\quad\le C r_k^{\theta'}\int_I\int_{2B}\int_{2B}|x-y|^{-d-2s+1+\gamma}\d y\d x\d t
        \le C r_k^{\theta'}\to 0.
    \end{align*}
    Choosing $\theta'>0$ so small that $\gamma+\theta'<2s$, we get
    \begin{align*}
        &\left|\int_I\int_B\int_{(2B)^c}(u_k(t,x)-u_k(t,y))\eta(t,x)K_k^{(3)}(t,x,y)\d y\d x\d t\right|\\
        &\quad\le C r_k^{\theta'}\int_{(2B)^c}(1+|y|)^{-d-2s+\gamma+\theta'}\d y
        \le C r_k^{\theta'}\to 0.
    \end{align*}
    This proves \eqref{eq:new-v-claim-kernel-2}.



    Proof of \eqref{eq:new-v-claim-6}: Using $\gamma<2s$ and \eqref{eq:conv-to-zero-v}, we obtain
    \begin{align*}
        \left|\int_{\R}\int_{\R^d}\tilde{g}_k(t,x)\eta(t,x)\d x\d t\right|
        \le C\|\tilde{g}_k\|_{L^\infty(Q^+)}
        \le C r_k^{2s-\gamma}\frac{\|g_k\|_{L^\infty(Q_1^+)}}{[v_k]_{C^\gamma_p(I_1\times\R^d)}}\to 0.
    \end{align*}

    Proof of \eqref{eq:new-v-claim-7}: by $\gamma>2s-1$, $\gamma<2s$, and \eqref{eq:conv-to-zero-v},
    \begin{align*}
        &\left|\int_I\int_{2B}\int_{2B}(\tilde{f}_k(t,x)-\tilde{f}_k(t,y))(\eta(t,x)-\eta(t,y))\tilde{I}_k(t,x,y)\d y\d x\d t\right|\\
        &\quad\le C[\tilde{f}_k]_{C^\gamma_x(2Q)}\int_I\int_{2B}\int_{2B}|x-y|^{-d-2s+\gamma+1}\d y\d x\d t
        \le C\frac{[f_k]_{C^\gamma_x(I_1\times\R^d)}}{[v_k]_{C^\gamma_p(I_1\times\R^d)}}\to 0,
    \end{align*}
    and
    \begin{align*}
        &\left|\int_I\int_B\int_{(2B)^c}(\tilde{f}_k(t,x)-\tilde{f}_k(t,y))\eta(t,x)\tilde{I}_k(t,x,y)\d y\d x\d t\right|\\
        &\quad\le C[\tilde{f}_k]_{C^\gamma_x(I\times\R^d)}\int_{(2B)^c}(1+|y|)^{-d-2s+\gamma}\d y
        \le C\frac{[f_k]_{C^\gamma_x(I_1\times\R^d)}}{[v_k]_{C^\gamma_p(I_1\times\R^d)}}\to 0.
    \end{align*}

    The claims in \eqref{eq:new-v-claim-8} and \eqref{eq:new-v-claim-9} follow exactly as the corresponding claims \eqref{eq:new-claim-8} and \eqref{eq:new-claim-9} with weights (and $\eps =0$) since the weights are again comparable to a constant in $\supp (\eta )$.



    Altogether, this proves claim \eqref{eq:Claim-limit-equation-v}. 
    
    \textbf{Step 3:} Recall that $u$ satisfies \eqref{eq:u-growth-v}, $u=0$ in $\{x_d<0\}$, and \eqref{eq:u-PDE-v} holds in the weak sense.
    Integrating by parts (see \cite[Lemma 3.4 (3.8)]{Barrios2025}), we obtain that for any $\eta \in C^{\infty}_c(\R \times \{ x_d > 0 \})$ it holds
    \begin{align*}
        &\int_{\R} \int_{\R^d}   u(t,x) \partial_t  \eta (t,x)  \d x \d t \\
        &\quad + C\int_{\R}\int_{\R^d} u(t,x) \mathcal{L}[K(x-y)]( \eta)(t,x) \d x \d t = 0 ,
    \end{align*}
    i.e., $u$ is a continuous distributional solution to \eqref{eq:u-PDE-v}.
    By the Liouville theorem in a half-space from \cite[Theorem 4.11]{FernandezReal2017} (see also \cite[Theorem 2.7.2]{RosOton2024Book}), there exists $a\in\R$ such that
    \begin{align*}
        u(t,x)=a(x_d)_+^s.
    \end{align*}
    Since $\gamma<s$, the growth estimate in \eqref{eq:u-growth-v} implies $a=0$. Thus, $u\equiv 0$, which contradicts $\|u\|_{L^\infty(Q_{1/2}^+)}\ge\delta/2$ from \eqref{eq:u-growth-v}. The proof is complete.
\end{proof}

\begin{Lemma}\label{Lem:APriori-Interior-regularity-v}
    Let $z_0=(0, e_d)$. Assume that we are in the same setting as in \autoref{Prop:APrioriEstimate_vi} and that $v\in C^1_{t,loc}(Q_{1}(z_0))\cap C^1_{x,loc}(Q_{1}(z_0)) \cap C^\gamma_p(I_1 \times \R^d)$ satisfies \eqref{eq:Apriori-est-v-weak-formulation} for all $\eta \in C^\infty_c(Q_{1}(z_0))$ where the coefficients and data satisfy the same assumptions as in \autoref{Prop:APrioriEstimate_vi} but with $Q_r^+$ replaced by $Q_r(z_0)$.
    Then, we have
    \begin{equation}\label{eq:APriori-Interior-regularity-v}
    \begin{aligned}
         \relax [v]_{C^{\gamma}_p (Q_{1/2}(z_0))} &\leq c \Big( \Vert v \Vert_{L^\infty (Q_{1}(z_0))} + \Vert  v |x-e_d| ^{-d-2s} \Vert_{L^{\infty}( I_1 ; L^1(\R ^d_+ \setminus B_{1}(e_d)))} \\
        & \qquad +\Vert  g \Vert_{L^{\infty}(  Q_{1}(z_0))} 
           + \Vert f \Vert_{C^{\gamma }_p( I_{1} \times \R^d)}  \\
           & \qquad+ \Vert M \Vert_{L^{\infty}_x(B_{1}(e_d) ; C^{\gamma  /2s}_t(I_{1}))} + \Vert N \Vert_{L^{\infty}_t(I_{1} ; C^{\gamma }_x(B_{1}(e_d)))}  \Big)
    \end{aligned}
    \end{equation}
    for some constant $c>0$ depending only on $d,s,\theta ,\sigma ,\gamma  ,\eps _0 ,\lambda, \Lambda$, and the constants in \autoref{Lem:Flattening}.
\end{Lemma}
\begin{proof}
    As in the proof of \autoref{Lem:APriori-Interior-regularity-w}, it suffices to show that for any $\delta\in(0,1)$ there is $c_\delta>0$ such that
    \begin{align}
    \label{eq:main-claim-v-int}
    \begin{split}
        [v]_{C^\gamma_p(Q_{1/2}(z_0))} &\le \delta [v]_{C^\gamma_p(I_1\times\R^d)}\\
        &\quad+c_\delta\Big(\|v\|_{L^\infty(Q_1(z_0))}+\|g\|_{L^\infty(Q_1(z_0))}
        +\|f\|_{C^\gamma_p(I_1\times\R^d)}\\
        &\qquad\qquad\qquad+\|M\|_{L^\infty_x(B_1(e_d);C^{\gamma/2s}_t(I_1))}
        +\|N\|_{L^\infty_t(I_1;C^\gamma_x(B_1(e_d)))}\Big).
        \end{split}
    \end{align}

    As in \autoref{Lem:APriori-Interior-regularity-w}, we prove \eqref{eq:main-claim-v-int} by contradiction. If \eqref{eq:main-claim-v-int} does not hold true, then there exist $\delta>0$ and sequences $(v_k)\subset C^\gamma_p(I_1\times\R^d)$ satisfying $v_k=0$ in $\{x_d<0\}$, flattening functions $(\Phi_k)$ as in \autoref{Lem:Flattening}, kernels $(K_k)$ satisfying \eqref{eq:ellipticity-K}, kernels $(I_k)$ satisfying $|I_k(t,x,y)|\le \Lambda |x-y|^{-d-2s}$, and sequences of coefficients $(F_k)$, $(J_k)$, $(B_k)$, $(\mu_k)$, $(\nu_k)$, and data $(g_k)$, $(f_k)$, $(M_k)$, $(N_k)$ such that \eqref{eq:Apriori-est-v-weak-formulation} holds for any $\eta\in C_c^\infty(Q_1(z_0))$ and the bounds in \eqref{eq:mu-nu-bounds-apriori-v}, \eqref{eq:F-J-b-bounds-apriori-v}, and \eqref{eq:conv-to-zero-v} hold true with $Q_1^+$ and $B_1^+$ replaced by $Q_1(z_0)$ and $B_1(e_d)$, respectively.
   
    Moreover, there exist $r_k\to0$ and $z_k=(t_k,x_k)\in Q_{1/2}(z_0)$ such that the rescaled functions
    \begin{equation*}
        u_k(t,x):=\frac{v_k(t_k+r_k^{2s}t,x_k+r_kx)-v_k(t_k,x_k)}{r_k^\gamma [v_k]_{C^\gamma_p(I_1\times\R^d)}}
    \end{equation*}
    satisfy
    \begin{equation}
    \label{eq:contra-v-int}
        \|u_k\|_{L^\infty(Q_{1/2})}\ge \frac{\delta}{2},\qquad u_k(0)=0.
    \end{equation}
    Since $x_k\in B_{1/2}(e_d)$, after passing to a subsequence we may assume that $x_k\to x_0$ with $(x_0)_d\ge 1/2$.

    It holds for every $k$ that
    \begin{equation}
    \label{eq:uk-growth-v-int}
        [u_k]_{C^\gamma_p(I_{1/(2r_k)}\times\R^d)}\le1,\qquad |u_k(t,x)|\le |x|^\gamma+|t|^{\gamma/(2s)}
    \end{equation}
    for all $|t|\le (2r_k)^{-2s}$ and $x\in\R^d$. Thus, by Arzelà--Ascoli's theorem, a subsequence of $(u_k)$ converges locally uniformly to some $u\in C^\gamma_p(\R^{d+1})$ with
    \begin{align}
    \label{eq:u-growth-v-int}
        |u(t,x)|\le |x|^\gamma+|t|^{\gamma/(2s)} \quad \forall (t,x)\in\R^{d+1},\qquad u(0)=0,\qquad \|u\|_{L^\infty(Q_{1/2})}\ge\frac{\delta}{2}>0.
    \end{align}

    We set $\tilde{g}_k, \tilde{F}_k, \tilde{J}_k, \tilde{\Phi}_k^x, \tilde{B}_k, \tilde{I}_k, \tilde{f}_k, \tilde{\mu}_k, \tilde{\nu}_k, \tilde{M}_k, \tilde{N}_k$ in the same way as in the proof of \autoref{Lem:APriori-Boundary-regularity-v}.
    Hence, we conclude that for any $\eta\in C_c^\infty(Q)$, where $Q$ is a cylinder such that $Q \subset Q_{1/(8r_k)}(0) \subset Q_{1/r_k}(-r_k^{-2s}t_k , r_k^{-1} (e_d - x_k))$, we have 
    \begin{align}
    \label{eq:uk-PDE-v-int}
    \begin{split}
        &\int_{\R}\int_{\R^d}\tilde{F}_k(t,x)\partial_tu_k(t,x)\eta(t,x)\d x\d t\\
        &\quad+\int_{\R}\int_{\R^d}\int_{\R^d}\tilde{J}_k(t,x)\tilde{J}_k(t,y)r_k^{d+2s}K_k(\tilde{\Phi}^x_k(t,x)-\tilde{\Phi}^x_k(t,y))\\
        &\qquad\qquad\qquad\qquad\qquad\qquad \times (u_k(t,x)-u_k(t,y))(\eta(t,x)-\eta(t,y))\d x\d y\d t\\
        &\quad+\int_{\R}\int_{\R^d}\tilde{B}_k(t,x)\cdot\nabla_xu_k(t,x)\eta(t,x)\d x\d t\\
        &=\int_{\R}\int_{\R^d}\eta(t,x)\tilde{g}_k(t,x)\d x\d t\\
        &\quad+\int_{\R}\int_{\R^d}\int_{\R^d}(\tilde{f}_k(t,x)-\tilde{f}_k(t,y))(\eta(t,x)-\eta(t,y))\tilde{I}_k(t,x,y)\d y\d x\d t\\
        &\quad+\int_{\R}\int_{\R^d}\eta(t,x)\tilde{\mu}_k(t,x)\partial_t\tilde{M}_k(t,x)\d x\d t\\
        &\quad+\int_{\R}\int_{\R^d}\eta(t,x)\tilde{\nu}_k(t,x)\cdot\nabla_x\tilde{N}_k(t,x)\d x\d t.
        \end{split}
    \end{align}

    We claim that $u$ satisfies in the weak sense
    \begin{align}
    \label{eq:limit-u-v-int}
        \partial_tu-C\mathcal{L}[K(x-y)](u)=0 \quad \text{in } \R\times\R^d,
    \end{align}
    for some kernel $K$ satisfying \eqref{eq:ellipticity-K} and some $C>0$. Once \eqref{eq:limit-u-v-int} is established, the global Liouville theorem (see \cite[Theorem 2.1]{FernandezReal2017}) implies, using \eqref{eq:u-growth-v-int} and $\gamma<s$, that $u\equiv a$ for some $a\in\R$. Since $u(0)=0$, it follows that $u\equiv0$, which contradicts the last claim in \eqref{eq:u-growth-v-int}.

    It remains to prove \eqref{eq:limit-u-v-int}. We establish the following claim.

    \textbf{Claim:} For any fixed cylinder $Q=I\times B=Q_R(0)$ and any test function $\eta\in C_c^\infty(Q)$, it holds
    \begin{equation}
    \label{eq:Claim-limit-equation-v-int}
    \begin{aligned}
        &-\int_{\R}\int_{\R^d}\tilde{F}_k(0)u_k(t,x)\partial_t\eta(t,x)\d x\d t\\
        &\quad+\int_{\R}\int_{\R^d}\int_{\R^d}\tilde{J}_k(0)\tilde{J}_k(0)K_k((D_x\Phi_k^x)(t_k,x_k)\cdot(x-y))\\
        &\qquad\qquad\qquad\qquad\qquad\qquad \times (u_k(t,x)-u_k(t,y))(\eta(t,x)-\eta(t,y))\d x\d y\d t \to 0.
    \end{aligned}
    \end{equation}

    Note that \eqref{eq:Claim-limit-equation-v-int} implies \eqref{eq:limit-u-v-int} exactly as in the proof of \autoref{Lem:APriori-Boundary-regularity-v}.

    To prove the claim, let us decompose the kernel into three parts $K_k^{(1)}(t,x,y)$, $K_k^{(2)}(t,x,y)$, $K_k^{(3)}(t,x,y)$ as in \eqref{eq:apriori-w-proof-bound-decomp-kernel}.
    The claim follows from \eqref{eq:uk-PDE-v-int} after integrating by parts, once we prove
    \begin{align}
    \label{eq:new-v-claim-1-int}
        \int_{\R}\int_{\R^d}\partial_t\tilde{F}_k(t,x)u_k(t,x)\eta(t,x)\d x\d t&\to0,\\
    \label{eq:new-v-claim-2-int}
        \int_{\R}\int_{\R^d}[\tilde{F}_k(0)-\tilde{F}_k(t,x)]u_k(t,x)\partial_t\eta(t,x)\d x\d t&\to0,\\
    \label{eq:new-v-claim-kernel-1-int}
        \int_{\R}\int_{\R^d}\int_{\R^d}(u_k(t,x)-u_k(t,y))(\eta(t,x)-\eta(t,y))K_k^{(2)}(t,x,y)\d y\d x\d t&\to0,\\
    \label{eq:new-v-claim-kernel-2-int}
        \int_{\R}\int_{\R^d}\int_{\R^d}(u_k(t,x)-u_k(t,y))(\eta(t,x)-\eta(t,y))K_k^{(3)}(t,x,y)\d y\d x\d t&\to0,\\
    \label{eq:new-v-claim-3-int}
        \int_{\R}\int_{\R^d}u_k(t,x)\tilde{B}_k(t,x)\cdot\nabla_x\eta(t,x)\d x\d t&\to0,\\
    \label{eq:new-v-claim-4-int}
        \int_{\R}\int_{\R^d}u_k(t,x)\mathrm{div}_x\tilde{B}_k(t,x)\eta(t,x)\d x\d t&\to0,\\
    \label{eq:new-v-claim-6-int}
        \int_{\R}\int_{\R^d}\tilde{g}_k(t,x)\eta(t,x)\d x\d t&\to0,\\
    \label{eq:new-v-claim-7-int}
        \int_{\R}\int_{\R^d}\int_{\R^d}(\tilde{f}_k(t,x)-\tilde{f}_k(t,y))(\eta(t,x)-\eta(t,y))\tilde{I}_k(t,x,y)\d y\d x\d t&\to0,\\
    \label{eq:new-v-claim-8-int}
        \int_{\R}\int_{\R^d}\eta(t,x)\tilde{\mu}_k(t,x)\partial_t\tilde{M}_k(t,x)\d x\d t&\to 0,\\
    \label{eq:new-v-claim-9-int}
        \int_{\R}\int_{\R^d}\eta(t,x)\tilde{\nu}_k(t,x)\cdot\nabla_x\tilde{N}_k(t,x)\d x\d t&\to 0.
    \end{align}

    We now prove \eqref{eq:new-v-claim-1-int}--\eqref{eq:new-v-claim-9-int}. All constants below may depend on $d,s,\theta,\sigma,\gamma,\eps_0,\lambda,\Lambda,\eta,Q$, and the constants in \autoref{Lem:Flattening}.

    Proof of \eqref{eq:new-v-claim-1-int}: Since $x_k\to x_0$ with $(x_0)_d\ge1/2$, the rescaled support stays a positive distance from $\{x_d=0\}$. Hence, by \eqref{eq:uk-growth-v-int} and \eqref{eq:F-J-b-bounds-apriori-v},
    \begin{align*}
        \left|\iint_Q\partial_t\tilde{F}_k u_k\eta\d x\d t\right|
        \le C\|\partial_t\tilde{F}_k\|_{L^\infty(Q)}
        \le C r_k^{2s}\|(x_d)_+^{2s-\eps_0}\partial_tF_k\|_{L^\infty(Q_1(z_0))}\to0.
    \end{align*}

    Proof of \eqref{eq:new-v-claim-2-int}: By \eqref{eq:uk-growth-v-int} and \eqref{eq:F-J-b-bounds-apriori-v},
    \begin{align*}
        \left|\iint_Q[\tilde{F}_k(0)-\tilde{F}_k(t,x)]u_k(t,x)\partial_t\eta(t,x)\d x\d t\right|
        \le C[\tilde{F}_k]_{C^\theta_p(Q)}
        \le C r_k^\theta [F_k]_{C^\theta_p(Q_1(z_0))}\to0.
    \end{align*}

    Proof of \eqref{eq:new-v-claim-kernel-1-int}: Recall (see \eqref{eq:K2-bound-w-boundary}) that for any $\sigma ' \in (0, \sigma ]$ and $\theta ' \in (0, \theta ]$, it holds that
    \begin{align*}
        |K_k^{(2)}(t,x,y)|\le C r_k^{\theta'\sigma'}|x-y|^{-d-2s-\sigma'}(|t|^{1/(2s)}+|x|+|x-y|)^{(1+\theta')\sigma'}.
    \end{align*}
    Choosing $\sigma'>0$ such that $\gamma>2s-1+\sigma'$ and then $\theta'\sigma'>0$ so small that $\gamma+\theta'\sigma'<2s$, we obtain
    \begin{align*}
        &\left|\int_I\int_{2B}\int_{2B}(u_k(t,x)-u_k(t,y))(\eta(t,x)-\eta(t,y))K_k^{(2)}(t,x,y)\d y\d x\d t\right|\\
        &\qquad\le C r_k^{\theta'\sigma'}\int_I\int_{2B}\int_{2B}|x-y|^{-d-2s+1+\gamma-\sigma'}\d y\d x\d t
        \le C r_k^{\theta'\sigma'}\to0,
    \end{align*}
    and
    \begin{align*}
        &\left|\int_I\int_B\int_{(2B)^c}(u_k(t,x)-u_k(t,y))\eta(t,x)K_k^{(2)}(t,x,y)\d y\d x\d t\right|\\
        &\qquad\le C r_k^{\theta'\sigma'}\int_{(2B)^c}(1+|y|)^{-d-2s+\gamma+\theta'\sigma'}\d y
        \le C r_k^{\theta'\sigma'}\to0.
    \end{align*}

    Proof of \eqref{eq:new-v-claim-kernel-2-int}: Recall (see \eqref{eq:bound-K3-apriori-w-boundary}) that for any $\theta'\in(0,\theta]$,
    \begin{align*}
        |K_k^{(3)}(t,x,y)|\le C r_k^{\theta'}(|t|^{1/(2s)}+|x|+|x-y|)^{\theta'}|x-y|^{-d-2s}.
    \end{align*}
    Using $\gamma>2s-1$ and choosing $\theta'>0$ so small that $\gamma+\theta'<2s$, we obtain
    \begin{align*}
        &\left|\int_I\int_{2B}\int_{2B}(u_k(t,x)-u_k(t,y))(\eta(t,x)-\eta(t,y))K_k^{(3)}(t,x,y)\d y\d x\d t\right|\\
        &\qquad\le C r_k^{\theta'}\int_I\int_{2B}\int_{2B}|x-y|^{-d-2s+1+\gamma}\d y\d x\d t
        \le C r_k^{\theta'}\to0,
    \end{align*}
    and
    \begin{align*}
        &\left|\int_I\int_B\int_{(2B)^c}(u_k(t,x)-u_k(t,y))\eta(t,x)K_k^{(3)}(t,x,y)\d y\d x\d t\right|\\
        &\qquad\le C r_k^{\theta'}\int_{(2B)^c}(1+|y|)^{-d-2s+\gamma+\theta'}\d y
        \le C r_k^{\theta'}\to0.
    \end{align*}

    Proof of \eqref{eq:new-v-claim-3-int}: Since $2s-1>0$,
    \begin{align*}
        \left|\int_{\R}\int_{\R^d}u_k\tilde{B}_k\cdot\nabla_x\eta\d x\d t\right|
        \le C\|\tilde{B}_k\|_{L^\infty(Q)}
        \le C r_k^{2s-1}\|B_k\|_{L^\infty(Q_1(z_0))}\to0.
    \end{align*}

    Proof of \eqref{eq:new-v-claim-4-int}: Using again that the rescaled support is away from the boundary,
    \begin{align*}
        \left|\int_{\R}\int_{\R^d}u_k\mathrm{div}_x\tilde{B}_k\eta\d x\d t\right|
        \le C\|\mathrm{div}_x\tilde{B}_k\|_{L^\infty(Q)}
        \le C r_k^{2s}\|(x_d)_+^{2s-\eps_0}\mathrm{div}_xB_k\|_{L^\infty(Q_1(z_0))}\to0.
    \end{align*}

    Proof of \eqref{eq:new-v-claim-6-int}: By $\gamma<2s$ and \eqref{eq:conv-to-zero-v},
    \begin{align*}
        \left|\int_{\R}\int_{\R^d}\tilde{g}_k(t,x)\eta(t,x)\d x\d t\right|
        \le C\|\tilde{g}_k\|_{L^\infty(Q)}
        \le C r_k^{2s-\gamma}\frac{\|g_k\|_{L^\infty(Q_1(z_0))}}{[v_k]_{C^\gamma_p(I_1\times\R^d)}}\to0.
    \end{align*}

    Proof of \eqref{eq:new-v-claim-7-int}: By $\gamma>2s-1$, $\gamma<2s$, and \eqref{eq:conv-to-zero-v},
    \begin{align*}
        &\left|\int_I\int_{2B}\int_{2B}(\tilde{f}_k(t,x)-\tilde{f}_k(t,y))(\eta(t,x)-\eta(t,y))\tilde{I}_k(t,x,y)\d y\d x\d t\right|\\
        &\qquad\le C[\tilde{f}_k]_{C^\gamma_x(2Q)}\int_I\int_{2B}\int_{2B}|x-y|^{-d-2s+\gamma+1}\d y\d x\d t
        \le C\frac{[f_k]_{C^\gamma_p(I_1\times\R^d)}}{[v_k]_{C^\gamma_p(I_1\times\R^d)}}\to0,
    \end{align*}
    and
    \begin{align*}
        &\left|\int_I\int_B\int_{(2B)^c}(\tilde{f}_k(t,x)-\tilde{f}_k(t,y))\eta(t,x)\tilde{I}_k(t,x,y)\d y\d x\d t\right|\\
        &\qquad\le C[\tilde{f}_k]_{C^\gamma_x(I\times\R^d)}\int_{(2B)^c}(1+|y|)^{-d-2s+\gamma}\d y
        \le C\frac{[f_k]_{C^\gamma_p(I_1\times\R^d)}}{[v_k]_{C^\gamma_p(I_1\times\R^d)}}\to0.
    \end{align*}

    Proof of \eqref{eq:new-v-claim-8-int}: Integrating by parts in time and using \eqref{eq:conv-to-zero-v} and \eqref{eq:mu-nu-bounds-apriori-v},
    \begin{align*}
        &\left|\int_{\R}\int_{\R^d}\eta(t,x)\tilde{\mu}_k(t,x)\partial_t\tilde{M}_k(t,x)\d x\d t\right|\\
        &\qquad=\left|\int_{\R}\int_{\R^d}\partial_t[\eta(t,x)\tilde{\mu}_k(t,x)](\tilde{M}_k(t,x)-\tilde{M}_k(0,x))\d x\d t\right|\\
        &\qquad\le C\big(\|\tilde{\mu}_k\|_{L^\infty(Q)}+\|\partial_t\tilde{\mu}_k\|_{L^\infty(Q)}\big)[\tilde{M}_k]_{C_t^{\gamma/2s}(Q)}
        \le C\frac{[M_k]_{C_t^{\gamma/2s}(Q_1(z_0))}}{[v_k]_{C^\gamma_p(I_1\times\R^d)}}\to0.
    \end{align*}

    Proof of \eqref{eq:new-v-claim-9-int}: Integrating by parts in space and using \eqref{eq:conv-to-zero-v} and \eqref{eq:mu-nu-bounds-apriori-v},
    \begin{align*}
        &\left|\int_{\R}\int_{\R^d}\eta(t,x)\tilde{\nu}_k(t,x)\cdot\nabla_x\tilde{N}_k(t,x)\d x\d t\right|\\
        &\qquad=\left|\int_{\R}\int_{\R^d}\operatorname{div}_x[\eta(t,x)\tilde{\nu}_k(t,x)](\tilde{N}_k(t,x)-\tilde{N}_k(t,0))\d x\d t\right|\\
        &\qquad\le C\big(\|\tilde{\nu}_k\|_{L^\infty(Q)}+\|\nabla_x\tilde{\nu}_k\|_{L^\infty(Q)}\big)[\tilde{N}_k]_{C^\gamma_x(Q)}\\
        &\qquad\le C\left(r_k^{2s-1}\|\nu_k\|_{L^\infty(Q_1(z_0))}+r_k^{2s}\|(x_d)_+^{2s}\nabla_x\nu_k\|_{L^\infty(Q_1(z_0))}\right)\frac{[N_k]_{C^\gamma_x(Q_1(z_0))}}{[v_k]_{C^\gamma_p(I_1\times\R^d)}}\to0.
    \end{align*}
    Altogether, this proves claim \eqref{eq:Claim-limit-equation-v-int}. 
\end{proof}

\begin{proof}[Proof of \autoref{Prop:APrioriEstimate_vi}]
    Finally, \autoref{Prop:APrioriEstimate_vi} follows from \autoref{Lem:APriori-Boundary-regularity-v} and \autoref{Lem:APriori-Interior-regularity-v}, exactly as in the proof of \autoref{Prop:APrioriEstimate}.
\end{proof}

\section{Higher regularity of solutions to nonlocal parabolic equations} \label{sec:Regularity-vi}

The goal of this section is to prove \autoref{Thm:Higher-tangential-reg-for-solutions} which shows higher regularity of a solution $\tilde{v}$ up to the boundary in a domain $\Omega \subset \R^{d+1}$ with zero Dirichlet exterior data.
The higher regularity is obtained in directions tangent to $\partial \Omega$.

Recall that by $\mathcal{C}^\gamma_{\mathrm{tang},p,q}$ and $\mathcal{L}^\infty_{\mathrm{tang},p,q}$ we denote the spaces of functions whose difference quotients up to order $p$ in time and $q$ in the tangential spatial direction are uniformly bounded in $C^\gamma_p$ and $L^\infty$, respectively (see \eqref{eq:Def-Cgamma-tang} and \eqref{eq:Def-Linfty-tang}).
Recall also that we say $\partial \Omega \in \mathcal{C}_1^{a,b}$ in $Q_r$ if $\partial \Omega \cap Q_r$ is a graph over the $d$-th coordinate of some function $\psi\colon Q_r' \to \R$ satisfying $\partial_t \psi, \nabla_{x'} \psi \in C_t^{a-1}C_{x'}^{b-1}(Q_r')$ (see \autoref{Def:RegularityParabolicDomain}).

\begin{Theorem}\label{Thm:Higher-tangential-reg-for-solutions}
    Let $s\in (1/2,1)$, and let $L$ be an operator of the form \eqref{eq:operator-L} with kernel $K$ satisfying \eqref{eq:ellipticity-K} and $K\in C^\infty (\Sph ^{d-1})$.
    Let $\Omega \subset \R^{d+1}$ be a domain with $0\in \partial \Omega$ and $\partial \Omega \in \mathcal{C}_1^{a,b}$ in $Q_2$ for some $a,b \in (1,\infty ) \setminus \Z$.
    Let $\tilde{v} \in C^\delta_p (Q_2) \cap L^\infty (I_2;L^{1}_{2s}(\R^d))$ for some $\delta\in(0,1)$ be a solution of
    \begin{equation*}
    \left\{ \begin{aligned}
        \partial_t \tilde{v} -L\tilde{v} &= \tilde{g} & &\text{in} \quad \Omega \cap Q_2 ,\\
        \tilde{v} &= 0 & &\text{in} \quad \Omega^c \cap Q_2 .
        \end{aligned} \right.
    \end{equation*}
    Assume that for some $\beta >0$ with $\beta \notin \Z$, we have $\partial _x^m\tilde{g} \in C^\beta _t (Q_2)$ for every $m\in \N_0$.
    Furthermore, assume that for every $0<r<1$ and every $\eta\in C^\infty _c(B_2)$ with $0\leq \eta \leq 1$ and $\eta =1$ on $B_r$, the function
    \begin{equation}\label{eq:etaTail-tilde-v}
       \mathcal{T}_\eta (t,x):= \int _{\R^d} (1-\eta (y)) \tilde{v}(t,y) K(x-y) \intd y 
    \end{equation}
    satisfies $\partial_x^m \mathcal{T}_\eta \in C^{\beta }_t(I_2 \times B_{r/2})$ for every $m\in \N_0$.

    Let $\Phi$ be the flattening diffeomorphism from \autoref{Lem:Flattening} and set $v= \tilde{v}\circ \Phi$.
    
    Then, there exists $\rho>0$ such that for every $\eps \in (0,s)$, we have
    \begin{equation} \label{eq:higher-tang-reg-for-v}
        v \in \mathcal{C}^{s-\eps} _{\mathrm{tang}, p_\ast ,q_\ast } (Q_\rho)
    \end{equation}
    and
    \begin{equation}\label{eq:higher-int-reg-in-Theorem-for-equations}
        x_d ^{1+\eps} \nabla _x \left( \frac{v}{x_d^s} \right) , \quad  x_d^{2s+\eps} \partial _t \left( \frac{v}{x_d^s} \right) \in \mathcal{L}^\infty _{\mathrm{tang},p_\ast ,q_\ast } (Q_\rho ^+) ,
    \end{equation}
    where $p_\ast = \min \{ a-1,\beta \}$ and $q_\ast = b-1$.
\end{Theorem}

Throughout this section we will work with the flattening diffeomorphism $\Phi$ from \autoref{Lem:Flattening}.
By $\rho_0 \in (0,1)$ we denote a fixed small radius such that all properties from \autoref{Lem:Flattening} and \autoref{Cor:properties-diff-quot-flattening} hold on $Q_{\rho_0}$.
Furthermore, we will decrease $\rho _0$ if necessary, and choose $C_\Phi\geq1$, such that
\begin{equation}\label{eq:Phi-bi-Lipschitz-domain-inclusions}
    \Phi(Q_\ell)\subset Q_{C_\Phi\ell},\qquad \Phi^{-1}(Q_\ell)\subset Q_{C_\Phi\ell}\qquad\text{for }0<\ell\leq\rho_0,
\end{equation}
which is possible since $\Phi$ is locally bi-Lipschitz.
This will allow us to freely transfer between the flattened and the original coordinates using $\Phi$ without leaving the domain where the equation and the estimates which we will prove hold true.

We start by collecting some known regularity results for the solution $\tilde{v}$ which we will use later.
\begin{Lemma}\label{Lem:Boundary-Regularity-v-tildev}
    Assume that we are in the setting of \autoref{Thm:Higher-tangential-reg-for-solutions}.
    Then, there exists some $\theta >0$ such that the solution $\tilde{v}$ satisfies
    \begin{equation} \label{eq:boundary-reg-tilde-v}
        \tilde{v}\in C^s_p(Q_1), \qquad \frac{\tilde{v}}{d_\Omega ^s}\in C^\theta _p (\Omega \cap Q_1) ,
    \end{equation}
    where $d_\Omega$ is the regularized distance function from \autoref{Lem:RegularizedDistance}.
    Furthermore, the flattened function $v:=\tilde{v}\circ \Phi$ is smooth in $x$ in the interior of $Q_{\rho_0}^+$.
    Moreover, for every $m\in \N_0$, there exists $c_m>0$ such that
    \begin{equation}\label{eq:higher-spatial-derv-for-v}
        |D_x^m v(t,x)| \leq c_m x_d^{s-m}\qquad \text{in}\quad Q_{\rho_0}^+ .
    \end{equation}
\end{Lemma}
\begin{proof}
    We start with the second statement in \eqref{eq:boundary-reg-tilde-v}.
    Choose $0<\theta < \min \{ b-1,2s-1\}$.
    Note that locally, we have $|L((d_\Omega)_+^s)| \leq c d_\Omega ^{\theta -s}$ by \cite[Proposition B.2.1.(ii)]{RosOton2024Book} and $|\partial _t d_\Omega ^s| \leq cd_\Omega ^{\theta -s}$.
    Hence, after a standard cut-off argument using a suitable cut-off function $\chi$, we can apply the boundary Harnack estimate from \cite[Corollary 3.5]{Kukuljan2023} with $u_1= \chi \tilde{v}$ and $u_2=\chi (d_\Omega)_+^s$ to obtain $\tilde{v}/d_\Omega ^s \in C^\theta _p (\Omega \cap Q_1)$.

    Arguing exactly as in \cite{Kukuljan2023} after equation (3.8), we can use the expansion in the interior from \cite[Proposition 3.4]{Kukuljan2023} together with $\chi (d_\Omega)_+^s\in C^s_p$ to obtain $\tilde{v}\in C^s_p(Q_1)$.

    Note that the bound for higher spatial derivatives $|D_x^m \tilde{v}| \leq c_m d_\Omega^{s-m}$ follows by localizing and rescaling the estimates from \cite[Corollary 3.8]{FernandezReal2017} on cylinders with radius comparable to $d_\Omega (t,x)$.
    Finally, using the chain rule, $d_\Omega \circ \Phi=x_d$, and the derivative bounds for $\Phi$ from \autoref{Lem:Flattening}, we obtain \eqref{eq:higher-spatial-derv-for-v}.
\end{proof}

Next, we will flatten the equation of $\tilde{v}$.
\begin{Lemma}\label{Lem:Flattend-equation-v}
    Assume that we are in the setting of \autoref{Thm:Higher-tangential-reg-for-solutions}.
    Let $r\in (0, \rho _0 /(4C_\Phi))$ and let $\eta\in C_c^\infty(B_{2r})$ be a cut-off function with $0\leq\eta\leq 1$ and $\eta=1$ on $B_r$.
    Set $v_\eta := (\eta \tilde{v}) \circ \Phi$.

    Then, $v_\eta \in C^s_p(I_r\times \R^d)$ with $\supp v_\eta(t,\cdot)\subset B_{2C_\Phi r}$ for all $t\in I_r$, and $ v_\eta$ satisfies the equation
    \begin{equation*}
        \left\{ \begin{aligned}
        F(t,x) \partial_t v_\eta -\mathcal{L} [J(t,x)J(t,y)K(\Phi^x (t,x) - \Phi ^x(t,y))  ](v_\eta) + B \cdot \nabla v _\eta &= g & &\text{in} \quad  Q_{r/(2C_\Phi)}^+ ,\\
        v_\eta &= 0 & &\text{in} \quad I_r\times\{x_d\leq0\} ,
        \end{aligned} \right.
    \end{equation*}
    with
    \begin{align*}
        F(t,x)=J(t,x) &:=| \det D_x \Phi^x  (t,x)| , \\
        B(t,x) &:=- | \det D_x \Phi^x  (t,x)| \cdot (D_x\Phi ^x (t,x))^{-1}\cdot \partial _t \Phi ^x(t,x) ,\\
        g(t,x)&:= J(t,x)\bigl(\tilde{g}(\Phi(t,x))+\mathcal{T}_\eta(\Phi(t,x))\bigr) ,
    \end{align*}
    where $\mathcal{T}_\eta$ is the tail of $\tilde{v}$ defined in \eqref{eq:etaTail-tilde-v}.
    Furthermore, $g \in \mathcal{L}^\infty _{\mathrm{tang},p_\ast ,q_\ast }(Q_{r/(2C_\Phi)}^+)$ for $p_\ast = \min \{ a-1,\beta \}$ and $q_\ast = b-1$.
\end{Lemma}
\begin{proof}
    By \autoref{Lem:Boundary-Regularity-v-tildev} and the regularity of $\Phi$ from \autoref{Lem:Flattening}, we get $v_\eta \in C^s_p(I_r\times \R^d)$ with $\supp v_\eta(t,\cdot)\subset B_{2C_\Phi r}$ for all $t\in I_r$ (using \eqref{eq:Phi-bi-Lipschitz-domain-inclusions}).
    Using the exterior condition $\tilde{v}=0$ in $\Omega ^c \cap Q_2$, we conclude $v_\eta = 0$ in $I_r \times \{ x_d \leq 0 \}$.

    Recall that $\partial_t \tilde{v} -L\tilde{v} = \tilde{g}$ in $\Omega \cap Q_2$.
    Hence, $\eta \tilde{v}$ satisfies 
    \begin{align*}
        \partial_t(\eta \tilde{v})-L(\eta \tilde{v})=\tilde{g}+\mathcal{T}_\eta \quad \text{in } \Omega \cap Q_{r/2}.
    \end{align*}
    Next, we transform this equation using the diffeomorphism $\Phi$.
    Note that by interior regularity and the chain rule, we have $(\partial_t(\eta \tilde{v}))\circ\Phi=\partial_tv_\eta-\bigl( (D_x\Phi^x)^{-1}\partial_t\Phi^x \bigr) \cdot\nabla_xv_\eta$.
    Furthermore, by a change of variables $z=\Phi ^x(t,y)$ in the integral of the operator $L$, we get
    \begin{equation*}
        F(t,x)(L(\eta \tilde{v}))(\Phi(t,x))=\mathcal{L}[J(t,x)J(t,y)K(\Phi^x(t,x)-\Phi^x(t,y))](v_\eta)(t,x).
    \end{equation*}
    Therefore, $v_\eta$ solves the claimed equation since $\Phi (Q_{r/(2C_\Phi)}^+) \subset \Omega \cap Q_{r/2}$.

    Recall that by assumption, we have $\partial_x^m \tilde{g}, \partial_x^m \mathcal{T}_\eta \in C^{\beta }_t(I_2 \times B_{r/2})$ for every $m\in \N_0$.
    Using the product and the chain rule for incremental quotients and the regularity of $\Phi$ (see \autoref{Lem:Flattening} and \autoref{Cor:properties-diff-quot-flattening}), we conclude $g \in \mathcal{L}^\infty _{\mathrm{tang},p_\ast ,q_\ast }(Q_{r/(2C_\Phi)}^+)$ for $p_\ast = \min \{ a-1,\beta \}$ and $q_\ast = b-1$.
\end{proof}

Now, we will take incremental quotients of the flattened equation from \autoref{Lem:Flattend-equation-v} to obtain higher regularity in the tangential directions.
Using the a priori estimate from \autoref{Prop:APrioriEstimate_vi}, we want to iteratively improve the tangential regularity of $v_\eta$.
We will start by proving one step in this iteration.
Recall (see \eqref{eq:Def-Cgamma-tang}) that by $\mathcal{C}^\gamma_{\mathrm{tang}, a,b}$ we denote the space of functions whose difference quotients up to order $a$ in the time direction and $b$ in the tangential spatial direction are uniformly bounded in $C^\gamma _p$.

\begin{Lemma}\label{Lem:Improvement-tang-reg-v}
    Assume that we are in the setting of \autoref{Thm:Higher-tangential-reg-for-solutions}.
    Let $r$ and $\eta$ be as in \autoref{Lem:Flattend-equation-v} and set $v_\eta := (\eta \tilde{v}) \circ \Phi$.
    Let $2s-1<\gamma < s$, $0\leq p \leq \min \{ a-1,\beta \}$, $0\leq q \leq b-1$ with $p,q \notin \N$ and assume that
    \begin{equation}\label{eq:Assumptions-improvement-tang-reg-v}
    \begin{aligned}
        v_\eta &\in \mathcal{C}^\gamma _{\mathrm{tang},(p-\gamma/(2s))_+,q}(I_r\times \R^d)  \quad & \text{if} \quad  p>0,\\
        v_\eta &\in \mathcal{C}^\gamma _{\mathrm{tang},p,(q-\gamma )_+}(I_r\times \R^d) \quad &\text{if} \quad q>0.
    \end{aligned}
    \end{equation}
    Then, we have $v_\eta \in \mathcal{C}^\gamma _{\mathrm{tang},p,q}(Q_{r/(4C_\Phi)})$.
\end{Lemma}
\begin{proof}
    Let $R:= r/(2C_\Phi)$.
    Recall from \autoref{Lem:Flattend-equation-v} that $v_\eta$ solves
    \begin{equation}\label{eq:Flattened-equation-v-in-proof}
        F\partial_t v_\eta - \mathcal{L}[\mathcal{K}]v_\eta +B \cdot \nabla v_\eta = g \quad \text{in }Q^+_{R},
    \end{equation}
    where $\mathcal{K}(t,x,y)= J(t,x)J(t,y) K (\Phi ^x (t,x)-\Phi ^x(t,y))$.

    Fix $0\leq P \leq p$ and $0\leq Q \leq q$ and set $V:= D_{\tau ,h} ^{P,Q}v_\eta $ for some $h=(h',0)\in \R ^{d-1} \times \{ 0 \}$ and $\tau \in \R$ sufficiently small such that all shifted points arising from $Q_{3R/4}^+$ in the definition of $V$ remain in $Q_R^+$.
    From now on all constants are independent of the increments $h$ and $\tau$.
    We will take finite differences $\Delta^{\lceil P \rceil}_{\tau ,t} \Delta ^{\lceil Q\rceil}_{h,x}$ of the equation \eqref{eq:Flattened-equation-v-in-proof} and divide by $|\tau | ^{P} |h| ^Q$ to obtain an equation for $V$.

    Let us start by taking incremental quotients of order $\Delta^{\lceil P \rceil}_{\tau ,t} \Delta ^{\lceil Q\rceil}_{h,x}$ of the first summand $F\partial _t v_\eta$ in the equation \eqref{eq:Flattened-equation-v-in-proof}.
    Using the product rule (see \eqref{eq:Product-rule-finite-differences}) for difference quotients, we obtain a summand $F \partial _t V$. We will treat the other summands as lower order terms and put them on the right-hand side of the equation for $V$.

    Note that if $\lceil P \rceil \geq 2$ (or $\lceil Q \rceil \geq 2$) we will have some freedom on how to distribute the incremental quotients (in particular the factors $|\tau | ^{-P} |h| ^{-Q}$) between $F$ and $\partial_t v_\eta$.
    Starting with the incremental quotients in time and assuming that $\lceil P\rceil\geq 2$, for the term of the form $ \Delta^{1}_{\tau ,t}F \cdot \partial _t \Delta^{\lceil P \rceil -1}_{\tau ,t} v_\eta $, we will make a case distinction.
    If $P-\lceil P\rceil+1\leq \gamma/(2s)$, then we will write the term, after dividing by $| \tau|^P$, as $ D_{\tau,t}^{\gamma/(2s)}F \cdot \partial_t D_{\tau,t}^{P-\gamma/(2s)}v_\eta $ ignoring time shifts coming from the product rule for a moment.
    If $P-\lceil P\rceil +1>\gamma/(2s)$, then we will write this term as $ D_{\tau,t}^{P-\lceil P\rceil+1}F \cdot \partial_t D_{\tau,t}^{\lceil P\rceil-1}v_\eta $.
    Hence, the order of incremental quotients in time on $v_\eta$ is at most $P-\gamma/(2s)$.
    For the spatial incremental quotients, we make a similar case distinction when there is a finite difference of order one on the term involving $F$, so that the order of the spatial incremental quotient on $v_\eta$ is at most $(Q-\gamma)_+$.

    For the other summands of \eqref{eq:Flattened-equation-v-in-proof}, we proceed similarly.
    To be more precise, we define
    \begin{align*}
        p_0 &:= P, \qquad p_i:=\min\{\lceil P\rceil-i,(P-\gamma/(2s))_+\} \quad\text{for }1\leq i\leq \lceil P\rceil,\\
        q_0 &:= Q, \qquad q_j:=\min\{ \lceil Q\rceil-j,(Q-\gamma)_+ \} \quad\text{for }1\leq j\leq \lceil Q\rceil.
    \end{align*}
    Furthermore, for $0\leq i \leq \lceil P\rceil$, $0\leq j \leq \lceil Q\rceil$ with $i>0$ or $j>0$, we set
    \begin{align*}
        f_{i,j}(t,x) = M_{i,j}(t,x)= N_{i,j}(t,x)&:= \frac{(\Delta_{\tau,t}^{\lceil P\rceil-i}\Delta_{h,x}^{\lceil Q\rceil-j}v_\eta)(t+i\tau,x+jh)}{|\tau|^{p_i}|h|^{q_j}} ,\\
        \mu _{i,j}(t,x) &:= \frac{(\Delta_{\tau,t}^i\Delta_{h,x}^jJ)(t,x)}{|\tau|^{P-p_i}|h|^{Q-q_j}} , \\
        \nu _{i,j}(t,x) &:= \frac{(\Delta_{\tau,t}^i\Delta_{h,x}^jB)(t,x)}{|\tau|^{P-p_i}|h|^{Q-q_j}} , \\
        I_{i,j}(t,x,y) & :=  \frac{(\Delta_{\tau,t}^i\Delta_{h,x}^j\mathcal{K})(t,x,y)}{|\tau|^{P-p_i}|h|^{Q-q_j}} ,
    \end{align*}
    where the incremental quotients of $\mathcal{K}$ are taken diagonally as defined in \eqref{eq:Def-Difference-Quotients-Kernel}.

    Altogether, we obtain that $V$ solves the equation
    \begin{equation}\label{eq:equation-for-V}
    \begin{aligned}
        F\partial_tV-\mathcal{L} [ \mathcal K ]V+B\cdot\nabla_x V & =D_{\tau,h}^{P,Q}g \\
        & \quad +\sum_{i+j>0}\binom{\lceil P\rceil}{i}\binom{\lceil Q\rceil}{j} \Big( \mathcal L[I_{ij}]f_{ij}-\mu_{ij}\partial_tM_{ij}-\nu_{ij}\cdot\nabla_xN_{ij} \Big)
    \end{aligned}
    \end{equation}
    in $Q_{3R/4}^+$.
    Now, we want to apply \autoref{Prop:APrioriEstimate_vi} rescaled to $Q_{3R/4}$ (note that by linearity of the equation, we can have multiple summands of the same type as right-hand sides in \autoref{Prop:APrioriEstimate_vi}).
    Testing \eqref{eq:equation-for-V} with any $\zeta\in C_c^\infty(Q_{3R/4}^+)$ and using the symmetry of the kernels in $x,y$ gives a weak formulation of the form required by \autoref{Prop:APrioriEstimate_vi}.
    Let us check that the remaining assumptions of \autoref{Prop:APrioriEstimate_vi} are satisfied for the coefficients above: 
    \begin{itemize}
        \item $V \in C_{p,loc}^{\gamma} (I_{3R/4} \times \R^d)$ with $V=0$ on $\{ x_d<0\}$ follows since $v_\eta \in C^s_p(I_r\times \R^d)$ with $v_\eta =0$ on $\{ x_d<0\}$ by \autoref{Lem:Flattend-equation-v}.
        \item $\|V\|_{L^\infty(I_{3R/4}\times\R^d)}+\|V\|_{L^\infty(I_{3R/4};L^1_{2s}(\R^d))}\leq c$ follows from  assumption \eqref{eq:Assumptions-improvement-tang-reg-v}.
        \item $F\geq \Lambda ^{-1}$ and $J\geq \Lambda ^{-1}$ in $Q_{3R/4}^+$ follow from \autoref{Lem:Flattening}(ii).
        \item $V \in C^{1}_{t,loc}(Q_{3R/4}^+) \cap C^1_{x,loc}(Q_{3R/4}^+)$, $F \in C^{1}_{t,loc}(Q_{3R/4}^+) \cap C^1_{x,loc}(Q_{3R/4}^+) $, $\mu_{i,j} \in  C^1_{t,loc}(Q_{3R/4}^+)$, $\nu_{i,j} \in  C^1_{x,loc}(Q_{3R/4}^+) $, $M_{i,j}\in   C^1_{t,loc}(Q_{3R/4}^+)$, $N_{i,j}\in C^1_{x,loc}(Q_{3R/4}^+)$, $F\in C^1_{t,loc}(Q_{3R/4}^+)$, and $B\in  C^1_{x,loc}(Q_{3R/4}^+)$ follow from interior regularity of $\Phi$ (see \autoref{Lem:Flattening}) and $v_\eta$.
        \item $F,J\in C^\theta _p(Q_{3R/4}^+)$ for some $\theta \in (0,1)$ follows from \autoref{Cor:properties-diff-quot-flattening}(i).
        \item $(x_d)_+^{2s-\eps _0}\mathrm{div}_xB\in L^\infty (Q_{3R/4}^+)$ and $(x_d)_+^{2s-\eps_0} \partial_t F \in L^\infty (Q_{3R/4}^+)$ for some $\eps_0>0$ follow from \autoref{Cor:properties-diff-quot-flattening}(ii).
        \item $D_{\tau,h}^{P,Q}g\in L^{\infty} (Q_{3R/4}^+)$ with the norm being bounded by a constant independent of the increments $\tau$ and $h$ follows from \autoref{Lem:Flattend-equation-v}.
        \item $|I_{i,j}(t,x,y)| \leq \Lambda |x-y|^{-d-2s}$ follows from \autoref{Cor:properties-diff-quot-flattening}(iv).
        \item $f_{i,j}, M_{i,j },N_{i,j} \in C^{\gamma  }_p (I_{3R/4} \times \R^d_+)$ with the norm being bounded by a constant independent of $\tau$ and $h$.
        Indeed, if $i\geq 1$ then $p_i \leq (p-\gamma /(2s))_+$ and $q_j \leq q$, so we can use the assumption $v_\eta \in \mathcal{C}^\gamma _{\mathrm{tang},(p-\gamma/(2s))_+,q}(I_r\times \R^d)$. If $j\geq 1$ then $q_j \leq (q-\gamma)_+$ and $p_i \leq p$ so we can use $v_\eta \in \mathcal{C}^\gamma _{\mathrm{tang},p,(q-\gamma )_+}(I_r\times \R^d)$.
        \item $\mu _{i,j} \in L^{\infty }(Q_{3R/4}^+)$ and $  \nu_{i,j} \in L^{\infty }(Q_{3R/4}^+)$ follow from \autoref{Cor:properties-diff-quot-flattening}(i).
        \item $(x_d)_+^{2s } \partial _t \mu _{i,j} \in L^{\infty }(Q_{3R/4}^+)$ and $(x_d)_+^{2s } \nabla _x \nu_{i,j}  \in L^{\infty }(Q_{3R/4}^+)$ follow from \autoref{Cor:properties-diff-quot-flattening}(iii) and the fact that $2s>1$.
    \end{itemize}
    Applying \autoref{Prop:APrioriEstimate_vi} yields that $V=D_{\tau ,h} ^{P,Q}v_\eta \in C^{\gamma} _{p} (Q_{R/2})$ where the norm is bounded by a constant independent of $\tau$ and $h$.
    Since $0\leq P \leq p$ and $0\leq Q \leq q$ were arbitrary and larger increments are controlled directly by \eqref{eq:Assumptions-improvement-tang-reg-v}, this implies $v_\eta \in \mathcal{C}^\gamma _{\mathrm{tang},p,q}(Q_{r/(4C_\Phi)})$.
\end{proof}

Recall that in \autoref{Thm:Higher-tangential-reg-for-solutions} (see \eqref{eq:higher-int-reg-in-Theorem-for-equations}), we also want to estimate how derivatives of difference quotients $D_{\tau , h}^{p,q}v$ behave at the boundary.
To obtain an estimate on $\nabla _x D_{\tau , h}^{p,q}v_\eta$ and $D^2_xD_{\tau , h}^{p,q}v_\eta$, we will interpolate between the interior estimates for $v_\eta$ and the boundary behavior of  $D_{\tau , h}^{p,q}v_\eta \in C^\gamma_p$ from \autoref{Lem:Improvement-tang-reg-v}.
For the estimate on $\partial _t D_{\tau , h}^{p,q}v_\eta$, we will prove an induction step similar to the one in \autoref{Lem:Improvement-tang-reg-v} and use the equation for $V=D_{\tau , h}^{p,q}v_\eta$ to obtain a pointwise bound on $\partial_tV$.

Recall that by $\mathcal{L}^\infty _{\mathrm{tang},p,q} $ we denote the space of functions where difference quotients up to order $p$ in time and $q$ in the tangential spatial direction are uniformly bounded in $L^\infty$ (see \eqref{eq:Def-Linfty-tang}).

\begin{Lemma}\label{Lem:Higher-int-reg-tang-for-v}
    Assume that we are in the setting of \autoref{Thm:Higher-tangential-reg-for-solutions}.
    Let $r$ and $\eta$ be as in \autoref{Lem:Flattend-equation-v} and set $v_\eta := (\eta \tilde{v}) \circ \Phi$.
    Let $2s-1<\gamma < s$, $0\leq p \leq \min \{ a-1,\beta \}$, $0\leq q \leq b-1$, $\zeta >0$ with $p,q \notin \{ 1,2, \dots \}$ and assume that $v_\eta \in \mathcal{C}^\gamma _{\mathrm{tang},p,q}(I_r\times \R^d )$.
    Assume in addition that
    \begin{equation}\label{eq:Assumptions-higher-int-time-reg-tang-v}
    \begin{aligned}
        x_d^{2s-\gamma+\zeta}\partial_t v_\eta &\in \mathcal{L}^\infty_{\mathrm{tang},(p-\gamma /(2s))_+,q}(Q_{r/(4C_\Phi)}^+) & \quad \text{if}\quad p>0,\\
        x_d^{2s-\gamma+\zeta}\partial_t v_\eta &\in \mathcal{L}^\infty_{\mathrm{tang},p,(q-\gamma)_+}(Q_{r/(4C_\Phi)}^+) & \quad \text{if}\quad q>0.
    \end{aligned}
    \end{equation}
    Then, we conclude that
    \begin{equation}\label{eq:higher-interior-estimates}
        x_d^{1-\gamma +\zeta}\nabla _x v_\eta , \quad x_d^{2-\gamma +\zeta}D^2 _x v_\eta , \quad x_d^{2s-\gamma +\zeta}\partial_t v_\eta  \in \mathcal{L}^\infty _{\mathrm{tang},p,q}(Q_{r/(4C_\Phi)}^+).
    \end{equation}
\end{Lemma}
\begin{proof}
    Let $R:= r/(2C_\Phi)$.
    Fix some $0\leq P \leq p$ and $0\leq Q \leq q$ and set $V:= D_{\tau ,h} ^{P,Q}v_\eta $ for some $h=(h',0)\in \R ^{d-1} \times \{ 0 \}$ and $\tau \in \R$ sufficiently small such that all shifted points arising from $Q_{3R/4}^+$ in the definition of $V$ remain in $Q_R^+$.
    From now on all constants are independent of the increments $h$ and $\tau$.

    First, we claim that for all $m\in \N$, it holds that
    \begin{equation}\label{eq:Decay-DmDQv}
        |D_x^m D_{h,x}^Qv_\eta | \leq c_m (x_d)_+^{s-m-Q} , \quad \text{for all } (t,x)\in I_r\times \R^d_+.
    \end{equation}
    Indeed, recall from \eqref{eq:higher-spatial-derv-for-v} (see \autoref{Lem:Boundary-Regularity-v-tildev}) that we have $|D_x^m v_\eta(t,x)|\leq c_m x_d^{s-m}$ on $I_r\times\R^d_+$, using the product rule, chain rule, \autoref{Lem:Flattening}, and $\supp v_\eta(t,\cdot)\subset B_{\rho_0/2}$.
    This implies \eqref{eq:Decay-DmDQv} for $Q=0$.
    If $Q>0$, we will make a case distinction.
    If $|h|\leq x_d$, then by \eqref{eq:higher-spatial-derv-for-v}, we obtain
    \begin{align*}
        |D_x^m D_{h,x}^Qv_\eta (t,x)| & = | D_{h,x}^Q (D_x^m v_\eta ) (t,x)| \leq |h|^{-Q} |h|^{\lceil Q\rceil } \sup _{\theta \in [0,\lceil Q \rceil]} |D_x^{\lceil Q\rceil +m} v_\eta (t,x+\theta h)| \\
        & \leq c_m |h|^{\lceil Q\rceil -Q} (x_d)_+^{s-\lceil Q\rceil -m} \leq c_m (x_d)_+^{s-m-Q} .
    \end{align*}
    If $|h|> x_d$, then using again \eqref{eq:higher-spatial-derv-for-v}, we get
    \begin{align*}
            |D_x^m D_{h,x}^Qv_\eta (t,x)| & = | D_{h,x}^Q (D_x^m v_\eta ) (t,x)| \leq c |h|^{-Q} |h|^{\lceil Q\rceil-1} \sup _{\theta \in [0,\lceil Q\rceil]} |D_x^{\lceil Q\rceil-1+m} v_\eta (t,x+\theta h)| \\
            & \leq c_m |h|^{\lceil Q\rceil-1-Q} (x_d)_+^{s-\lceil Q\rceil+1-m} \leq c_m (x_d)_+^{s-m-Q}.
    \end{align*}
    This proves \eqref{eq:Decay-DmDQv}.

    Next, we want to use the interior estimates from \eqref{eq:Decay-DmDQv} and interpolate them together with the boundary decay coming from the assumption $v_\eta\in\mathcal{C}^\gamma_{\mathrm{tang},p,q}(I_r\times\R^d)$.
    We will use the interpolation inequality in space
    \begin{align*}
        \|D_x^k \psi \|_{L^\infty(B_{\rho/4}(x))} \le c_m\|D_x^m \psi \|_{L^\infty(B_{\rho/2}(x))}^{k/m} \| \psi  \|_{L^\infty(B_{\rho/2}(x))}^{1-k/m} + c_m\rho^{-k}\| \psi  \|_{L^\infty(B_{\rho/2}(x))}
    \end{align*}
    for $k\in \N$ and $m>k$.
    Let $\zeta>0$ be fixed by the assumption of the lemma.
    Applying this interpolation inequality for $\psi =D_{h,x}^Qv_\eta$ in a ball $B_{\rho/4}(x)$ at a fixed time $t\in I_r$ where $\rho=x_d \in (0,1)$, and using $\| D_{h,x}^Qv_\eta \|_{L^\infty(B_{\rho/2}(x))}\leq c\rho^\gamma$ from the assumption and $D_{h,x}^Qv_\eta =0$ on $\{ x_d=0\}$, as well as \eqref{eq:Decay-DmDQv}, yields
    \begin{equation}\label{eq:higher-interior-est-case-P-zero}
        \|D_x^k D_{h,x}^Qv_\eta \|_{L^\infty(B_{\rho/4}(x))} \le c_m \rho^{\frac{k(s-m-Q)}{m}} \rho ^{\left(1-\frac{k}{m}\right)\gamma} + c \rho^{-k}\rho^\gamma \le c \rho^{\gamma-k-\zeta}
    \end{equation}
    for $k\in \N$ and $m$ large enough, since
    \begin{equation*}
        \frac{k(s-Q-\gamma)}{m}\to0\qquad\text{as }m\to\infty .
    \end{equation*}
    For $k=1$ and $k=2$, this proves the first two statements in \eqref{eq:higher-interior-estimates} in the case $P=0$.

    Now, let us consider the case $P>0$.
    Recall that for $t\in I_R$ and $\rho =x_d \in (0,R)$, we have by the estimate for $P=0$
    \begin{equation*}
        \| D^m_x \Delta _{\tau ,t} D_{\tau ,t}^PD_{h,x}^Qv_\eta (t,\cdot ) \| _{L^\infty (B_{\rho /2}(x))} \leq c_m | \tau | ^{-P} \rho ^{\gamma -m -\zeta } 
    \end{equation*}
    for all $m\in \N$.
    Furthermore, by the assumption $v_\eta \in \mathcal{C}^\gamma _{\mathrm{tang},p,q}(I_r\times \R^d )$, we get
    \begin{equation*}
        \| \Delta _{\tau ,t} D_{\tau ,t}^PD_{h,x}^Qv_\eta (t,\cdot )\| _{L^\infty (B_{\rho /2}(x))} \leq c \min \{ \rho ^\gamma , | \tau | ^{\gamma /(2s)}\} .
    \end{equation*}
    Fix $k\in\{1,2\}$ and choose $m > k+2skP/\min\{ \gamma, \zeta\}$.
    If $|\tau | \leq  \rho ^{2s}$, then the interpolation inequality above gives
    \begin{align*}
        \| D^k_x \Delta _{\tau ,t} D_{\tau ,t}^PD_{h,x}^Qv_\eta (t,\cdot ) \| _{L^\infty (B_{\rho /4}(x))} & \leq c_m\rho^{(\gamma-m-\zeta)k/m}|\tau|^{\gamma/(2s)-(P+\gamma/(2s))k/m}+c_m\rho^{-k}|\tau|^{\gamma/(2s)} \\
        &\leq c_m\rho^{\gamma-k-(2sP+\zeta)k/m}+c_m\rho^{\gamma-k}\leq c\rho^{\gamma-k-\zeta}.
    \end{align*}
    If $|\tau | >  \rho ^{2s}$, then the interpolation inequality also implies
    \begin{align*}
        \| D^k_x \Delta _{\tau ,t} D_{\tau ,t}^PD_{h,x}^Qv_\eta (t,\cdot ) \| _{L^\infty (B_{\rho /4}(x))} & \leq c_m\rho^{\gamma-k-\zeta k/m }|\tau |^{-Pk/m}+c_m\rho^{\gamma -k} \\
        &\leq c_m\rho^{\gamma-k-(2sP+\zeta ) k/m}+c_m\rho^{\gamma-k}\leq c\rho^{\gamma-k-\zeta}.
    \end{align*}
    Hence, we have shown that
    \begin{equation*}
        |\Delta _{\tau ,t} ^{\lceil P\rceil +1}  D_{h,x}^Q D_x^kv_\eta (t,x )| \leq c x_d^{\gamma -k-\zeta } | \tau | ^P.
    \end{equation*}
    Note that for $P=p\notin\Z$, the characterization of Hölder spaces by higher order differences (see e.g. \cite[(H.6) on p.185]{FernandezReal2022} for $P\in (0,1)$ or \cite[Section 2]{Andersson1997} for larger $P$), together with the already shown estimate for $P=0$ (see \eqref{eq:higher-interior-est-case-P-zero}), implies $\| D_{h,x}^Q D_x^kv_\eta(\cdot,x)\|_{C^p(I_R)}\leq c x_d^{\gamma -k-\zeta }$.
    Hence, we conclude
    \begin{equation}\label{eq:first-two-interior-higher-regularity-results}
        x_d^{1-\gamma +\zeta}\nabla _x v_\eta , \quad x_d^{2-\gamma +\zeta}D^2 _x v_\eta   \in \mathcal{L}^\infty _{\mathrm{tang},p,q}(Q_{3R/4}^+),
    \end{equation}
    which proves the first two statements in \eqref{eq:higher-interior-estimates}.
    Here we have used that time and tangential spatial shifts leave $x_d$ unchanged.

    Finally, let us prove the third statement in \eqref{eq:higher-interior-estimates}.
    For the third statement, the interpolation does not work as above since we cannot control arbitrarily high time derivatives.
    Instead, we will use the equation for $V:=D_{\tau ,h} ^{P,Q}v_\eta$ from the proof of \autoref{Lem:Improvement-tang-reg-v} and rewrite it in terms of $\partial_t V$ and then compute pointwise how the other terms behave at the boundary, using that we already know \eqref{eq:first-two-interior-higher-regularity-results} and the estimates from the induction steps before.

    For the time-derivative estimate, we consider those $(t,x),\tau,h$ for which all points entering $D_{\tau,h}^{P,Q}v_\eta(t,x)$ lie in $Q_{R/2}^+$.
    Using that $F \geq c > 0$, and the equation for $V$ (see \eqref{eq:equation-for-V}), we obtain
    \begin{align*}
        c |\partial _t V| & \leq \left| D_{\tau,h}^{P,Q}g \right| + \left| B \cdot \nabla V \right| + c\sum _{i+j>0} \left| \mu _{i,j} \partial_t M_{i,j} \right| \\
        &\qquad + c\sum _{i+j>0} \left| \nu _{i,j} \cdot \nabla_x N_{i,j} \right| +\left| \mathcal{L}[\mathcal{K}](V) \right| +c\sum_{i+j>0} \left|\mathcal{L}[ I_{i,j}(t,x,y)](f_{i,j}) \right| 
    \end{align*}
    with $f_{i,j} ,\mu _{i,j}, \nu _{i,j}, I_{i,j}, \mathcal{K}$ defined as above in the proof of \autoref{Lem:Improvement-tang-reg-v}.

    The first term $|D_{\tau,h}^{P,Q}g|\leq c$ is uniformly bounded by \autoref{Lem:Flattend-equation-v}.
    By \eqref{eq:first-two-interior-higher-regularity-results} and the boundedness of $B$, we have
    \begin{equation*}
        \left| B(t,x) \cdot \nabla V \right| \leq c (x_d)_+^{\gamma -1-\zeta} \le c (x_d)_+^{-2s+\gamma -\zeta} 
    \end{equation*}
    since $s>1/2$.
    The terms involving $\mu_{i,j}$ and $M_{i,j}$ are also bounded by $c(x_d)_+^{-2s+\gamma-\zeta}$ since $\mu_{i,j}$ is uniformly bounded by \autoref{Cor:properties-diff-quot-flattening}(i) and $|\partial_t M_{i,j}| \leq c(x_d)_+^{-2s+\gamma-\zeta}$ by the assumption \eqref{eq:Assumptions-higher-int-time-reg-tang-v}.

    Similarly, $|\nu_{i,j}\cdot\nabla_x N_{i,j}|\leq c(x_d)_+^{-2s+\gamma-\zeta}$ by \autoref{Cor:properties-diff-quot-flattening}(i) and \eqref{eq:first-two-interior-higher-regularity-results}.

    It remains to bound the terms with the nonlocal operators.
    We will only show
    \begin{equation}\label{eq:oper-LIij-pointwise-bound}
        \left| \mathcal{L}[I_{i,j}(t,x,y)](f_{i,j})(t,x) \right| \leq c(x_d)_+^{-2s+\gamma-\zeta} 
    \end{equation}
    since the term $|\mathcal{L}[\mathcal{K}](V)|$ can be treated  in the same way.
    We fix $t$ and suppress it from the notation.
    First, let us separate the integral into a near field and a far field part
    \begin{align*}
        |\mathcal{L}[ I_{i,j} (x,y)] (f_{i,j})| & \leq \frac 12 \left| \pv \int_{ B_{c_0 \rho}} (2f_{i,j}(x)-f_{i,j}(x+y) - f_{i,j}(x-y)) I_{i,j}(x,x+y) \d y \right| \\
        & \qquad + \frac 12 \left| \pv \int_{ B_{c_0\rho}} (f_{i,j}(x)-f_{i,j}(x-y)) (  I_{i,j}(x,x-y)- I_{i,j}(x,x+y))\d y \right| \\
        & \qquad +  \left| \int _{\R^d \setminus B_{c_0 \rho}(x)} (f_{i,j}(x)-f_{i,j}(y)) I_{i,j}(x,y) \d y  \right| \\
        & = J_{1} + J_{2} + J_3,
    \end{align*}
    where $\rho =x_d > 0$ and $c_0 \in (0,1/2)$ is the constant from \autoref{Cor:properties-diff-quot-flattening}(v).

    First, note that by the second statement in \eqref{eq:first-two-interior-higher-regularity-results}, we have
    \begin{equation*}
        \| D^2_x f_{i,j} \| _{L^\infty (B_{\rho/2}(x))} \leq  c \rho ^{\gamma -2-\zeta} .
    \end{equation*}
    Hence, for all $y\in B_{c_0 \rho}$, we have $|2f_{i,j}(x)-f_{i,j}(x+y) - f_{i,j}(x-y)| \le c |y|^2 \rho^{\gamma -2-\zeta}$.
    Furthermore, recall that by \autoref{Cor:properties-diff-quot-flattening}(iv), we have $|I_{i,j}(x,y)| \le c |x-y|^{-d-2s}$.
    For $J_1$, we therefore obtain
    \begin{equation*}
        J_1 \leq c \rho^{\gamma -2-\zeta} \int _{B_{c_0 \rho}} |y| ^{2-d-2s}\d y \leq c \rho^{-2s+\gamma -\zeta }.
    \end{equation*}

    Next, we bound $J_3$.
    Note that by \autoref{Cor:properties-diff-quot-flattening}(iv), we have
    \begin{equation*}
        J_3 \le c\int _{\R^d \setminus B_{c_0\rho}(x)} \frac{|f_{i,j}(x) - f_{i,j}(y)|}{|x-y|^{d+2s}} \d y .
    \end{equation*}
    Using the assumption $v_\eta\in\mathcal{C}^\gamma_{\mathrm{tang},p,q}(I_r\times\R^d)$, we obtain by the transformation $y=x+\rho z$
    \begin{align*}
        J_3 &\le c\int _{\R^d \setminus B_{c_0\rho}(x)} \frac{\rho^{\gamma}+|y_d | ^{\gamma}}{|x-y|^{d+2s}} \d y 
        \le c \rho^{\gamma -2s}\int _{\R^d \setminus B_{c_0}} \frac{1+ |1+z_d|^{\gamma}}{|z|^{d+2s} }\d z\le c \rho^{\gamma -2s} \le c \rho^{\gamma -2s-\zeta} ,
    \end{align*}
    since $\gamma<2s$.

    It remains to prove $J_2 \le c \rho^{-2s+\gamma -\zeta}$.
    By \autoref{Cor:properties-diff-quot-flattening}(v), we get
    \begin{equation*}
        |I_{i,j}(x,x-y)- I_{i,j}(x,x+y)| \le c \rho^{-1}|y|^{1-d-2s}, \quad \text{for all } 0<|y| < c_0\rho .
    \end{equation*}
    Together with \eqref{eq:first-two-interior-higher-regularity-results}, this implies
    \begin{align*}
        J_2 \le c \rho^{\gamma -1-\zeta} \int _{B_{c_0\rho}} \rho^{-1}|y| ^{2-d-2s}\d y \leq c \rho^{-2s + \gamma -\zeta} .
    \end{align*}

    This proves \eqref{eq:oper-LIij-pointwise-bound}.
    Hence, we have shown that $|\partial_tV|\leq c(x_d)_+^{-2s+\gamma-\zeta}$, which proves the third statement in \eqref{eq:higher-interior-estimates}.
\end{proof}

\begin{proof}[Proof of \autoref{Thm:Higher-tangential-reg-for-solutions}]
    Let $\eps \in (0,s)$ and choose some $\max\{2s-1,s-\eps \} < \gamma <s$.
    Choose finite partitions $0=p_0 < \dots < p_M=\min\{a-1,\beta\}$ and $0=q_0<\dots < q_N =b-1$, such that $p_1,\dots,p_M,q_1,\dots,q_N\notin\Z$ and $| p_{i+1}- p_{i}| \leq \gamma /(2s)$ and $| q_{i+1}- q_{i}| \leq \gamma$.
    
    Starting from $v_\eta\in C^s_p$ given by \autoref{Lem:Flattend-equation-v}, we will use \autoref{Lem:Improvement-tang-reg-v} to obtain $v_\eta \in\mathcal{C}^\gamma_{\mathrm{tang},p_i,q_j}$ by induction on $i+j$.
    At each step we will choose a smaller cut-off function so that the global assumptions (see \eqref{eq:Assumptions-improvement-tang-reg-v}) in \autoref{Lem:Improvement-tang-reg-v} are satisfied by the step before.
    This proves $ v\in\mathcal{C}^{s-\eps }_{\mathrm{tang},p_M,q_N}(Q_\rho) $.

    To obtain \eqref{eq:higher-int-reg-in-Theorem-for-equations}, we will use a similar induction argument together with \autoref{Lem:Higher-int-reg-tang-for-v}.
    With $\zeta = \gamma -s + \eps >0$, this induction yields
    \begin{equation}\label{eq:higher-int-reg-after-induction}
        x_d^{1-s+\eps }\nabla_xv,\quad x_d^{s+\eps }\partial_tv\in\mathcal{L}^\infty_{\mathrm{tang},p_M,q_N}(Q_\rho^+).
    \end{equation}
    Note that this immediately implies $x_d^{2s+\eps} \partial _t \big( v/x_d^s \big) \in \mathcal{L}^\infty_{\mathrm{tang},p_M,q_N}(Q_\rho^+)$ since $\partial _t$ does not act on $x_d^{-s}$.
    Similarly, we obtain $x_d^{1+\eps} \partial _{x_i} \big( v/x_d^s \big) \in \mathcal{L}^\infty_{\mathrm{tang},p_M,q_N}(Q_\rho^+)$ for all $i\in \{ 1, \dots , d-1\}$.
    For $\partial _d=\partial _{x_d}$, we get for all $0\leq p \leq \min \{ a-1,\beta \}$ and all $0\leq q \leq b-1$
    \begin{align*}
        \left| D_{\tau ,h}^{p,q} \partial_d \left( \frac{v}{x_d^{s}} \right) \right| \leq s \left|   \left( \frac{D_{\tau ,h}^{p,q} v}{x_d^{s+1}} \right) \right| + \left|   \left( \frac{D_{\tau ,h}^{p,q} \partial _d v}{x_d^{s}} \right) \right| \leq c x_d ^{-1-\eps},
    \end{align*}
    where for the first summand, we have used $ v\in\mathcal{C}^{s-\eps }_{\mathrm{tang},p,q}$ and for the second summand, we have used \eqref{eq:higher-int-reg-after-induction}.
    This proves \eqref{eq:higher-int-reg-in-Theorem-for-equations}.
\end{proof}

\begin{Remark}\label{Rem:Assum-Kphi-Cinfty}
    The assumption $K\in C^\infty(\Sph^{d-1})$ and the spatial smoothness assumption of $\tilde{g}$ and $\mathcal{T}_\eta $ in \autoref{Thm:Higher-tangential-reg-for-solutions} are only used in the proof of \autoref{Lem:Higher-int-reg-tang-for-v} to justify the interpolation argument with arbitrarily high spatial interior estimates.
    These assumptions are far from optimal.
    They could be relaxed by proving an interior Schauder estimate for \eqref{eq:equation-for-V} of order $2s+\eps$, which would also control the one time derivative needed for the result in \eqref{eq:higher-int-reg-in-Theorem-for-equations}.
    Since for our main result (\autoref{thm:main-regularity}), we have to assume $K\in C^\infty(\Sph^{d-1})$ and $\varphi\in C_c^\infty(\R^d)$, we keep the present shorter proof.
\end{Remark}

\section{A regularity estimate for a nonlocal equation in the half-line}\label{sec:half-line-estimate}

Throughout this section we write $x=(x',r)\in\R^{d-1}\times\R$, where $r=x_d$. Moreover, we denote by $(-\Delta_r)^s$ the one-dimensional fractional Laplacian acting on $r$.

The following result analyzes the boundary regularity for solutions $U$ to a nonlocal equation in $r$ up to $r = 0$. It shows a sharp gain of half a derivative in time for $U/r^s$ and its tangential derivatives. This result will be the key ingredient in obtaining the endpoint regularity of the free boundary in time in \autoref{Thm:localized-sol-tail-free-boundary-regularity}.

\begin{Proposition}\label{lem:endpoint}
Let $s\in(1/2,1)$, $\beta\ge2$ with $\beta+1/2\notin\mathbb Z$, and
$M\in\mathbb N_0$. Let $\alpha,\gamma$ satisfy
\[
 1-s<\gamma<s,\qquad \frac{1-\gamma}{2s}<\alpha<\frac12 .
\]

Let $U$ be a solution to
\begin{equation}\label{eq:ep-global}
 \begin{cases}
 A(t,x')\partial_t U+(-\Delta_r)^s U
 =B(t,x')\partial_r U+H(t,x',r)
 &\text{in }\R\times\R^{d-1}\times(0,\infty),\\
 U=0&\text{in }\R\times\R^{d-1}\times(-\infty,0]
 \end{cases}
\end{equation}
with $\supp U \subset (-1,1) \times B_1$ satisfying for some $\eps > 0$ and every $|m| \le M$
\begin{align*}
    \partial_{x'}^m U \in C(\R \times \R^{d-1} \times [0,\infty)) \cap C^{2s+\eps}_{r,loc}(\R \times \R^d_+) \cap C^1_{t,loc}(\R \times \R^d_+).
\end{align*}

Suppose that $0<c\le A\le C$ and that, for every $|m|\le M$,
\begin{align}
 &\|\partial_{x'}^m A\|_{C_t^{\beta-1}}
 +\|\partial_{x'}^m B\|_{C_t^{\beta-1+\alpha}}
 +\|\partial_{x'}^m H\|_{C_t^{\beta-1}}
 \le C_m,\label{eq:ep-hyp-data}\\
 &\|\partial_{x'}^m U\|_\infty+\|\partial_t \partial_{x'}^m U\|_{C_t^{\beta-2}}
 +\|r^{1-\gamma}\partial_r \partial_{x'}^m U\|_{C_t^{\beta-2+\alpha}}
 \le C_m .\label{eq:ep-hyp-sol}
\end{align}

Then it holds
\begin{equation}\label{eq:ep-conclusion}
 \left\|\partial_{x'}^m\left(\frac{U}{r^s}\right)\right\|_
 {C_t^{\beta-1/2}(\R\times\R^d_+)} \le C'_m\qquad (|m|\le M).
\end{equation}
Here $C'_m$ depends only on $d,s,\beta,\alpha,\gamma,c,C$, and the constants $C_j$ for $j\le m$.
\end{Proposition}

\begin{proof}
We write $g_m:=\partial_{x'}^m U$ and denote 
$\Delta_\delta f(t)=f(t+\delta)-f(t)$. We take
\begin{align*}
    N=\left\lceil\beta-\tfrac12\right\rceil .
\end{align*}
Since $\beta+1/2\notin\mathbb Z$, we have
$N>\beta-1/2>\beta-1+\alpha$.
We fix a small $\kappa\in(0,1)$, to be chosen below, and, for $0<h\le1$,
we set $\delta=\kappa h$ and
\begin{align*}
    W_{h,m}(t,x',r)
    := h^{-\beta}(\Delta_{\kappa h}^N g_m)(ht,x',h^{1/(2s)}r).
\end{align*}
Notice that
\begin{align}
\label{eq:ep-normalization}
    \frac{W_{h,m}(t,x',r)}{r^s} = h^{1/2-\beta} \frac{(\Delta_{\kappa h}^N g_m)(ht,x',h^{1/(2s)}r)}{(h^{1/(2s)}r)^s} = h^{1/2-\beta}\Delta_{\kappa h}^N\left(\frac{g_m}{r^s}\right)(ht,x',h^{1/(2s)}r).
\end{align}
We will prove by induction on $|m|$ that, uniformly for $0<h\le1$,
\begin{align}
    \label{eq:ep-induction}
    |W_{h,m}(t,x',r)|+|\partial_t W_{h,m}(t,x',r)|
    &\le C'_m r^s, \qquad  |\partial_r W_{h,m}(t,x',r)|
    &\le C'_m(r^{s-1}+r^s)
\end{align}
for all $(t,x',r)\in\R\times\R^d_+$.

Note that due to \eqref{eq:ep-normalization}, the first estimate in \eqref{eq:ep-induction} implies
\begin{align*}
    \left\|\Delta_{\kappa h}^N \left(\frac{g_m}{r^s}\right)\right\|_{L^\infty(\R \times \R^{d}_+)} \le C'_m h^{\beta-1/2}.
\end{align*}
As we will see below, this implies the desired result. The other two claims in \eqref{eq:ep-induction} are needed to keep the induction going.

We fix $m$ and assume that \eqref{eq:ep-induction} holds true for $m' < m$. The proof of \eqref{eq:ep-induction} is split into several steps.

\medskip
\textbf{Step 1.} First, we derive an equation for the rescaled increments $W_{h,m}$.

Set $A_h(t,x'):=A(ht,x')$ and $B_h(t,x'):=B(ht,x')$.
We claim that
\begin{align}
    \label{eq:ep-rescaled}
    \left\{
    \begin{alignedat}{2}
        A_h\partial_t W_{h,m}+(-\Delta_r)^s W_{h,m}
        &=h^{1-\frac{1}{2s}}B_h\partial_r W_{h,m}+G_{h,m}
        &\qquad&\text{in }\R\times\R^d_+,\\
        W_{h,m}&=0
        &&\text{in }\R\times\R^d_-,
    \end{alignedat}
    \right.
\end{align}
where the following estimates hold uniformly for $0<h\le1$,
\begin{align}
    c\le A_h\le C,\qquad
    &\|\partial_{x'}^j A_h\|_{C_t^{\beta-1}(\R\times\R^{d-1})}
    +\|\partial_{x'}^j B_h\|_{C_t^{\beta-1+\alpha}(\R\times\R^{d-1})}
    \le C_j     \quad \forall |j|\le M,
    \label{eq:ep-scaled-coeff}\\
    &|G_{h,m}(t,x',r)|\le D_m(r^{\gamma-1}+r^s)
    \quad\text{in }\R\times\R^d_+.
    \label{eq:ep-scaled-source}
\end{align}
Here $D_m\ge1$ depends on $C_{m'}'$ for $m' < m$.

In what follows, we denote by $C$ a constant that is independent
of $m,h,\kappa$.

Note that the estimates in \eqref{eq:ep-scaled-coeff} follow immediately from \eqref{eq:ep-hyp-data} and $h\le1$.
To derive the equation in \eqref{eq:ep-rescaled}, we differentiate \eqref{eq:ep-global} in the tangential directions and obtain
\begin{align*}
    A\partial_t g_m+(-\Delta_r)^s g_m
    = B\partial_r g_m &+\partial_{x'}^m H\\
    &+\sum_{0<j\le m}\binom mj
    \left(\partial_{x'}^j B\,\partial_r g_{m-j}
    -\partial_{x'}^j A\,\partial_t g_{m-j}\right).
\end{align*}

Next, note that by the definition of $W_{h,m}$,
\begin{align*}
    \partial_t W_{h,m}(t,x',r)
    &= h^{1-\beta}(\Delta_{\kappa h}^N\partial_t g_m)
    (ht,x',h^{1/(2s)}r),\\
    (-\Delta_r)^s W_{h,m}(t,x',r)
    &= h^{1-\beta}(\Delta_{\kappa h}^N(-\Delta_r)^s g_m)
    (ht,x',h^{1/(2s)}r),\\
    h^{1-\frac1{2s}}\partial_r W_{h,m}(t,x',r)
    &= h^{1-\beta}(\Delta_{\kappa h}^N\partial_r g_m)
    (ht,x',h^{1/(2s)}r).
\end{align*}

Hence, by applying the operator $h^{1-\beta}\Delta_{\kappa h}^N$
to the equation for $g_m$ above and rescaling, we obtain
\begin{align*}
    A_h\partial_t W_{h,m}+(-\Delta_r)^s W_{h,m}
    &=h^{1-\frac1{2s}}B_h\partial_r W_{h,m}+G_{h,m},
\end{align*}
where $G_{h,m}=\sum_{l=1}^4 G_{h,m}^{(l)}$ and
\begin{align*}
    G_{h,m}^{(1)}
    &:=h^{1-\beta}\Delta_{\kappa h}^N
    (\partial_{x'}^m H)(ht,x',h^{1/(2s)}r),\\
    G_{h,m}^{(2)}
    &:=-h^{1-\beta}\sum_{0 \le j\le m}\binom mj
    \Big(\Delta_{\kappa h}^N
    (\partial_{x'}^j A\,\partial_t g_{m-j}) -\partial_{x'}^j A\,\Delta_{\kappa h}^N\partial_t g_{m-j}\Big)
    (ht,x',h^{1/(2s)}r),\\
    G_{h,m}^{(3)}
    &:=h^{1-\beta}\sum_{0 \le j\le m}\binom mj
    \Big(\Delta_{\kappa h}^N
    (\partial_{x'}^j B\,\partial_r g_{m-j}) -\partial_{x'}^j B\,\Delta_{\kappa h}^N\partial_r g_{m-j}\Big)
    (ht,x',h^{1/(2s)}r),\\
    G_{h,m}^{(4)}
    &:=\sum_{0<j\le m}\binom mj
    \left(h^{1-\frac1{2s}}\partial_{x'}^j B_h\,
    \partial_r W_{h,m-j}
    -\partial_{x'}^j A_h\,\partial_t W_{h,m-j}\right).
\end{align*}
Here we used the identities
\begin{align*}
    &h^{1-\beta}\Delta_{\kappa h}^N
    (A\partial_t g_m)(ht,x',h^{1/(2s)}r)\\
    &\quad=A_h\partial_t W_{h,m}+h^{1-\beta}
    \left(\Delta_{\kappa h}^N(A\partial_t g_m)
    -A\Delta_{\kappa h}^N\partial_t g_m\right)
    (ht,x',h^{1/(2s)}r)
\end{align*}
and
\begin{align*}
    &h^{1-\beta}\Delta_{\kappa h}^N
    (B\partial_r g_m)(ht,x',h^{1/(2s)}r)\\
    &\quad=h^{1-\frac1{2s}}B_h\partial_r W_{h,m}+h^{1-\beta}
    \left(\Delta_{\kappa h}^N(B\partial_r g_m)
    -B\Delta_{\kappa h}^N\partial_r g_m\right)
    (ht,x',h^{1/(2s)}r),
\end{align*}
as well as the analogous identities for the terms involving lower
tangential derivatives.

It remains to establish \eqref{eq:ep-scaled-source}.
For this, recall that, for $u\ge0$, $0\le l\le N$ and $0<{\kappa h}\le1$,
\begin{align}
    \|\Delta_{\kappa h}^l f\|_{L^\infty(\R)}
\le C(\kappa h)^{\min\{l,u\}}\|f\|_{C_t^u(\R)}.
    \label{eq:ep-difference-bound}
\end{align}
Thus, by the discrete product rule
\eqref{eq:Product-rule-finite-differences}, for $1\le b\le N$,
we obtain
\begin{align}
    \label{eq:ep-comm}
    \begin{split}
    \|\Delta_{\kappa h}^N(af)-a\Delta_{\kappa h}^N f\|_{L^\infty(\R)} &\le C\sum_{l=1}^N
    \|\Delta_{\kappa h}^l a\|_{L^\infty(\R)}
    \|\Delta_{\kappa h}^{N-l}f\|_{L^\infty(\R)} \\
    &\le C(\kappa h)^b
    \|a\|_{C_t^b(\R)}\|f\|_{C_t^{b-1}(\R)},
\end{split}
\end{align}
where in the last inequality we used that for any $1\le l\le N$,
\begin{align*}
    \min\{l,b\}+\min\{N-l,b-1\}\ge b.
\end{align*}

We now estimate the four terms in $G_{h,m}$.
Since $N>\beta-1$, by \eqref{eq:ep-hyp-data} and
\eqref{eq:ep-difference-bound}, we have
\begin{align*}
    \|G_{h,m}^{(1)}\|_{L^\infty(\R\times\R^d_+)}
    &\le C h^{1-\beta}(\kappa h)^{\beta-1}
    \|\partial_{x'}^m H\|_{C_t^{\beta-1}(\R\times\R^d_+)}
    \le C_m.
\end{align*}

For the second term, we apply \eqref{eq:ep-comm} with $b=\beta-1$.
By \eqref{eq:ep-hyp-data} and \eqref{eq:ep-hyp-sol}, we obtain
\begin{align*}
    \|G_{h,m}^{(2)}\|_{L^\infty(\R\times\R^d_+)}
    &\le C h^{1-\beta}(\kappa h)^{\beta-1}
    \sum_{j\le m}\binom mj
    \|\partial_{x'}^j A\|_{C_t^{\beta-1}(\R\times\R^{d-1})} 
    \|\partial_t g_{m-j}\|_{C_t^{\beta-2}(\R\times\R^d_+)}
    \le C_m.
\end{align*}
Similarly, for the third term, we apply \eqref{eq:ep-comm} with
$b=\beta-1+\alpha<N$.
Using \eqref{eq:ep-hyp-data} and the third estimate in
\eqref{eq:ep-hyp-sol}, we obtain
\begin{align*}
    |G_{h,m}^{(3)}(t,x',r)| \le C_m h^{1-\beta}(\kappa h)^{\beta-1+\alpha}
    (h^{1/(2s)}r)^{\gamma-1} \le C_m h^{\alpha+\frac{\gamma-1}{2s}}r^{\gamma-1} \le C_m r^{\gamma-1},
\end{align*}
where we used $\alpha>(1-\gamma)/(2s)$.

Finally, we estimate $G_{h,m}^{(4)}$. First, we note that $G_{h,0}^{(4)}=0$. For $|m|>0$, all the terms in $G_{h,m}^{(4)}$ involve
derivatives of $W_{h,m-j}$ with $|m-j|<|m|$.
Thus, by the induction hypothesis \eqref{eq:ep-induction},
\eqref{eq:ep-scaled-coeff}, and $h^{1-\frac1{2s}}\le1$, we have
\begin{align*}
    |G_{h,m}^{(4)}(t,x',r)|
    &\le D_m(r^{s-1}+r^s)
    \qquad\text{in }\R\times\R^d_+.
\end{align*}
Combining the above estimates and using that
$1+r^{s-1}\le2(r^{\gamma-1}+r^s)$ for $r>0$, since $\gamma<s$,
we obtain \eqref{eq:ep-scaled-source}, as desired.

\medskip
\textbf{Step 2.} Recall that our goal is to show \eqref{eq:ep-induction}, namely that $|W_{h,m}| \le C r^s$. The main difficulty is that this property is in general false for solutions to 
\eqref{eq:ep-rescaled}--\eqref{eq:ep-scaled-coeff}--\eqref{eq:ep-scaled-source}, since $A r_+^s$ would be a solution for any $A \ge 1$ if $B_h=G_{h,m}=0$. Hence, we need to exploit the additional information that the functions $W_{h,m}$ and $W_{2h,m}$ are related, since they are obtained from the same function $g_m$. The main goal of this step is therefore to show that there exist some $\lambda \in (0,1)$ and $h_0 \in (0,1/2)$ such that for all $h \in (0,h_0)$, it holds
\begin{align}
\label{eq:ep-contraction}
    M_{h,m} \le \lambda M_{2h,m} + C_m, \qquad \text{where} \qquad  M_{h,m}:= \left\|\frac{W_{h,m}}{r^s}\right\|_{L^\infty(\R\times\R^d_+)},
\end{align}
where the choices of $h_0,\lambda$ are independent of $m$. From there, we will deduce \eqref{eq:ep-induction} by a standard iteration argument once we show that $M_{h,m} < \infty$. We proceed in several substeps.

\medskip
\textbf{Step 2.1.}  First, for $0<h\le1/2$, we use the identity
\begin{align}
\label{eq:ep-identity}
    \Delta_{2\kappa h}^N f(t)
    &=\sum_{j=0}^N\binom Nj\Delta_{\kappa h}^N f(t+j\kappa h),
\end{align}
which gives
\begin{align*}
2^\beta W_{2h,m}(t/2,x',2^{-1/(2s)}r) &=h^{-\beta}
(\Delta_{2\kappa h}^N g_m)
(ht,x',h^{1/(2s)}r)\\
&=h^{-\beta}\sum_{j=0}^N\binom Nj
(\Delta_{\kappa h}^N g_m)
(ht+j\kappa h,x',h^{1/(2s)}r)\\
&=\sum_{j=0}^N\binom Nj
W_{h,m}(t+j\kappa,x',r).
\end{align*}
Next, we subtract $2^N W_{h,m}(t,x',r)$ from both sides,
divide by $2^N r^s$, and obtain
\begin{align}
\label{eq:ep-finite-difference-comparison}
  \frac{|W_{h,m}(t,x',r)|}{r^s} \le 2^{\beta-1/2-N}M_{2h,m} +\frac1{2^N}\sum_{j=0}^N\binom Nj
\frac{|W_{h,m}(t+j\kappa,x',r)-W_{h,m}(t,x',r)|}{r^s}.  
\end{align}
Here we used $(2^{-1/(2s)}r)^s=2^{-1/2}r^s$. Note that $2^{\beta-1/2-N} < 1$. Thus, to prove \eqref{eq:ep-contraction}, it suffices to control the second summand in \eqref{eq:ep-finite-difference-comparison}.

More precisely, we claim that for some $a_0\in(0,1)$ independent of
$h,\kappa,m$ we have
\begin{align}
    M_{h,m}
    &\le (1+Ch^{1-\frac1{2s}})S_{h,m}+CD_m, \qquad \text{where} \qquad S_{h,m} := \left\|\frac{W_{h,m}}{r^s}\right\|_{L^\infty(\R\times\R^{d-1} \times (a_0,\infty))}
    \label{eq:ep-barrier}
\end{align}
for $0<h\le1$, and that for some $\xi>0$ and all $j=0,\ldots,N$,
\begin{align}
    |W_{h,m}(t+j\kappa,x',r)-W_{h,m}(t,x',r)|
    &\le C\kappa^\xi(M_{h,m}+D_m)r^s
    \qquad\text{for }r\ge a_0,
    \label{eq:ep-osc}
\end{align}
provided $\kappa$ is sufficiently small.

Assuming \eqref{eq:ep-barrier} and \eqref{eq:ep-osc} for the moment, we first explain how to derive \eqref{eq:ep-contraction}. First, note that by \eqref{eq:ep-barrier}, we have $M_{h,m}<\infty$ for each fixed $h$, since $S_{h,m}<\infty$ by the boundedness of $g_m$.
Moreover, applying \eqref{eq:ep-osc} in
\eqref{eq:ep-finite-difference-comparison}, we obtain
\begin{align}
    S_{h,m}
    &\le 2^{\beta-1/2-N}M_{2h,m}
    +C\kappa^\xi(M_{h,m}+D_m).
    \label{eq:ep-doubling}
\end{align}
Using \eqref{eq:ep-barrier}, we deduce
\begin{align*}
    M_{h,m}
    &\le (1+Ch^{1-\frac1{2s}})
    \left(2^{\beta-1/2-N}M_{2h,m}
    +C\kappa^\xi(M_{h,m}+D_m)\right)+CD_m.
\end{align*}
Collecting the terms involving $M_{h,m}$, we obtain
\begin{align*}
    \left(1-C(1+Ch^{1-\frac1{2s}})\kappa^\xi\right)M_{h,m}
    &\le (1+Ch^{1-\frac1{2s}})2^{\beta-1/2-N}M_{2h,m}+CD_m.
\end{align*}
Since $2^{\beta-1/2-N}<1$ and $1-1/(2s)>0$, we can first choose $\kappa>0$ and then $h_0\in(0,1/2)$ sufficiently small, such that
for some $\lambda\in(0,1)$, the estimate \eqref{eq:ep-contraction} holds true, as desired. Note that the choices of $\kappa,h_0,\lambda$ are independent of $m$.
It remains to prove \eqref{eq:ep-barrier} and \eqref{eq:ep-osc}.

\medskip
\textbf{Step 2.2.} The goal of this step is to establish \eqref{eq:ep-barrier} with the help of a barrier argument. Let us first choose $s<b<2s+\gamma-1$, which is possible since
$s+\gamma>1$. 

Let $\chi\in C^\infty(\R)$ be such that
$0\le\chi\le1$, $\chi=1$ in $(-\infty,1/4]$, and
$\chi=0$ in $[1/2,\infty)$. We define the following barrier function
\begin{align*}
    Q(r):=\chi(r)\big(r_+^s-r_+^b\big)+1-\chi(r).
\end{align*}
Then, by construction we have $Q=0$ for $r\le0$, $Q(r)=r^s-r^b$ for $r\in(0,1/4)$,
and $Q=1$ for $r\ge1/2$. Moreover, since $b>s$, we have
\begin{align}
\label{eq:Q-bound}
    0<Q(r)\le Cr^s\qquad\text{for all }r>0.
\end{align}

Moreover, we claim that there is $a_0 > 0$ sufficiently small, such that
\begin{align}
\label{eq:Q-fl-claim}
    (-\Delta_r)^s Q-h^{1-\frac1{2s}}B_h Q' \ge 1+r^{\gamma-1} \quad \text{in } \R\times\R^{d-1}\times(0,a_0).
\end{align}

To prove it, note that since $Q(r)=r_+^s-r_+^b$ for $r\le1/4$ and $b<2s$, we have for $0<r<1/8$
\begin{align*}
    \left|(-\Delta_r)^s  \big(Q-r_+^s+r_+^b\big)(r)\right|\le C\int_{1/4}^\infty
    \frac{1+z^b}{|r-z|^{1+2s}} \d z \le C.
\end{align*}
Consequently, by \cite[Lemmas 2.2 and 2.3]{RosOton2016a}, we have
\begin{align*}
    (-\Delta_r)^s Q(r)\ge c_b r^{b-2s}-C \quad\text{for }0<r<1/8.
\end{align*}
Moreover, since $b>s$, we have
\begin{align*}
    |Q'(r)|=|sr^{s-1}-br^{b-1}|
    \le Cr^{s-1}
    \qquad\text{for }0<r<1/8.
\end{align*}
Thus, using \eqref{eq:ep-scaled-coeff} and that $h^{1-\frac1{2s}}\le1$, we obtain after choosing $a_0\in(0,1/8)$ sufficiently small,
\begin{align*}
    (-\Delta_r)^s Q-h^{1-\frac1{2s}}B_h Q' \ge c_b r^{b-2s}-C(1+r^{s-1}) \ge1+r^{\gamma-1} \quad \text{ in } \R\times\R^{d-1}\times(0,a_0),
\end{align*}
since $b-2s<\gamma-1<s-1<0$. This proves \eqref{eq:Q-fl-claim}.

Now, for sufficiently large $C_1,C_2>0$, we consider the barrier
\begin{align*}
    \overline W(r)
    :=& r_+^s \left\|\frac{W_{h,m}}{r^s}\right\|_
    {L^\infty(\R\times\R^{d-1}\times(a_0,\infty))}  + Q(r) \left(C_1 D_m+C_2 h^{1-\frac1{2s}}
    \left\|\frac{W_{h,m}}{r^s}\right\|_
    {L^\infty(\R\times\R^{d-1}\times(a_0,\infty))}\right).
\end{align*}

By construction of $\overline W$, we have
\begin{align*}
    \overline W(r)\ge |W_{h,m}(t,x',r)|
    \qquad\text{for all }r\notin(0,a_0).
\end{align*}
Moreover, in $\R\times\R^{d-1}\times(0,a_0)$ we have
\begin{align*}
    (-\Delta_r)^s\overline W
    &-h^{1-\frac1{2s}}B_h\overline W'\\
    &\ge
    -Ch^{1-\frac1{2s}}
    \left\|\frac{W_{h,m}}{r^s}\right\|_
    {L^\infty(\R\times\R^{d-1}\times(a_0,\infty))}
    r^{s-1}\\
    &\quad+
    \left(C_1D_m+C_2h^{1-\frac1{2s}}
    \left\|\frac{W_{h,m}}{r^s}\right\|_
    {L^\infty(\R\times\R^{d-1}\times(a_0,\infty))}
    \right)(1+r^{\gamma-1})\\
    &\ge C_1D_m(1+r^{\gamma-1})
    \ge |G_{h,m}|,
\end{align*}
where we used that $r^{s-1}\le r^{\gamma-1}$ for $0<r<a_0$
and \eqref{eq:ep-scaled-source}, choosing $C_1,C_2$ sufficiently
large.

In particular, by \eqref{eq:ep-rescaled}, we have
\begin{align*}
    \left(A_h\partial_t+(-\Delta_r)^s
    -h^{1-\frac1{2s}}B_h\partial_r\right)
    (\overline W\pm W_{h,m})\ge 0 \quad \text{in } \R\times\R^{d-1}\times(0,a_0).
\end{align*}
Since $W_{h,m}$ has compact support, by the comparison principle applied for each fixed $x'$, we get
\begin{align*}
    |W_{h,m}(t,x',r)|\le\overline W(r)
    \qquad\text{in }\R\times\R^d_+.
\end{align*}
Dividing by $r^s$ and using \eqref{eq:Q-bound}, we conclude \eqref{eq:ep-barrier}.

\medskip
\textbf{Step 2.3.}
The goal of this step is to establish \eqref{eq:ep-osc}, which will follow by using interior estimates for \eqref{eq:ep-rescaled}. In the same way, we will show that
\begin{align}
\label{eq:ep-gradient}
    |\partial_r W_{h,m}(t,x',r)|
    &\le C\left(
    \left\|\frac{W_{h,m}}{r^s}\right\|_{L^\infty(\R\times\R^d_+)}
    +D_m\right)(r^{s-1}+r^s) \quad \text{in } \R\times\R^d_+.
\end{align}
The latter estimate will be used to establish the third claim in \eqref{eq:ep-induction}.

We would like to use the interior estimate of \cite[Theorem~1.3]{FernandezReal2017}, which unfortunately does not directly apply, since the equation considered in their paper does not include any drift terms. However, by a change of variables as in \cite{Silvestre2012}, we can circumvent this issue.

Indeed, fix $(t_0,x',r_0)\in\R\times\R^d_+$ and let $\theta$ and
$\eta$ solve
\begin{align*}
    \theta'(t)&=A_h(\theta(t),x'), &\theta(0)&=t_0,\\
    \eta'(t)&=-h^{1-\frac1{2s}}B_h(\theta(t),x'), &\eta(0)&=0.
\end{align*}
By \eqref{eq:ep-scaled-coeff}, $\theta$ is bi-Lipschitz and
$|\eta(t)|\le C|t|$, uniformly in $h$.

We take $\ell=c_0\min\{1,r_0\}$, where $c_0>0$ is a sufficiently
small constant, and consider the rescaled function
\begin{align*}
    w(t,r):=r_0^{-s}W_{h,m}
    \big(\theta(\ell^{2s}t),x',r_0+\ell r+\eta(\ell^{2s}t)\big).
\end{align*}
Note that since $2s>1$, choosing $c_0$ sufficiently small yields
\begin{align*}
    r_0+\ell r+\eta(\ell^{2s}t)\asymp r_0
    \qquad\text{for }|t|,|r|\le1.
\end{align*}
Thus, by the chain rule  and the scaling properties of $(-\Delta_r)^s$, and \eqref{eq:ep-rescaled}, we obtain (see \cite{Silvestre2012})
\begin{align}
    \label{eq:ep-no-drift}
    \partial_t w+(-\Delta_r)^s w
    &=\ell^{2s}r_0^{-s}G_{h,m}
    \big(\theta(\ell^{2s}t),x',r_0+\ell r+\eta(\ell^{2s}t)\big) \quad \text{in } (-1,1)\times(-1,1).
\end{align}
Moreover, by \eqref{eq:ep-scaled-source},
\begin{align*}
    &\Vert \ell^{2s}r_0^{-s}G_{h,m}
    \big(\theta(\ell^{2s}t),x',r_0+\ell r+\eta(\ell^{2s}t)\big)\Vert_{L^\infty((-1,1)\times(-1,1))} \\
    &\qquad\qquad\le CD_m\ell^{2s}r_0^{-s}(r_0^{\gamma-1}+r_0^s) \\
    &\qquad\qquad\le CD_m,
\end{align*}
where we used $s+\gamma>1$. Furthermore, using the fact that
$W_{h,m} \equiv 0$ for $r\le0$, we have
\begin{align*}
    |w(t,r)| \le \left\|\frac{W_{h,m}}{r^s}\right\|_{L^\infty(\mathbb R\times\mathbb R^d_+)}
\frac{(r_0+\ell r+\eta(\ell^{2s}t))_+^s}{r_0^s} \le C\left\|\frac{W_{h,m}}{r^s}\right\|_{L^\infty(\R\times\R^d_+)}
    (1+|r|^s)
\end{align*}
in $(-1,1)\times\R$, where we used that
\begin{align*}
    \frac{(r_0+\ell r+\eta(\ell^{2s}t))_+^s}{r_0^s} \le
\left(1+\frac{\ell}{r_0}|r|
+C\frac{\ell^{2s}}{r_0}\right)^s \le (1+C|r|+C)^s \le C(1+|r|^s).
\end{align*}

Applying \cite[Theorem~1.3]{FernandezReal2017} (after a suitable localization) and setting $\xi=(s+1/2)/(2s)$, we obtain, for some $c_1\in(0,1)$,
\begin{align*}
    \|\partial_r w\|_{L^\infty((-c_1^{2s},c_1^{2s})\times(-c_1,c_1))}
    +[w]_{C_t^\xi((-c_1^{2s},c_1^{2s})\times(-c_1,c_1))} \le C\left(
    \left\|\frac{W_{h,m}}{r^s}\right\|_{L^\infty(\R\times\R^d_+)}
    +D_m\right).
\end{align*}
Since
$\partial_r W_{h,m}(t_0,x',r_0)=r_0^s\ell^{-1}\partial_r w(0,0)$ and
$\ell^{-1}\le C(r_0^{-1}+1)$, we obtain \eqref{eq:ep-gradient}.
Similarly,
\begin{align*}
    |W_{h,m}(t_0+z,x',r_0)-W_{h,m}(t_0,x',r_0)| \le C\left(
    \left\|\frac{W_{h,m}}{r^s}\right\|_{L^\infty(\R\times\R^d_+)}
    +D_m\right)r_0^s
    \left(\frac{|z|^\xi}{\ell^{2s\xi}}+\frac{|z|}{\ell}\right)
\end{align*}
whenever $|z|\le c\ell^{2s}$. For $r_0\ge a_0$, we  take $z=j\kappa$, with $j=0,\ldots,N$, and further estimate
\begin{align*}
    \frac{|z|^\xi}{\ell^{2s\xi}}+\frac{|z|}{\ell}\le
\frac{(N\kappa)^\xi}{(c_0a_0)^{2s\xi}}
+\frac{N\kappa}{c_0a_0} \le C\kappa^\xi,
\end{align*}
where we used \(0<\kappa<1\) and \(0<\xi<1\). Altogether, this yields \eqref{eq:ep-osc}.

\medskip
\textbf{Step 3.} Having established \eqref{eq:ep-barrier}, \eqref{eq:ep-osc}, and therefore also \eqref{eq:ep-contraction}, we can now conclude the proof of the first estimate in \eqref{eq:ep-induction}. First, we note that by definition of $W_{h,m}$, we have for $h_0\le h\le1$,
\begin{align*}
    S_{h,m}
    &\le 2^N h_0^{-\beta}a_0^{-s}
    \|g_m\|_{L^\infty(\R\times\R^d_+)}\le C_m.
\end{align*}
Using \eqref{eq:ep-barrier}, we conclude that $M_{h,m}$ is bounded uniformly for $h_0\le h\le1$.
For $0<h<h_0$, choose $k\in\mathbb N$ such that
$2^kh\in[h_0,2h_0)$. Iterating \eqref{eq:ep-contraction} gives
\begin{align*}
    M_{h,m} \le \lambda M_{2h,m} + C D_m \le \lambda^k M_{2^kh,m}+CD_m\sum_{j=0}^{k-1}\lambda^j
    \le C'_m.
\end{align*}
We therefore obtain that for any $h \in (0,1]$,
\begin{align}
    \label{eq:ep-weighted-bound}
    \left\|\frac{W_{h,m}}{r^s}\right\|_{L^\infty(\R\times\R^d_+)}
    &\le C'_m.
\end{align}
This proves the first estimate in \eqref{eq:ep-induction} at order $|m|$.

\medskip
\textbf{Step 4.}
It remains to prove the other two estimates in \eqref{eq:ep-induction} at order $|m|$ and to show that \eqref{eq:ep-weighted-bound} implies the desired result \eqref{eq:ep-conclusion} at order $|m|$.

First, note that by \eqref{eq:ep-normalization} and \eqref{eq:ep-weighted-bound}, it holds for any $h \in (0,1]$,
\begin{align*}
    \left\|\Delta_{\kappa h}^N
    \left(\frac{g_m}{r^s}\right)\right\|_{L^\infty(\R\times\R^d_+)}
    &\le C'_m h^{\beta-1/2}.
\end{align*}
Since $\kappa$ is fixed and $h\in (0,1]$, we get for any $a \in (0, \kappa]$,
\begin{align}
    \left\|\Delta_a^N\left(\frac{g_m}{r^s}\right)\right\|_
    {L^\infty(\R\times\R^d_+)}
    &\le C'_m |a|^{\beta-1/2}.
    \label{eq:ep-final-difference}
\end{align}
Moreover, the boundedness of $g_m/r^s$ follows from the compact support of $U$. Indeed, choose $T>0$ such that
$U=0$ for $|t|\ge T$, and fix $k\in\N$ such that
$2^k\kappa>2T$. Then, for $t\in[-T,T]$, we have
\begin{align*}
    \Delta_{2^k\kappa}^N
    \left(\frac{g_m}{r^s}\right)(t,x',r)
    =(-1)^N\frac{g_m(t,x',r)}{r^s}.
\end{align*}
Thus, by applying the identity \eqref{eq:ep-identity}
and using \eqref{eq:ep-final-difference}, we obtain
\begin{align*}
    \left\|\frac{g_m}{r^s}\right\|_{L^\infty(\R\times\R^d_+)}
    &\le 2^{kN}
    \left\|\Delta_\kappa^N
    \left(\frac{g_m}{r^s}\right)\right\|_
    {L^\infty(\R\times\R^d_+)}
    \le C'_m.
\end{align*}

Since $\beta-1/2\notin\mathbb N$ and
$N>\beta-1/2$, and by the characterization of H\"older spaces via finite differences,
\begin{align*}
    \left\|\frac{g_m}{r^s}\right\|_{C_t^{\beta-1/2}(\R\times\R^d_+)}
    &\le C\left(
    \left\|\frac{g_m}{r^s}\right\|_{L^\infty(\R\times\R^d_+)}
    +\sup_{a \in (0,\kappa] }\frac{\left\|\Delta_a^N(g_m/r^s)\right\|_
    {L^\infty(\R\times\R^d_+)}}{|a|^{\beta-1/2}}\right) \le C'_m,
\end{align*}
which proves \eqref{eq:ep-conclusion} at order $|m|$.
Since $\beta-1/2>1$, we also have
\begin{align*}
    \left\|\frac{\partial_t g_m}{r^s}\right\|_
    {C_t^{\beta-3/2}(\R\times\R^d_+)}
    &\le C'_m .
\end{align*}
Consequently, using \eqref{eq:ep-difference-bound}, we obtain
\begin{align*}
    |\partial_t W_{h,m}(t,x',r)|
    &=h^{1-\beta+1/2}r^s
    \left|\Delta_{\kappa h}^N
    \left(\frac{\partial_t g_m}{r^s}\right)(ht,x',h^{1/(2s)}r)\right|\\
    &\le C'_m h^{1-\beta+1/2}(\kappa h)^{\beta-3/2}r^s
    \le C'_m r^s,
\end{align*}
which gives the second estimate in \eqref{eq:ep-induction} at order $|m|$.
Finally, inserting \eqref{eq:ep-weighted-bound} into
\eqref{eq:ep-gradient} gives
$|\partial_r W_{h,m}(t,x',r)|\le C'_m(r^{s-1}+r^s)$.

This establishes \eqref{eq:ep-induction} at order $|m|$ and completes
the proof.
\end{proof}

\section{Higher regularity of the free boundary for local solutions}\label{sec:mainproofs-local}
The goal of this section is to prove \autoref{Thm:localized-sol-tail-free-boundary-regularity}.
Throughout this section we will work with a solution $u$ to the localized obstacle problem
\begin{align}
\label{eq:localized-obstacle}
\min \{\partial_t u-Lu,u-\varphi\}=0
\qquad \text{in } Q_2.
\end{align}
\subsection{Almost optimal regularity in time}

We first prove the following version of \autoref{Thm:localized-sol-tail-free-boundary-regularity} with a loss of $\eps$ derivatives in  $t$.

\begin{Theorem}
\label{Thm:localized-sol-tail-free-boundary-regularity-eps}
Let $s\in (\frac12,1)$ and let $K\in C^\infty (\Sph ^{d-1})$ satisfy \eqref{eq:ellipticity-K}. Let $u$ be a solution to \eqref{eq:localized-obstacle} with $\varphi\in C^\infty_c(\R^d)$ and assume that for some $\delta>0$
\begin{align}
\label{eq:assumptions-u-local-solutions}
u\in C^{1+s}_x(I_2\times\R^d)\cap C^{1+\delta}_t(I_2\times\R^d),
\qquad
u,\partial_t u,\nabla_x u\in L^\infty(I_2;L^1_{2s}(\R^d)).
\end{align}

Set $v:=u-\varphi$ and $\Omega:=\{v>0\}$.
Assume that $0\in\partial\Omega$, that the free boundary $\Gamma = \partial \Omega \cap Q_2$ satisfies $\Gamma\in \mathcal{C}_1^{a,b}$ in $Q_2$ for some $a,b>1$, and that $\partial_{x_d}v\geq c d_\Omega^s$ in $\Omega\cap Q_2$ for some $c>0$.

Then, for every $\beta>1$, and every $\varepsilon>0$,
we have the implication
\begin{align}
\label{eq:tail-to-fb-eps}
\forall r \in (0,1),~ \eta\in \mathcal{A}_r : ~~\mathcal{T}_\eta v\in C^\beta_t(I_2\times B_{r/2}) \qquad \Longrightarrow \qquad
\Gamma\in C^{\beta+\frac12-\varepsilon}_t C^\infty_x \quad \text{near }0.
\end{align}
Here $\mathcal{A}_r$ is the space of all $\eta \in C_c^\infty(B_2)$ with $0 \le \eta \le 1$ and $\eta \equiv 1$ in $B_r$.
\end{Theorem}

Throughout this subsection, we work in the setting of \autoref{Thm:localized-sol-tail-free-boundary-regularity-eps} and assume the tail condition in \eqref{eq:tail-to-fb-eps} holds true for some $\beta>1$.
We write $\Omega\cap Q_2=\{x_d>\psi(t,x')\}\cap Q_2$ as in \autoref{Def:RegularityParabolicDomain} and set $\partial_0:=\partial_t$.
By \eqref{eq:assumptions-u-local-solutions}, we can differentiate \eqref{eq:localized-obstacle} in the sense of distributions in $\Omega\cap Q_2$ and obtain
\begin{equation}\label{eq:Equation-for-partial-i-v}
    \left\{ \begin{aligned}
        \partial_t (\partial _i v) - L (\partial _i v) &= \partial _i L \varphi & &\text{in} \quad \Omega \cap Q_2 ,\\
        \partial_i v &= 0 & &\text{in} \quad \Omega^c \cap Q_2 ,
        \end{aligned} \right.
\end{equation}
for any $i\in \{ 0, 1, \dots , d\}$.

Let $r_0\in(0,1/4)$ be sufficiently small, to be chosen below in the proof of \autoref{Lem:equation-for-w-i}, and let $\kappa _1, \kappa _2 \in C^\infty _c(\R ^d)$ be smooth cut-off functions satisfying $\ind _{B_{7r_0/4}}  \leq \kappa _1 \leq \ind _{B_{2r_0}}$ and $\ind _{B_{4r_0/3}} \leq \kappa _2 \leq \ind _{B_{3r_0/2}}$.
For any $i=0,1, \dots ,d$, we define
\begin{equation}\label{eq:Def-tilde-vi-tilde-wi}
    \tilde{v}_i:= \kappa _1\partial _i  v
        \qquad \text{and} \qquad \tilde{w}_{i}:= \kappa _2 \frac{\tilde{v}_i}{\tilde{v}_d}
\end{equation}
and extend $\tilde{w}_{i}$ continuously to $\{\tilde{v}_d=0\}$, setting it to zero wherever $\kappa_2=0$ (see \autoref{Lem:equation-for-tilde-w-i}).

We start by deriving an equation for $\tilde{w}_{i}$ in the following lemma.

\begin{Lemma} \label{Lem:equation-for-tilde-w-i}
    Assume that we are in the setting of \autoref{Thm:localized-sol-tail-free-boundary-regularity-eps}.
    Then the function $\tilde{w}_{i}$ defined in \eqref{eq:Def-tilde-vi-tilde-wi} solves
    \begin{equation*}
        (\tilde{v} _d)^2 \partial_t\tilde{w}_{i} -\mathcal{L}[ \tilde{v}_d(x) \tilde{v}_d(y) K(x-y) ] (\tilde{w}_{i}) = \tilde{g}_{i} \quad \text{in} \quad \Omega \cap Q_{r_0}
    \end{equation*}
    for any $i\in \{ 0, 1, \dots , d-1\}$, where
    \begin{equation}\label{eq:Def-tilde-g-i}
        \tilde{g}_{i}=    \tilde{v}_d \big( \partial_i L \varphi + L((1-\kappa _2) \partial _i v) \big) - \tilde{v}_i \big( \partial_d L\varphi + L ((1-\kappa _1)\partial _d v ) \big) .
    \end{equation}
    Furthermore, we have $\tilde{w}_i\in C^{s-\eps}_p(\overline{\Omega} \cap Q_{3r_0/2})$ for every $\eps \in (0,s)$.
\end{Lemma}
\begin{proof}
    By interior regularity from the equation \eqref{eq:Equation-for-partial-i-v}, we can compute the claimed equation for $\tilde{w}_i$ in the pointwise sense.
    Note that for $(t,x)\in \Omega \cap Q_{r_0}$, we have
    \begin{align*}
        -\mathcal{L}[ \tilde{v}_d(x) \tilde{v}_d(y) K(x-y) ] (\tilde{w}_{i}) &= \pv \int _{\R ^d} \left( \kappa _2(x) \frac{\tilde{v}_i(x)}{\tilde{v}_d(x)}- \kappa_2(y)\frac{\tilde{v}_i(y)}{\tilde{v}_d(y)} \right) \tilde{v}_d(x)\tilde{v}_d(y) K(x-y) \d y \\
        & = -\tilde{v}_d L (\kappa _2 \tilde{v}_i) + \tilde{v}_i L \tilde{v}_d .
    \end{align*}
    Furthermore, for $(t,x)\in \Omega \cap Q_{r_0}$, we get
    \begin{align*}
        (\tilde{v} _d)^2 \partial_t\tilde{w}_{i} = \tilde{v}_d \partial _t \tilde{v}_i - \tilde{v}_i \partial _t \tilde{v}_d .
    \end{align*}
    Combining these two identities and using \eqref{eq:Equation-for-partial-i-v}, as well as $\kappa_1=\kappa_2=1$ on $B_{r_0}$ and $\kappa_1\kappa_2=\kappa_2$, we obtain
    \begin{align*}
        (\tilde{v} _d)^2 \partial_t\tilde{w}_{i} -\mathcal{L}[ \tilde{v}_d(x) & \tilde{v}_d(y) K(x-y) ] (\tilde{w}_{i}) = \tilde{v}_d\big(\partial_t\tilde{v}_i-L(\kappa_2\tilde{v}_i)\big)-\tilde{v}_i\big(\partial_t\tilde{v}_d - L\tilde{v} _d \big) \\
        &= \tilde{v}_d\big( \partial_iL\varphi+L((1-\kappa_2)\partial_i v)\big) - \tilde{v}_i \big( \partial_d L \varphi+L((1-\kappa_1)\partial_d v)\big) \\
        &= \tilde{g}_i
    \end{align*}
    for all $(t,x)\in \Omega \cap Q_{r_0}$.

    Using the assumption $\partial _d v \geq cd_\Omega ^s$ from \autoref{Thm:localized-sol-tail-free-boundary-regularity-eps}, we can apply the boundary Harnack result from \cite[Corollary 3.5]{Kukuljan2023} to obtain $\partial_i v / \partial_d v\in C_p^{s-\eps}(\overline{\Omega}\cap Q_{1/2})$ for every $\eps\in(0,s)$, which implies $\tilde{w}_i\in C^{s-\eps}_p(\overline{\Omega} \cap Q_{3r_0/2})$.
\end{proof}

Let $\Phi$ be the flattening diffeomorphism from \autoref{Lem:Flattening}.
For $i \in \{ 0, 1, \dots ,d\}$, we define
\begin{equation}\label{eq:Def-vi-wi}
    v_i:=\tilde{v}_i \circ \Phi \qquad \text{and} \qquad w_i := \tilde{w}_i \circ \Phi
\end{equation}
where $\tilde{v}_i$ and $\tilde{w}_i$ are defined in \eqref{eq:Def-tilde-vi-tilde-wi} above.
Next, we will flatten the equation for $\tilde{w}_i$ from \autoref{Lem:equation-for-tilde-w-i}.

\begin{Lemma}\label{Lem:equation-for-w-i}
    Assume that we are in the setting of \autoref{Thm:localized-sol-tail-free-boundary-regularity-eps} and let $v_i$ and $w_i$ be defined as in \eqref{eq:Def-vi-wi}.
    Then, for any $i \in \{ 0, 1, \dots , d-1\}$, the function $w_i$ solves
    \begin{equation*}
        \begin{aligned}
            F(t,x) (x_d)_+ ^{2s} \partial_tw_{i}  - \mathcal{L}[J(t,x)J(t,y)(x_d)_+^s (y_d)_+^s K(\Phi ^x(t,x) &-\Phi ^x (t,y))](w_{i}) \\
     & +(x_d)_+^{2s}B(t,x) \cdot \nabla w_{i} = g_{i}
        \end{aligned}
    \end{equation*}
    in $Q^+_R$ for some small $R>0$, where
    \begin{equation*}
        \begin{aligned}
            F(t,x) & :=  \left( \frac{v_d  (t,x)}{(x_d)_+^s} \right) ^2 | \det D_x \Phi^x  (t,x)|,   & 
            J(t,x) & :=\frac{v_d  (t,x)}{(x_d)_+^s}  | \det D_x \Phi^x  (t,x)| , \\
            B(t,x) & : = -F(t,x) (D_x\Phi ^x (t,x))^{-1}\partial _t \Phi ^x(t,x)  , & 
            g_i(t,x) & :=\tilde{g}_{i}(\Phi (t,x))\cdot  | \det D_x \Phi^x  (t,x)|,
        \end{aligned}
    \end{equation*}
    and $\tilde{g}_i$ is defined in \eqref{eq:Def-tilde-g-i}.

    Furthermore, assume that we have $\partial \Omega \in \mathcal{C}^{a,b}_1$ in $Q_2$ for some $a,b\in (1,\infty )\setminus \Z$ and fix $\hat\beta\in(1,\beta)\setminus\Z$.
    Then, there exist $\theta \in (0,1)$ and $c>0$ such that $F\in C_p^\theta(Q_R^+)$, $J\in C_p^\theta(I_R\times\R^d_+)$, and $F,J\geq c$ in $Q_R^+$.
    Furthermore, we get $B,~ x_d\partial_tF,~ x_d\nabla_xB\in L^\infty(Q_R^+)$.
    Moreover, for  every $\gamma \in (0,s)$, we have $w_i \in C_p^{\gamma}(I_R \times\R^d_+)$ and for every $\eps >0$, we have 
    \begin{gather*}
        x_d^\eps J\in\mathcal{L}^\infty_{\mathrm{tang},p_*,q_*}(I_R\times\R^d_+),\qquad 
            x_d^{2\eps } F , ~~ x_d^{2\eps} B, ~~ x_d^{-s+\eps}g_i\in\mathcal{L}^\infty_{\mathrm{tang},p_*,q_*}(Q_R^+),\\
            x_d^{2s+\eps}\partial_tF, ~~ x_d^{1+2\eps}\nabla_xB \in\mathcal{L}^\infty_{\mathrm{tang},p_*,q_*}(Q_R^+)
    \end{gather*}
    where $p_\ast := \min \{ a-1,\hat \beta -1  \}$ and $q_\ast := b-1$.
\end{Lemma}
\begin{proof}
    By a change of variables using the diffeomorphism $\Phi$ from \autoref{Lem:Flattening} and arguing exactly as in the proof of \autoref{Lem:Flattend-equation-v}, the equation for $\tilde{w}_i$ from \autoref{Lem:equation-for-tilde-w-i} implies the claimed equation for $w_i$.

    It remains to verify the regularity statements of the coefficient and source terms.
    For this we want to apply \autoref{Thm:Higher-tangential-reg-for-solutions} to $\partial _iv$ for every $i\in \{ 0,1,\dots ,d\}$.
    Recall that $\partial _i v$ solves \eqref{eq:Equation-for-partial-i-v}, so it remains to verify the assumption on the tail in \autoref{Thm:Higher-tangential-reg-for-solutions}.

    Let $\eta\in C^\infty _c(B_2)$ be a cut-off function with $0\leq \eta \leq 1$ and $\eta =1$ on $B_r$ for some $r\in (0,1)$.
    Then, by \eqref{eq:assumptions-u-local-solutions} and the smoothness of the kernel $K$, the tail $\mathcal{T}_\eta (t,x):= \int _{\R^d} (1-\eta (y)) \partial_iv(t,y) K(x-y) \intd y $ satisfies $\partial _x^m\mathcal{T}_\eta \in L^{\infty}(I_2 \times B_{r/2})$ for all $m\in\N _0$.
    Furthermore, by the tail condition in \eqref{eq:tail-to-fb-eps}, we have $\mathcal{T}_\eta\in C_t^{\beta-1}(I_2\times B_{r/2})$ in the case $i=0$.
    In the case $i\in \{ 1, \dots ,d\}$, integration by parts yields
    \begin{equation*}
        \mathcal{T}_\eta(t,x)=\partial_i\int_{\R^d}(1-\eta(y))v(t,y)K(x-y)\intd y+\int_{\R^d}\partial_i\eta(y)v(t,y)K(x-y)\intd y.
    \end{equation*}
    By interpolation, the first summand belongs to $C_t^{\hat{\beta}}(I_2\times B_{r/2})$ for every $\hat{\beta}\in(1,\beta)\setminus\Z$.
    The second summand belongs to $C_t^\beta(I_2\times B_{r/2})$ since it can be written as a constant multiple of the difference of two tails of $v$ to which the tail condition in \eqref{eq:tail-to-fb-eps} applies.
    Hence, by interpolation, we obtain
    \begin{equation*}
        \partial_x^m\mathcal{T}_\eta\in C_t^{\hat{\beta}-1}(I_2\times B_{r/2})
    \end{equation*}
    for every $m\in \N_0$ and for every $\hat{\beta} \in (1, \beta)\setminus\Z$.

    Therefore, we can apply \autoref{Thm:Higher-tangential-reg-for-solutions} to $\partial_i v$ with time exponent $\hat{\beta}-1$ and obtain \eqref{eq:higher-tang-reg-for-v} and \eqref{eq:higher-int-reg-in-Theorem-for-equations} for $(\partial_i v)\circ\Phi$ on some cylinder $Q_\rho$.
    Now, we choose $r_0\in (0,1/4)$ sufficiently small such that $\Phi^{-1}(I_{r_0}\times B_{2r_0})\Subset Q_\rho$.
    Then, we choose $R>0$ sufficiently small such that $\Phi (Q_R)\subset Q_{r_0/2}$.
    Hence, from \autoref{Thm:Higher-tangential-reg-for-solutions}, we obtain
    \begin{equation} \label{eq:application-of-thm-bound-reg-sol}
        x_d^\eps\frac{v_i}{x_d^s},\quad x_d^{1+\eps}\nabla_x\left(\frac{v_i}{x_d^s}\right),\quad x_d^{2s+\eps}\partial_t\left(\frac{v_i}{x_d^s}\right)\in\mathcal{L}^\infty_{\mathrm{tang},p_*,q_*}(I_R\times\R^d_+),
    \end{equation}
    where the first result follows from the $\mathcal{C}^{s-\eps}_{\mathrm{tang},p_*,q_*}$ regularity together with $v_i=0$ on $I_R\times\{x_d\leq 0\}$.

    Note that \eqref{eq:application-of-thm-bound-reg-sol} (with $\eps/2$ for the term $\partial_tF$), together with the properties of $\Phi$ from \autoref{Cor:properties-diff-quot-flattening} and the product rule for incremental quotients, implies
    \begin{gather*}
        x_d^\eps J\in\mathcal{L}^\infty_{\mathrm{tang},p_*,q_*}(I_R\times\R^d_+),\qquad 
            x_d^{2\eps } F , ~~ x_d^{2\eps} B \in\mathcal{L}^\infty_{\mathrm{tang},p_*,q_*}(Q_R^+),\\
            x_d^{2s+\eps}\partial_tF, ~~ x_d^{1+2\eps}\nabla_xB \in\mathcal{L}^\infty_{\mathrm{tang},p_*,q_*}(Q_R^+) .
    \end{gather*}
    Moreover, for the term $g_i$, we use the definition of $\tilde{g}_i$ from \eqref{eq:Def-tilde-g-i}, as well as \eqref{eq:application-of-thm-bound-reg-sol} and \autoref{Cor:properties-diff-quot-flattening}, to obtain
    \begin{align*}
        x_d^{-s+\eps}g_i &= |\det D_x\Phi^x | \cdot \left( x_d^\eps\frac{v_d}{x_d^s} \right) \cdot \big( \partial_i L \varphi + L((1-\kappa _2) \partial _i v) \big) \circ \Phi \\
        & \qquad - |\det D_x\Phi^x | \, \left( x_d^\eps\frac{v_i}{x_d^s} \right) \cdot \big( \partial_d L\varphi + L ((1-\kappa _1)\partial _d v ) \big) \circ \Phi \in\mathcal{L}^\infty_{\mathrm{tang},p_*,q_*}(Q_R^+),
    \end{align*}
    where we have also used the regularity for the tail $\mathcal{T}_\eta$ from above.

    Furthermore, by \autoref{Lem:Boundary-Regularity-v-tildev}, we get $v_d/x_d^s\in C_p^\theta(I_R\times\R^d_+)$ for some $\theta>0$, which together with \autoref{Cor:properties-diff-quot-flattening}(i) implies $F\in C_p^\theta(Q_R^+)$ and $J\in C_p^\theta(I_R\times\R^d_+)$.
    Moreover, using the assumption $\partial_d v \geq c d_\Omega^s$ from \autoref{Thm:localized-sol-tail-free-boundary-regularity-eps} and \autoref{Lem:Flattening}(i)-(ii), we obtain $F,J \geq c$ in $Q_R^+$.
    By \autoref{Lem:equation-for-tilde-w-i} and the regularity of $\Phi$, we get $w_i\in C_p^\gamma(I_R\times\R^d_+)$ for every $\gamma\in(0,s)$.

    Finally, note that by the interior estimates from \autoref{Lem:Boundary-Regularity-v-tildev}, we have $|\nabla _x \big(v_i / x_d^s\big) |\leq c x_d^{-1}$ on $Q_R^+$.
    Furthermore, using $\partial_t\partial_d v = \partial_d\partial_t v$, we also get $|\partial _t \big(v_d / x_d^s\big) | \leq c x_d^{-1}$ on $Q_R^+$.
    Together with \autoref{Lem:Flattening} and \autoref{Cor:properties-diff-quot-flattening}, this implies that $B,x_d\partial_t F,x_d\nabla_x B\in L^\infty(Q_R^+)$.
\end{proof}

One could also prove \autoref{Thm:localized-sol-tail-free-boundary-regularity-eps} by iterating separately in time and in the tangential spatial variables, since by using the spatial estimates of arbitrarily high order, we could conclude \autoref{Thm:localized-sol-tail-free-boundary-regularity-eps} by interpolation.
Here we estimate mixed incremental quotients of $w_i$ directly, as in \autoref{Lem:Improvement-tang-reg-v}.

\begin{Lemma}\label{Lem:Improvement-tang-reg-w}
    Assume that we are in the setting of \autoref{Thm:localized-sol-tail-free-boundary-regularity-eps} and let $R>0$ be as in \autoref{Lem:equation-for-w-i}.
    Fix some $\hat{\beta}\in (1,\beta )\setminus \Z$.
    Assume that $\partial \Omega \in \mathcal{C}^{a,b}_1$ in $Q_2$ for some $a,b\in (1,\infty )\setminus \Z$ and let $0\leq p\leq \min \{ a-1 , \hat{\beta }-1\}$ and $0\leq q\leq b-1$ with $p,q\notin \{ 1,2,\dots \}$.
    Furthermore, assume that there exist $\eps >0$ and $2s-1 <\gamma <s-\eps$ with $\gamma+2\eps <1$ such that for every $i\in \{ 0,1,\dots , d-1\}$, we have
    \begin{equation}\label{eq:Assumptions-improvement-tang-reg-w-i}
    \begin{aligned}
        w_i &\in \mathcal{C}^{\gamma +2\eps} _{\mathrm{tang},(p-(\gamma+2\eps)/(2s))_+,q}(I_R \times \R^d_+)  \quad & \text{if} \quad  p>0,\\
        w_i &\in \mathcal{C}^{\gamma +2\eps } _{\mathrm{tang},p,(q-(\gamma+2\eps))_+}(I_R \times \R^d_+) \quad &\text{if} \quad q>0.
    \end{aligned}
    \end{equation}
    Then, for every $i\in \{ 0, 1, \dots ,d-1\}$, we have $w_i\in \mathcal{C}^\gamma _{\mathrm{tang},p,q} (Q_{R/2}^+)$.
    In particular, for every $\delta_1,\delta_2\geq 0$ with $2s\delta_1+\delta _2 \leq \gamma $ and $p+\delta_1,q+\delta_2\notin \{1,2,\dots\}$, we obtain $\partial \Omega \in \mathcal{C}_1^{p+1+\delta _1,q+1 + \delta _2}$ in $Q_{R/2}$.
\end{Lemma}
\begin{proof}
    First, we will show $w_i\in \mathcal{C}^\gamma _{\mathrm{tang},p,q} (Q_{R/2}^+)$.
    The proof is very similar to the proof of \autoref{Lem:Improvement-tang-reg-v} using the a priori estimate \autoref{Prop:APrioriEstimate} instead of \autoref{Prop:APrioriEstimate_vi}.

    Fix $i\in\{0,\dots,d-1\}$ and set $w:=w_i$ and $g:=g_i$. Fix $0\leq P \leq p$ and $0\leq Q \leq q$ and set $W:= D_{\tau ,h} ^{P,Q}w $ for some $h=(h',0)\in \R ^{d-1} \times \{ 0 \}$ and $\tau \in \R$ sufficiently small such that all shifted points arising from $Q_{3R/4}^+$ in the definition of $W$ remain in $Q_R^+$.
    From now on all constants are independent of the increments $h$ and $\tau$.
    As in the proof of \autoref{Lem:Improvement-tang-reg-v}, we will take finite differences $\Delta^{\lceil P \rceil}_{\tau ,t} \Delta ^{\lceil Q\rceil}_{h,x}$ of the equation for $w$ from \autoref{Lem:equation-for-w-i} and divide by $|\tau | ^{P} |h| ^Q$ to obtain an equation for $W$.

    As in the proof of \autoref{Lem:Improvement-tang-reg-v}, set
    \begin{align*}
        p_0 &:= P, \qquad p_i:=\min\{\lceil P\rceil-i,(P-(\gamma +2\eps )/(2s))_+\} \quad\text{for }1\leq i\leq \lceil P\rceil,\\
        q_0 &:= Q, \qquad q_j:=\min\{ \lceil Q\rceil-j,(Q-(\gamma +2\eps ))_+ \} \quad\text{for }1\leq j\leq \lceil Q\rceil.
    \end{align*}
    Furthermore, for $0\leq i \leq \lceil P\rceil$, $0\leq j \leq \lceil Q\rceil$ with $i>0$ or $j>0$, we set
    \begin{align*}
        f_{i,j}(t,x) = M_{i,j}(t,x)= N_{i,j}(t,x)&:= \frac{(\Delta_{\tau,t}^{\lceil P\rceil-i}\Delta_{h,x}^{\lceil Q\rceil-j}w)(t+i\tau,x+jh)}{|\tau|^{p_i}|h|^{q_j}} ,\\
        \mu _{i,j}(t,x) &:= \frac{(\Delta_{\tau,t}^i\Delta_{h,x}^jF)(t,x)}{|\tau|^{P-p_i}|h|^{Q-q_j}} , \\
        \nu _{i,j}(t,x) &:= \frac{(\Delta_{\tau,t}^i\Delta_{h,x}^jB)(t,x)}{|\tau|^{P-p_i}|h|^{Q-q_j}} , \\
        I_{i,j}(t,x,y) & := (x_d)_+^\eps (y_d)_+ ^\eps \frac{(\Delta_{\tau,t}^i\Delta_{h,x}^j\mathcal{K})(t,x,y)}{|\tau|^{P-p_i}|h|^{Q-q_j}} ,
    \end{align*}
    where $\mathcal{K}(t,x,y):=J(t,x)J(t,y)K(\Phi^x(t,x)-\Phi^x(t,y))$.

    Altogether, we obtain that $W$ solves the equation
    \begin{equation}\label{eq:equation-for-W}
    \begin{aligned}
        x_d^{2s}F\partial_tW- &\mathcal{L}[(x_d)_+^s(y_d)_+^s\mathcal{K}]W+x_d^{2s}B\cdot\nabla_xW  \\
        & =D_{\tau,h}^{P,Q}g
        +\sum_{i+j>0}\binom{\lceil P\rceil}{i}\binom{\lceil Q\rceil}{j}\Big(\mathcal{L}[(x_d)_+^{s-\eps}(y_d)_+^{s-\eps}I_{i,j}]f_{i,j} \\
         & \qquad \qquad \qquad \qquad \qquad\qquad \qquad \qquad-x_d^{2s}\mu_{i,j}\partial_tM_{i,j}-x_d^{2s}\nu_{i,j}\cdot\nabla_xN_{i,j}\Big)
    \end{aligned}
    \end{equation}
    in $Q_{3R/4}^+$.
    By symmetry of the weighted kernels, testing with any $\zeta\in C_c^\infty(Q_{3R/4}^+)$ gives a weak formulation of the form required by \autoref{Prop:APrioriEstimate}.

    As in the proof of \autoref{Lem:Improvement-tang-reg-v}, we have $W\in C^\gamma _{p,loc}(I_{3R/4} \times  \overline{\R^d_+})$ by \autoref{Lem:equation-for-w-i} and by using the assumptions \eqref{eq:Assumptions-improvement-tang-reg-w-i}, we know that $W$ is uniformly bounded by a constant independent of $\tau$ and $h$.
    Note that by \eqref{eq:Assumptions-improvement-tang-reg-w-i}, we also have
    \begin{equation*}
        \| f_{i,j} \| _{C^{\gamma+2\eps}_p (I_{3R/4}\times \R^d_+)} + \| M_{i,j} \| _{C^{\gamma+2\eps}_p (Q_{3R/4}^+)} +\| N_{i,j} \| _{C^{\gamma+2\eps}_p (Q_{3R/4}^+)} \leq c
    \end{equation*}
    for some $c>0$ independent of $\tau$ and $h$.
    Moreover, by \autoref{Lem:equation-for-w-i} and \autoref{Cor:properties-diff-quot-flattening}, we have $|I_{i,j}(t,x,y)|\leq c|x-y|^{-d-2s}$.
    All the remaining assumptions of \autoref{Prop:APrioriEstimate} follow from the hypotheses of \autoref{Thm:localized-sol-tail-free-boundary-regularity-eps} and the estimates in \autoref{Lem:equation-for-w-i}.
    Hence, by applying \autoref{Prop:APrioriEstimate} (with a scaling and covering argument), we conclude $w_i\in \mathcal{C}^\gamma _{\mathrm{tang},p,q} (Q_{R/2}^+)$.

    By taking traces and using the finite difference characterization of Hölder spaces, we obtain
    \begin{equation}\label{eq:TraceReg}
         w_{i}(\cdot, 0) \in C_t^{p+\delta_1}C_{x'}^{q+\delta_2}(Q_{R/2}')
    \end{equation}
    for every $\delta_1,\delta_2\geq 0$ with $2s\delta _1+ \delta _2\leq \gamma$ and $p+\delta_1,q+\delta_2\notin \{1,2,\dots\}$.
    
    Near the origin, $\kappa_1 \equiv \kappa_2 \equiv 1$, so $\tilde{w}_{i} = \partial_i v / \partial_d v$.
    Since $\partial_d v>0$ in $\Omega\cap Q_2$, the level sets $\{ v=\tau >0 \}$ are locally given by graphs $x_d=\psi_\tau(t,x')$ with $\psi_\tau\to\psi$ locally uniformly as $\tau \to 0$.
    The inward space-time unit normal vector $\nu$ at such a level set $\{ v = \tau \}$ can be expressed in terms of these quotients $\tilde{w}_i$ in the following way. For any $i \in \{0, \dots, d-1\}$ (recall that $i=0$ is the time coordinate), we have
    \begin{equation*}
        \nu^{(i)}(t,x) = \frac{\partial_i v}{|\nabla_{(t,x)} v|} = \frac{\partial_i v / \partial_d v}{\left( \sum_{j=1}^{d-1} (\partial_j v / \partial_d v)^2 + 1 + (\partial_t v / \partial_d v)^2 \right)^{1/2}} = \frac{\tilde{w}_{i}}{\left( \sum_{j=1}^{d-1} \tilde{w}_{j}^2 + 1 + \tilde{w} _{0}^2 \right)^{1/2}}.
    \end{equation*}
    By sending $\tau \to 0$, we obtain the inward unit normal vector of $\partial\Omega$.
    
    On the other hand, since $\partial \Omega$ is locally given by the graph $x_d = \psi(t,x')$, we also have the standard representation
    \begin{equation*}
        \nu = \frac{1}{\sqrt{1+|\partial_t \psi|^2 + |\nabla_{x'} \psi|^2}} \begin{pmatrix} -\partial_t \psi \\ -\nabla_{x'} \psi \\ 1 \end{pmatrix}.
    \end{equation*}
    Comparing the components and using $\Phi(t,x',0)=(t,x',\psi(t,x'))$ yields $\partial_i \psi = -\nu^{(i)} / \nu^{(d)} = -w_i(\cdot,0)$ for $i \in \{1,\dots,d-1\}$ and $\partial_t \psi = -\nu^{(0)} / \nu^{(d)} = -w_0(\cdot,0)$.
    By \eqref{eq:TraceReg}, it follows that $\nabla_{x'} \psi, \partial_t \psi \in C_t^{p+\delta_1}C_{x'}^{q+\delta_2}(Q_{R/2}')$.
    
    We conclude that $\partial \Omega \in \mathcal{C}_1^{p+1+\delta_1,q+1+\delta_2}$ in $Q_{R/2}$.
\end{proof}

We are now in a position to prove \autoref{Thm:localized-sol-tail-free-boundary-regularity-eps}.

\begin{proof}[Proof of \autoref{Thm:localized-sol-tail-free-boundary-regularity-eps}]
    Fix $m\in \N_0$ and $\eps >0$.
    Choose $\hat{\beta} \in (1,\beta ) \setminus \Z$ and $\bar \gamma \in (2s-1,s)$ such that
    \begin{equation}\label{eq:relation-beta-hat-beta-bar-gamma}
        \beta +\frac{1}{2} - \eps < \hat{\beta} +\frac{\bar \gamma}{2s} \notin \Z .
    \end{equation}
    As in the proof of \autoref{Thm:Higher-tangential-reg-for-solutions}, we choose finite partitions $0=p_0<\dots<p_M=\hat{\beta} -1$ and $0=q_0<\dots<q_N$ such that $p_1, \dots , p_M , q_1, \dots ,q_N \notin \Z$, $m<q_N$, and 
    \begin{equation}\label{eq:smallness-induction-step}
        2s \max_j (p_{j+1}-p_j)+\max_k(q_{k+1}-q_k)< \bar \gamma .
    \end{equation}
    We will show by induction on $j+k$ that locally around the origin, for every $ i\in \{ 0,1, \dots ,d-1 \}$, we have
    \begin{equation}\label{eq:induction-higher-regularity-w}
        w_i\in\mathcal{C}^{\gamma }_{\mathrm{tang},p_j,q_k} \qquad \text{for every } \bar \gamma\leq\gamma <s .
    \end{equation}
    Note that for $p_0=0$, $q_0=0$ this follows from \autoref{Lem:equation-for-w-i}.

    To prove \eqref{eq:induction-higher-regularity-w} for some fixed $p_j$ and $q_k$, we will use \autoref{Lem:Improvement-tang-reg-w}. Fix some $\bar \gamma \leq \gamma < s$ and $\eta >0$ such that $\gamma +2\eta <s$.
    Note that we have to rescale so that in the induction the cut-off functions are nested and the global assumptions in \eqref{eq:Assumptions-improvement-tang-reg-w-i} are satisfied by the local conclusions in the step before.
    Indeed, the first assumption in \eqref{eq:Assumptions-improvement-tang-reg-w-i}, when $j>0$, follows from the estimate \eqref{eq:induction-higher-regularity-w} at $(p_{j-1},q_k)$ with exponent $\gamma +2\eta$, since $(p_j-(\gamma +2\eta)/(2s))_+\leq p_{j-1}$.
    Likewise, the second assumption in \eqref{eq:Assumptions-improvement-tang-reg-w-i}, when $k>0$, follows from the estimate \eqref{eq:induction-higher-regularity-w} at $(p_j,q_{k-1})$ with exponent $\gamma +2\eta$, since $(q_k-(\gamma +2\eta))_+\leq q_{k-1}$.
    At $(p_0,q_0)$ the domain assumption in \autoref{Lem:Improvement-tang-reg-w} follows from the initial regularity of $\partial \Omega$.
    At $(p_j,q_k)$, we use the boundary conclusion of \autoref{Lem:Improvement-tang-reg-w} with $\delta _1=p_{j+1}-p_j$ and $\delta _2=q_{k+1}-q_k$, setting $p_{M+1}=p_M$ and $q_{N+1}=q_N$.
    By \eqref{eq:smallness-induction-step}, this gives $\partial \Omega \in \mathcal{C}_1^{1+p_{j+1},1+q_{k+1}}$, which supplies the domain assumption for $(p_{j+1},q_k)$ and $(p_j,q_{k+1})$.
    Hence, by applying \autoref{Lem:Improvement-tang-reg-w}, we obtain \eqref{eq:induction-higher-regularity-w} for all $p_j$ and $q_k$.

    Finally, applying \autoref{Lem:Improvement-tang-reg-w} once more with $p=p_M=\hat{\beta}-1$, $q=q_N$, and $\gamma=\bar{\gamma}$, we can take $\delta _1 = \bar{\gamma} /2s$ and $\delta _2=0$ in the boundary conclusion of \autoref{Lem:Improvement-tang-reg-w}.
    This yields $\partial \Omega \in \mathcal{C}_1^{\hat{\beta}+ \bar{\gamma}/2s , 1+q_N}$ and, using $q_N>m$ and \eqref{eq:relation-beta-hat-beta-bar-gamma}, this implies $\partial ^m_{x'} \psi \in C_t^{\beta +1/2-\eps}$.

    Note that by a scaling and covering argument, we can choose the nested cylinders in the induction argument such that they all contain the cylinder $Q_\rho$ for some $\rho >0$ independent of $m$ and $\eps$.
\end{proof}

\subsection{Optimal regularity in time}\label{sec:optimal-regularity}
We are now in a position to prove \autoref{Thm:localized-sol-tail-free-boundary-regularity}.
Let us first recall the setup of \autoref{Thm:localized-sol-tail-free-boundary-regularity}.
Throughout this subsection let $s\in (1/2,1)$ and let $u$ be a solution to the localized obstacle problem \eqref{eq:localized-obstacle} where $\varphi \in C^\infty_c (\R^d)$ and $K\in C^\infty (\Sph ^{d-1})$ satisfies \eqref{eq:ellipticity-K}.
As above, we set $v=u-\varphi$ and $\Omega = \{ v > 0\}$ and write $\Omega\cap Q_2=\{x_d>\psi(t,x')\}\cap Q_2$.
Assume that $0\in \partial \Omega$ and $\partial \Omega \in \mathcal{C}_1^{a,b}$ in $Q_2$ for some $a,b>1$.
Moreover, assume that $u$ satisfies \eqref{eq:assumptions-u-local-solutions} and $\partial _{x_d}v \geq c d_\Omega ^s$ in $\Omega \cap Q_2$ for some $c>0$.

Furthermore, we assume that there exists $\beta \geq 2$ with $\beta +\frac{1}{2} \notin \Z$ such that
\begin{equation} \label{eq:Tail-assumption-localized-theorem}
    \forall r \in (0,1),~ \eta\in \mathcal{A}_r, ~ \nu \in \N _0^d : ~~\partial_x^\nu \mathcal{T}_\eta v\in C^\beta_t (I_2\times B_{r/2}),
\end{equation}
where $\mathcal{A}_r$ is the space of all $\eta \in C_c^\infty(B_2)$ with $0 \le \eta \le 1$ and $\eta \equiv 1$ in $B_r$.

Compared with \autoref{Thm:localized-sol-tail-free-boundary-regularity-eps}, here we assume regularity of $\mathcal{T}_\eta v$ in space and in time since an application of the interpolation argument in the proof of \autoref{Lem:equation-for-w-i} would lead to a loss of regularity in time for spatial derivatives of $\mathcal{T}_\eta v$.

Now, choose
\begin{equation*}
    \max\{ 2s-1,1-s \}< \gamma <\mu <s,\qquad \frac{1-\gamma}{2s}<\alpha<\frac 12
\end{equation*}
such that $\beta + \alpha \notin \Z$.
By \autoref{Thm:localized-sol-tail-free-boundary-regularity-eps} (with $\eps =1/2 - \alpha$), we obtain
\begin{equation} \label{eq:regularity-psi-from-eps-localized-thm}
    \partial_{x'}^\nu \psi\in C_t^{\beta+\alpha}(Q_\rho') \qquad \text{for every } \nu \in\N_0^{d-1}
\end{equation}
for some $\rho >0$.
Hence, for the flattening diffeomorphism we can work directly with $\psi$ (compare with the definition of $\Phi$ in \eqref{eq:definition-Phi-flattening-in-proof} where $\psi _r$ is a regularization of $\psi$ in the spatial variables).
Therefore, we can use the flattening diffeomorphism
\begin{equation}\label{eq:flattening-diffeo-optimal-time}
    \Phi(t,x):=(t,\Phi^x(t,x)),\qquad \Phi^x(t,x):=(x',x_d+\psi(t,x')),
\end{equation}
where, after decreasing $\rho$ if necessary, we have extended $\psi$ to $\R\times\R^{d-1}$ by means of a smooth cut-off function.
Taking $d_\Omega(t,x)=x_d-\psi(t,x')$ near the origin, the estimates in \autoref{Lem:Flattening} and \autoref{Cor:properties-diff-quot-flattening} hold for this choice of $\Phi$ as well, with $a=\beta+\alpha$ and arbitrarily large $b\notin\Z$.

As in \autoref{lem:endpoint}, we write $x=(x',r)$ with $r=x_d$.
For $i\in\{0,d\}$ we set
\begin{equation}\label{eq:def-v-i-in-optimal-time-section}
    v_i:=\tilde v_i\circ\Phi=(\kappa_1\partial_i v)\circ\Phi,
\end{equation}
where $\tilde v_i$ is defined in \eqref{eq:Def-tilde-vi-tilde-wi} and $\kappa _1$ is a smooth cutoff function satisfying $\ind _{B_{7r_0/4}}  \leq \kappa _1 \leq \ind _{B_{2r_0}}$.
Choosing $r_0>0$ and $R>0$ sufficiently small, we have $v_i=0$ in $I_R\times\{r\leq 0\}$.

\begin{Lemma}\label{Lem:initial-reg-v-i-optimal-time-proof}
    There exist $R>0$ and $q>\beta-1$ such that for $i\in\{0,d\}$ and $\nu \in\N_0^{d-1}$, there exists $c_\nu >0$ such that
    \begin{equation*}
        \| \partial_{x'}^\nu v_i \|_{C_t^q(I_R;C^\gamma _x(\R^d))} \leq c_\nu \quad \text{and} \quad \|r^{1-\gamma}\partial_r \partial_{x'}^\nu v_i\|_{C_t^{\beta-2+\alpha}(I_R\times\R^d_+)}\leq c_\nu.
    \end{equation*}
\end{Lemma}
\begin{proof}
    We deduce the result by applying \autoref{Thm:Higher-tangential-reg-for-solutions}.
    As in the proof of \autoref{Lem:equation-for-w-i}, we assume that $r_0>0$ and $R>0$ are sufficiently small such that the regularity results from \autoref{Thm:Higher-tangential-reg-for-solutions} yield regularity results which hold globally in space.

    Choose $p,q \notin\Z$ such that $\beta-2+\alpha<p<\beta-1<q<p+(\mu-\gamma)/(2s)$.
    By applying \autoref{Thm:Higher-tangential-reg-for-solutions} to \eqref{eq:Equation-for-partial-i-v} with time exponent $p$, $a=\beta+\alpha$ and $b-1>|\nu|$ we get $r^{1-\gamma}\partial_r \partial_{x'}^\nu v_i\in C_t^p(I_R\times\R^d_+)$ (see \eqref{eq:higher-int-reg-after-induction}), which proves the second estimate.

    Using \autoref{Thm:Higher-tangential-reg-for-solutions}, in particular \eqref{eq:higher-tang-reg-for-v} with $\eps=s-\mu$, we obtain $\|\Delta_{\tau,t}^{\lceil p\rceil} \partial_{x'}^\nu v_i \|_{C_p^\mu}\leq c_\nu|\tau|^p$.
    Hence, by interpolating in space, we get
    \begin{equation*}
        \|\Delta_{\tau,t}^{\lceil p\rceil+1}\partial_{x'}^\nu v_i\|_{C_x^\gamma}\leq c\|\Delta_{\tau,t}^{\lceil p\rceil+1}\partial_{x'}^\nu v_i\|_{L^\infty}^{1-\gamma/\mu}\|\Delta_{\tau,t}^{\lceil p\rceil +1}\partial_{x'}^\nu v_i\|_{C_x^\mu}^{\gamma/\mu}\leq c_\nu|\tau|^{p+\frac{\mu-\gamma}{2s}}.
    \end{equation*}
    This implies also the first estimate.
    Note that by a covering argument we can choose $r_0$ and $R$ independently of $\nu$.
\end{proof}

Next, we will derive a one-dimensional equation for $v_i$.
Recall that, as in Section \ref{sec:half-line-estimate}, we denote by $(-\Delta_r)^s$ the one-dimensional fractional Laplacian acting on $r$.
\begin{Lemma}\label{Lem:one-dimensional-equation-v-i}
    For $i\in\{0,d\}$, the function $v_i$ defined in \eqref{eq:def-v-i-in-optimal-time-section} solves
    \begin{equation}\label{eq:1-d-equation}
        \left\{\begin{aligned}
            A\partial_t v_i+(-\Delta_r)^s v_i &= B\partial_r v_i+H_i &&\text{in } Q_R^+,\\
            v_i &= 0 &&\text{in } I_R\times\{r\leq 0\} ,
        \end{aligned}\right.
    \end{equation}
    where the functions $A= A(t,x')$, $B=B(t,x')$ and $H_i = H_i(t,x)$ satisfy $0<c^{-1}\leq A\leq c$ for some $c>0$ and for every $\nu \in\N_0^{d-1}$, 
    \begin{equation*}
        \|\partial_{x'}^\nu A\|_{C_t^{\beta-1}(Q_R')}+\|\partial_{x'}^\nu B\|_{C_t^{\beta-1+\alpha}(Q_R')}+\|\partial_{x'}^\nu H_i\|_{C_t^{\beta-1}(Q_R^+)}\leq c_\nu,
    \end{equation*}
    where $c_\nu>0$ is a constant depending on $\nu$.
\end{Lemma}
\begin{proof}
    Fix $i\in \{ 0,d\}$.
    As in the proof of \autoref{Lem:Flattend-equation-v}, we flatten the equation for $\tilde{v}_i$ using the flattening diffeomorphism $\Phi$ from \eqref{eq:flattening-diffeo-optimal-time}.
    Note that $\det D_x\Phi^x=1$ and $\partial_t\Phi^x=\partial_t\psi\, e_d$.
    Hence, we obtain
    \begin{equation*}
        \partial_t v_i-\mathcal{L}[\mathcal{K}]v_i=\partial_t\psi\,\partial_r v_i+G_i \qquad \text{in } Q_R^+
    \end{equation*}
    for $R>0$ sufficiently small, where
    \begin{equation*}
        \mathcal{K}(t,x,y):=K(\Phi^x(t,x)-\Phi^x(t,y)),\qquad G_i:=\big(\partial_i L\varphi+\mathcal{T}_{\kappa_1}(\partial_i v)\big)\circ\Phi.
    \end{equation*}
    By \eqref{eq:Tail-assumption-localized-theorem} and \eqref{eq:regularity-psi-from-eps-localized-thm}, we get $\partial_{x'}^\nu G_i\in C_t^{\beta-1}(Q_R^+)$ for every $\nu\in\N_0^{d-1}$.
     For simplicity, we suppress $t$ in the notation and set
    \begin{equation*}
        K_0(x',z):=K(D_x\Phi^x(x)z)=K(z',z_d+\nabla_{x'}\psi(x')\cdot z'),
    \end{equation*}
    where we used that by construction,
    \begin{align*}
        D_x\Phi^x(t,x)z =
        \begin{pmatrix}
            I_{d-1} & 0\\
            \nabla_{x'}\psi(t,x')^{T} & 1
        \end{pmatrix}
        \begin{pmatrix}
            z'\\ z_d
        \end{pmatrix}
            =
        \begin{pmatrix}
            z'\\
            z_d+\nabla_{x'}\psi(t,x')\cdot z'
        \end{pmatrix}.
    \end{align*}
    Note that $K_0$ is obtained by replacing the free boundary
    locally by its spatial tangent plane and that it is homogeneous in $z$, in contrast to $\mathcal{K}$.
    
    Next, we claim that for all $\nu \in \N_0^{d-1}$, we have
    \begin{align}
         \|\partial_{x'}^\nu K_0(x',z)\|_{C_t^{\beta+\alpha}} &\leq c_\nu |z|^{-d-2s} ,\label{eq:kernel-statement-1} \\
         \|\partial_{x'}^\nu\big(\mathcal{K}(x,x+z)-K_0(x',z)\big)\|_{C_t^{\beta+\alpha}} &\leq c_\nu |z|^{1-d-2s}. \label{eq:kernel-statement-2}
    \end{align}
    Indeed, we can follow the proof of \autoref{Cor:properties-diff-quot-flattening}(v) to prove \eqref{eq:kernel-statement-1} and \eqref{eq:kernel-statement-2}.
    As in the proof of \autoref{Cor:properties-diff-quot-flattening}(v), set
    \begin{equation*}
        B_z(x):=-D_x\Phi^x(x)z,\qquad R_z(x):=\Phi^x(x)-\Phi^x(x+z)-B_z(x).
    \end{equation*}
    Note that $B_z(x)+rR_z(x)=-(z',z_d+\xi_r\cdot z')$ for some $|\xi_r|\leq\|\nabla_{x'}\psi\|_{L^\infty}$.
    Hence, \eqref{eq:BzThehtaRz-Comp-z} now holds true for every $z\neq 0$.
    Furthermore, using the regularity of $\psi$ from \eqref{eq:regularity-psi-from-eps-localized-thm}, we get for every $r\in[0,1]$
    \begin{equation*}
        \|\partial_{x'}^\nu(B_z+rR_z)\|_{C_t^{\beta+\alpha}}\leq c_\nu |z|,\qquad \|\partial_{x'}^\nu R_z\|_{C_t^{\beta+\alpha}}\leq c_\nu |z'|^2.
    \end{equation*}
    Hence, by the chain rule and the homogeneity of $K$, we obtain \eqref{eq:kernel-statement-1}.
    Moreover, we get $\|\partial_{x'}^\nu DK(B_z+rR_z)\|_{C_t^{\beta+\alpha}}\leq c_\nu |z|^{-d-2s-1}$.
    Using $K(B_z(x))=K_0(x',z)$ (by \eqref{eq:ellipticity-K}), \eqref{eq:K-diff-Phi-DPhi} implies \eqref{eq:kernel-statement-2}.

    By \eqref{eq:ellipticity-K}, we get
    \begin{equation*}
        \int_{\R^{d-1}}K_0(x',z)\intd z'=\frac{|z_d|^{-1-2s}}{A(x')},\quad \text{where} \quad A(x'):=\left(\int_{\R^{d-1}}K_0(x',(\xi',1))\intd\xi'\right)^{-1}.
    \end{equation*}
    Therefore, we can rewrite the equation for $v_i$ as a one-dimensional equation.
    Indeed, by the previous observation together with the evenness of $K_0$ in $z$, we have 
    \begin{equation*}
        \mathcal{L}[\mathcal{K}]v_i=\pv\int_{\R^d}
    \big(v_i(x+z_de_d)-v_i(x)\big)K_0(x',z)\intd z
    +R_i(x) =-A^{-1}(-\Delta_r)^s v_i+R_i
    \end{equation*}
    with
    \begin{align*}
        R_i(x)&:=\int_{\R^d}\big( v_i(x+z) - v_i(x)\big)\big(\mathcal{K}(x,x+z)-K_0(x',z)\big)\intd z\\
        &\qquad +\int_{\R^d}\big(v_i(x+z)-v_i(x+z_de_d)-\nabla_{x'}v_i(x)\cdot z'\big)K_0(x',z)\intd z.
    \end{align*}
    Therefore, $v_i$ solves \eqref{eq:1-d-equation} with $B:= A\partial _t \psi$, $H_i:= AG_i + AR_i$ where $A$ is defined above.
    It remains to verify the regularity properties of these coefficient functions.

    Note that by \autoref{Lem:initial-reg-v-i-optimal-time-proof}, we have
    \begin{equation*}
        \|\partial_{x'}^\nu\big(v_i(x+z)-v_i(x)\big)\|_{C_t^{\beta-1}}\leq c_\nu\min\{1,|z|^\gamma\}.
    \end{equation*}
    Using this estimate for $\nabla_{x'}v_i$, we get by the fundamental theorem of calculus that
    \begin{equation*}
        \|\partial_{x'}^\nu\big(v_i(x+z)-v_i(x+z_de_d)-\nabla_{x'}v_i(x)\cdot z'\big)\|_{C_t^{\beta-1}}\leq c_\nu |z'|\min\{1,|z|^\gamma\}.
    \end{equation*}
    These two estimates together with \eqref{eq:kernel-statement-1} and \eqref{eq:kernel-statement-2} imply that $\partial_{x'}^\nu R_i\in C_t^{\beta-1}(Q_R^+)$, where we have also used that $1+\gamma>2s>1$.

    By \eqref{eq:ellipticity-K} and \eqref{eq:kernel-statement-1}, we have $0<c^{-1}\leq A\leq c$ and $\partial_{x'}^\nu A\in C_t^{\beta+\alpha}(Q_R')$.
    Therefore, using \eqref{eq:regularity-psi-from-eps-localized-thm}, we also get $\partial_{x'}^\nu B\in C_t^{\beta-1+\alpha}(Q_R')$ and $\partial_{x'}^\nu H_i\in C_t^{\beta-1}(Q_R^+)$.
\end{proof}

\begin{proof}[Proof of \autoref{Thm:localized-sol-tail-free-boundary-regularity}]
    Let $\chi \in C^\infty _c(Q_R)$ be a smooth cut-off function with $\chi =1$ in $Q_{R/2}$.
    For $i\in \{ 0,d\}$, \autoref{Lem:one-dimensional-equation-v-i} implies that $\chi v_i$ solves the equation in \autoref{lem:endpoint} with
    \begin{equation*}
        H=\chi H_i+v_i\big(A\partial_t\chi+(-\Delta_r)^s\chi-B\partial_r\chi\big)- \int_\R\frac{\Delta_{ze_d,x}\chi\,\Delta_{ze_d,x}v_i}{|z|^{1+2s}}\intd z,
    \end{equation*}
    and with $A$ and $B$ from \autoref{Lem:one-dimensional-equation-v-i} extended globally such that the bounds in \autoref{Lem:one-dimensional-equation-v-i} hold true globally.
    Note that by \autoref{Lem:initial-reg-v-i-optimal-time-proof}, we have
    \begin{equation*}
        \|\partial_{x'}^\nu(\Delta_{ze_d,x}\chi\,\Delta_{ze_d,x}v_i)\|_{C_t^{\beta-1}}\leq c_\nu\min\{1,|z|^{1+\gamma}\}
    \end{equation*}
    for every $\nu \in\N_0^{d-1}$.
    Since $1+\gamma>2s$, it follows from \autoref{Lem:initial-reg-v-i-optimal-time-proof} and \autoref{Lem:one-dimensional-equation-v-i} that $\|\partial_{x'}^\nu H\|_{C_t^{\beta-1}}\leq c_\nu$ for every $\nu\in\N_0^{d-1}$.
    Furthermore, we get $\|\partial_{x'}^\nu A\|_{C_t^{\beta-1}} +\|\partial_{x'}^\nu B\|_{C_t^{\beta-1+\alpha}} \le c_\nu$ by \autoref{Lem:one-dimensional-equation-v-i} and 
    \begin{equation*}
        \|\partial_{x'}^\nu(\chi v_i)\|_\infty+\|\partial_t \partial_{x'}^\nu(\chi v_i)\|_{C_t^{\beta-2}}+\|r^{1-\gamma}\partial_r \partial_{x'}^\nu(\chi v_i)\|_{C_t^{\beta-2+\alpha}}\le c_\nu
    \end{equation*}
    by \autoref{Lem:initial-reg-v-i-optimal-time-proof}.

    Therefore, we can apply \autoref{lem:endpoint} and obtain
    \begin{equation*}
        \partial_{x'}^\nu\left(\frac{v_i}{r^s}\right)\in C_t^{\beta-1/2}(Q_{R/2}^+) \qquad \text{for every } \nu\in\N_0^{d-1}.
    \end{equation*}
    Since $\partial_d v\geq c d_\Omega^s$ and $d_\Omega\circ\Phi=r$, we have $v_d/r^s\geq c>0$ in $Q_{R/2}^+$ for $R$ sufficiently small.
    Hence, writing $v_0/v_d=(v_0/r^s)(v_d/r^s)^{-1}$, we obtain
    \begin{equation*}
        \partial_{x'}^\nu\left(\frac{v_0}{v_d}\right)\in C_t^{\beta-1/2}(Q_{R/2}^+) \qquad \text{for every } \nu\in\N_0^{d-1}.
    \end{equation*}
    As in the proof of \autoref{Lem:Improvement-tang-reg-w}, we have
    \begin{equation*}
        \partial_t\psi(t,x')=-\lim_{r\downarrow 0}\frac{v_0(t,x',r)}{v_d(t,x',r)}.
    \end{equation*}
    Thus, using $\beta -1/2 \notin \Z$, we conclude that the free boundary is $C^{\beta +1/2}_t C^\infty_x$ near the origin.
\end{proof}

\section{Higher regularity of the free boundary for global solutions}\label{sec:mainproofs}
\subsection{Regularity of the free boundary near regular free boundary points}
By $L^1_{2s}(\R^d)$ we denote the tail space which consists of all functions $f\in L^1_{loc}(\R^d)$ such that
\begin{equation*}
    \| f \| _{L^1_{2s}(\R^d)} := \int _{\R^d} |f(x)| (1+|x|)^{-d-2s} \intd x < \infty .
\end{equation*}

\begin{Theorem}\label{Thm:Tails-C11}
    Let $s\in (1/2,1)$ and let $L$ be an operator of the form \eqref{eq:operator-L} with a kernel $K$ satisfying \eqref{eq:ellipticity-K}.
    Assume that $u$ is a solution to the fractional parabolic obstacle problem
    \begin{equation*}
        \left\{ \begin{aligned}
        \min \{ \partial_t u -Lu ,u-\varphi\} &= 0 & &\text{in} \quad (-T,0) \times \R ^d ,\\
        u (-T, \cdot ) &= \varphi & &\text{in} \quad \R^d ,
        \end{aligned} \right.
    \end{equation*}
    for some obstacle $\varphi \in C^4_b (\R^d )$.
    Then, for every compact interval $J\Subset (-T,0)$, we have
    \begin{equation*}
        v:=u-\varphi \in C^{1,1}_t (J; L^1_{2s}(\R ^d)).
    \end{equation*}
    Moreover, if $K\in C^\infty (\Sph^{d-1})$, then for every $r>0$ and every $\eta\in C^\infty _c(\R^d )$ with $0\leq \eta \leq 1$ and $\eta =1$ on $B_r$, the function $\mathcal{T}_\eta v(t,x):= \int _{\R^d} (1-\eta (y)) v(t,y) K(x-y) \intd y$ satisfies
    \begin{equation} \label{eq:C-11-reg-tail-cutoff}
        \sup _{x\in B_{r/2}} \| \partial_x^\nu \mathcal{T}_\eta v(\cdot , x) \| _{C^{1,1} (J)} < \infty \qquad \text{for every } \nu\in\N_0^d.
    \end{equation}
\end{Theorem}
\begin{proof}
    First, we claim that $\lambda (t,x):=\partial _t u - Lu$ is nonincreasing in time, i.e.,
    \begin{equation}\label{eq:lambda-non-increasing}
        \lambda (t+h,x) \leq \lambda (t,x)  \quad \text{for all } h\geq 0 \text{ such that } t,t+h\in(-T,0).
    \end{equation}
    Indeed, note that $\lambda (t,x)\geq 0$ everywhere.
    If $\lambda (t+h,x)=0$, then there is nothing to show.
    If $\lambda (t+h,x)>0$, then $(t+h,x)\in \{ u=\varphi \}$ is a contact point and since $\partial_tu\geq 0$ (see \cite[Lemma 3.2]{Caffarelli2013}) also $(t,x)\in \{ u=\varphi \}$, and we get
    \begin{equation*}
        \partial_t u(t+h,x)= \partial _t u(t,x)=0, \quad u(t+h,x)=u(t,x)=\varphi (x) .
    \end{equation*}
    Hence, using $u(t,y)\leq u(t+h,y)$, we get
    \begin{align*}
        \lambda (t+h,x) &= \pv \int _{\R^d} \left( u(t+h,x)-u(t+h,y)\right) K(x-y)\d y \\
        & \leq \pv \int _{\R^d} \left( u(t,x)-u(t,y)\right) K(x-y) \d y = \lambda(t,x) ,
        \end{align*}
    proving \eqref{eq:lambda-non-increasing}.

    Now, let us fix a compact interval $J \Subset (-T,0)$.
    Recall that $\partial _t u = \partial_t v \geq 0$ is continuous.
    By \cite[Corollary 1.7]{Figalli2023}, we get $0 \leq \partial _t v \leq c$ in $J \times \R^d$ for some constant $c>0$ depending on $J$.
    Furthermore, by semi-convexity (see \cite[Proposition 2.4 and Remark 2.5]{RosOton2023}), we get
    \begin{equation} \label{eq:semiconvexity-in-time}
        \Delta_{h,t} \partial_t v \geq -c h
    \end{equation}
    for all $h>0$ such that $t,t+h\in J$.

    Note that \eqref{eq:semiconvexity-in-time} implies $| \Delta _{h,t} \partial _t v | \leq  \Delta _{h,t} \partial _t v +2ch$, and \eqref{eq:lambda-non-increasing} implies $\Delta _{h,t}\partial_t v \leq  L (\Delta _{h,t}u)$.
    Hence, setting $\rho (y):=(1+|y|^2)^{-(d+2s)/2}$ and using $(1+|y|)^{-d-2s}\leq \rho (y)$, we can estimate
    \begin{align*}
         \| \Delta_{h,t}\partial_t v \|_{L^1_{2s}(\R^d)} &\leq  \int _{\R^d} | \Delta_{h,t}\partial_t v | \rho (y) \d y 
         \leq \int _{\R^d} L (\Delta _{h,t}u) \rho (y) \d y + 2ch \| \rho \|_{L^1(\R^d)} \\
         & = \int _{\R^d} \Delta _{h,t} u L \rho (y) \d y + 2ch \| \rho \|_{L^1(\R^d)} \leq c h,
    \end{align*}
    where we have used the symmetry of $K$ to integrate by parts, as well as $L \rho \in L^1(\R^d)$ and $| \Delta _{h,t} u | \leq c h$.
    This proves $v \in C^{1,1}_t (J; L^1_{2s}(\R ^d))$.

    Finally, by the smoothness and homogeneity of $K$, we have
    \begin{equation*}
        |\partial_x^\nu K(x-y)|\leq c_{\nu,r}(1+|y|)^{-d-2s} \qquad \text{for all } x\in B_{r/2},~ y\in\R^d\setminus B_r
    \end{equation*}
    for every $\nu\in\N_0^d$.
    Hence, \eqref{eq:C-11-reg-tail-cutoff} follows immediately from $v\in C^{1,1}_t(J;L^1_{2s}(\R^d))$ by differentiating under the integral sign, which yields
    \begin{align*}
        \partial_t\partial_x^\nu\mathcal T_\eta v(t,x) =\int_{\R^d}(1-\eta(y)) \partial_t v(t,y)\partial_x^\nu K(x-y)\,dy.
    \end{align*}
It follows that
\begin{align*}
    |\Delta_{h,t}\partial_t\partial_x^\nu
\mathcal T_\eta v(t,x)| \le C_{\nu,r} \|\Delta_{h,t}\partial_t v\|_{L^1_{2s}(\R^d)} \le C_{\nu,r,J}h,
\end{align*}
uniformly for $x\in B_{r/2}$, as desired.
\end{proof}

\begin{proof}[Proof of \autoref{thm:main-regularity}]
    After shifting, rotating and rescaling, we may assume that the regular free boundary point $z_0$ is at the origin and that $\Omega \cap Q_2 = \{ x_d > \psi(t,x') \} \cap Q_2$ with $\nabla _{x'}\psi (0)=0$ for some $\psi $ satisfying $\partial_t \psi , \nabla _{x'} \psi \in C_p^{\alpha_0}(Q_2')$ for some $\alpha_0>0$ (see \cite[Theorem 1.1]{Barrios2018} or \cite[Corollary 1.4]{Figalli2023}).
    Note that $u$ satisfies the regularity conditions in  \eqref{eq:apriori-regularity-intro} by \cite[Corollary 1.7]{Figalli2023}.

    Furthermore, after rescaling, we have $\partial_d v \geq c d_\Omega^s$ in $\Omega \cap Q_2$ for some $c>0$. 
    Indeed, by \cite[Corollary 3.5]{Kukuljan2023}, $\partial _d v / d_\Omega^s$ extends continuously up to $\partial \Omega$ near the origin.
    If this extension $\partial _d v / d_\Omega^s$ is positive at the origin, then $\partial _d v \geq c d_\Omega^s$ follows immediately by continuity.
    If the extension is non-positive at the origin, then integrating in the $x_d$-direction from the boundary would contradict the lower bound in \eqref{eq:def-free boundary-point-regular}.
    This yields $\partial_d v \geq c d_\Omega^s$ in $\Omega \cap Q_2$ for some $c>0$. 

    Finally, the tail condition in \autoref{Thm:localized-sol-tail-free-boundary-regularity} is satisfied by \autoref{Thm:Tails-C11}.
    Hence, the desired result follows by applying \autoref{Thm:localized-sol-tail-free-boundary-regularity} with $\beta=2$.
\end{proof}

\subsection{Smoothness in time of the free boundary}
In this subsection, we will prove \autoref{Thm:FreeBoundary-Smoothness-In-Time}.
We start with the following proposition which shows how the regularity of the free boundary at all free boundary points in a time interval implies regularity of the tail of the solution in time.

We will say that the free boundary is locally $\mathcal{C}_1^{\beta,\infty}$ if $\partial\Omega$ is locally $\mathcal{C}_1^{\beta,m}$ for every $m\in\N$ (in the sense of  \autoref{Def:RegularityParabolicDomain}).
If the free boundary is described by the graph of $x_d=\psi(t,x')$, then this means that $D _{x'} ^m\psi \in C^\beta _t$ for every $m\in \N_0$.

\begin{Proposition}\label{Prop:Time-reg-free-boundary-implies-time-reg-tail}
    Let $s\in (1/2,1)$, and let $L$ be an operator of the form \eqref{eq:operator-L} satisfying \eqref{eq:ellipticity-K} and $K\in C^\infty (\Sph ^{d-1})$.
    Assume that $u$ is a solution to the fractional parabolic obstacle problem
    \begin{equation*}
        \left\{ \begin{aligned}
        \min \{ \partial_t u -Lu ,u-\varphi\} &= 0 & &\text{in} \quad (-T,0) \times \R ^d ,\\
        u (-T, \cdot ) &= \varphi & &\text{in} \quad \R^d ,
        \end{aligned} \right.
    \end{equation*}
    for some obstacle $\varphi \in C^\infty_c (\R^d )$.
    Furthermore, given $t_0 \in (-T,0)$ and $0<\eps<\min\{t_0+T,-t_0\}$, assume that 
    \begin{equation*}
        \Gamma _\eps := \partial \{ u>\varphi \}\cap \left( [ t_0 -\eps , t_0+\eps ]  \times \R^d \right)     
    \end{equation*}
    is compact and that every free boundary point in $\Gamma _\eps$ is a regular free boundary point.
    Moreover, assume that for some $\beta \in (1,\infty )\setminus \Z$ the free boundary at every point in $\Gamma _\eps$ is locally $\mathcal{C}_1^{\beta, \infty}$.

    Then, for every $z\in \R^d$, $r>0$, and for every $\eta \in C^\infty _c(\R^d)$ with $0\leq \eta \leq 1$ and $\eta =1$ on $B_r(z)$, the tail of $v:=u-\varphi$ defined by
    \begin{equation*}
        \mathcal{T}_\eta (t,x):= \int _{\R^d} (1-\eta (y)) v(t,y) K(x-y) \intd y   
    \end{equation*}
    satisfies $\mathcal{T}_\eta \in C^\beta _t (J \times B_{r/2}(z))$ for every interval $J\Subset (t_0-\eps , t_0+\eps )$.
\end{Proposition}
\begin{proof}
    We will use the higher boundary regularity in time of \autoref{Thm:Higher-tangential-reg-for-solutions} and higher interior regularity in time to iteratively improve $\alpha \in (0,\beta-1]$ such that
    \begin{equation}\label{eq:Tail-C-alpha-Proposition-iteration}
    \begin{aligned}
        \int _{\R^d}  \partial _t & v (t,y) \rho (y) \d y \in C^\alpha _t (J) \\
        & \text{for all smooth } \rho \text{ satisfying } |D^m _y \rho(y)|\leq c_m(1+|y|)^{-d-2s} \text{ for every } m \in \N_0
    \end{aligned}
    \end{equation}
    for every interval $J\Subset (t_0-\eps , t_0+\eps )$.
    Note that \eqref{eq:Tail-C-alpha-Proposition-iteration} for $\alpha = \beta -1$ implies the claim of the proposition.

    So let us assume that \eqref{eq:Tail-C-alpha-Proposition-iteration} holds true for some $\alpha \in (0, \beta -1)\setminus \Z$. 
    We will now improve $\alpha$.
    First, we will work near a free boundary point $z_0$ within $J\times \R^d$.
    Note that $\partial _t v$ solves the equation $\partial _t (\partial _t v) - L (\partial _t v) =0$ in $\Omega := \{ v>0 \}$ and satisfies $\partial _t v =0$ in $\Omega ^c$.
    Hence, using the tail assumption \eqref{eq:Tail-C-alpha-Proposition-iteration} and the fact that the kernel $K$ satisfies $|D^m_y K(y)|\leq c_m(1+|y|)^{-d-2s}$ away from $0$ for every $m \in \N_0$, \autoref{Thm:Higher-tangential-reg-for-solutions} implies that $ (\partial _t v) \circ \Phi \in \mathcal{C}^{s-\delta}_{\mathrm{tang},\alpha ,0} (Q_r (z_0))$ for every $\delta \in (0,s)$ in a smaller cylinder $Q_r (z_0)$.
    In particular, this gives 
    \begin{equation} \label{eq:better-in-time-regularity-partial-t-v}
        (\partial _t v) \circ \Phi \in C_t ^{\alpha + \frac{s-\delta}{2s}} (Q_r (z_0))   
    \end{equation}
    for every $\delta \in (0,s)$ such that $\alpha+(s-\delta)/(2s)\notin \Z$.

    Now, given a cut-off function $\chi \in C^{\infty} _c (J \times \R^d)$ with $\chi =1$ in a neighborhood of $z_0$ and $\supp(\chi \circ \Phi) \subset Q_r (z_0)$, we get by the change of variables $y=\Phi^x(t,\xi)$ that
    \begin{equation}\label{eq:Tail-cut-off-at-free-boundary-point}
    \begin{aligned}
        \int _{\R^d} \partial _t v (t,y) \rho (y) \chi (t,y) \d y 
        &= \int _{\R^d} (\partial _t v) \circ \Phi (t,\xi) \rho (\Phi^x(t,\xi)) \chi ( \Phi (t,\xi)) |\det D_\xi \Phi^x(t,\xi)| \d \xi.
    \end{aligned}
    \end{equation}
    Note that by \eqref{eq:better-in-time-regularity-partial-t-v} and \autoref{Lem:Flattening}, the right-hand side of \eqref{eq:Tail-cut-off-at-free-boundary-point} is $C^{\bar \alpha }_t$ for any
    \begin{equation}\label{eq:condition-bar-alpha}
        \bar \alpha \in ( \alpha ,  \alpha + 1/2) \cap  (\alpha , \beta -1], \qquad \bar\alpha\notin\Z .
    \end{equation}

    Now, let us choose smooth functions $ \chi _1 , \dots , \chi _N \in C^\infty _c (J \times \R^d)$ and $\chi _0 \in C^\infty (\R^d)$ such that
    \begin{equation*}
        \chi _0 + \sum _{i=1} ^N \chi _i =1 \quad \text{in} \quad  (J' \times \R^d ) \cap  \Omega 
    \end{equation*}
    for a fixed interval $J' \Subset J$.
    Moreover, we choose the cut-off functions $\chi _1, \dots ,\chi _N$ such that each support is either contained in a small enough neighborhood of a free boundary point as before or completely contained in $\Omega $.
    Choose $\chi _0$ constant on each component of $\R^d\setminus\overline{B_R}$ for some large $R$, with $J'\times\supp \chi _0 \subset\Omega$.
    This is needed if $\Omega$ is unbounded.

    Then, by the argument above (see \eqref{eq:Tail-cut-off-at-free-boundary-point}), the integrals with cutoffs $\chi_i$ near free boundary points satisfy $\int (\partial _t v) \rho \chi _i \d y \in C^{\bar \alpha }_t$.
    For the cut-off functions $\chi_i$ which have compact support in $\Omega$, we can use the interior regularity of $\partial _t v$ (following the proof of \cite[Corollary 3.4]{FernandezReal2017} and taking higher order finite differences in time) to conclude that $\partial _t v \in C^{\bar \alpha }_t$ and therefore $\int (\partial _t v) \rho \chi _i \d y \in C^{\bar \alpha }_t$.
    Finally, for the cut-off function $\chi_0$, we can use the equation for $\partial _t v$ and the symmetry of $L$ to conclude that
    \begin{equation}\label{eq:integration-by-parts-chi-0-term}
    \begin{aligned}
        \frac{d}{dt}\int _{\R^d} (\partial _t v) \rho \chi _0 \d y &= \int _{\R^d} L (\partial _t v) \rho \chi _0 \d y = \int _{\R^d} (\partial _t v) L (\rho \chi _0) \d y .
    \end{aligned}
    \end{equation}
    Note that by using the decay property of $\rho$ from \eqref{eq:Tail-C-alpha-Proposition-iteration}, we also get $|D^m_y L(\rho \chi _0)| \leq c_m(1+|y|)^{-d-2s}$ for every $m \in \N_0$.
    Hence, by the assumption \eqref{eq:Tail-C-alpha-Proposition-iteration}, the right-hand side of \eqref{eq:integration-by-parts-chi-0-term} is $C^\alpha _t$ and therefore, using \eqref{eq:integration-by-parts-chi-0-term}, we get $\int (\partial _t v) \rho \chi _0 \d y \in C^{\bar \alpha }_t$.

    Since $\partial _t v =0$ in $\Omega ^c$, we have
    \begin{align*}
        \int _{\R^d}  (\partial _t  v)  \rho  \d y = \int _{\R^d}  (\partial _t v) \rho  \chi _0  \d y + \sum _{i=1} ^N \int _{\R^d}  (\partial _t v ) \rho  \chi _i  \d y \in C^{\bar \alpha }_t 
    \end{align*}
    for any $\bar \alpha$ satisfying \eqref{eq:condition-bar-alpha}.
    This improves the regularity of the tail in \eqref{eq:Tail-C-alpha-Proposition-iteration}.

    It remains to prove \eqref{eq:Tail-C-alpha-Proposition-iteration} for some $\alpha \in (0, \beta -1]$ since then, by the previous argument, we can improve $\alpha$ in finitely many steps to get \eqref{eq:Tail-C-alpha-Proposition-iteration} for $\alpha = \beta -1$.
    However, by \cite[Corollary 1.7]{Figalli2023}, we have $\partial _t v \in C^\alpha _t (J\times \R^d)$ for some $\alpha \in (0,1)$ and therefore obtain \eqref{eq:Tail-C-alpha-Proposition-iteration} for this $\alpha$.
    This concludes the proof.
\end{proof}
\begin{proof}[Proof of \autoref{Thm:FreeBoundary-Smoothness-In-Time}]
    By \autoref{thm:main-regularity}, the free boundary is locally $\mathcal{C}_1^{\beta,\infty}$ at every free boundary point in $(t_0-\eps,t_0+\eps) \times\R^d$ for $\beta=5/2$.
    Hence, by \autoref{Prop:Time-reg-free-boundary-implies-time-reg-tail}, the tails $\mathcal{T}_\eta$ of $v:=u-\varphi$ are locally $C_t^\beta$ in $(t_0-\eps,t_0+\eps)$ for $\beta=5/2$.
    Using \autoref{Thm:localized-sol-tail-free-boundary-regularity-eps}, we conclude that the free boundary at every free boundary point in $(t_0-\eps,t_0+\eps) \times\R^d$ is locally $\mathcal{C}_1^{\beta + 1/2 -\delta ,\infty}$ for $\beta=5/2$ and every $\delta\in(0,1/2)$.

    Now, we can iterate \autoref{Prop:Time-reg-free-boundary-implies-time-reg-tail} and \autoref{Thm:localized-sol-tail-free-boundary-regularity-eps} to improve the time regularity of the free boundary and the tails.
    This yields that the free boundary is locally smooth in time and in space near all free boundary points in $(t_0-\eps,t_0+\eps) \times\R^d$.
\end{proof}
\begin{Remark}
    The assumption in \autoref{Thm:FreeBoundary-Smoothness-In-Time} and \autoref{Prop:Time-reg-free-boundary-implies-time-reg-tail} that $\Gamma _\eps = \partial \{ u>\varphi \}\cap ( [ t_0 -\eps , t_0+\eps ]  \times \R^d )$ is compact is used to cover the free boundary with finitely many charts and use \eqref{eq:Tail-cut-off-at-free-boundary-point}.

    This compactness assumption holds true if, for example, the obstacle $\varphi \in C^\infty _c(\R^d)$ satisfies $\varphi \geq 0$.
    Indeed, in this case (assuming $\varphi \not\equiv 0$, otherwise $u=\varphi =0$), we have $-L\varphi <0$ in $B_R^c$ for some large $R>1$.
    Then, at any contact point $(t_0,x_0)\in \Omega ^c$, we have $-L(u-\varphi )(t_0,x_0)\leq 0$ since $u-\varphi$ attains its minimum at $(t_0,x_0)$.
    Because $\partial _t u (t_0,x_0) =0$, the obstacle equation implies $-Lu(t_0,x_0) = \partial _t u(t_0,x_0) -Lu (t_0,x_0) \geq 0$ and therefore $-L \varphi (x_0) \geq 0$.
    Hence, the free boundary is contained in $(-T ,0) \times B_R$ and the compactness assumption holds.

    The compactness assumption also holds true if, for example, the obstacle $\varphi \in C^\infty _c (\R^d)$ satisfies $\varphi \leq 0$.
    Indeed, by the comparison principle from \cite[Lemma 3.1]{Caffarelli2013}, this implies $u= \varphi = 0$ on $(-T,0)\times (\supp \varphi )^c$.

    We believe that, if the compactness assumption is violated and $\int u(t_0,y) \d y = 0$, one can construct an example (similar to the one in Section \ref{sec:counterexample}) of a solution that has infinitely many regular free boundary points near infinity and for which $\mathcal{T}_\eta v \not \in C^\infty_t$.
\end{Remark}

\section{Counterexample to smoothness in time}
\label{sec:counterexample}
The goal of this section is to construct an obstacle $\varphi \in C^\infty _c(\R^d)$ such that the solution $u$ to the parabolic obstacle problem \eqref{eq:ParabolicObstacleProblem} with $-L=(-\Delta )^s$, $s\in (1/2,1)$, possesses a regular free boundary point at which the free boundary is not in $C^{5/2 +\eps }_t$ for any $\eps >0$.

First, we will collect some results which we will use in the construction of the counterexample later.
We start with a characterization of regular free boundary points in terms of the positivity set $\{ u>\varphi \}$. 

\begin{Proposition}\label{Prop:Equivalence-reg-free-boundary-point}
    Let $s\in (1/2,1)$, and let $L$ be an operator of the form \eqref{eq:operator-L} satisfying \eqref{eq:ellipticity-K}.
    Assume that $u$ is a solution to the nonlocal parabolic obstacle problem 
    \begin{equation*}
        \min \{ \partial_t u -L u ,u-\varphi\} = 0 \quad \text{in} \quad (0,T) \times \R ^d , \qquad 
        u (0, \cdot ) = \varphi \quad\text{in} \quad \R ^d ,
\end{equation*}
    for some obstacle $\varphi \in C^{4}_c (\R^d )$ and $z_0=(t_0,x_0)\in \partial \{ u>\varphi \}$ is a free boundary point with $t_0 \in (0,T)$.

    Then, $z_0$ is a regular free boundary point in the sense of \eqref{eq:def-free boundary-point-regular}
    if and only if, after rotation in space,
    \begin{equation*}
        \{ u>\varphi \} \supset \{ x_d > \psi (t,x') \}
    \end{equation*}
    locally around $z_0$, where $\psi(t_0,\cdot)$ is $C^1$ near $x_0'$, $\psi(t_0,x_0')=(x_0)_d$, and, for some $C>0$, the following bound holds uniformly for all $(t,x')$ sufficiently close to $(t_0,x_0')$
    \begin{equation}\label{eq:Lipschitz-time-bound-psi}
        |\psi(t,x')-\psi(t_0,x')|\leq C|t-t_0|.
    \end{equation}
\end{Proposition}

This result is implicitly written within the proof of \cite[Corollary 1.3]{Figalli2023}. For completeness, here we decide to give a detailed proof.

\begin{proof}
    The forward implication follows from \cite[Corollary 1.4]{Figalli2023}.

    Next, we will prove the backward implication for the case of spatial dimension $d=1$.
    So let us assume that $z_0=(t_0,x_0)$ is a free boundary point with $\{ u>\varphi \} \supset \{ x > \psi (t) \}$ locally around $z_0$, where $\psi (t)$ satisfies $\psi(t_0)=x_0$ and \eqref{eq:Lipschitz-time-bound-psi}. 
    Since any free boundary point satisfies either $\sup _{Q_r(z_0)}(u-\varphi) \asymp r^{1+s}$ or $\sup _{Q_r(z_0)}(u-\varphi) \lesssim  r^{2-\eps}$ for any $\eps >0$, we just have to exclude the second case.

    After translation assume that $z_0=(t_0,0)$, $\psi (t_0)=0$ and 
    \begin{equation*}
        \{ u(t,\cdot) > \varphi  \} \supset \{ x\in (-4r,4r) \, : \, x >\psi (t) \}   
    \end{equation*}
    for all $t_0 -\tau < t \leq t_0$ for some $r,\tau >0$.
    Choose $M> 1+C$, where $C>0$ is the constant from \eqref{eq:Lipschitz-time-bound-psi}, and after decreasing $\tau >0$ if necessary, we can assume that $0<\tau < t_0/2$ and $M\tau < r$.

    Fix some $p\in (s,1)$ and a cut-off function $\eta \in C^\infty_c(-2r,2r)$ satisfying $\ind _{[-r,r]} \leq \eta \leq \ind _{[-2r,2r]}$, and define
    \begin{equation*}
        q(t,x)=a \eta (x-M(t_0-t)) (x-M(t_0-t))_+^p
    \end{equation*}
    for some constant $a>0$ to be chosen later.
    For $t$ and $x$ in the time-space parallelogram $t_0-\tau <t\leq t_0$ and $0<z<r/2$, with $z=x-M(t_0-t)$, we compute
    \begin{equation*}
        \partial_t q (t,x) -Lq(t,x) \leq  aM\eta ' (z) z_+^p +aMp\eta (z) z_+^{p-1} -ac_0z_+^{p-2s} +a c_1 r^{p-2s}
    \end{equation*}
    where we have used
    \begin{equation*}
        -L (\cdot )_+^p (z)=-c_0z ^{p-2s}, \quad -L [(\eta -1)(\cdot )_+^p ] (z) = \int _r^\infty (1-\eta (y))y^p K(y-z)\d y \leq c_1 r^{p-2s}
    \end{equation*}
    for some constants $c_0,c_1>0$.
    Hence, we can choose some small $\rho\in (0,r/2)$ independent of $a$ such that in the smaller parallelogram $\{ t_0-\tau <t\leq t_0, 0<z<\rho \}$, we have $\partial_t q (t,x) -Lq(t,x) \leq 0 $. Note that here we have also used $s>1/2$ to get $p-1>p-2s$.

    Set $w:=\partial _t u $. Note that $w$ is continuous and satisfies $w\geq 0$, $\partial_t w -Lw =0$ in $\{ u>\varphi \}$, and $w= 0$ in $\{ u=\varphi \}$.
    Furthermore, by the strong maximum principle, we have $w>0$ in $\{ u>\varphi \}$.
    Hence, we can choose $a>0$ sufficiently small so that $q\leq w$ at the initial time of the time-space parallelogram $\{ t_0-\tau\} \times \R$ and such that $q\leq w$ in $\{ t_0-\tau <t\leq t_0, z\notin (0,\rho ) \}$.
    Indeed, $\psi(t)\leq (M-1)(t_0-t)$ for $t\leq t_0$, so the initial support of $q$ and the set $\{t_0-\tau\leq t\leq t_0,\ \rho\leq z\leq2r\}$ are compactly contained in $\{u>\varphi\}$.

    Using the comparison principle, we conclude that $az^p=q(t,x)\leq w(t,x)$ in $t_0-\tau <t\leq t_0$, $0<z<\rho$. Therefore, for every $x\in (0, \min \{ \rho, M\tau\})$, we get
    \begin{align*}
        u(t_0,x)-\varphi (x) & \geq u(t_0,x) - u(t_0- x/M,x)
        = \int _0^{x/M} w(t_0 -h,x)\d h \\
        &\geq a \int _0^{x/M} (x-Mh) ^p\d h
        = \frac{a}{M(p+1)}x^{1+p},
    \end{align*}
    which contradicts $\sup _{Q_r(z_0)}(u-\varphi) \lesssim  r^{2-\eps}$.
    We conclude that $z_0$ is a regular free boundary point.

    If the spatial dimension satisfies $d>1$, a similar barrier argument proves that $z_0$ is a regular free boundary point.
    Instead of using the barrier $z_+^p$, one has to attach spatial cones translated in time as above and use the subsolution barrier in cones from \cite[Lemma 4.1]{RosOton2017}.
\end{proof}

Next, we prove a proposition used later in the construction, which allows us to turn the forcing from the tail, viewed as a right-hand side with only \(C_t^{1,1}\) regularity, into a local lower bound for the solution.
\begin{Proposition}\label{Prop:t-5-2-lower-bound}
    Let $s\in (1/2,1)$, $\overline{b}\in C^\beta _p ((-t_1,t_1)\times \R^{d-1})$ for some $\beta >2s$ and $t_1 >0$.
    Let $R>0$ and set
    \begin{equation*}
        D_t := \{ (x',x_d) \, \colon \, \overline{b}(t,x')-R < x_d < \overline{b}(t,x') , ~ |x'|<R \} .
    \end{equation*}
    Assume that $w$ is a bounded supersolution to
    \begin{equation*}
        \partial_t w +(-\Delta )^s w \geq c_0 t^2 \quad \text{for}\quad t\in (0,t_1), ~ x \in   D_t
    \end{equation*}
    for some $c_0>0$. Assume furthermore that $w\geq 0$ globally, and $w(0, \cdot )=0$.

    Then, there exist $c>0$ and $t_2\in (0,t_1)$ depending only on $d$, $s$, $\beta$, $R$, $c_0$, $t_1$, and $ \| \overline{b}\|_{C^\beta _p}$, such that
    \begin{equation*}
        w(t,x',\overline{b}(t,x')-l) \geq c t^{5/2}l^s
    \end{equation*}
    for all $0<t<t_2$, $0<l<  t^{1/(2s)}/2$, $|x'|\leq R/2$.
\end{Proposition}
\begin{proof}
    First, let us prove the proposition in the case $d=1$ using a barrier argument.
    Choose some $\eta \in C^\infty_c((-1,1))$ with $0\leq \eta \leq 1$ and $\eta =1$ on $(-1/2,1/2)$ and set 
    \begin{equation*}
        \Phi (z):= \eta (z) \left( z_+^s+z_+^{3s-1} \right) .
    \end{equation*}
    Using $s\in (1/2,1)$, we get $s<3s-1<2s$.
    Hence, for all $z>0$, we have by \cite[Lemma B.1.6]{RosOton2024Book} 
    \begin{equation*}
        (-\Delta )^s \Phi (z) \leq -c_1 z_+^{s-1} +c. 
    \end{equation*}
    For some small constant $a>0$, which we will define later, set
    \begin{equation*}
        q(t,x) := a t^3 \Phi \left( z \right) \qquad \text{where} \qquad z= \frac{\overline{b}(t)-x}{t^{1/(2s)}}.
    \end{equation*}
    A direct computation yields
    \begin{equation*}
        (\partial_t + (-\Delta )^s)q (t,x) = a t^2 \left[ 3\Phi (z) - \frac{z}{2s}\Phi '(z)+ t^{1-\frac{1}{2s}}\overline{b}' (t) \Phi '(z) + (-\Delta )^s \Phi (z) \right] .
    \end{equation*}
    Note that for all $z>0$, we have $|\Phi (z)|+ |z\Phi '(z)|\leq c$ and $|\Phi '(z)|\leq c z^{s-1}$.
    Therefore, for $x<\overline{b}(t)$, we obtain
    \begin{equation*}
        (\partial_t + (-\Delta )^s)q (t,x) \leq a t^2 \left[ c+ \left( c \| \overline{b}'\|_{L^\infty} t^{1-\frac{1}{2s}}-c_1  \right) z^{s-1}\right] .
    \end{equation*}
    Now choose $0<t_2<\min \{ t_1,1,R^{2s}\}$ sufficiently small such that $c \| \overline{b}' \|_{L^\infty} t_2^{1-\frac{1}{2s}}\leq c_1/2$, which is possible since $s>1/2$.
    By choosing $a>0$ sufficiently small, we obtain for all $0<t<t_2$ and $x\in D_t$
    \begin{equation*}
        (\partial_t + (-\Delta )^s)q(t,x) \leq c a t^2 \leq c_0t^2 \leq (\partial_t + (-\Delta )^s)w(t,x) .
    \end{equation*}
    Moreover, $q(0,\cdot )=0$ and $q(t,\cdot )=0$ outside $(\overline{b}(t)-t^{1/(2s)},\overline{b}(t))\subset D_t$.
    Hence, the comparison principle yields $q\leq w$.

    Evaluating at $0<l<t^{1/(2s)}/2$ for some $0<t<t_2$, we conclude
    \begin{align*}
        w(t,\overline{b}(t)-l)\geq a t^3 \Phi \left( \frac{l}{t^{1/(2s)}} \right) \geq a t^3 \left( \frac{l}{t^{1/(2s)}} \right) ^s =a t^{5/2 }l^s ,
    \end{align*}
    which proves \autoref{Prop:t-5-2-lower-bound} in the case $d=1$.

    For $d>1$, we include a spatial cutoff function $\chi \in C^\infty _c(B_R')$ with $0\leq \chi \leq 1$ and $\chi =1$ on $B_{R/2}'$ and define $q(t,x):= at^3\chi (x')\Phi (z)$ where $z=(\overline{b}(t,x')-x_d )/(t^{1/(2s)})$.
    Now choose $2s-1<\alpha < \min \{ s,\beta -1 \}$. Then, $\overline{b}(t,\cdot )$ has uniformly bounded $C^{1,\alpha}$ spatial norms.
    After rescaling by $t^{1/(2s)}$, we can follow the arguments in the proofs of \cite[Proposition 2.3]{RosOton2017} and \cite[Lemma 2.7]{RosOton2017} to obtain
    \begin{equation*}
        t(-\Delta )^s [\Phi (z(t,\cdot ))] (x) \leq -c_1 z^{s-1} +c z^{\alpha -s} +c \leq -\frac{c_1}{2}z^{s-1} +c \qquad \text{for}\quad z>0 ,
    \end{equation*}
    where in the last step we have absorbed the error term $cz^{\alpha -s}$ into $-c_1 z^{s-1}$, which is possible since $\alpha -s>s-1$.

    Since $\Phi \in C^{s}(\R )$ and $\overline{b}$ is Lipschitz in the spatial variable, we have $[\Phi (z(t,\cdot ))] _{C^s (\R^d)}\leq c t^{-1/2}$.
    Hence, using the product formula involving the carré du champ operator for the fractional Laplacian, we obtain
    \begin{equation*}
        t \left| (-\Delta )^s [\chi \Phi (z)] - \chi (-\Delta )^s [\Phi (z)] \right| \leq ct (1+t^{-1/2}) \leq c , \quad \text{for}\quad t\in (0,t_1).
    \end{equation*}
    From here on, we argue exactly as in the case $d=1$.
\end{proof}

Finally, before starting with the construction of the counterexample, we will prove the following technical lemma which will be used in the construction of the counterexample to guarantee that the support of the obstacle is compact.
\begin{Lemma}\label{Lem:Compact-inverse-frac-lap}
    Let $s\in (0,1)$ and let $F\in C^\infty _c (B_3)$ with $F\geq 0$.
    Then, there exists $H\in C^\infty _c (B_5)$ with $H\geq 0$ such that $(-\Delta )^s H = F$ in $B_4$ and $(-\Delta )^s H \leq 0 $ in $\R ^d \setminus B_4$.
\end{Lemma}
\begin{proof}
    Choose some $\gamma \in C^\infty _c ((4,5))$ with $\gamma \geq 0$ and $\int _{4}^5 \gamma (r)\d r =1$, and let $H_r$ be the solution to $(-\Delta )^s H_r = F$ in $B_r$ with $H_r=0$ in $\R ^d \setminus B_r$.
    We claim that
    \begin{equation*}
        H(x):= \int _4^5 H_r(x) \gamma (r)\d r
    \end{equation*}
    satisfies the desired properties.
    Clearly, $H$ has compact support in $B_5$, $H$ is continuous, bounded, and $H\geq 0$ since these properties are true for $H_r$.

    Note that for all $\eta \in C^\infty _c (B_4)$, we have
    \begin{align*}
        \int _{\R^d} H(x) (-\Delta )^s \eta (x)\d x &= \int _4^5 \int _{\R ^d} H_r(x) (-\Delta )^s \eta (x)\d x \gamma (r)\d r 
        = \int _4^5 \int _{\R ^d} F(x) \eta (x)\d x \gamma (r)\d r \\
        & = \int _{\R ^d} F(x) \eta (x)\d x .
    \end{align*}
    Hence, $(-\Delta )^s H = F$ in $B_4$ in the distributional sense and therefore, we conclude that $H\in C^\infty_{loc}(B_4)$ and $(-\Delta )^s H = F$ holds pointwise in $B_4$.

    To see that $H$ is smooth on the whole of $\R^d$, it is enough to show that $H$ is smooth on $B_6 \setminus B_3$.
    Note that by boundary regularity (see, e.g., \cite[Theorem 1.4]{Abatangelo2020}), for every $r\in [4,5]$, the function $x\mapsto H_r(x)/(r-|x|)_+^s$ is smooth up to the boundary for $x\in \overline{B}_r \setminus B_3$.
    Furthermore, by rescaling the equation for $H_r$ onto the unit ball and using the estimate from \cite[Theorem 1.4]{Abatangelo2020}, we conclude that $Q(r,x):=H_r(x)/(r-|x|)_+^s$ is smooth in $r\in [4,5]$ and $x\in \overline{B}_r \setminus B_3$. 
    Indeed, $r^{-2s}H_r(r \, \cdot)$ solves the zero-exterior problem on $B_1$ with right-hand side $F(r\,\cdot)$.
    By applying \cite[Theorem 1.4]{Abatangelo2020} to difference quotients in $r$, we get smooth dependence on $r$ in every spatial $C^k$ norm of $Q$.

    Hence, using the transformation $y=r-|x|$, we can write for $x\in B_6 \setminus B_3$,
    \begin{equation*}
        H(x) = \int _{|x|}^\infty Q(r,x) (r-|x|)^s \gamma (r)\d r = \int _0^{\infty} Q(y+|x|,x) y^s \gamma (y+|x|)\d y 
    \end{equation*}
    and conclude that $H$ is smooth on the whole of $\R^d$.

    Finally, for $4<|x|<r$, we have $(-\Delta )^s H_r (x) =F(x)=0$, and for $|x|>r$, we have
    \begin{equation*}
        (-\Delta )^s H_r (x) = \int _{B_r} \frac{-H_r(y)}{|x-y|^{d+2s}}\d y \leq 0.
    \end{equation*}
    Hence, we conclude that $(-\Delta )^s H \leq 0$ in $\R ^d \setminus B_4$.
\end{proof}

Now, let us start with the construction of the counterexample.
Let $s\in (1/2,1)$.
We will give all details for the case of spatial dimension $d=1$ and later comment on how the construction can be adapted to any dimension $d>1$.

\textbf{Step 1:} Define $\overline{\varphi} \in C^\infty _c (\R )$ as 
\begin{equation*}
    \overline{\varphi} (x) = \begin{cases}
        -\exp \left( -\frac{1}{1-x^2} \right) &\text{ for } |x|<1,\\
        0 &\text{ for } |x|\geq 1,
    \end{cases}
\end{equation*}
and let $\overline{u}$ be the solution of the obstacle problem
\begin{equation*}
        \min \{ \partial_t \overline{u} +(-\Delta )^s \overline{u} ,\overline{u}-\overline{\varphi }\} = 0 \quad \text{in} \quad (0,T) \times \R  , \qquad 
        \overline{u} (0, \cdot ) = \overline{\varphi} \quad\text{in} \quad \R .
\end{equation*}
By symmetry and the maximum principle (see \cite[Lemma 3.1]{Caffarelli2013}), the solution $\overline{u}$ satisfies
\begin{equation*}
    \overline{\varphi }\leq \overline{u}\leq 0 ,\quad \overline{u} =0 \text{ outside } (-1,1), \quad \overline{u}(t,x)=\overline{u}(t,-x).
\end{equation*}
Furthermore, recall that $\partial_t\overline{u}\geq 0$ (see \cite[Lemma 3.2]{Caffarelli2013}).

Note that there exists some small $a_0\in (0,1)$ such that $(-\Delta )^s \overline{\varphi }<0$ on $(-a_0,a_0)$, which implies
\begin{equation}\label{eq:overline-u-solution-detaches-in-middle}
    \overline{u}(t,x)>\overline{\varphi} (x)\qquad \text{for all}\quad t>0, \,x\in (-a_0,a_0) .
\end{equation}
Indeed, if $\overline{u}(t_0,x_0)=\overline{\varphi} (x_0)$ for some $t_0>0, x_0\in (-a_0,a_0)$, then, using $\partial_t \overline{u}\geq 0$, we would have $\overline{u}(t,x_0)= \overline{u}(t_0,x_0)$ for all $t\leq t_0$ and therefore $\partial_t \overline{u} (t_0,x_0)=0$.
On the other hand, this would imply 
\begin{equation*}
    \partial _t \overline{u} (t_0,x_0)+(-\Delta )^s\overline{u}(t_0,x_0) = \pv \int _{\R } \frac{\overline{\varphi} (x_0)-\overline{u}(t_0,y)}{|y-x_0|^{1+2s}}\d y \leq (-\Delta )^s \overline{\varphi} (x_0)<0 ,
\end{equation*}
contradicting the obstacle problem equation.

Next, we define
\begin{equation*}
    \overline{b}(t):= \sup \{ x>0 \, : \, \overline{u}(t,y) > \overline{\varphi}(y) \text{ for all } y \in (-x,x) \} 
\end{equation*}
so that the points $(t,\overline{b}(t))$ for $t>0$ form a part of the free boundary.
Note that $\overline{b}(t)\in [a_0,1]$ and that $t\mapsto \overline{b}(t)$ is non-decreasing since $\partial _t \overline{u}\geq 0$.
Hence, there exists some $t_\ast >0$ such that $\overline{b}(t)$ is differentiable at $t_\ast$.
Applying \autoref{Prop:Equivalence-reg-free-boundary-point} yields that $(t_\ast ,\overline{b}(t_\ast ))$ is a regular free boundary point.

\textbf{Step 2:} Choose some cut-off function $\chi \in C^\infty_c( (2,3))$ with $0 \leq \chi \leq 1$ and $\chi = 1$ in $(7/3,8/3)$.
Note that the function $\chi (\cdot ) (-\Delta )^s \overline{u}(t_\ast ,\cdot ) $ is non-negative and belongs to $C^\infty _c ((2,3))$.
By \autoref{Lem:Compact-inverse-frac-lap}, there exists $H\in C^\infty _c ((-5,5))$ with $H\geq 0$ such that
\begin{equation*}
    (-\Delta )^s H (x)= \chi (x) (-\Delta )^s \overline{u}(t_\ast ,x)  \quad \text{in} \quad (-4,4), \qquad (-\Delta )^s H \leq 0 \quad \text{in} \quad \R \setminus (-4,4).
\end{equation*}
We define the obstacle $\varphi$ as
\begin{equation*}
    \varphi  := \overline{\varphi }-H \in C^\infty _c (\R)
\end{equation*}
and let $u$ be the solution to the obstacle problem
\begin{equation*}
        \min \{ \partial_t u +(-\Delta )^s u ,u-\varphi \} = 0 \quad \text{in} \quad (0,T) \times \R  , \qquad 
        u (0, \cdot ) = \varphi \quad\text{in} \quad \R .
\end{equation*}

\textbf{Step 3:}
Set $v := u-\varphi $ and $\overline{v}:= \overline{u}-\overline{\varphi}$. We claim that
\begin{equation} \label{eq:v-eq-overline-v-upto-t-ast}
    v(t,\cdot )= \overline{v}(t,\cdot ) \quad \text{for all } t\in [0,t_\ast ].
\end{equation}
To prove \eqref{eq:v-eq-overline-v-upto-t-ast}, we will show that $U:=\overline{u}-H$ satisfies
\begin{equation}\label{eq:obstacle-eq-U}
    \min \{ \partial_t U +(-\Delta )^s U ,U-\varphi \} = 0 \quad \text{in} \quad (0,t_\ast) \times \R  , \qquad 
        U (0, \cdot ) = \varphi \quad\text{in} \quad \R  ,
\end{equation}
and therefore, by uniqueness of the solution to the obstacle problem (see \cite[Lemma 3.1]{Caffarelli2013}), we conclude that $U=u$ in $(0,t_\ast )\times \R$, which implies \eqref{eq:v-eq-overline-v-upto-t-ast}.

To verify \eqref{eq:obstacle-eq-U}, first, note that $U(0,\cdot ) = \overline{u}(0,\cdot )-H = \overline{\varphi}-H = \varphi$.
Next, for $(t,x)\in (0,t_\ast )\times (\R \setminus (2,3))$, we have $(-\Delta )^sH \leq 0$ and therefore, we conclude $\partial _t U(t,x) +(-\Delta )^s U (t,x) \geq 0$.
For $(t,x)\in (0,t_\ast )\times (2,3)$, using $\partial_t \overline{u}\geq 0$, we have
\begin{equation*}
    \partial _t U(t,x) +(-\Delta )^s U (t,x) = (-\Delta )^s \overline{u}(t,x) -\chi (x) (-\Delta )^s \overline{u}(t_\ast ,x) \geq 0 .
\end{equation*}
On the other hand, $U-\varphi = \overline{u}-\overline{\varphi}\geq 0$, and if $U(t,x)-\varphi (x)>0$ for some $(t,x)\in (0,t_\ast )\times \R$, then $x\in (-1,1)$ and thus, $\partial _t U(t,x) +(-\Delta )^s U (t,x) =0$.
This proves \eqref{eq:obstacle-eq-U} and therefore also \eqref{eq:v-eq-overline-v-upto-t-ast}.

Next, we will show
\begin{equation}\label{eq:v-geq-overline-v}
    v (t,\cdot) \geq \overline{v} (t,\cdot ) \quad \text{for all } t>0.
\end{equation}
As above, it suffices to show that $U \leq u$ for $t>t_\ast$.
Assume by contradiction that there exist points with $U>u$.
Choose some $T>t_\ast$ and some small $\xi >0$ such that the function
\begin{equation*}
    q(t,x):=U(t,x)-u(t,x)-\xi (t-t_\ast )
\end{equation*}
is positive at some point $(\hat{t},\hat{x})$ in $(t_\ast ,T] \times \R$.
Note that since $U(\hat{t},\hat{x})>u(\hat{t},\hat{x})\geq \varphi (\hat{x})$, we have $\overline{u}(\hat{t},\hat{x})>\overline{\varphi}(\hat{x})$ and therefore, $\hat{x}\in [-1,1]$.
Hence, we can without loss of generality assume that $q$ attains its positive maximum in $[t_\ast ,T] \times \R $ at $(\hat{t},\hat{x})$.
Therefore, we have $\partial _t q(\hat{t},\hat{x})\geq 0$ and $(-\Delta )^s q(\hat{t},\hat{x}) \geq 0$.
On the other hand, we have $(\partial_tU  +(-\Delta )^sU)(\hat{t},\hat{x})=0$ and $(\partial _t u+(-\Delta )^s u)(\hat{t},\hat{x})\geq 0$, which would imply $(\partial _t q +(-\Delta)^s q)(\hat{t},\hat{x})\leq -\xi $.
Hence, there can be no point with $U>u$ and we conclude \eqref{eq:v-geq-overline-v}.


\textbf{Step 4:} 
Recall from \eqref{eq:overline-u-solution-detaches-in-middle} that there exists some $a_0\in (0,1)$ such that $\overline{u}>\overline{\varphi}$ for $x\in (-a_0,a_0)$ and for all times $t>0$.
Using \eqref{eq:v-eq-overline-v-upto-t-ast}, this also implies $u>\varphi$ for $x\in (-a_0,a_0)$.
Since $\partial _t u>0$ in $\{ u>\varphi \} $, by continuity, there exist some $t_1>0$ and $c_0>0$ such that
\begin{equation}\label{eq:lower-bound-time-derivative-interior}
    \partial_t u\geq c_0 \qquad \text{for} \quad t\in [t_\ast ,t_\ast +2t_1 ], ~ x \in [-a_0/2,a_0/2] .
\end{equation}
Let us now examine the effect on the interval $(7/3,8/3)$.
Recall that by \eqref{eq:v-eq-overline-v-upto-t-ast}, we have $v=u-\varphi =0$ for all $x\in (7/3,8/3)$ and $t\leq t_\ast$.
First, we claim that
\begin{equation}\label{eq:u-detaches-from-obstacle}
    u(t,x)>\varphi (x) \qquad \text{for all}\quad t>t_\ast , ~ x\in(7/3,8/3) .
\end{equation}
Indeed, note that by construction of the obstacle $\varphi$, we get $\partial_t u =(-\Delta )^su=0$ for all $x\in (7/3,8/3)$ at the time $t=t_\ast$. 
Now, assume that \eqref{eq:u-detaches-from-obstacle} does not hold, and there exist $x\in (7/3,8/3)$ and $t\in (t_\ast ,t_\ast +2t_1)$ such that $u(t,x)=\varphi (x)$ and hence, $\partial_t u(t,x)=0$.
Then, using $\partial_t u + (-\Delta )^su\geq 0$ together with \eqref{eq:lower-bound-time-derivative-interior}, we would obtain
\begin{align*}
    \partial _tu(t,x)&\geq - (-\Delta )^su (t,x) 
    = -(-\Delta )^s [u (t,\cdot )- u (t_\ast , \cdot )] (x) 
    = \int _{\R} \frac{u(t,y)-u(t_\ast ,y)}{|x-y|^{1+2s}} \d y \\
    & \geq \int _{-a_0/2}^{a_0/2} \frac{u(t,y)-u(t_\ast ,y)}{|x-y|^{1+2s}} \d y \geq c(t-t_\ast )>0 ,
\end{align*}
which contradicts $\partial_t u(t,x)=0$.
Therefore, \eqref{eq:u-detaches-from-obstacle} follows.

Next, fix some small interval $J\Subset (7/3,8/3)$. We aim to show that $\partial _t u (t ,x) \geq c(t-t_\ast)$ for small $t>t_\ast$ and $x\in J$.
Choose a function $\zeta \in C^\infty _c ((7/3,8/3))$ with $0\leq \zeta \leq 1$ and $\zeta =1$ on $J$.
Recall that $t_1$ was defined in \eqref{eq:lower-bound-time-derivative-interior}.
Decrease $t_1>0$ if necessary such that $t_1  \| (-\Delta )^s \zeta \| _{L^\infty (\R )} \leq 1$.
For some fixed $0<\delta <t_1$, we define
\begin{equation*}
    q_\delta (t,x):= \frac{u(t+\delta,x) -u (t,x)}{\delta} -  (t-t_\ast ) \mu\zeta (x)
\end{equation*}
for some small constant $\mu >0$ which we specify later.
Using that $u$ is a caloric solution in the set described in \eqref{eq:u-detaches-from-obstacle}, we conclude that
\begin{equation}\label{eq:lower-bound-operator-on-q-delta}
    (\partial _t + (-\Delta )^s) q_\delta (t,x) \geq -2\mu
\end{equation} 
for all $t\in (t_\ast , t_\ast + t_1 )$ and $x \in (7/3,8/3)$.
Next, we claim that
\begin{equation}\label{eq:q-delta-geq-0}
    q_\delta (t,x) \geq 0 , \qquad \text{for all}\quad t\in (t_\ast ,t_\ast +t_1), ~ x \in \R .
\end{equation}
Note that $q_\delta ( t_\ast , x)\geq 0$ for all $x\in \R$ and $q_\delta (t , x)\geq 0$ for all $x\notin \supp (\zeta )$, $t\geq t_\ast$.
Now, assume that \eqref{eq:q-delta-geq-0} does not hold.
Then, there exist $\hat{t}\in (t_\ast ,t_\ast +t_1)$ and $\hat{x}\in \R$ such that $q_\delta (\hat{t},\hat{x})<0$.
We can without loss of generality assume that $q_\delta (\hat{t},\hat{x})$ is a global minimum of $q_\delta$ in $[t_\ast,\hat{t}]\times \R$.
Furthermore, note that $\hat{x}\in (7/3,8/3)$.

At this minimum $(\hat{t},\hat{x})$ we have $\partial_t q_\delta (\hat{t},\hat{x})\leq 0$.
Moreover, using \eqref{eq:lower-bound-time-derivative-interior}, we obtain
\begin{align*}
    (-\Delta )^s q_\delta (\hat{t},\hat{x}) &\leq \int _{-a_0/2}^{a_0/2} \frac{q_\delta (\hat {t},\hat{x})- q_\delta (\hat {t},y)}{|\hat{x}-y|^{1+2s}} \d y \leq - \int _{-a_0/2}^{a_0/2} \frac{q_\delta (\hat {t},y)}{|\hat{x}-y|^{1+2s}}\d y \\
    & \leq -c _0 \int _{-a_0/2}^{a_0/2} \frac{1}{|\hat{x}-y|^{1+2s}}\d y \leq -c_1
\end{align*}
for some constant $c_1>0$ independent of $(\hat{t},\hat{x})$ and $\mu>0$ from the definition of $q_\delta$.
Hence, we conclude that $(\partial_t +(-\Delta )^s) q_\delta (\hat{t},\hat{x}) \leq -c_1$, which contradicts \eqref{eq:lower-bound-operator-on-q-delta} if we choose $\mu>0$ such that $2\mu < c_1$.
Therefore, \eqref{eq:q-delta-geq-0} follows for all small $\delta >0$.
For $\delta$ to zero, we obtain $\partial_t v (t,x)=\partial_t u (t,x) \geq \mu (t-t_\ast )$ for all $t\in (t_\ast , t_\ast + t_1)$ and  $x\in J$.
Integrating this bound in time, we conclude that
\begin{equation}\label{eq:lower-bound-v-order-t-squared}
    v(t,x) \geq c (t-t_\ast) ^2 ,\qquad \text{for all}\quad t \in (t_\ast , t_\ast +t_1), ~ x\in J .
\end{equation}

\textbf{Step 5:} 
Recall from Step 1 that $\overline{b}(t)$ describes the free boundary locally around the regular free boundary point $(t_\ast , \overline{b} (t_\ast))$ of $\overline{u}$.
Using \eqref{eq:v-eq-overline-v-upto-t-ast}, we conclude that $(t_\ast , \overline{b} (t_\ast))$ is also a regular point of the obstacle solution $u$.
Denote by $b(t)$ the function which describes the free boundary of $u$ locally around $(t_\ast , \overline{b} (t_\ast))$.
Hence, $b(t)=\overline{b}(t)$ for all $t\leq t_\ast $, and $b(t) \geq \overline{b}(t)$ for all $t\geq t_\ast$ by \eqref{eq:v-geq-overline-v}.
We aim to show $(b-\overline{b})(t_\ast +\tau )\geq c\tau ^{5/2}$ for all small $\tau \geq 0$.

Choose some small $R\in (0,a_0)$ and $\kappa \in C^\infty _c((-2,2))$ with $0\leq \kappa \leq 1$ and $\kappa =1 $ on $(-1,1)$.
Set $w=\kappa (v-\overline{v})$.
Then, by \eqref{eq:v-geq-overline-v}, we have $w\geq 0$ globally, and using \eqref{eq:v-eq-overline-v-upto-t-ast}, we obtain $w(t_\ast ,\cdot )=0$.
Moreover, using \eqref{eq:lower-bound-v-order-t-squared}, we get for all $t\in (t_\ast ,t_\ast +t_1)$ and $x \in (\overline{b}(t)-R,\overline{b}(t))$
\begin{align*}
    \partial_t w + (-\Delta )^s w & = \int _{\R} \frac{(1-\kappa (y)) (v(y)-\overline{v}(y))}{|x-y|^{1+2s}} \d y
    \geq  \int _{J} \frac{v(y)}{|x-y|^{1+2s}} \d y \geq c_0 (t-t_\ast ) ^2
\end{align*}
for some $c_0 >0$.
Hence, after a time shift $t=t_\ast +\tau$, we can apply \autoref{Prop:t-5-2-lower-bound}, and obtain
\begin{equation}\label{eq:lower-bound-w-with-tau-l}
    c\tau ^{5/2}l^s \leq w (t_\ast +\tau , \overline{b}(t_\ast +\tau )-l)
\end{equation}
for all sufficiently small $\tau >0$ and $l\in (0,\tau ^{1/(2s)}/2)$.

On the other hand, using the $C^{1+s}_x$ regularity of $v$, we get
\begin{equation}\label{eq:upper-bound-w-boundary-reg}
    w (t_\ast +\tau , \overline{b}(t_\ast +\tau )-l) \leq v (t_\ast +\tau , \overline{b}(t_\ast +\tau )-l) \leq c (l+(b-\overline{b})(t_\ast +\tau))^{1+s} 
\end{equation}
for sufficiently small $l\geq 0$ and small $\tau \geq 0$.
We want to set $l=(b-\overline{b})(t_\ast +\tau)$ and combine \eqref{eq:lower-bound-w-with-tau-l} and \eqref{eq:upper-bound-w-boundary-reg}.

First, note that by using $b-\overline{b}\in C^\beta_p$ for some $\beta >2s$ (see \cite{Kukuljan2023}), we conclude $l:=(b-\overline{b})(t_\ast +\tau) \leq c \tau ^{\beta /(2s)} <  \tau ^{1/(2s)}/2$ for all small $\tau > 0$.
Furthermore, we have $(b-\overline{b})(t_\ast +\tau)>0$ for sufficiently small $\tau>0$ since otherwise \eqref{eq:lower-bound-w-with-tau-l} and \eqref{eq:upper-bound-w-boundary-reg} would imply $c\tau ^{5/2}l^s \leq c l^{1+s}$, which would yield a contradiction for $l\to 0$.
Hence, we can combine \eqref{eq:lower-bound-w-with-tau-l} and \eqref{eq:upper-bound-w-boundary-reg} to obtain $c \tau ^{5/2} ((b-\overline{b})(t_\ast +\tau) )^s \leq c ((b-\overline{b})(t_\ast +\tau) )^{1+s}$ and conclude that
\begin{equation*}
   c\tau ^{5/2} \leq b(t_\ast +\tau)-\overline{b}(t_\ast +\tau ) 
\end{equation*}
for all small $\tau \geq 0$.
Since $b(t)=\overline{b}(t)$ for all $t\leq t_\ast$, this implies that at least one of the two branches $b$ or $\overline{b}$ is not in $C^{5/2+\eps}_t$ at $t=t_\ast$ for any $\eps >0$.

\begin{proof}[Proof of \autoref{Thm:Existence-Counterex}]
    The existence of a counterexample for spatial dimension $d=1$ follows from the construction in Steps 1-5 above.
    For $d>1$, the same construction can be repeated using analogous radially symmetric functions.
\end{proof}


	
\printbibliography

\end{document}